\documentclass[11pt,reqno]{amsart}

\usepackage[T1]{fontenc}
\usepackage[utf8]{inputenc}
\usepackage{amsmath, amssymb, amsthm, mathrsfs, mathtools}
\usepackage{tikz-cd}

\RequirePackage[T1]{fontenc}
\RequirePackage[utf8]{inputenc}

\RequirePackage{amsmath}
\RequirePackage{amsthm}
\RequirePackage{amsfonts}
\RequirePackage{amssymb}

\RequirePackage{bbm}
\RequirePackage{mathrsfs}
\RequirePackage{stmaryrd}

\RequirePackage{geometry}
\RequirePackage[
    unicode=true,
    pdfusetitle,
    bookmarks=true,
    bookmarksnumbered=false,
    bookmarksopen=false,
    breaklinks=false,
    pdfborder={0 0 1},
    pagebackref=true,   
    colorlinks=true,
    linkcolor=blue,
    citecolor=blue
]{hyperref}

\renewcommand*{\backref}[1]{}

\renewcommand*{\backrefalt}[4]{
    \ifcase #1 \relax     \or        \textit{(Cited on page~#2.)}    \else      \textit{(Cited on pages~#2.)}
    \fi
}

\usepackage{setspace}

\RequirePackage{color}
\RequirePackage{xcolor}
\RequirePackage{tikz}
\RequirePackage{tikz-cd}
\usepackage{graphicx}

\hypersetup{
    colorlinks=true,   
    linkcolor=blue,   
    citecolor=blue,    
    urlcolor=magenta  
}
\usepackage[capitalize, nameinlink]{cleveref}

\RequirePackage{enumitem}
\RequirePackage{ulem}
\usepackage{mathdots}

\providecommand{\theoremname}{Theorem}
\providecommand{\definitionname}{Definition}
\providecommand{\propositionname}{Proposition}
\providecommand{\corollaryname}{Corollary}
\providecommand{\lemmaname}{Lemma}
\providecommand{\examplename}{Example}
\providecommand{\examplesname}{Examples}
\providecommand{\remarkname}{Remark}
\providecommand{\remarksname}{Remarks}
\providecommand{\faitname}{Fact}
\providecommand{\faitsname}{Facts}

\theoremstyle{plain}
\newtheorem{mainresult}{Theorem}

\crefname{mainresult}{Theorem}{Theorems}
\Crefname{mainresult}{Theorem}{Theorems}

\crefname{remarks}{Remark}{Remarks}
\Crefname{remarks}{Remark}{Remarks}

\numberwithin{equation}{section}
\numberwithin{figure}{section}

\theoremstyle{plain}

\newtheorem{thm}{ThÃ©orÃ¨me}[section]

\newtheorem{theorem}[thm]{\theoremname}

\newtheorem{proposition}[thm]{\propositionname}

\newtheorem{cor}[thm]{\corollaryname}
\newtheorem{corollary}[thm]{\corollaryname}

\newtheorem{lemma}[thm]{\lemmaname}

\theoremstyle{definition}

\newtheorem{definition}[thm]{\definitionname}

\theoremstyle{definition}
\newtheorem{rem}[thm]{\remarkname}

\newtheorem{remark}[thm]{\remarkname}

\newtheorem{remarks}[thm]{\remarksname}

\theoremstyle{definition}

\theoremstyle{definition}

\newcommand{\IA}{\mathbb{A}} 
 
\newcommand{\IC}{\mathbb{C}}

\newcommand{\IQ}{\mathbb{Q}} 
\newcommand{\IR}{\mathbb{R}}

\newcommand{\IZ}{\mathbb{Z}}

\newcommand{\R}{\IR}

\newcommand{\Q}{\IQ}
\newcommand{\Z}{\IZ}

\newcommand{\cO}{\mathcal{O}}

\newcommand{\cW}{\mathcal{W}}

\newcommand{\Hom}{\mathrm{Hom}}

\newcommand{\gn}{\mathfrak{n}}

\newcommand{\hF}{\mathbf{h}_F}

\newcommand{\Res}{\operatorname{Res}}
\newcommand{\Spec}{\operatorname{Spec}}

\renewcommand{\dim}{\operatorname{dim}}

\renewcommand{\ker}{\operatorname{ker}}

\newcommand{\ord}{\operatorname{ord}}

\newcommand{\vol}{\operatorname{vol}}
\newcommand{\Frac}{\operatorname{Frac}}

\newcommand{\GL}{\operatorname{GL}}
\renewcommand{\Hom}{\operatorname{Hom}}

\newcommand{\Ind}{\operatorname{Ind}}

\title[Twisted adjoint $p$-adic $L$-function]
{Twisted adjoint $p$-adic $L$-function for ordinary families on unitary groups}

\author{Zheng Wang}
\address{LAGA UMR 7539, Institut Galil\'ee,
Universit\'e Sorbonne Paris Nord (Paris 13)}
\email{zheng.wang@math.univ-paris13.fr}



\begin{document}

\begin{abstract}
Let $F$ be an imaginary quadratic field, let $\alpha$ be the associated quadratic character, let $p$ be an odd prime split in $F$, and let $G$ be a definite unitary group of odd rank $n$. We construct a twisted adjoint $p$-adic $L$-function for ordinary families on $G$ in the weight direction, interpolating the non-critical values $L^{\mathrm{imp}}(\Pi_P,\operatorname{Ad}\otimes \alpha,1)$ at the arithmetic specializations $P$. We realize the twisted adjoint $L$-value as the residue of the Asai $L$-function of the stable base change of $\Pi_P$ to $\mathrm{GL}_n(\mathbb A_F)$ via the Flicker--Rallis period, and then interpolate the \textit{modified} Flicker--Rallis periods by a big linear form on ordinary completed cohomology. Our $p$-adic $L$-function is a canonical ideal whose specializations differ from the expected values by a congruence number and by a control defect which vanishes under a Calegari--Geraghty hypothesis. The interpolation formula includes the modified Euler factor at $p$ and the $p$-adic Gamma factor consistent respectively with the Coates--Perrin-Riou conjecture and the Perrin-Riou conjecture.
\end{abstract}

\maketitle

\section{Introduction}

\subsection{Background and motivation}

Let $f\in S_k(N,\alpha)$ be an elliptic cuspidal eigenform, where $\alpha$ is the quadratic character associated with an imaginary quadratic extension \(F/\mathbb Q\). The arithmetic of the twisted adjoint $L$-value $L(1,\mathrm{Ad}(f)\otimes\alpha)$ and its relation to congruences have been widely studied. For example, combining the results of \cite{Hid81a} and \cite{Urb95}, the algebraic part of this $L$-value measures congruences between the base change of $f$ and non-base-change Bianchi forms over $F$. It is worth noting that, in the sense of Deligne \cite{Del79}, this $L$-value is \textit{non-critical}. To extract the algebraic part, Hida \cite{Hid99} considered the base-change form $f_F$ over $F$ and used the factorization
\begin{align}\label{eq:Hidamiracle}
L(s+k-1,f_F,\mathrm{As})=
L(s,\mathbf{1})L(s,\mathrm{Ad}(f)\otimes\alpha),
\end{align}
from which Hida identified $L(1,\mathrm{Ad}(f)\otimes\alpha)$ with the residue at $s=1$ of the Asai $L$-function. The algebraicity then follows from an integral formula for this residue. Hida \cite{Hid99} further formulated a conjecture, in accordance with the Bloch--Kato conjecture, on the relation between this algebraic value and the corresponding twisted adjoint Selmer group $\mathrm{Sel}(\mathbb{Q},\mathrm{Ad}(f)\otimes\alpha)$. Recently, Tilouine and Urban \cite{TU22} proved a version of Hida's conjecture. As a first step towards interpolating this result in families, Lee \cite{Lee21} investigated a $p$-adic interpolation of $L(1,\mathrm{Ad}(f)\otimes\alpha)$ along Hida families.

The main object of this paper is to extend the picture above to higher rank. At first sight, one might expect \eqref{eq:Hidamiracle} to admit a direct analogue for general $n$. However, \eqref{eq:Hidamiracle} relies on a low-dimensional coincidence: for $n=2$, we have the exceptional identification
$$
 \mathrm{Sym}^2(\rho)\simeq \mathrm{Ad}(\rho)\otimes\det(\rho), \qquad \wedge^2\rho=\det(\rho).
$$
This low-dimensional coincidence is what allows $L(s,\mathbf{1})$ to factor out in Hida's formula. Nevertheless, another observation here is the conjugate self-duality of the automorphic representation $\pi_F$ attached to $f_F$ as a base-change representation with trivial central character. This suggests a natural higher-rank generalization to unitary groups, as conjugate self-dual cuspidal automorphic representations of $\GL_n(\mathbb{A}_F)$ are naturally related to \textit{unitary groups} thanks to the works of Mok \cite{Mok15} and Kaletha--M\'inguez--Shin--White \cite{KMSW14}.

More precisely, let $G$ be a unitary group associated with $F/\mathbb{Q}$, let $\Pi$ be an automorphic representation of $G$, and let $\Pi^F=\mathrm{SBC}(\Pi)$ denote its stable base change to $\GL_n(\mathbb{A}_F)$. Then $\Pi^F$ is conjugate self-dual. For odd $n$ (similar results hold for even $n$), one obtains \begin{equation}\label{eq:Un_Asai} L(s,\Pi^F,\mathrm{As^+}) =
\zeta_{\mathbb{Q}}(s)
L(s,\Pi,\mathrm{Ad}\otimes\alpha).
\end{equation}
We again identify the non-critical $L$-value $L(1,\Pi,\mathrm{Ad}\otimes\alpha)$  with the residue at $s=1$ of the Asai $L$-function of $\Pi^F$. This residue admits an automorphic interpretation through the Flicker--Rallis period, see for example \cite[Proposition~3.2]{Zha14}. This interprets $L(1,\Pi,\mathrm{Ad}\otimes\alpha)$ as a period and serves as a higher-rank analogue of Hida's integral formula, which allows us to study its algebraicity and to seek a $p$-adic interpolation.

In the present work, we focus on the $p$-adic interpolation of Asai residues arising from the stable base change of ordinary families on definite unitary groups via the interpolation of Flicker--Rallis periods. Through \eqref{eq:Un_Asai}, this yields a $p$-adic $L$-function for non-critical twisted adjoint values. Our construction involves a new normalization of the Eichler--Shimura map and of the test vector. As in related constructions such as \cite{GS93,Kit94,Lee21}, the specialization of the universal eigenclass produces an error term. We describe it by a congruence number and a control defect, and the latter vanishes under a Calegari--Geraghty hypothesis.

\subsection{Main results}

We now summarize the main results of the paper. Let $F/\mathbb{Q}$ and $\alpha$ be as above, and let $p$ be an odd prime which splits in $F$. We assume throughout the paper that $n$ is odd, so that we may choose a definite unitary group which is quasi-split at every finite place \cite[Section~2.1]{Ger19}.

Let $G^F=\mathrm{Res}_{F/\mathbb{Q}}\GL_n$, and let $\cO$ be the ring of integers of a sufficiently large finite extension $K$ of $\mathbb{Q}_p$. Let $T_n$ be the diagonal torus of $\GL_n$, $T^1_n=\ker(T_n(\mathbb{Z}_p)\to T_n(\mathbb{F}_p))$, and $\Lambda=\cO[[T^1_n]]$ the weight algebra. Let $\Lambda_F=\mathcal{O}[[T_n^1\times T_n^1]]$, and let $c_\ast : \Lambda_F \rightarrow \Lambda$ be induced by $[t_1,t_2]\mapsto [t_1t_2^{-1}]$. We write $\hF$ for the universal ordinary Hecke algebra of $G^F$.

We first describe the local calculation at $p$. Let $\Pi^F$ be a regular algebraic cohomological conjugate self-dual ordinary (in the sense of \cref{subsection:ordinary}) cuspidal automorphic representation of $\GL_n(\mathbb A_F)$. The first main result is a $p$-adic Rankin--Selberg period for $\GL_n\times \GL_n$, in this conjugate self-dual setting.

\begin{mainresult}\label{thm:pRS}
Let $W^{\ord}$ be the ordinary Whittaker function in the Whittaker model of $(\Pi^F)_p$ normalized by $W^{\ord}(I_n,w_n)=1$. We define a modified $p$-local Rankin--Selberg period whose evaluation at $W^{\ord}$ agrees with the Coates--Perrin-Riou modifying factor, up to an explicit sign $c_{\Pi^F}\in\{\pm1\}$ which is calculated in \cref{cor:Euler-factor}, see \cref{thm:explicit}. If $(\Pi^F)_p$ is Iwahori-spherical, then $c_{\Pi^F}=1$. \end{mainresult}

Following this, in \cref{section:interpolation}, we also construct a modified cohomological Flicker--Rallis functional $\mathbb L_\mu$ whose evaluation on the normalized ordinary Eichler--Shimura class chosen in \cref{subsection:EichlerShimura} is expressed in terms of the Asai residue and the Coates--Perrin-Riou modifying factor, up to some explicit constant, see \cref{prop:cohomological-Asai}. On the ordinary completed cohomology (see \cref{subsection:Hecke} for definition), we construct a big evaluation map $\mathbb L_\Lambda$ with values in $\Lambda$, which is $\Lambda_F$-linear via $c_\ast$ and interpolates the $\mathbb L_\mu$ for every dominant weight $\mu$, see \cref{prop:interpolation}.

\medskip
Next we construct $p$-adic $L$-functions interpolating the Asai residues along Hida families of $G^F$. Let $\mathfrak m$ be a non-Eisenstein maximal ideal of $\hF$, let $\mathbb T=(\hF)_{\mathfrak m}$, and let $\mathbb H$ be the top degree ordinary completed cohomology localized at $\mathfrak m$. Let $\mathbb I$ be a normal domain, finite and torsion-free over $\Lambda$, with fraction field $\mathcal K$, regarded as a $\Lambda_F$-algebra through $c_\ast$, and let $\lambda^F:\mathbb T\to\mathbb I$ be a Hida family. Let $\overline{\mathbb H}_{\mathbb I}$ be the image of $\mathbb H\otimes_{\Lambda_F}\mathbb I$ in $\mathbb H\otimes_{\Lambda_F}\mathcal K$, and let $\overline{\mathbb H}{}^{\lambda^F}_{\mathbb I}$ be its projection to $(\mathbb H\otimes_{\Lambda_F}\mathcal K)[\lambda^F]$, which is a torsion-free $\mathbb I$-module of rank one. Evaluating $\mathbb L_\Lambda$ on it gives a canonical $\mathbb I$-submodule
\[
\mathfrak L_p:=\mathbb L_{\Lambda}\otimes_{\Lambda_F} \mathcal{K}\bigl(\overline{\mathbb H}{}^{\lambda^F}_{\mathbb I}\bigr)\subset\mathcal K .
\]

For an arithmetic point $P\in \Spec(\mathbb I)$ of dominant weight $\mu$, let $\Pi_P$ be the cuspidal automorphic representation of $\GL_n(\mathbb A_F)$ attached to $\lambda^F\bmod P$, and let $\cO_P$ be the integral closure of $\cO$ in the residue field of $P$. Let $\overline H_\mu$ be the torsion-free quotient of the $\mathfrak m$-localized ordinary cohomology of weight $\mu_F$. We define two ideals of $\cO_P$ which measure the defect of interpolation: the congruence number $f_P$ which generates the Fitting ideal of the congruence module of $\Pi_P$ in $\overline H_\mu\otimes_\cO\cO_P$, and the control defect $\mathfrak d_P$ which is characterized as follows: after projection to the $\Pi_P$-eigenline, the image of $\mathbb H$ is $\mathfrak d_P$ times the image of $\overline H_\mu\otimes_\cO\cO_P$ (\cref{lem:defect}).

\begin{mainresult}[\cref{thm:padicL-ideal,thm:padicL}]\label{thm:main_congruence}
Assume $p>n+1$, \eqref{eq:split}, and that the tame conductor of $\Pi_P$ is $\mathfrak n$ for every arithmetic point $P$. Then for every such $P$ above weight $\mu$, we have $\mathfrak L_p\subset\mathbb I_P$ and
\[
\mathfrak L_p(P)=\mathfrak d_P\cdot p^n\,\Delta_\mu\,\mathcal E_p(\Pi_P)\,
\frac{\operatorname*{Res}_{s=1}L^{\mathrm{imp}}(\Pi_P,\mathrm{As},s)}{\Omega_{t_F,P}\,f_P}\cdot\cO_P ,
\]
where $\mathfrak L_p(P)$ is the $\cO_P$-module generated by the values at $P$ of the elements of $\mathfrak L_p$. Moreover, if \eqref{eq:Van} holds for one dominant weight, then $\mathfrak d_P=\cO_P$. If $\overline{\mathbb H}{}^{\lambda^F}_{\mathbb I}$ is free over $\mathbb I$, then $\mathfrak L_p$ is principal.\end{mainresult}

Here $\Delta_\mu:=\prod_{1\le i<j\le n}(\mu_i-\mu_j+j-i)!$, the factor $p^n$ comes from the volume of the level at $p$, $\mathcal E_p(\Pi_P)$ is the modified Euler factor of \cref{thm:pRS}, and $\Omega_{t_F,P}$ is the integral cohomological period of \cref{subsection:EichlerShimura}; see \cref{rmk:perrinriou} for a discussion on $\Delta_\mu$ and $\Omega_{t_F,P}$. The freeness of $\overline{\mathbb H}{}^{\lambda^F}_{\mathbb I}$ over $\mathbb I$ holds for instance if $\mathbb H$ is free of rank one over $\mathbb T$, which is proved in an analogous setting in \cite[Theorem~13]{TU24} under the usual assumptions for the Calegari--Geraghty patching method \cite{CG18}. The same argument may apply here, but our deformation problem with mirahoric tame level is more delicate.

Now let $G$ be a definite unitary group associated with $F/\mathbb{Q}$ such that $G(\mathbb{R})\simeq U(n)$. Let $\mathbf{h}$ be the universal ordinary Hecke algebra of $G$ constructed in \cite{Ger19}. The main result \cref{thm:bcHida} of \cref{section:unitary} is the stable base change on universal ordinary Hecke algebras. This result and \cref{thm:main_adjoint} rely on the endoscopic classification of \cite{Mok15,KMSW14} for unitary groups, see \cref{section:unitary}.

\begin{mainresult}\label{thm:main_base_change}
Let $\mathfrak m_G\subset\mathbf h$ be a non-Eisenstein maximal ideal. Then there exists a unique non-Eisenstein maximal ideal $\mathfrak m_F\subset\hF$, together with a canonical continuous surjective homomorphism of $\Lambda_F$-algebras
\[
\theta:
(\hF)_{\mathfrak m_F}
\twoheadrightarrow
\mathbf h_{\mathfrak m_G},
\]
which is compatible with the stable base change of the Hecke operators at split places and at $p$.
\end{mainresult}

In particular, the base-change construction of \cref{thm:main_base_change} attaches to every ordinary Hida family of $G$ a conjugate self-dual Hida family of $G^F$. Combining \cref{thm:main_congruence} above with \eqref{eq:Un_Asai}, we obtain the following theorem, which is the main result of this paper.

\begin{mainresult}[\cref{thm:unitarypadicL}]
\label{thm:main_adjoint}
Let $\lambda:\mathbf{h}\longrightarrow \mathbb I$ be an ordinary Hida family, where $\mathbb I$ is a normal domain, finite and torsion-free over $\Lambda$, and assume that its residual Galois representation is absolutely irreducible. Let $\mathfrak L_p$ be the ideal of \cref{thm:main_congruence} attached to the stable base change of $\lambda$ given by \cref{thm:main_base_change}. Assume $p>n+1$ and \eqref{eq:split}. Then for every arithmetic point $P$ above weight $\mu$, \[
\mathfrak L_p(P)=\mathfrak d_P\cdot p^{n-1}\,\Delta_\mu\,
\mathcal E_p^{\mathrm{Ad}\otimes\alpha}(\Pi_P)\,
\frac{L^{\mathrm{imp}}(\Pi_P,\mathrm{Ad}\otimes\alpha,1)}{\Omega_{t_F,P}\,f_P}\cdot\cO_P .
\]
If \eqref{eq:Van} holds for some dominant weight, then $\mathfrak d_P=\cO_P$. If the lattice in \cref{thm:main_congruence} is free over $\mathbb I$, then $\mathfrak L_p$ is principal.
\end{mainresult}

Here $\Pi_P$ can be any automorphic representation of $G(\mathbb A_{\mathbb Q})$ realizing $\lambda\bmod P$, and $\Omega_{t_F,P}$, $f_P$ and $\mathfrak d_P$ are defined by its stable base change $\Pi_P^F=\mathrm{SBC}(\Pi_P)$ as above. The factor $\mathcal E_p^{\mathrm{Ad}\otimes\alpha}(\Pi_P)$ is the Coates--Perrin-Riou modifying factor of $\mathrm{Ad}(\Pi_P)\otimes\alpha$. The power $p^{n-1}$ instead of $p^n$ comes from the factor $1-p^{-1}$ relating the two modifying factors at $p$, see \eqref{eq:CPR}.

\begin{remarks}\label{rmk:perrinriou}
Let $M_P=\mathrm{Ad}(M_{\Pi_P})\otimes\alpha(1)$, where $M_{\Pi_P}$ is the motive conjecturally attached to $\Pi_P$, so that $L(M_P,s)=L(s+1,\Pi_P,\mathrm{Ad}\otimes\alpha)$ and $s=0$ is not critical for $M_P$.
\begin{enumerate}
\item The period of $L(M_P,0)$ predicted by the conjectures of Beilinson and Bloch--Kato \cite{Bei85,BK90}, in the formulation of Fontaine and Perrin-Riou \cite{FP94,PR95}, is a Beilinson regulator. Periods of this type were studied in \cite{Urb95,TU22} for $\GL_2$ over an imaginary quadratic field and in \cite{Ricoul25} for $\GL_3$ and $\mathrm U(2,1)$, and we expect $\Omega_{t_F,P}$ to be such a period.

\item One can check that, at the trivial character, \cref{thm:main_adjoint} has the shape predicted by \cite[Conjecture~4.2.2]{PR95}. For a suitable type at infinity, $\Delta_\mu$ is the $p$-adic factor at infinity of loc.\ cit., while the complex factor at infinity cancels with the archimedean part of $L(M_P,s)$, which explains why no power of $\pi$ occurs. The power of $2$ in the archimedean contribution of \cref{prop:arch-explicit-evaluation} is also consistent with this conjecture.

\item The trivial character is an exceptional zero for $M_P$ excluded from \cite[Conjecture~4.2.2]{PR95}. Thus, the cyclotomic $p$-adic $L$-function of $M_P$ is expected to vanish there, with leading term given by an $\mathcal L$-invariant \cite{Gre94,Ben11}. For the adjoint of an elliptic modular form, Hida identified Greenberg's $\mathcal L$-invariant with the logarithmic derivative of the $\mathbf U_p$-eigenvalue along the Hida family \cite{Hid04}. Our $\mathfrak L_p$ should be understood as an improved $p$-adic $L$-function in the weight direction, in the spirit of Greenberg--Stevens \cite{GS93} and of Hida \cite{Hid88}. 
\end{enumerate}
\end{remarks}

\begin{remark}
Our method does not extend directly to the cyclotomic direction, since it relies on the pole of the Asai $L$-function at $s=1$, which disappears after twisting by a nontrivial character. We hope to construct in the future a two-variable $p$-adic $L$-function, in the weight and cyclotomic variables, which would allow a comparison with \cite[Conjecture~4.2.2]{PR95} at nontrivial characters.
\end{remark}

\subsection{Strategy for the proof}
Let $\Pi^F$ be a conjugate self-dual cohomological ordinary automorphic representation of $G^F(\mathbb A)$ of weight $\mu_F=(\mu,\mu^\vee)$. The cuspidal cohomology of $Y^F(1,1)$ is concentrated in the range $[q_F,t_F]$, where
\[
q_F=\frac{n(n-1)}{2},
\qquad
t_F=q_F+n-1=\frac{n(n+1)}{2}-1.
\]
The latter is also the dimension of the locally symmetric space associated with $\GL_n/\mathbb Q$. This allows us to realize the Flicker--Rallis period cohomologically by
\begin{enumerate}
    \item [1.] restricting the top-degree Eichler--Shimura class $\delta^{t_F}(\phi_f^{\ord})$ to the subspace $X^\Q$ associated to $\GL_n/\Q$ in the locally symmetric space $X^F$ associated to $\GL_n/F$,
\item [2.] pairing the algebraic coefficient systems, via $V_{\mu_F}(\cO)\cong V_{\mu}(\cO) \otimes V_{\mu^\vee}(\cO)$,
\item [3.] integrating in top degree.
\end{enumerate}
The Flicker--Rallis period formula then relates this evaluation to the Asai residue. To study its algebraicity and interpolate it $p$-adically, we need to do some modifications. 

At $p$, we use a translation, in the spirit of \cite{Loe21} and following the methods of \cite{DZ24,LS25}. The translated support becomes transverse to the diagonal, which reduces the local period to an explicit integral by \cite{LLSS23}. This yields the Coates--Perrin-Riou modifying factor, up to the explicit sign of \cref{thm:pRS}. At infinity, we use the normalization in \cite{HMN25} (see also \cite{Wan26}), and the archimedean contribution is computed in \cref{prop:arch-explicit-evaluation}, giving the $p$-adic Gamma factor $\Delta_\mu$.

To interpolate this modified Flicker--Rallis period, \cref{section:interpolation} uses ordinary completed cohomology and Hida's independence-of-weight formalism \cite{ACC23,Hid95,KT17}. At finite levels, we establish $\mathbb{L}_\mu$ as a cohomological analogue of the modified Flicker--Rallis period. We then construct a big linear form $\mathbb L_\Lambda$ on the ordinary completed cohomology interpolating $\mathbb{L}_\mu$ at every cohomological weight.

We next fix a Hida family $\lambda^F$. In \cref{section:Hida}, following \cite{KT17}, we construct a perfect complex over $\Lambda_F$ whose cohomology computes the ordinary completed cohomology. Then the specialization spectral sequence gives a control in top degree after inverting $p$, and an integral control under the hypothesis \eqref{eq:Van}.  Using semisimplicity and multiplicity one at arithmetic points, we can show that $\mathbb H$ is free of rank one over $\mathbb T$ locally at every arithmetic point. Using congruence module theory, we further show that the specialization of $\overline{\mathbb H}{}^{\lambda^F}_{\mathbb I}$ at $P$ differs from the $\cO_P$-basis of the $\Pi_P$-isotypic one-dimensional subspace by the ideal $\mathfrak d_Pf_P^{-1}$. Taking $\mathfrak L_p:=\mathbb L_\Lambda (\overline{\mathbb H}{}^{\lambda^F}_{\mathbb I})$ then gives \cref{thm:main_congruence}.

Finally, in \cref{section:unitary} we establish the stable base change of big ordinary Hecke algebras. The construction uses the classical base-change maps between the sub-Hecke algebras consisting of operators at split unramified primes and places above $p$. After localization, the associated Galois representations and Chebotarev density identify the localized Hecke algebras with these subalgebras. Then passing to the inverse limit gives the morphism $\theta$ of \cref{thm:main_base_change}, and composing a unitary Hida family $\lambda$ with $\theta$ gives its stable base change $\lambda^F$. The Asai interpolation \cref{thm:main_congruence} together with \eqref{eq:Un_Asai} then gives the interpolation formula of \cref{thm:main_adjoint}.

\section*{Acknowledgements}
The author is deeply grateful to his advisor Jacques Tilouine for suggesting this project, for numerous inspiring conversations, and for his constant support. It is a profound pleasure to dedicate this article to Jacques Tilouine on the occasion of his retirement.
The author is also sincerely grateful to his coadvisor Daniel Disegni for suggesting the use of the techniques developed in \cite{DZ24} and for directing his attention to \cite{LS25}.
The author would also like to thank Tristan Ricoul, whose work has been an important source of inspiration for several aspects of this paper, particularly those concerning periods in \cref{section:L} and stable base change in \cref{subsection:base change}.
He warmly thanks Rapha{\"e}l Beuzart-Plessis for helpful conversations, and Tasho Kaletha for answering his question about stable base change. He thanks Lichang Zhang and Xiaoyu Zhang for useful discussions on techniques in \cref{section:Euler,section:interpolation}, and Shih-Yu Chen for helpful comments on \cref{subsection:cohomologicalinterpretation}.
He benefited from discussions with Lambert A'Campo and Yuanyang Jiang on deformation theory and local-global compatibility, which led him to adopt the argument presented in \cref{section:Hida} instead of an earlier version relying on the Calegari--Geraghty patching argument.
A significant part of this work was completed at the Centre International de Rencontres Math{\'e}matiques (CIRM) during a conference in February 2026, where a key insight leading to \cref{section:Euler} arose. The author is grateful to the organizers for their warm hospitality and for providing an excellent research environment.

During the preparation of this article, the author was a doctoral fellow of the MathPhDInFrance program, coordinated by the
Fondation Sciences Math{\'e}matiques de Paris (FSMP), enrolled at the
{\'E}cole Doctorale Galil{\'e}e and hosted by LAGA.

\medskip
\noindent\textit{AI disclosure.} AI was used for computations in \cref{lem:open-orbit-representative}, \cref{cor:representative-sign}, \cref{lem:diagonal} and \cref{prop:arch-explicit-evaluation}. It was also used to search the literature and polish the text. 
\medskip

\medskip
\noindent\textit{Funding.} This project has received funding from the European Union's Horizon Europe research and innovation programme under the Marie Sk\l odowska-Curie grant agreement No.~101126554. This work received support from the French government under the France 2030 investment plan, as part of the Initiative d'Excellence d'Aix-Marseille Universit\'e -- AMIDEX AMX-23-COFU-01.

\section{Notation}\label{section:2}

In this section, we fix the notation and recall some definitions and well-known properties of automorphic $L$-functions.

\subsection{Basic notation}\label{subsection:notations}
Let $L$ be a number field. We denote by $\mathcal{O}_L$ its ring of integers, $\mathfrak{d}_L$ its different and $D_L$ its discriminant. If $v$ is any place of $L$, we denote by $L_v$ the completion at $v$. When $v$ is finite, we denote by $\mathcal{O}_{L_v}$ (or simply $\mathcal{O}_v$ when the context is clear) its ring of integers and $\varpi_v$ a uniformizer of $L_v$. Let $S_\infty(L)$ be the set of archimedean places of $L$, $\mathbb{A}_L$ the adeles of $L$ and $\mathbb{A}_{L,f}$ its finite part. When $L = \mathbb{Q}$, we simply write $\mathbb{A}$ and $\mathbb{A}_f$.

Let $n \geq 1$ be an integer. Let $\GL_n$ denote the general linear group of degree $n$, $B_n$ its standard upper-triangular Borel subgroup, $N_n$ and $T_n$ respectively the unipotent radical and the maximal torus of $B_n$. Let $Z_n$ denote the center of $\GL_n$. We also denote by $G^F$ the $\mathbb{Q}$-algebraic group $\mathrm{Res}_{F/\mathbb{Q}}(\GL_{n/F})$, whose $A$-points are given, for any $\mathbb{Q}$-algebra $A$, by $G^F(A) = \GL_n(F \otimes_{\mathbb{Q}} A)$.

Let $K_\infty^F=U(n)$ be the maximal compact subgroup of $G^F(\mathbb R)=\GL_n(\IC)$, and let $\mathfrak g_\infty^F$ and $\mathfrak k_\infty^F$ denote the Lie algebras of $G^F(\mathbb R)$ and $K_\infty^F$, respectively. Let $Z_\infty^F$ denote the archimedean center. We set $ \mathfrak p_\infty^F := \mathfrak g_\infty^F/ (\mathfrak k_\infty^F+\mathbb R\cdot I_n). $ Equivalently, viewing $M_n(\IC)$ as a real Lie algebra, one has $ M_n(\IC) = \mathbb R\cdot I_n \oplus \mathfrak u(n) \oplus H_n^0, $ where $H_n^0$ is the real vector space of trace-zero Hermitian matrices. Thus $ \mathfrak p_\infty^F\simeq H_n^0$ with $ \dim_{\mathbb R}\mathfrak p_\infty^F=n^2-1. $ We write $\mathfrak p_{\infty,\IC}^F$ for its complexification and $(\mathfrak p_{\infty,\IC}^F)^*$ for its dual.

We denote by $\psi_{\mathbb{Q}} = \bigotimes_v \psi_{\mathbb{Q}_v} : \mathbb{Q}\backslash\mathbb{A} \to \mathbb{C}^\times$ the additive unramified character defined by:
\[
    \psi_{\mathbb{Q}_p}(x) = \exp(-2\sqrt{-1}\pi[x]_p), \quad x \in \mathbb{Q}_p,
\]
\[
    \psi_{\mathbb{R}}(x) = \exp(2\sqrt{-1}\pi x), \quad x \in \mathbb{R}.
\]

Here $[x]_p := \sum_{k=-m}^{-1} c_k p^k$ is the $p$-fractional part of $x = \sum_{k=-m}^{\infty} c_k p^k$. For the fixed imaginary quadratic field $F=\Q(\sqrt d)$, where $d<0$ is square-free, we fix throughout the additive character
\[
\psi_F=\bigotimes_w\psi_w:
F\backslash\mathbb{A}_F\longrightarrow\mathbb{C}^\times
\]
defined by $ \psi_F(x) = \psi_\Q\!\left( \mathrm{Tr}_{\mathbb{A}_F/\mathbb{A}_\Q}(\sqrt d\,x) \right). $ Since $\mathrm{Tr}_{F/\Q}(\sqrt d)=0$, the restriction of $\psi_F$ to $\mathbb{A}_\Q$ is trivial. Moreover, $\psi_F^c=\psi_F^{-1}$. We denote by $\alpha$ the quadratic character of $\Q^\times\backslash\mathbb{A}_\Q^\times$ attached to $F/\Q$.

Let $\mathfrak d_F$ denote the different of $F/\Q$, and set $\mathfrak f:=\sqrt d\,\mathfrak d_F.$ Then the conductor of $\psi_F$ is $\mathfrak f^{-1}$. More explicitly,
\[
\mathfrak f=
\begin{cases}
(d), & d\equiv 1\pmod 4,\\
(2d), & d\equiv 2,3\pmod 4.
\end{cases}
\]
 If $\psi : F\backslash\mathbb{A}_F \to \mathbb{C}^\times$ is any additive character, it defines a character of $N_n(F)\backslash N_n(\mathbb{A}_F)$, also denoted by $\psi$ and defined by $    \psi(n) = \psi(n_{1,2} + \cdots + n_{n-1,n})$ for $n \in N_n(\mathbb{A}_F). $

\subsection{Measures}\label{subsec:measure}

We choose the additive Haar measure on $\mathbb{A}_F$ to be self-dual with respect to $\psi_F$, and for every place $v$ of $\Q$ we fix the additive Haar measure $dx_v$ on $\Q_v$ which is self-dual with respect to $\psi_{\Q_v}$. At the real place this is the Lebesgue measure. For $n\geq1$ we equip $\GL_n(\Q_v)$ with the gauge measure $ dg_{v} = |\det g|_v^{-n} \prod_{1\leq i,j\leq n} dx_v(g_{ij}) $ and $N_n(\Q_v)$ with the product measure $ dn_{v} = \prod_{1\leq i<j\leq n} dx_v(n_{ij}), $ so that $\vol(N_n(\Z_q),dn_{q})=1$ for every finite prime $q$. We equip $Z_n(\R)\simeq\R^\times$ with the multiplicative Haar measure $d^\times z=|z|^{-1}dz$ and $O(n)$ with the probability Haar measure. The quotient measures on $Z_\infty K_\infty\backslash \GL_n(\R)$ are taken with respect to these choices.

Let $w$ be a finite place of $F$. Since the conductor of $\psi_w$ is $\mathfrak f_w^{-1}$, the self-dual Haar measure $dx_w$ on $F_w$ satisfies $ \vol(\cO_w,dx_w) = \mathrm N(\mathfrak f_w)^{-1/2}. $ For the archimedean place, we use the self-dual measure with respect to $\psi_\infty$, namely $ dx_\infty = 2\sqrt{|d|}\,dx\,dy$, where we identify $F_\infty\simeq\mathbb{C}$ and write $z=x+iy$. Then we take the global Haar measure $dx=\prod_w dx_w$ which thus satisfies $\vol(\mathbb{A}_F/F,dx)=1$.

At a finite prime $q$, we will also use the normalized measure $ \left(\prod_{j=1}^{n}\zeta_{\Q_q}(j)\right) dg_{q}, $ for which $\GL_n(\Z_q)$ has volume $1$. In the global Flicker--Rallis period, we use these normalized measures at places away from the fixed tame level and $p$. For the remaining places, we use the measures specified in \cref{section:L,subsection:RankinSelbergLocal}. 

\subsection{Rankin--Selberg $L$-function}
We recall some facts about Rankin--Selberg $L$-functions, which are the prototype of the adjoint and Asai $L$-functions considered below.

\subsubsection{Local and imprimitive factors}
Let $L$ be a non-archimedean local field whose residue field has $q$ elements, let $\psi$ be a non-trivial additive character of $L$, and let $\Pi$ and $\Pi'$ be unitary generic irreducible admissible representations of $\GL_n(L)$. For $W \in \mathcal{W}(\Pi, \psi)$, $W' \in \mathcal{W}(\Pi', \psi^{-1})$ and $\Phi \in \mathcal{S}(L^n)$, consider
\[
    \mathcal{Z}(W, W', \Phi, s) = \int_{N_n(L)\backslash \GL_n(L)} W(g)W'(g)\Phi(e_n g)|\det(g)|^s dg.
\]
For $\mathrm{Re}(s)$ large these integrals converge absolutely and are rational functions of $q^{-s}$, and they span a fractional ideal of $\mathbb{C}[q^{-s}, q^s]$ with a unique generator of the form $P(q^{-s})^{-1}$, where $P \in \mathbb{C}[X]$ and $P(0) = 1$ \cite[Theorem~2.7]{JPSS83}. This generator is the local Rankin--Selberg factor $L(\Pi \times \Pi', s)$. In particular, it does not vanish. As $\Pi$ and $\Pi'$ are unitary, the integrals converge absolutely for $\mathrm{Re}(s) \geq 1$, so $L(\Pi \times \Pi', s)$ has no pole at $s = 1$ \cite[Proposition~1.5]{JS81}. Write
\[
    L(\Pi, s) = \prod_{i=1}^{r} (1 - \alpha_i q^{-s})^{-1}, \qquad L(\Pi', s) = \prod_{j=1}^{r'} (1 - \beta_j q^{-s})^{-1},
\]
with $\alpha_i, \beta_j \in \mathbb{C}^\times$. Then $r \leq n$, with equality if and only if $\Pi$ is unramified \cite[Section~3]{Jac79}. The imprimitive factor is
\[
    L^{\mathrm{imp}}(\Pi \times \Pi', s) = \prod_{i=1}^{r} \prod_{j=1}^{r'} (1 - \alpha_i \beta_j q^{-s})^{-1}.
\]
By \cite[Corollary~3.3]{Jo23}, one has $L^{\mathrm{imp}}(\Pi \times \Pi', s) = P(q^{-s})L(\Pi \times \Pi', s)$ for a polynomial $P$ with $P(0) = 1$, hence $L^{\mathrm{imp}}(\Pi \times \Pi', s)$ has no pole at $s=1$, and the two factors coincide if $\Pi$ and $\Pi'$ are unramified \cite[Section~2]{JS81}.

\subsubsection{Global $L$-function}
Let $E$ be a number field and $\Pi=\otimes_w\Pi_w$, $\Pi'=\otimes_w\Pi'_w$ unitary cuspidal automorphic representations of $\GL_n(\mathbb{A}_E)$. The global Rankin--Selberg $L$-function is defined as $L(\Pi \times \Pi', s) = \prod_w L(\Pi_w \times \Pi'_w, s)$, and $L^{\mathrm{imp}}(\Pi \times \Pi', s)$ is defined in the same way using imprimitive factors.

\begin{theorem}[{\cite{JS81,JPSS83}}]
$L(\Pi \times \Pi', s)$ converges absolutely, uniformly on compact subsets, in some right half-plane, and has a meromorphic continuation to $\mathrm{Re}(s) > 1 - \varepsilon$ for some $\varepsilon > 0$. Its only possible pole there is simple and located at $s = 1$, and it occurs if and only if $\Pi' \simeq \Pi^\vee$.
\end{theorem}

The same holds for $L^{\mathrm{imp}}(\Pi \times \Pi', s)$, since it differs from $L(\Pi \times \Pi', s)$ by finitely many local factors, which neither vanish nor have a pole at $s = 1$.

\subsubsection{Adjoint $L$-functions}
Let $\pi$ be a generic irreducible admissible representation of $\GL_n(L)$. We define its imprimitive adjoint local factor by
\[
L^{\mathrm{imp}}(\pi\times\pi^\vee,s)
=
\zeta_L(s)L^{\mathrm{imp}}(\pi,\mathrm{Ad},s).
\]
Similarly, the local adjoint factor $L(\pi,\mathrm{Ad},s)$ is defined by $L(\pi\times\pi^\vee,s)=\zeta_L(s)L(\pi,\mathrm{Ad},s)$. If $\pi$ is unramified with Satake parameters $\alpha_1,\ldots,\alpha_n$, both factors are equal to
\[
(1-q^{-s})
\prod_{i,j=1}^n
(1-\alpha_i\alpha_j^{-1}q^{-s})^{-1}.
\]
For a cuspidal automorphic representation $\Pi$ of $\GL_n(\mathbb A_F)$, we define $L^{\mathrm{imp}}(\Pi,\mathrm{Ad},s)$ by
\[
L^{\mathrm{imp}}(\Pi\times\Pi^\vee,s)
=
\zeta_F(s)L^{\mathrm{imp}}(\Pi,\mathrm{Ad},s).
\]

\subsection{Asai $L$-functions}
Let $\Pi = \otimes_w \Pi_w$ be a unitary cuspidal representation of $\GL_n(\mathbb{A}_F)$. Each $\Pi_w$ is a unitary generic irreducible admissible representation of $\GL_n(F_w)$.

\subsubsection{Local factors}
Let $v$ be a finite place of $\Q$. If $v$ splits into $w$ and $w'$ in $F$, the local Asai factor is $L(\Pi_v, \mathrm{As}, s) = L(\Pi_w \times \Pi_{w'}, s)$, where $\Pi_w$ and $\Pi_{w'}$ are viewed as representations of $\GL_n(\Q_v)$. It has no pole at $s = 1$ \cite[Proposition~1.5]{JS81}.

Suppose that $v$ does not split, let $w$ be the place of $F$ above $v$, and let $\psi_w$ be a non-trivial unramified additive character of $F_w$ which is trivial on $\Q_v$. For $W \in \mathcal{W}(\Pi_w, \psi_w)$ and $\Phi \in \mathcal{S}(\Q_v^n)$, consider
\[
\mathcal{Z}_v(W, \Phi, s) = \int_{N_n(\Q_v)\backslash \GL_n(\Q_v)} W(g)\Phi(e_ng)|\det(g)|^sdg,
\]
where $e_n = (0, \dots, 0, 1)$. As in the split case, these integrals span a fractional ideal of $\mathbb{C}[q_v^{\pm s}]$ with a unique generator of the form $P(q_v^{-s})^{-1}$, $P(0) = 1$, and $L(\Pi_v, \mathrm{As}, s)$ is defined to be this generator. Since $\Pi_w$ is unitary, the integrals converge absolutely for $\mathrm{Re}(s) \geq 1$ \cite[Proposition p.305]{Fli88}, so $L(\Pi_v, \mathrm{As}, s)$ has no pole at $s = 1$. If $\Pi_w$ is unramified with Satake parameter $(\alpha_i)_{i=1}^n$, then $L(\Pi_v, \mathrm{As}, s)$ is
\[
\prod_{i=1}^n (1 - \alpha_i q_v^{-s})^{-1} \prod_{j<k} (1 - \alpha_j\alpha_k q_v^{-2s})^{-1}
\quad\text{or}\quad
\prod_{i=1}^n (1 - \alpha_i^2 q_v^{-s})^{-1} \prod_{j<k} (1 - \alpha_j\alpha_k q_v^{-s})^{-1},
\]
according as $v$ is inert or ramified in $F$.

\subsubsection{Imprimitive factors}
Suppose that $\Pi$ is ramified above $v$. If $v$ splits, we set $L^{\mathrm{imp}}(\Pi_v, \mathrm{As}, s) = L^{\mathrm{imp}}(\Pi_w \times \Pi_{w'}, s)$. If $v$ does not split, let $\rho_{\mathrm{ur}}$ be the unramified standard module attached to $\rho = \Pi_w$ \cite[Definition~1.3]{Mat13}, an unramified representation of $\GL_r(F_w)$ with $r < n$, and set $L^{\mathrm{imp}}(\Pi_v, \mathrm{As}, s) = L(\rho_{\mathrm{ur}}, \mathrm{As}, s)$. In both cases there is a polynomial $P_v$ with $P_v(0) = 1$ such that $L^{\mathrm{imp}}(\Pi_v, \mathrm{As}, s) = P_v(q_v^{-s})L(\Pi_v, \mathrm{As}, s)$ \cite[Corollaries 3.3 and 4.3]{Jo23}. In particular, $L^{\mathrm{imp}}(\Pi_v, \mathrm{As}, s)$ does not vanish and has no pole at $s=1$. If $\Pi_v$ is unramified, then $P_v = 1$.

\subsubsection{Global $L$-function}
The global Asai $L$-function is $L(\Pi, \mathrm{As}, s) = \prod_v L(\Pi_v, \mathrm{As}, s)$, where $v$ runs over the finite places of $\Q$, and $L^{\mathrm{imp}}(\Pi, \mathrm{As}, s)$ is defined in the same way from the imprimitive factors. Once the prime $p$ is fixed (from \cref{subsection:Hecke} on), we always take the primitive factor at $p$, that is,
\[
L^{\mathrm{imp}}(\Pi,\mathrm{As},s):=L(\Pi_p,\mathrm{As},s)\prod_{v\neq p}L^{\mathrm{imp}}(\Pi_v,\mathrm{As},s),
\]
and similarly for the adjoint $L$-functions. This is the factor produced by our test vector at $p$, see the proof of \cref{proposition:period}.

\begin{theorem}[{\cite[Theorem p.297]{Fli88}, \cite{FZ95}}]
$L(\Pi, \mathrm{As}, s)$ converges absolutely, uniformly on compact subsets, in some right half-plane, and has a meromorphic continuation to $\mathrm{Re}(s) > 1 - \varepsilon$ for some $\varepsilon > 0$. Its only possible pole there is simple and located at $s = 1$, and it occurs if and only if $\Pi$ is $\GL_n(\mathbb{A}_{\Q})$-distinguished.
\end{theorem}

As above, the same holds for $L^{\mathrm{imp}}(\Pi, \mathrm{As}, s)$.

\section{Preliminaries}\label{section:pre}

\subsection{Archimedean parameters of cohomological representations of $\GL_n(\IC)$}
\label{subsec:weight}

We recall the archimedean parameters of cohomological representations of $\GL_n(\IC)$, following \cite[\S3]{Clo90} and \cite[\S8]{Hid95}.

Let $\mu_F\in\Z^{2n}$ be a dominant integral weight, and let $V_{\mu_F}(\IC)$ denote the corresponding irreducible algebraic representation of $\operatorname{Res}_{\IC/\IR}\GL_n$. An irreducible admissible representation $\pi$ of $\GL_n(\IC)$ is said to be cohomological of weight $\mu_F$ if for some $q$
\[
H^q\bigl(
\mathfrak g_\infty^F,K_\infty^FZ_\infty^F;
\pi\otimes V_{\mu_F}(\IC)
\bigr)\neq 0.
\]
Suppose further that the restriction of $\pi$ to $\mathrm{SL}_n(\IC)$ is tempered, which is automatic when $\pi=\Pi_\infty$ for a cuspidal cohomological automorphic representation $\Pi$ of $\GL_n(\IA_F)$. We use the Tate-normalized local Langlands correspondence
\[
\rho_\pi
:=
\operatorname{rec}_{\IC}^{T}(\pi)
=
\operatorname{rec}_{\IC}
\bigl(\pi\otimes|\det|_{\IC}^{(1-n)/2}\bigr),
\]
following the convention of \cite[\S2.1]{CT14}. For a cohomological representation $\pi$, its parameter can be written as
\[
\rho_\pi(z^{-1})
=
\operatorname{diag}
\bigl(
z^{a_1}\bar z^{b_1},
\ldots,
z^{a_n}\bar z^{b_n}
\bigr),
\qquad z\in\IC^\times,
\]
where $a_i,b_i\in\Z$ satisfy $ a_1>\cdots>a_n, b_1<\cdots<b_n, $ and $ a_i+b_i=\mathrm w $ for some integer $\mathrm w$ independent of $i$. The cohomological weight is then given by $ \mu_F = \bigl( \mathbf a-\delta+\mathbf 1,\, w_0(\mathbf b)-\delta+\mathbf 1 \bigr), $ where $ \mathbf a=(a_1,\ldots,a_n), \mathbf b=(b_1,\ldots,b_n), \delta=(n,n-1,\ldots,1), \mathbf 1=(1,\ldots,1), $ and $w_0$ is the longest Weyl element, acting by $ w_0(b_1,\ldots,b_n)=(b_n,\ldots,b_1). $

If $\pi$ is conjugate self-dual, namely $\pi^c\simeq\pi^\vee$, then $ a_i+b_i=n-1$ for $1\leq i\leq n$. Equivalently, its cohomological weight is of the form $ \mu_F=(\mu,\mu^\vee)$ where $ \mu^\vee:=-w_0(\mu). $ In this case, $ a_i=\mu_i+n-i, b_i=i-1-\mu_i. $

For an automorphic representation $\Pi$ of $\GL_n(\IA_F)$, we say that $\Pi$ has cohomological weight $\mu_F$ if its archimedean component $\Pi_\infty$ is cohomological of weight $\mu_F$.

\subsection{New vector theory and Whittaker model for $\GL_n$}\label{subsection:newform}
Let $L$ be a non-archimedean local field of characteristic zero, with valuation ring $\mathcal{O}$ and prime ideal $\wp$. For an integer $c \ge 0$, let $K(\wp^c)$ be the mirahoric subgroup of level $\wp^c$, which is the open compact subgroup of $\GL_n(L)$ formed by matrices in $\GL_n(\mathcal{O})$ whose last row is congruent to $ e_n := (0, \dots, 0, 1) $ modulo $\wp^c$. Let $\pi$ be an irreducible admissible representation of $\GL_n(L)$ which is generic. Let $\psi$ be a non-trivial unramified additive character of $L$, i.e. such that $\psi(\mathcal{O}_L) = 1$ and $\psi(\varpi^{-1}) \neq 1$. We denote by $\mathcal{W}(\pi, \psi)$ the Whittaker model of $\pi$ with respect to $\psi$, and by $\phi \mapsto W_\phi$ the isomorphism $\pi \xrightarrow{\sim} \mathcal{W}(\pi, \psi)$. For any non-negative integer $c$, we denote by $V(c)$ the space of $K(\wp^c)$-fixed vectors in $\pi$. The following theorem is due to Jacquet, Piatetski-Shapiro, and Shalika (see \cite[Section~5]{JPSS81}):

\begin{theorem}\label{thm:newvector}
Let $\pi$ be an irreducible admissible representation of $\GL_n(L)$ which is generic. There exists a non-negative integer $c$ such that $V(c) \neq 0$. Moreover, if $c(\pi) \ge 0$ is the minimal integer with this property, then:
\[
\dim V(c(\pi)) = 1
\]
and $c(\pi)$ coincides with the conductor exponent of $\pi$, characterized by the $\varepsilon$-factor $\varepsilon(s,\pi,\psi)$. In particular, $c(\pi)=c(\pi^\vee)$.
\end{theorem}

The integer $c(\pi)$ of the above theorem is called the \textit{mirahoric conductor} of $\pi$. We will say that $\wp^{c(\pi)}$ is the \textit{mirahoric level} of $\pi$. A nonzero form $\phi$ in $V(c(\pi))$ will sometimes be called a newvector or a newform. In fact, $W_\phi(I_n)\neq 0$ for any nonzero newform $\phi$ in $\pi$ (see \cite[Corollary~4.4]{Miy14}). The unique newform $\phi$ such that $W_\phi (I_n)=1$ is called the \textit{essential vector} of $\pi$ with respect to $\psi$, and is denoted $\phi_\pi^\circ$. When $c(\pi)=0$, i.e. when $\pi$ is unramified, $\phi_\pi^\circ$ is called the \textit{spherical vector}.

\subsection{Hecke algebra and ordinary (completed) cohomology groups}\label{subsection:Hecke}

\subsubsection{Cochains and compactly supported cohomology}
We first follow \cite{KT17} to describe the compactly supported cohomology in terms of cochains. Recall that $G^F=\mathrm{Res}_{F/\Q} \GL_n$. We define
\[ Y^F:= G^F(\IA_{\Q,\infty}) / Z^F_\infty K^F_\infty,\]
which is a manifold. By \cite{BS73}, we can define a smooth manifold with corners $\overline{Y^F}$ by adding boundary strata (corresponding to the $\Q$-rational parabolic subgroups of $G^F$) to $Y^F$, in which $Y^F$ is an open submanifold. Then the action of $G^F(\Q)$ extends naturally to $\overline{Y^F}$ whose action on the boundary $\partial \overline{Y^F}:=\overline{Y^F} \backslash Y^F$ is explicit and preserves the boundary (see for example \cite[\S 3.1.2]{NT16}). Then we can define
 \[\mathfrak{Y}^F=G^F(\Q)\backslash [G^F(\IA_\Q^\infty)\times {Y^F}],\]
 and
\[\overline{\mathfrak{Y}^F}=G^F(\Q)\backslash [G^F(\IA_\Q^\infty)\times \overline{Y^F}],\]
where we give $G^F(\IA_\Q^\infty)$ the discrete topology. Now for any good open compact subgroup $U\subset G^F(\IA^\infty)$ (in the sense of \cite[Section~6.1]{KT17}), we define
\[{Y^F}(U) = \mathfrak{Y}^F/U=G^F(\Q)\backslash [G^F(\IA_\Q^\infty)/U\times{Y^F}]\]
and
\[\overline{Y^F}(U) =\overline{ \mathfrak{Y}}^F/U=G^F(\Q)\backslash [G^F(\IA_\Q^\infty)/U\times \overline{Y^F}].\]
Then $\overline{Y^F}(U)$ is the Borel--Serre compactification of $Y^F(U)$, and we denote by $j_U$ the open immersion $Y^F(U) \hookrightarrow \overline{Y^F}(U)$, and $i_U$ the closed immersion $\partial\overline{Y^F}(U):=\overline{Y^F}(U)\backslash Y^F(U)\rightarrow \overline{Y^F}(U)$.  Now given $M$ a (left) $\Z[U]$-module on which the group $Z^F \cap U \subset U$ acts trivially, we can define a local system $\mathcal{L}_M$ on $Y^F(U)$ as the sheaf of local sections of the morphism
\[
G^F(\Q) \backslash [G^F(\IA_\Q^\infty)\times Y^F \times M] / U \to G^F(\Q) \backslash [G^F(\IA_\Q^\infty)\times Y^F ] / U 
\]
On the left-hand side, the group $G^F(\Q) \times U$ acts by $(\gamma, u) \cdot (g^\infty, x, m) = (\gamma g^\infty u^{-1}, \gamma x, um)$.  Similarly, we can define a local system $\mathcal{L}_M$ on $\overline{Y^F}(U)$, and this will cause no confusion since
\[ R\Gamma_{Y^F(U),c}\mathcal{L}_M= R\Gamma_{\overline{Y^F}(U)}j_{U,!}\mathcal{L}_M.\]
Then $H^*(Y^F(U), M) = H^*(Y^F(U), \mathcal{L}_M)$ and $H_c^*(Y^F(U), M) = H^*(\overline{Y^F}(U), j_{U,!}\mathcal{L}_M)$ are defined. Let $C_{\IA, \bullet}$ denote the complex of singular chains with $\Z$-coefficients, valued in $G^F(\IA_\Q^\infty)\times Y^F$, and $C_{\IA,\bullet}^c$ denote the relative singular chain complex
\[C_{\IA,\bullet}^c=C_\bullet(G^F(\IA_\Q^\infty)\times \overline{Y^F}, G^F(\IA_\Q^\infty) \times \partial\overline{Y^F}; \Z ).\]
They are naturally $\Z[G^F(\Q) \times U]$-modules. Then we define $C^\bullet_{\IA}(U, M) = \Hom_{G^F(\Q) \times U}(C_{\IA, \bullet}, M)$ and $C^\bullet_{\IA, c}(U, M) = \Hom_{G^F(\Q) \times U}(C^c_{\IA, \bullet}, M)$.

\begin{proposition}
There are canonical isomorphisms
\begin{align*}
H^*(Y^F(U), M) &\cong H^*(C_{\IA}^\bullet(U, M)), \\
H_c^*(Y^F(U), M) &\cong H^*(C^\bullet_{\IA, c}(U, M)). 
\end{align*}
\end{proposition}

\begin{proof}
	The first isomorphism is \cite[Proposition~6.2]{KT17}. For the second isomorphism, note that one can choose representatives $g_1,\ldots,g_s\in G^F(\IA_\Q^\infty)$ for $G(F)\backslash G(\mathbb{A}_F^\infty)/U$ and calculate $ \overline{Y^F}(U) = \bigsqcup_{i=1}^s \Gamma_{g_i,U}\backslash \overline{Y^F}. $ For each $g \in G(\mathbb{A}_F^\infty)$, the neat subgroup $\Gamma_{g_i,U}:=g_i U g_i^{-1} \cap G^F(\Q) \subset G(\mathbb{R})$ acts freely on $\overline{Y^F}$, and $\Gamma_{g_i,U}\backslash \overline{Y^F}$ is compact, see \cite[\S 3.1.2]{NT16}. Then the same proof as in \cite[Proposition~6.2]{KT17} works.
\end{proof}

\subsubsection{Hecke operators}
Let $U_p$ denote the $p$-component of $U$, and let $M$ be a finite $\mathbb{Z}_p$-module equipped with a continuous action of $U_p$. We can thus regard $M$ as a $G^{F}(\IA_\Q^{\infty p})\times U_p$-module by projecting to the factor $U_p$. Then for good subgroups $U,V$ and $g\in G^F(\IA_\Q^{\infty p})$, we can define the double coset action $ [UgV]^* : {C}_\IA^\bullet(V,M) \longrightarrow {C}_\IA^\bullet(U,M) $ as follows. Fix a decomposition $ UgV=\coprod_i g_iV (g_i\in G^{\infty,S}), $ and take $\varphi\in{C}_\IA^\bullet(V,M)$. If $(h,\sigma)\in C_{\IA,\bullet}$, then we define
\[
([UgV]^*\varphi)(h,\sigma)
=
\sum_i g_i\varphi(g_i^{-1}(h,\sigma))=\sum_i g_i\varphi(hg_i,\sigma).
\]
It is easy to check that this does not depend on the choice of double coset decomposition and thus defines a map between the cohomology groups $H^\ast(Y^F(U),M)$ and $H^\ast(Y^F(V),M)$. If $U=V$, we see that the Hecke algebra away from $p$, namely $\mathcal{H}(G^F(\IA_\Q^{\infty p}), U^p)$, acts on the groups $H^*(Y^F(U), M)$. One can similarly define these actions on $H_c^*(Y^F(U), M)$.

\medskip
\noindent
We now consider the Hecke action at $p$, which is of most interest in Hida theory. We first introduce some particular open compact subgroups and associated Hecke operators. If $w$ is a finite place of $F$, then we fix a choice $\varpi_w$ of uniformizer of $\mathcal{O}_{F_w}$, and define for each $i = 1, \dots, n$ a matrix $\alpha_{w,i} = \mathrm{diag}(\varpi_w, \dots, \varpi_w, 1, \dots, 1)$ (with exactly $i$ entries equal to $\varpi_w$). If $U$ is good and $U_w = \GL_n(\mathcal{O}_{F_w})$, then the unramified Hecke operators $T_w^i = [U_w \alpha_{w,i} U_w] \in \mathcal{H}(G(F_w), U_w)$ are independent of the choice of $\varpi_w$, and pairwise commute.

If $w$ is a finite place of $F$ and $c \ge b \ge 0$ are integers, then we define an open compact subgroup $I_w(b, c)$ of $\GL_n(\mathcal{O}_{F_w})$ by the formula
\[
I_w(b, c) = \left\{ \begin{pmatrix} t_1 & * & \cdots & * \\ 0 & t_2 & \ddots & \vdots \\ \vdots & \ddots & \ddots & * \\ 0 & \cdots & 0 & t_n \end{pmatrix} \mod \varpi_w^c, \text{ with } t_1 \equiv \cdots \equiv t_n \equiv 1 \mod \varpi_w^b \right\}. 
\]
If $U_w = I_w(b, c)$ for some integers $0 \le b \le c$, then we define the operators $\mathbf U_w^i$ by the same formula $\mathbf U_w^i = [U_w \alpha_{w,i} U_w]$. In contrast to the unramified case, these operators do depend on the choice of $\varpi_w$, but this dependence will not be important in what follows. If $a \in I_w(1, c)$ then we write $\langle a \rangle = [U_w a U_w]$. Note that $I_w(b, c)$ is normal in $I_w(1, c)$, and $\mathbf U_w^i$ defined for different $(b,c)$ are compatible. Thus we suppress the indices, see \cite[Lemma~6.5]{KT17}.

Similarly, if $w$ is a finite place of $F$ and $c \ge b \ge 0$ are integers, then we define the open compact subgroup $\bar{I}_w(b,c)$ of $\GL_n(\mathcal{O}_{F_w})$ by the formula
\[
\bar{I}_w(b,c) = \left\{ \begin{pmatrix} 
t_1 & 0 & \cdots & 0 \\ 
* & t_2 & \ddots & \vdots \\ 
\vdots & \ddots & \ddots & 0 \\ 
* & \cdots & * & t_n 
\end{pmatrix} \mod \varpi_w^c, \text{ with } t_1 \equiv \cdots \equiv t_n \equiv 1 \mod \varpi_w^b \right\}.
\]
If $U_w = \bar{I}_w(b,c)$ for some integers $0 \le b \le c$, then we define the operators $\bar{\mathbf U}_w^i$ by the same formula $\bar{\mathbf U}_w^i = [U_w \bar{\alpha}_{w,i} U_w]$, where $\bar{\alpha}_{w,i}=\mathrm{diag}(1,\ldots,1,\varpi_w,\ldots,\varpi_w)$. We may also omit the indices for the same reason. We define $\langle a\rangle$ for $a\in \bar{I}_w(1,c)$ analogously.
\medskip 
\noindent

Throughout the paper, the levels $U$ we use satisfy $U_p\subset I_{\mathfrak p}(1,1)\times \bar{I}_{\bar{\mathfrak p}}(1,1)$. In particular, they are good under the standing hypothesis by the following lemma.

\begin{lemma}\label{lem:good-gamma1-level}
Assume that $p>n+1$ and $p$ splits in $F$ as $p\mathcal O_F=\mathfrak p\bar{\mathfrak p}$. Then $U$ is a good subgroup in the sense of \cite[\S6.1]{KT17} if $U_p\subset I_{\mathfrak p}(1,1)\times \bar{I}_{\bar{\mathfrak p}}(1,1)$.
\end{lemma}

\begin{proof}
It suffices to verify the neatness condition, and we adapt \cite[Lemma~6.5.2]{ACC23}. Let $g\in G^F(\mathbb A^\infty)$ and $\gamma\in gUg^{-1}\cap G^F(\mathbb Q)$. Identify $F_{\mathfrak p}$ with $\mathbb Q_p$. Since $g_{\mathfrak p}^{-1}\gamma g_{\mathfrak p}\in I_{\mathfrak p}(1,1)$ is unipotent modulo $p$, its characteristic polynomial is congruent to $(X-1)^n$ modulo $p$. For an eigenvalue $\lambda$ of $\gamma$, the element $x=\lambda-1$ is therefore a root of a monic polynomial of degree $n$ whose other coefficients lie in $p\mathbb Z_p$. By comparing valuations, we get $v_p(\lambda-1)\geq1/n$. Since $\{z\in\overline{\mathbb Q}_p^\times: v_p(z-1)\geq1/n\}$ is a group, every element $\zeta$ of the group generated by the eigenvalues of $\gamma$ satisfies $v_p(\zeta-1)\geq1/n$. If such a $\zeta$ is a non-trivial root of unity, then its reduction is $1$, so it has order $p^a$ with $a\geq1$, and $v_p(\zeta-1)=\frac{1}{p^{a-1}(p-1)}\leq\frac{1}{p-1}<\frac1n$, a contradiction. Hence this group is torsion-free, and $gUg^{-1}\cap G^F(\mathbb Q)$ is neat.
\end{proof}

\subsubsection{Coefficient systems}
We now introduce the coefficient systems of most automorphic interest. Write $\GL_n$ for the general linear group over $\IZ$, and $T_n\subset B_n\subset\GL_n$ for its standard diagonal maximal torus and upper-triangular Borel subgroup. We consider coefficient systems on the spaces $Y^F(U)$ corresponding to algebraic representations of $\GL_n$.

Let $\mu=(\mu_1,\ldots,\mu_n)$ with $\mu_1\geq\cdots\geq\mu_n$, and write $w_0\mu$ for the tuple $(w_0\mu)_i=\mu_{n+1-i}$. We define the algebraic representation $V_\mu = \Ind_{B_n}^{\GL_n}(w_0\mu)_{/\Z}$ of highest weight $\mu$, as in \cite[\S1]{Ger19}. Let $\mu^\vee=-w_0\mu=(-\mu_n,\ldots,-\mu_1)$, and define similarly $V_{\mu^\vee} = \Ind_{B_n}^{\GL_n}(w_0\mu^\vee)_{/\Z} = \Ind_{B_n}^{\GL_n}(-\mu)_{/\Z}.$ At the place $\bar{\mathfrak p}$, we use $w_n$ to translate and realize it as $V_{\mu^\vee} \simeq \Ind_{\bar B_n}^{\GL_n}(\mu^\vee)$, which is more compatible with our opposite Iwahori setting.

Let $K$ be the fraction field of a sufficiently large finite extension $\mathcal O$ of $\mathbb Z_p$. We use the standard integral algebraic lattices $V_\mu(\mathcal O)\subset V_\mu(K),$ $V_{\mu^\vee}(\mathcal O)\subset V_{\mu^\vee}(K)$, namely the $\GL_n(\mathcal O)$-stable lattices used in \cite[\S6.4]{KT17} and \cite[\S2.2]{ACC23}. Equivalently, these are the lattices denoted $M_\mu$ and $M_{\mu^\vee}$ in the ordinary coefficient formalism of \cite[\S2.2]{Ger19}. We set
\[
V_{\mu_F}(\mathcal O)
=
V_\mu(\mathcal O)\otimes_{\mathcal O}
V_{\mu^\vee}(\mathcal O),
\qquad
V_{\mu_F}(K)
=
V_{\mu_F}(\mathcal O)\otimes_{\mathcal O}K.
\]
The $w_n$-translated realization at $\bar{\mathfrak p}$ does not change the integral structure, since $w_n\in\GL_n(\mathbb Z_p)$ and $V_{\mu^\vee}(\mathcal O)$ is $\GL_n(\mathbb Z_p)$-stable.

We also fix a rank one submodule which is of extremal weight. This will be the key part of $V_{\mu_F}(\cO)$ in our ordinary setting. Let $L_{\mu} = \mathcal O(w_0\mu) \otimes_{\mathcal O} \mathcal O(-w_0\mu) $ and define the projection map
\[
p_{\mu}
:
V_{\mu_F}(\mathcal O)
\longrightarrow
L_{\mu}.
\]
We also denote by $ \iota_{\mu}: L_{\mu} \longrightarrow V_{\mu_F}(\mathcal O) $ the injection map.  Thus $ p_{\mu} \circ \iota_{\mu} = \operatorname{id}_{L_{\mu}}. $ Note that the two components of $L_{\mu}$ are respectively the lowest weight line and the highest weight line (with respect to $B_n$) in $V_\mu(\mathcal{O})$ and $V_{\mu^\vee}(\mathcal{O})$. Since the characters $-\mu^\vee$ and $\mu^\vee$ are inverse to one another, there is a canonical $T_n(\Z_p)$-equivariant map $ m_{\mu}: L_{\mu} \longrightarrow \mathcal O, $ such that $ m_{\mu}(1\otimes1)=1. $ We write $ m_{\mu,K}$ and $\iota_{\mu,K}$ for their extensions of scalars to $K$. The two induced representations $V_\mu(K)$ and $V_{\mu^\vee}(K)$ are well known to be contragredient to each other. We denote for the moment by
\[\langle \cdot,\cdot \rangle^\circ:
V_\mu(K)\otimes_KV_{\mu^\vee}(K)
\longrightarrow K
\]
the $\GL_n(K)$-invariant pairing normalized by $ \langle \cdot,\cdot \rangle^\circ \circ \iota_{\mu,K}= m_{\mu,K}. $ In particular, we note that the restriction of $\langle \cdot,\cdot \rangle^\circ$ to $L_\mu$ takes values in $\mathcal{O}$.
\medskip

Fixing uniformizers at the two places $\mathfrak p$ and $\bar{\mathfrak p}$ of $F$ above $p$, we identify $F_{\mathfrak p}$ and $F_{\bar{\mathfrak p}}$ with $\Q_p$. Let $D_n = \{ \mathrm{diag}(p^{r_1},\ldots,p^{r_n}) : r_1\geq\cdots\geq r_n \}$, $\bar D_n = \{ \mathrm{diag}(p^{s_1},\ldots,p^{s_n}) : s_1\leq\cdots\leq s_n \}.$ Let $D=D_n\times\bar D_n$ and $B=B_n(\Z_p)\times\bar B_n(\Z_p)$, and let $\Delta=BDB$. Thus $\Delta$ is a semigroup. Let $N=N_n(\Z_p)\times\bar N_n(\Z_p)$, $I=I_{\mathfrak p}(0,1)\times\bar I_{\bar{\mathfrak p}}(0,1),$ $\Delta_I=IDI$. We modify the $\Delta_I$-action on $V_{\mu_F}(K)$ so that it keeps $V_{\mu_F}(\mathcal{O})$. Namely, under the realization
\[
V_{\mu_F}(K)
\simeq
\Ind_{B_n}^{\GL_n}(w_0\mu)(K)
\otimes
\Ind_{\bar B_n}^{\GL_n}(\mu^\vee)(K),
\]
for $\xi=(\xi_1,\xi_2)\in D$ we define
\begin{equation}\label{equation:modified-action}
\xi\circ\Phi
:=
(w_0\mu,\mu^\vee)(\xi^{-1})\,\xi\cdot\Phi.
\end{equation}

The action \eqref{equation:modified-action} preserves $V_{\mu_F}(\mathcal O)$. Indeed, on the first factor, if $\nu$ is a weight of $V_\mu$, then the normalized action of $\xi_1\in D_n$ on the $\nu$-weight space is multiplication by $(\nu-w_0\mu)(\xi_1)$. Since $w_0\mu$ is the lowest weight, $\nu-w_0\mu$ is a non-negative integral combination of the positive roots, and the definition of $D_n$ shows that this scalar lies in $\mathcal O$. The same argument applies to the second factor after conjugation by $w_n$, which exchanges $\bar D_n$ with $D_n$. Hence
\[
\Delta_I\circ V_{\mu_F}(\mathcal O)
\subset
V_{\mu_F}(\mathcal O).
\]
This is the integral normalization of the action used in \cite[Lemma~6.11]{KT17}, \cite[\S2.2]{Ger19} and \cite[\S5.2]{ACC23}, see also \cite[\S6.2]{Hida98} for the original motivation of this normalization. We thus have the following lemma.

\begin{lemma}\label{lem:integral}
$(w_0\mu)(\alpha_{\mathfrak p,i}^{-1})\mathbf U_{\mathfrak p}^i$ and $\mu^\vee(\bar\alpha_{\bar{\mathfrak p},i}^{-1})\bar{\mathbf U}_{\bar{\mathfrak p}}^i$ on $ C_{\mathbb A}^\bullet \bigl( U,V_{\mu_F}(\mathcal O)\otimes_{\mathcal O}K \bigr) $ and $ C_{\mathbb A,c}^\bullet \bigl( U,V_{\mu_F}(\mathcal O)\otimes_{\mathcal O}K \bigr) $ preserve respectively $C_{\mathbb A}^\bullet(U,V_{\mu_F}(\mathcal O))$ and $C_{\mathbb A,c}^\bullet(U,V_{\mu_F}(\mathcal O))$. Consequently they induce endomorphisms of $ H_\ast^\bullet \bigl( Y^F(U),V_{\mu_F}(A) \bigr) $ for $\ast \in \{\varnothing, c, \mathrm{cusp}\}$, and $A= \cO/\varpi^c \cO$ for $c\geq 1$ or $A=\cO$.
\end{lemma}

\begin{proof}
This follows from the discussion on the normalized action above. See also the calculation in \cite[Lemma~6.11]{KT17}.\end{proof}

Denote by $\mathbf U_{\mathfrak p,\mu}^i = (w_0\mu)(\alpha_{\mathfrak p,i}^{-1})\mathbf U_{\mathfrak p}^i$ the induced endomorphism of the complexes $C_{\mathbb{A}}^\bullet(U, V_{\mu_F}(A))$ and $C_{\mathbb{A},c}^\bullet(U, V_{\mu_F}(A))$, for $A= \cO/\varpi^c \cO$ with $c\geq 1$ or $A=\cO$. Similarly, denote by $\bar{\mathbf U}_{\bar{\mathfrak p},\mu^\vee}^i=\mu^\vee(\bar{\alpha}_{\bar{\mathfrak p},i}^{-1})\bar{\mathbf U}_{\bar{\mathfrak p}}^i$, where $\overline{\alpha}_{\bar{\mathfrak p},i}=\operatorname{diag}(1,\ldots,1,\varpi_{\bar{\mathfrak p}},\ldots,\varpi_{\bar{\mathfrak p}})$. Assuming that $p$ splits as $\mathfrak p$ and $\bar{\mathfrak p}$ in $F$, we then define
\begin{equation}
\mathbf U_{p,\mu} = \prod_{i=1}^n \mathbf U_{\mathfrak p,\mu}^i \prod_{i=1}^n \bar{\mathbf U}_{\bar{\mathfrak p},\mu^\vee}^i = \left( \prod_{i=1}^n (w_0\mu)(\alpha_{\mathfrak p,i}^{-1}) \prod_{i=1}^n \mu^\vee(\bar\alpha_{\bar{\mathfrak p},i}^{-1})  \right) \cdot \mathbf U_p,\label{def:Up}
\end{equation}
where $\mathbf U_p:=\prod_{i=1}^n \mathbf U_{\mathfrak p}^i\prod_{i=1}^n \bar{\mathbf U}_{\bar{\mathfrak p}}^i$ denotes the unnormalized operator. It is the double coset operator of $p\,t=(pt_n,p\bar t_n)$, where $t=(t_n,\bar t_n)$ is as in \cref{subsec:twisting_identity}. Hence on the $p$-component of an automorphic representation $\Pi$, the operator $\mathbf U_p$ acts as $\omega_{\Pi_p}(pI_n,pI_n)\,\mathcal U_t$, where $\mathcal U_t$ is the local operator of \cref{subsec:twisting_identity}.

\subsubsection{Ordinary completed cohomology}
For an open compact subgroup $U$ of $G^F(\IA_\Q^\infty)$ and $c\geq b\geq 1$, define $U(b,c)$ to be the good open compact subgroup such that $U(b,c)^p=U^p$, $U(b,c)_p=I_{\mathfrak p}(b,c)\times \bar{I}_{\bar{\mathfrak p}}(b,c)$. The operator $\mathbf U_{p,\mu}$ therefore acts on the groups $H_\ast^\bullet(Y^F(U(c,c)), V_{\mu_F}(\cO/\varpi^c \cO))$ for all $c \ge 1$ and $\ast \in \{\varnothing, c, \text{cusp}\}$. We write $Y^F(c,c)=Y^F(U(c,c))$ if $U$ is clear from context. As these are finite $\mathcal{O}$-modules, we define $e=\lim_{n\rightarrow \infty} \mathbf U_{p,\mu}^{n!}$ to be the conjugate self-dual-ordinary (or simply CSD-ordinary) operator and $eH_c^\bullet (Y^F(c, c), V_{\mu_F}(\cO/\varpi^c \cO))$ to be the CSD-ordinary part on which the $\mathbf U_{p,\mu}$-eigenvalue in $\mathcal{O}$ is invertible, see for example \cite[Section~2.4]{KT17} for details. To define the transition maps, one needs to be cautious, as we use cohomology groups instead of the homology groups used in \cite{KT17}. We first need the following lemma.

\begin{lemma}\label{lem:pullback}
Let $1\leq b\leq c$, let $A=\cO/\varpi^{r}\cO$ for $r\geq 1$ or $A=\cO$. Let $\pi\colon Y^F(U(b,c+1))\to Y^F(U(b,c))$ be the natural covering map, and let $\pi^\ast$ be the pullback map on cochains, given by the inclusion $C^\bullet_{\IA,c}(U(b,c),V_{\mu_F}(A))\subset C^\bullet_{\IA,c}(U(b,c+1),V_{\mu_F}(A))$. Let $S\colon C^\bullet_{\IA,c}(U(b,c+1),V_{\mu_F}(A))\to C^\bullet_{\IA,c}(U(b,c),V_{\mu_F}(A))$ be the double coset operator $[U(b,c)\,\varsigma_p\,U(b,c+1)]^\ast$ normalized by the same factor as in \eqref{def:Up}, where \[\varsigma_p=\bigl(\prod_{i=1}^n\alpha_{\mathfrak p,i},\prod_{i=1}^n\bar\alpha_{\bar{\mathfrak p},i}\bigr)=\bigl(\mathrm{diag}(p^n,\ldots,p),\mathrm{diag}(p,\ldots,p^n)\bigr),\] so that $\mathbf U_p=[U(b,c)\,\varsigma_p\,U(b,c)]^\ast$.\begin{enumerate}
\item We have $S\circ\pi^\ast=\mathbf U_{p,\mu}$ on $C^\bullet_{\IA,c}(U(b,c),V_{\mu_F}(A))$ and $\pi^\ast\circ S=\mathbf U_{p,\mu}$ on $C^\bullet_{\IA,c}(U(b,c+1),V_{\mu_F}(A))$. Moreover, $\pi^\ast$ commutes with the operators $\mathbf U^i_{\mathfrak p,\mu}$, $\bar{\mathbf U}^i_{\bar{\mathfrak p},\mu^\vee}$, with the diamond operators and with the Hecke operators away from $p$.
\item The map $\pi^\ast$ induces isomorphisms $eH^\bullet_c(Y^F(U(b,c)),V_{\mu_F}(A))\xrightarrow{\sim}eH^\bullet_c(Y^F(U(b,c+1)),V_{\mu_F}(A))$.
\end{enumerate}
\end{lemma}

\begin{proof}
The double coset identity $U(b,c)\,\varsigma_p\,U(b,c+1)=U(b,c+1)\,\varsigma_p\,U(b,c+1)$, together with the fact that $U(b,c)\,\varsigma_pU(b,c)$ and $U(b,c+1)\,\varsigma_pU(b,c+1)$ have the same coset representatives, gives (1). This is proved in \cite[Lemmas 2.10 and 2.19]{Ger19}. Then (2) follows since $\mathbf U_{p,\mu}$ is invertible on ordinary parts.
\end{proof}

Let $A=\cO$ or $A=\cO/\varpi^{r}\cO$ with $r\geq1$. For $c\geq1$, the group $U(c+1,c+1)$ is normal in $U(c,c+1)$, and the quotient is represented by diagonal matrices, which normalize $N$ and commute with $\varsigma_p$. Hence the trace map along $U(c+1,c+1)\subset U(c,c+1)$ commutes with $\mathbf U_{p,\mu}$. We define
\[
\tau_c\colon eH_c^\bullet(Y^F(c+1,c+1),V_{\mu_F}(A))\longrightarrow eH_c^\bullet(Y^F(c,c),V_{\mu_F}(A))
\]
as the composite of this trace map with the inverse of the isomorphism $\pi^\ast$ of \cref{lem:pullback}(2). Using the maps $\tau_c$ composed with the reduction $\cO/\varpi^{c+1}\cO\to\cO/\varpi^c\cO$ as transition maps, we define the (CSD-)ordinary completed cohomology group by
\[\varprojlim eH_c^i (Y^F(c, c), V_{\mu_F}(\cO/\varpi^c \cO)).\]
By \cite[Lemma~6.1]{KT17}, the group $U(1,c)/U(c,c)$ acts freely on $Y^F(U(c,c))$ for every $c\geq 1$. The quotient map induces an isomorphism $U(1,c)/U(c,c)\cong T(1,c)$ where $T(1,c)=T_n(1,c)\times T_n(1,c)$ is defined by
\[T_n(1,c)=\ker (T_n(\Z_p/p^c \Z_p) \rightarrow T_n(\Z_p/p\Z_p)).\] 
This gives $eH_c^i (Y^F(c, c), V_{\mu_F}(\cO/\varpi^c \cO))$ an $\cO/\varpi^c \cO [T(1,c)]$-module structure, where we let $u\in T(1,c)$ act by the diamond operator $\langle u^{-1}\rangle$, and we denote this action by $[u]$ (compare \cite[Proposition~2.22 and Definition~2.24]{Ger19}). By taking the limit, we have \[\Lambda_F =\varprojlim \cO/\varpi^c \cO [T(1,c)]\cong \cO[[(1+p\Z_p)^{2n}]],\] the Iwasawa algebra, and this gives the ordinary completed cohomology a $\Lambda_F$-module structure.

\begin{lemma}\label{lem:minimal-complex}
There is a minimal complex $F_{\infty,\mu}^\bullet$ of $\Lambda_F$-modules such that
\[
H^i(F_{\infty,\mu}^\bullet)\cong \varprojlim_c eH_c^i (Y^F(c, c), V_{\mu_F}(\cO/\varpi^c \cO)).
\]
\end{lemma}

\begin{proof}
This is \cite[Proposition~6.12]{KT17}, whose proof applies after some modifications. First, we need to replace \cite[Lemma~6.10]{KT17} by \cref{lem:pullback}(2). Second, the isomorphism $C_{\mathbb A,\bullet}(V)\otimes_{\mathcal O[\Delta]}\mathcal O\cong C_{\mathbb A,\bullet}(U)$ of \cite[Lemma 6.9]{KT17}, where $\Delta=U/V$, should be replaced by the isomorphism $C^\bullet_{\mathbb A,c}(V,\mathcal O/\varpi^c\mathcal O)\otimes_{\mathcal O[\Delta]}\mathcal O\cong C^\bullet_{\mathbb A,c}(V,\mathcal O/\varpi^c\mathcal O)^{\Delta}=C^\bullet_{\mathbb A,c}(U,\mathcal O/\varpi^c\mathcal O)$ induced by the trace map, which holds since the norm map induces an isomorphism from coinvariants to invariants on free $\mathcal O/\varpi^c\mathcal O[\Delta]$-modules. 

We quickly explain why the two hypotheses of \cite[Lemma 6.9]{KT17} are satisfied in our setting. First, for every good normal subgroup $V\triangleleft U$, the complex $C_{\IA,c}^\bullet(V,\cO/\varpi^c \cO)$ is a perfect complex of $\cO/\varpi^c \cO[U/V]$-modules. Indeed, choose a $U/V$-equivariant finite triangulation of the Borel--Serre compactification $\overline{Y^F}(V)$, given by a finite simplicial complex $K$ together with a subcomplex $L$ triangulating the boundary $\partial\overline{Y^F}(V)$. By \cite[Lemma~6.1]{KT17}, the group $U/V$ acts freely on $Y^F(V)$, and thus it permutes freely the simplices of $K$ which are not contained in $L$, hence $C_{\IA,c}^\bullet(V,\cO/\varpi^c \cO)$ is quasi-isomorphic to the relative cochain complex of the pair $(K,L)$, which is a bounded complex of finite free $\cO/\varpi^c \cO[U/V]$-modules. Second, for the condition $Z(F)\cap U(1,c)\subset U(c,c)$ of \cite[Lemma~6.9]{KT17}, if $aI_n\in Z(F)\cap U(1,c)$, then $a\in\cO_F^\times$, which is a finite group since $F$ is imaginary quadratic, while the condition at either place above $p$ gives $a\in1+p\mathbb Z_p$. As $p$ is odd, it follows that $a=1$.
\end{proof}

Note that one also has $H^i(F_{\infty,\mu}^\bullet)\cong \varprojlim eH_c^i (Y^F(c, c), V_{\mu_F}(\cO))$. When $\mu$ is the trivial weight, we simply denote this minimal complex by $F_\infty^\bullet$. As in \cite[Proposition~2.22]{Ger19}, the projection $p_\mu\otimes_\cO\cO/\varpi^c\cO$ introduced above is $U(c,c)$-equivariant, where $U(c,c)$ acts trivially on $L_\mu\otimes_\cO\cO/\varpi^c\cO$. Indeed, the upper (resp. lower) unipotent matrices at $\mathfrak p$ (resp. $\bar{\mathfrak p}$) preserve the kernel of the projection to the lowest (resp. highest) weight line, while the remaining entries of $U(c,c)_p$ act trivially modulo $\varpi^c$. In this way, $p_\mu$ induces the map
\begin{align}
p_{\mu,*}:
\mathcal C^\bullet_{\mathbb A,c}
\left(U(c,c),V_{\mu_F}\otimes_{\mathcal O}\mathcal O/\varpi^c\right)
\longrightarrow
\mathcal C^\bullet_{\mathbb A,c}
\left(U(c,c),\mathcal O/\varpi^c\right),\label{eq:independentofweight}
\end{align}
equivariant for the Hecke operators away from $p$, and satisfying the equations
\[
\mathbf U_{p}\,p_{\mu,*}
=
p_{\mu,*}\mathbf U_{p,\mu}
\quad\text{and}\quad
p_{\mu,*}[u]
=
(w_0\mu,-w_0\mu)(u)^{-1}[u]\,p_{\mu,*}
\]
for all $u\in T(1,c)$. Moreover, by \eqref{equation:modified-action}, the modified action of $\varsigma_p^r$ on $V_{\mu_F}\otimes_\cO\cO/\varpi^c$ is $\iota_\mu\circ p_\mu$ for $r\geq c$, hence the proof of \cite[Proposition~6.13]{KT17}, with the roles of the injection and of the projection exchanged, shows that $\mathbf U_{p,\mu}^r$ factors through $p_{\mu,*}$ and that $p_{\mu,*}$ induces isomorphisms on ordinary parts. We denote by $\alpha_{\mu,*}$ the inverse isomorphism, which gives the independence-of-weight isomorphism \cite[Corollary~6.14]{KT17}:
\[
\alpha_{\mu,*}:
eH_c^\ast\left(Y^F(c,c),\mathcal O/\varpi^c\right)
\xrightarrow{\ \sim\ }
eH_c^\ast\left(
Y^F(c,c),V_{\mu_F}\otimes_{\mathcal O}\mathcal O/\varpi^c
\right),
\]
which satisfies $\alpha_{\mu,*}[u]=(w_0\mu,-w_0\mu)(u)[u]\,\alpha_{\mu,*}$. This gives a Hecke-equivariant isomorphism of minimal complexes of $\Lambda_F$-modules $F_{\infty,\mu}^\bullet \cong F_{\infty}^\bullet \otimes_\cO \cO\bigl((w_0\mu,-w_0\mu)^{-1}\bigr)$, where $\Lambda_F$ acts on the second factor through the character $(w_0\mu,-w_0\mu)^{-1}$. In particular, there is a canonical isomorphism of $\cO$-modules
\[H^i(F^\bullet_\infty)\cong \varprojlim eH_c^i (Y^F(c, c), V_{\mu_F}(\cO)).\]
Let $P_{\mu_F}$ be the kernel of the map $\Lambda_F \rightarrow \cO$ induced by the character $(w_0\mu, -w_0\mu)$. As in \cite[Corollary~6.8]{KT17}, we have
\[H^i(F_\infty^\bullet \otimes_{\Lambda_F} \Lambda_F/ P_{\mu_F}) \cong eH_c^i (Y^F(1, 1), V_{\mu_F}(\cO)).\]
By \cite[Theorem~5.6.4]{Wei94}, we have the spectral sequence
\begin{equation}
E_2^{p,q}
=
\operatorname{Tor}_{-p}^{\Lambda_F}
\left(
H^q(F_\infty^\bullet),
\Lambda_F/P_{\mu_F}
\right)
\Longrightarrow
eH_c^{p+q}(Y^F(1, 1), V_{\mu_F}(\cO)).\label{eq:spectralsequence}
\end{equation}
In top degree $t_F$, the edge map
\[H^{t_F}(F_\infty^\bullet)\otimes_{\Lambda_F}
\Lambda_F/P_{\mu_F} \rightarrow eH_c^{t_F}(Y^F(1, 1), V_{\mu_F}(\cO))
\]
is the map occurring in Hida's control theorem. Hida proved in many cases that its kernel and cokernel are finite, see for example \cite{Hid95,Hida98}. In \cref{section:Hida}, after localization at a non-Eisenstein maximal ideal, we show that this map becomes an isomorphism after inverting $p$ (\cref{lem:rational-control}), and that it is an isomorphism under the Calegari--Geraghty vanishing hypothesis \eqref{eq:Van} (\cref{prop:exactcontrol}).

\subsection{Ordinary automorphic representations}\label{subsection:ordinary}
 Let $\Pi$ be a cohomological automorphic representation of $\GL_n(\IA_F)$ associated to $V_{\mu_F}$ for $\mu_F\in (\Z_+^{2n})$. We fix a prime $p$ which splits in $F$ and is coprime to the mirahoric level of $\Pi$ and fix an isomorphism of fields $\iota \colon \overline{\Q_p}\overset{\sim}{\rightarrow} \IC$. Let $(\mathfrak p,\bar{\mathfrak p})$ be the two places of $F$ dividing $p$, and let $\varpi_{\mathfrak p}$ be a uniformizer in $\cO_{F_{\mathfrak p}}$. For each pair of integers $0\leq b\leq c$, recall that $I_{\mathfrak p}(b,c)$ is the Iwahori-type subgroup of $\GL_n(\cO_{F_{\mathfrak p}})$ defined in \cref{subsection:Hecke}. For $b>0$, the space $(\iota^{-1}\Pi_{\mathfrak p})^{I_{\mathfrak p}(b,b)}$ carries commuting actions of the scaled Hecke operators
\[ \mathbf U^i_{\mathfrak p,\mu}:=(w_0\mu)(\alpha_{\mathfrak p,i}^{-1}) \mathbf U_{\mathfrak p}^i =\bigg(\prod_{j=1}^i \tau(\varpi_{\mathfrak p})^{-\mu_{n-j+1}} \bigg)\mathbf U_{\mathfrak p}^i,	\label{eq:normalizedhecke}
\]
for $i=1,\ldots,n$. Here $\tau \colon F\rightarrow \mathbb{C}$ corresponds to the place $\mathfrak p$. We define the ordinary part $(\iota^{-1}\Pi_{\mathfrak p})^{I_{\mathfrak p}(b,b),\ord}$ of $(\iota^{-1}\Pi_{\mathfrak p})^{I_{\mathfrak p}(b,b)}$ to be the maximal subspace which is invariant under each $\mathbf U^i_{\mathfrak p,\mu}$ and such that every eigenvalue of each $\mathbf U^i_{\mathfrak p,\mu}$ is a $p$-adic unit. This space is independent of the choice of $\varpi_{\mathfrak p}$ (but does depend on our choice of $\iota$). We define
\[(\iota^{-1}\Pi_{\mathfrak p})^{\ord}:=\varinjlim\limits_{b>0}(\iota^{-1}\Pi_{\mathfrak p})^{I_{\mathfrak p}(b,b),\ord}.\]

	We say that $\Pi$ is $\iota$-ordinary (or simply ordinary, once $\iota$ is fixed) at $\mathfrak p$ if the space $(\iota^{-1}\Pi_{\mathfrak p})^{\ord}$ is nonzero.
    We have the following important lemma (\cite[Lemma~5.4]{Ger19}).
 	\begin{lemma} \label{lemma:ordinary}
	\begin{enumerate}\label{cor:dimension1}
		\item [1.]If $\Pi$ is ordinary at $\mathfrak p$, then $\Pi_{\mathfrak p}$ is a subquotient of a principal series representation. 		\item [2.] For any $\iota\colon \overline{\Q_p}\overset{\sim}{\rightarrow}\IC$, the space $(\iota^{-1}{\Pi_{\mathfrak p}})^{\ord}$ has dimension at most 1.
	\end{enumerate}
\end{lemma}

In our conjugate self-dual setting, if $\Pi$ is ordinary at $\mathfrak p$, then $\Pi_{\bar{\mathfrak p}}$ is also ordinary at $\bar{\mathfrak p}$. For our cohomological construction, however, it is more natural to use the opposite Borel subgroup at $\bar{\mathfrak p}$, since the invariant pairing $V_\mu(\mathbb C)\otimes V_{\mu^\vee}(\mathbb C)\to\mathbb C$ pairs the lowest weight line of $V_\mu$, of weight $w_0\mu$, with the highest weight line of $V_{\mu^\vee}$, of weight $\mu^\vee=-w_0\mu$. We therefore use ordinary operators at $\mathfrak p$ and \textit{antiordinary} operators at $\bar{\mathfrak p}$, in the terminology of \cite{EHLS20}. Following Hida, the latter may also be called ordinary with respect to the opposite Borel $\bar B_n$. Using the opposite Iwahori subgroups $\bar I_{\bar{\mathfrak p}}(b,c)$ and the operators $\bar{\mathbf U}_{\bar{\mathfrak p}}^i$ of \cref{subsection:Hecke}, we consider the normalized Hecke operators
$$ \bar{\mathbf U}^i_{\bar{\mathfrak p},\mu^\vee} = \mu^\vee(\bar{\alpha}_{\bar{\mathfrak p}, i}^{-1}) \bar{\mathbf U}_{\bar{\mathfrak p}}^i = \left( \prod_{j=1}^i \tau^c(\varpi_{\bar{\mathfrak p}})^{\mu_j} \right) \bar{\mathbf U}_{\bar{\mathfrak p}}^i, $$
where $\tau^c : F \to \mathbb{C}$ corresponds to the place $\bar{\mathfrak p}$. The antiordinary part $(\iota^{-1}\Pi_{\bar{\mathfrak p}})^{\bar{I}_{\bar{\mathfrak p}}(b,b), \mathrm{antiord}}$ is the maximal subspace which is invariant under each $\bar{\mathbf U}^i_{\bar{\mathfrak p},\mu^\vee}$ and on which every eigenvalue of each $\bar{\mathbf U}^i_{\bar{\mathfrak p},\mu^\vee}$ is a $p$-adic unit, and we set
$$ (\iota^{-1}\Pi_{\bar{\mathfrak p}})^{\mathrm{antiord}} := \varinjlim_{b>0} (\iota^{-1}\Pi_{\bar{\mathfrak p}})^{\bar{I}_{\bar{\mathfrak p}}(b,b), \mathrm{antiord}}. $$
Similarly, we have
 	\begin{lemma} \label{lemma:antiordinary}
	\begin{enumerate}
		\item [1.]If $\Pi$ is antiordinary at $\bar{\mathfrak p}$, then $\Pi_{\bar{\mathfrak p}}$ is a subquotient of a principal series representation.
		\item [2.] For any $\iota\colon \overline{\Q_p}\overset{\sim}{\rightarrow}\IC$, the space $(\iota^{-1}{\Pi_{\bar{\mathfrak p}}})^{\mathrm{antiord}}$ has dimension at most 1.
	\end{enumerate}
\end{lemma}

\begin{remark}
	Under our definitions, $\Pi_{\bar{\mathfrak p}}$ is ordinary if and only if it is antiordinary. However, the corresponding ordinary and antiordinary vectors are in general different: their one-dimensional spaces are identified by the action of $w_n$. This explains the asymmetric normalization of the Whittaker functions at the two places above $p$, namely $ W_{\phi_{\mathfrak p}}(I_n)=1$ and $W_{\phi_{\bar{\mathfrak p}}}(w_n)=1$. See the end of \cref{subsection:EichlerShimura} and \cref{subsubsection:ordinaryvector} for notations and details.
\end{remark}

\begin{definition}
We say that $\Pi$ is $\iota$-CSD-ordinary if $\Pi_{\mathfrak p}$ is $\iota$-ordinary with respect to $B_n$ and $\Pi_{\bar{\mathfrak p}}$ is $\iota$-antiordinary with respect to $\bar B_n$.
\end{definition}

For simplicity, when no confusion can arise, we say that $\Pi$ is ordinary if it is $\iota$-CSD-ordinary, and we call the CSD-ordinary operators and parts of \cref{subsection:Hecke} simply ordinary. By \cref{lem:3.7valuation} below, for conjugate self-dual $\Pi$ this is equivalent to $\Pi_{\mathfrak p}$ being $\iota$-ordinary.

\begin{lemma}\label{lem:3.7valuation}
Let $\Pi$ be a regular algebraic, conjugate self-dual cuspidal automorphic representation of $\GL_n(\mathbb A_F)$ of weight $\mu_F=(\mu,\mu^\vee)$, and suppose that $p\mathcal O_F=\mathfrak p\bar{\mathfrak p}$ in $F$. Then $\Pi_{\mathfrak p}$ is $\iota$-ordinary if and only if $\Pi_{\bar{\mathfrak p}}$ is $\iota$-antiordinary.
\end{lemma}

\begin{proof}
Identify $F_{\mathfrak p}$ and $F_{\bar{\mathfrak p}}$ with $\Q_p$ and write $\pi=\iota^{-1}\Pi_{\mathfrak p}$. By conjugate self-duality, $\iota^{-1}\Pi_{\bar{\mathfrak p}}\simeq\pi^\vee\simeq\pi\circ\jmath$, where $\jmath(g)={}^{t}g^{-1}$. Since $\jmath(\overline I_{\bar{\mathfrak p}}(c,c))=I_{\mathfrak p}(c,c)$, a vector of $\pi$ fixed by $I_{\mathfrak p}(c,c)$ is a vector of $\pi^\vee$ fixed by $\overline I_{\bar{\mathfrak p}}(c,c)$, and under this identification
\begin{equation}
	\bar{\mathbf U}^i_{\bar{\mathfrak p}}
=
(\mathbf U^n_{\mathfrak p})^{-1}\mathbf U^{n-i}_{\mathfrak p}.\label{eq:CSD-U-relation}
\end{equation}
Suppose that $\pi$ is ordinary, and let $\phi$ be a nonzero ordinary vector. By \cref{lemma:ordinary} it is an eigenvector of the $\mathbf U_{\mathfrak p}^i$, say $\mathbf U^i_{\mathfrak p}\phi=e_i\phi$, and we set $e_0=1$. Since the eigenvalues of $\mathbf U^i_{\mathfrak p,\mu}=(w_0\mu)(\alpha_{\mathfrak p,i}^{-1})\mathbf U^i_{\mathfrak p}$ are $p$-adic units, $\operatorname{val}_p(e_i)=\sum_{j=1}^{i}\mu_{n-j+1}$. By \eqref{eq:CSD-U-relation}, $\bar{\mathbf U}^i_{\bar{\mathfrak p}}\phi=f_i\phi$ with $f_i=e_{n-i}/e_n$, so $\operatorname{val}_p(f_i)=-\sum_{j=1}^{i}\mu_j =-\operatorname{val}_p\bigl(\mu^\vee(\bar\alpha_i^{-1})\bigr)$. Hence the eigenvalues of $\bar{\mathbf U}^i_{\bar{\mathfrak p},\mu^\vee}=\mu^\vee(\bar\alpha_i^{-1})\,\bar{\mathbf U}^i_{\bar{\mathfrak p}}$ are $p$-adic units, i.e.\ $\Pi_{\bar{\mathfrak p}}$ is $\iota$-antiordinary. The converse follows by the same argument.
\end{proof}

We also have the following proposition refining \cite[Lemma~2.5]{CT14}, which is useful for understanding the $p$-component of $\Pi$.

\begin{proposition}\label{proposition:localcsd}
Let $F$ be an imaginary quadratic field in which $p$ splits as $\mathfrak p\bar{\mathfrak p}$. Suppose that $\Pi$ is an ordinary, cohomological, regular algebraic, conjugate self-dual cuspidal automorphic representation of $\GL_n(\mathbb{A}_F)$. Then:
\begin{enumerate}
\item $\iota^{-1}\Pi_{\mathfrak p}$ is generic, and there exist characters $\kappa_1,\ldots,\kappa_n$ of $F_{\mathfrak p}^\times$ such that $ \iota^{-1}\Pi_{\mathfrak p} \hookrightarrow \operatorname{Ind}_B^{\GL_n} (\kappa_1\otimes\cdots\otimes\kappa_n). $
\item $\iota^{-1}\Pi_{\bar{\mathfrak p}}$ is generic, and, after identifying $F_{\mathfrak p}$ and $F_{\bar{\mathfrak p}}$ via complex conjugation, we have $ \iota^{-1}\Pi_{\bar{\mathfrak p}} \hookrightarrow \operatorname{Ind}_B^{\GL_n} (\kappa_1'\otimes\cdots\otimes\kappa_n') $ with $\kappa_i'=\kappa_{n+1-i}^{-1}$ for $1\leq i\leq n$.
\end{enumerate}
\end{proposition}

\begin{proof}
Since $\Pi$ is cuspidal, its local components are generic.

(1) By the $\iota$-ordinarity and regular algebraicity of $\Pi$, it follows from \cite[Lemma~2.5]{CT14} that $\iota^{-1}\Pi_{\mathfrak p}$ is the unique generic subquotient of a normalized principal series $\sigma=\operatorname{Ind}_B^{\GL_n}(\chi)$, where $\chi=\kappa_1\otimes\cdots\otimes\kappa_n$ and the inducing characters can be ordered so that $\operatorname{val}_p(\kappa_1(\varpi_{\mathfrak p}))<\cdots< \operatorname{val}_p(\kappa_n(\varpi_{\mathfrak p}))$.

The characters $w(\chi)$, for $w\in S_n$, occurring in the normalized Jacquet module $r_B(\sigma)$ are pairwise distinct, hence $r_B(\sigma)$ is semisimple, see \cite[Proposition~5.4]{Hida98}. Since $r_B$ is exact, $r_B(\iota^{-1}\Pi_{\mathfrak p})$ is also semisimple. By Jacquet's lemma \cite{Cas95}, the space $\operatorname{Hom}_T(r_B(\iota^{-1}\Pi_{\mathfrak p}),\chi)$ is nonzero, so Frobenius reciprocity gives a nonzero morphism from $\iota^{-1}\Pi_{\mathfrak p}$ to $\operatorname{Ind}_B^{\GL_n}(\chi)$. Since $\iota^{-1}\Pi_{\mathfrak p}$ is irreducible, this morphism is injective, which proves (1).

(2) As remarked after \cref{lemma:antiordinary}, $\Pi_{\bar{\mathfrak p}}$ is antiordinary, hence also ordinary at $\bar{\mathfrak p}$. Applying (1) at $\bar{\mathfrak p}$, we get $\iota^{-1}\Pi_{\bar{\mathfrak p}}\hookrightarrow\operatorname{Ind}_B^{\GL_n}(\kappa_1'\otimes\cdots\otimes\kappa_n')$ with $\operatorname{val}_p(\kappa'_1(\varpi_{\bar{\mathfrak p}}))<\cdots<\operatorname{val}_p(\kappa'_n(\varpi_{\bar{\mathfrak p}}))$. As $\iota^{-1}\Pi_{\bar{\mathfrak p}}\simeq(\iota^{-1}\Pi_{\mathfrak p})^\vee$ after identifying $F_{\mathfrak p}$ and $F_{\bar{\mathfrak p}}$, we have $\kappa'_i=\kappa_{n+1-i}^{-1}$ for $1\leq i\leq n$ by the inequalities.
\end{proof}

\subsection{Cohomology groups}\label{subsec:coho}
Before constructing the Eichler--Shimura isomorphism, we first recall some facts about cohomology groups.

	Let $A$ be one of $\mathcal{O}, {K}$ or $\mathbb{C}$. We consider the Betti cohomology groups $H^q(Y^F(U), V_{\mu_F}(A))$ and the Betti cohomology with compact support $H_c^i(Y^F(U), V_{\mu_F}(A))$. There is a natural map
\[
    i_A : H_c^\bullet(Y^F(U), V_{\mu_F}(A)) \rightarrow H^\bullet(Y^F(U), V_{\mu_F}(A))
\]
The interior cohomology $H_!^i(Y^F(U), V_{\mu_F}(A))$ is defined to be the image of $i_A$. For $\ast\in \{\varnothing, c,!\}$, let
\[
\overline{H}_{\ast}^{\bullet}
\bigl(Y^F(U),V_{\mu_F}(\mathcal O)\bigr)
:=
H_{\ast}^{\bullet}
\bigl(Y^F(U),V_{\mu_F}(\mathcal O)\bigr)
/(\mathcal O\text{-torsion})
\]
be the $\mathcal O$-torsion-free quotient of the corresponding cohomology group.

The cuspidal cohomology $H_{\mathrm{cusp}}^\bullet(Y^F(U), V_{\mu_F}(\mathbb{C}))$ is defined to be the following relative Lie algebra cohomology group (see \cite[Chapter I]{BW00}):
\[
    H_{\mathrm{cusp}}^\bullet(Y^F(U), V_{\mu_F}(\mathbb{C})) = H^\bullet(\mathfrak{g}_\infty^F, K^F_\infty Z_\infty^F; \mathcal{A}_{\mathrm{cusp}}(G^F(\mathbb{Q})\backslash G^F(\mathbb{A})/U) \otimes V_{\mu_F}(\mathbb{C}))
\]
where $\mathcal{A}_{\mathrm{cusp}}(G^F(\mathbb{Q})\backslash G^F(\mathbb{A})/U)$ is the space of $U$-fixed cusp forms on $G^F(\mathbb{A})$. A priori, the cuspidal cohomology is naturally contained in $H^\bullet(Y^F(U), V_{\mu_F}(\mathbb{C}))$. In fact, there is an injection:
\[
    H_{\mathrm{cusp}}^\bullet(Y^F(U), V_{\mu_F}(\mathbb{C})) \hookrightarrow H_!^\bullet(Y^F(U), V_{\mu_F}(\mathbb{C}))
\]
More precisely, by \cite[Theorem~5.2]{Bor81} (see also \cite[Theorem~1.4.1]{Har90}), we have a canonical map
\[
    s : H_{\mathrm{cusp}}^q(Y^F(U), V_{\mu_F}(\mathbb{C})) \hookrightarrow H_c^q(Y^F(U), V_{\mu_F}(\mathbb{C}))
\]
which is a section of $i_{\mathbb{C}} : H_c^q(Y^F(U), V_{\mu_F}(\mathbb{C})) \rightarrow H^q(Y^F(U), V_{\mu_F}(\mathbb{C}))$, so the cuspidal cohomology group $H_{\mathrm{cusp}}^q(Y^F(U), V_{\mu_F}(\mathbb{C}))$ can be viewed as a subgroup of $H_c^q(Y^F(U), V_{\mu_F}(\mathbb{C}))$. We define the cuspidal cohomology groups with coefficients in $K$ to be:
\[
    H_{\mathrm{cusp}}^\bullet(Y^F(U), V_{\mu_F}(K)) = H_{\mathrm{cusp}}^\bullet(Y^F(U), V_{\mu_F}(\mathbb{C})) \cap H_c^\bullet(Y^F(U), V_{\mu_F}(K))
\]
It follows from \cite[Th\'eor\`{e}me 3.19]{Clo90} that:
\[
    H_{\mathrm{cusp}}^\bullet(Y^F(U), V_{\mu_F}(K)) \otimes_{K} \mathbb{C} = H_{\mathrm{cusp}}^\bullet(Y^F(U), V_{\mu_F}(\mathbb{C}))
\]
We then define the cuspidal cohomology groups with coefficients in $\mathcal{O}$ to be:
\[
    H_{\mathrm{cusp}}^\bullet(Y^F(U), V_{\mu_F}(\mathcal{O})) = H_{\mathrm{cusp}}^\bullet(Y^F(U), V_{\mu_F}(\mathbb{C})) \cap \bar{H}_c^\bullet(Y^F(U), V_{\mu_F}(\mathcal{O}))
\]
In particular $H_{\mathrm{cusp}}^\bullet(Y^F(U), V_{\mu_F}(\mathcal{O}))$ is torsion-free.

\subsection{Eichler--Shimura isomorphism}\label{subsection:EichlerShimura}
	
	We now construct the Eichler--Shimura isomorphism. The subtle point will be the choice of a basis at the archimedean place and normalized ordinary vectors at the places above \(p\). For $\Pi$ as below, we enlarge $\cO$ if necessary so that it contains the Hecke eigenvalues of $\Pi$. The constructions below are compatible with further finite extensions of $\cO$, since taking Hecke eigenspaces commutes with flat base change.

	Let $\Pi$ be a cuspidal ordinary automorphic representation of $G^F(\IA)$ and let $\Pi_f$ denote its finite part. Since $\Pi$ is cuspidal, $\Pi$ and (hence) $\Pi_f$ are generic. For $\psi$ fixed as in \cref{subsection:notations}, we denote by $\cW(\Pi_f, \psi_f)$ the Whittaker model of $\Pi_f$ with respect to the character $\psi_f$ of $N_n(\IA_{F,f})$, and by $\phi_f\mapsto W_{\phi_f}$ the isomorphism $\Pi_f \overset{\sim}{\rightarrow} \cW(\Pi_f, \psi_f)$. We can decompose $\Pi_f$ as a tensor product of local representations $\Pi_f=\otimes_w \Pi_w$ over the set $S_f(F)$ of finite places of $F$, see \cite[Theorem~3]{Fla79}.

	 We now fix once and for all an ideal $\mathfrak n\subset\cO_F$, which is prime to $p$, and assume
\begin{equation}
	\mathfrak{n} \text{ is supported at places above primes
split in } F \text{ and is stable under conjugation}. \tag{Split}\label{eq:split}
\end{equation} 
In \crefrange{section:pre}{section:Hida}, whenever a cuspidal representation $\Pi$ is considered with this tame datum, we assume that its tame mirahoric level is $\mathfrak n$. More precisely, for any $w\in S_f(F)$, the representation $\Pi_w$ is an irreducible admissible generic representation of $\GL_n(F_w)$. Then $c(\Pi_w)=c_w:=v_w(\mathfrak{n})$ is its mirahoric conductor as in \cref{subsection:newform}.

	We define the mirahoric subgroup $K(\gn)$ of level $\gn$ as the following open compact subgroup of $G^F(\IA_f)=\GL_n(\IA_F)$:
	\[K(\gn):=\prod_{w\nmid \gn} \GL_n(\cO _w) \times \prod_{w\mid \gn} K(w^{c_w}).\]
	 We then take the open subgroup $U$ to be, in the notation of \cref{subsection:Hecke},
	\begin{align*}
		U = U(1,1)= \{ x\in K(\mathfrak{n}) \mid x_{\mathfrak p}\in I_{\mathfrak p}(1,1), x_{\bar{\mathfrak p}} \in \bar{I}_{\bar{\mathfrak p}}(1,1)\}. 
	\end{align*}
	From the local theory in \cref{subsection:newform}, we know that the space of $K(\gn)_w$-fixed vectors in $\Pi_w$ is one-dimensional for $w\nmid p$. Then by \cref{cor:dimension1} and \cref{lemma:antiordinary}, the $\mathbf U_{p,\mu}$-ordinary part $e\Pi_f^{U}$ has dimension at most $1$. We assume from now on that it is nonzero, i.e.\ that $\Pi$ occurs in $eH^\bullet_{\mathrm{cusp}}(Y^F(U),V_{\mu_F}(\IC))$, so that it has dimension $1$. We will take a normalized test vector from this one-dimensional subspace.
 
	\medskip
	\noindent
	
	As in \cite[(3.21)]{BR17}, we define the space of cusp forms
	\[S_{\mu_F}^F(U)=\bigoplus\limits_{\Pi_f \in \text{Coh}(G^F,\mu_F)} \cW_\psi(\Pi)^{U}   \]
	where the $\Pi_f$'s occurring in the direct sum are of cohomological weight $\mu_F=(\mu,\mu^\vee)$. For any fixed element $[\Pi_\infty]\in H^i(\mathfrak{g}_\infty^F,K_\infty^F  Z_\infty^F; \cW_{\psi_\infty}(\Pi_\infty)\otimes V_{\mu_F}(\IC))\cong H^i(\mathfrak{g}_\infty^F,K_\infty^F Z_\infty^F ; \Pi_\infty \otimes V_{\mu_F}(\IC))$, we have a Hecke-equivariant map
	\[\delta_{\psi,\Pi}^i \colon \cW_\psi (\Pi_f)^{U} \rightarrow H_c^i(Y^F(U),V_{\mu_F}(\IC)),\]
	defined as the composition of the following maps:
	\begin{align*}
	\mathcal{W}_\psi(\Pi_f)^{U} & \to \mathcal{W}_\psi(\Pi_f)^{U} \otimes {H}^i(\mathfrak{g}_\infty^F,K_\infty^F Z_\infty^F; \mathcal{W}_{\psi_\infty}(\Pi_\infty) \otimes V_{\mu_F}(\mathbb{C})) \\
		& \to {H}^i(\mathfrak{g}_\infty^F,K_\infty^F Z_\infty^F; \mathcal{W}_\psi(\Pi)^{U} \otimes V_{\mu_F}(\mathbb{C})) \\
		& \to {H}^i(\mathfrak{g}_\infty^F,K_\infty^F Z_\infty^F; \Pi^{U} \otimes V_{\mu_F}(\mathbb{C})) \\
		& \to {H}^i(\mathfrak{g}_\infty^F,K_\infty^F Z_\infty^F; \mathcal{A}_0^\infty(\omega_\Pi)^{U} \otimes V_{\mu_F}(\mathbb{C}))[\Pi_f^{U}] \\
		& \to {H}_{\mathrm{cusp}}^i(U, V_{\mu_F}(\mathbb{C}))[\Pi_f^{U}] \\
		& \to {H}_c^i(U, V_{\mu_F}(\mathbb{C}))[\Pi_f^{U}],
	\end{align*}
	sending $W \mapsto W \otimes [\Pi_\infty]$.
	
We focus on the top degree $t_F$. Then $ H^{t_F}\bigl( \mathfrak g_\infty^F,K_\infty^F Z_\infty^F ; \mathcal W_{\psi_\infty}(\Pi_\infty)\otimes V_{\mu_F}(\mathbb C) \bigr) $ is one-dimensional. More precisely, it is realized by the cochain space
\[
C^{t_F}\left(
\mathfrak g_\infty^F,K_\infty^FZ_\infty^F;
\mathcal W(\Pi_\infty)\otimes V_{\mu_F}(\mathbb C)
\right)
\simeq
\left(
\mathcal W(\Pi_\infty)\otimes V_{\mu_F}(\mathbb C)
\otimes
\bigwedge^{t_F}
(\mathfrak p_{\infty,\mathbb C}^F)^*
\right)^{K_\infty^F}.
\]
We choose a normalized vector $[\Pi_\infty]_{t_F}$ from the right-hand side space, which will be constructed precisely following \cite{HMN25} in \cref{subsection:cohomologicalinterpretation}. We define the Eichler--Shimura map in degree $t_F$ by
\[
\delta^{t_F}:
S_{\mu_F}^F(U)
\longrightarrow
H_c^{t_F}\bigl(
U,V_{\mu_F}(\mathbb C)
\bigr)
\]
as follows. We fix a $\Pi_f$ appearing in $S_{\mu_F}^F(U)$. For $\phi_f\in\mathcal W_\psi(\Pi_f)$, we then define $ \delta^{t_F}(\phi_f) = \delta_{\psi,\Pi}^{t_F}(\phi_f). $

	\medskip
	\noindent
	We now explain how to choose the ordinary test vector in the space of $U$-fixed vectors using the Whittaker model. Recall from \cref{subsection:notations} that the finite part $\psi_f=\bigotimes_{w\nmid\infty}\psi_w$ of the fixed additive character has conductor $\mathfrak f^{-1}$.

 We then consider the form $\phi_{\Pi}^{\ord} := \otimes_w \phi_w$ in $\Pi_f$ with:
\begin{itemize}
    \item if $w \nmid p\mathfrak{f}$, then $\phi_w$ is the essential vector $\phi_{\Pi_w}^\circ$ of $\Pi_w$ with respect to $\psi_w$,
    \item if $w$ divides $\mathfrak{f}$, the conductor of $\psi_w$ is $\mathfrak{f}_w^{-1}=\wp_w^{-c(\psi_w)}$, where $c(\psi_w):=v_w(\mathfrak f_w)$ is the conductor exponent of $\psi_w$. Since $\psi_w$ is ramified, one cannot normalize the choice of a newform $\phi_w \in \Pi_w$ by the condition $W(I_n) = 1$ on $\mathcal{W}(\Pi_w, \psi_w)$, because this value may vanish. To avoid this complication, we follow \cite[Section~8]{HJ24}. Then $\psi_w = \varpi_w^{c(\psi_w)} \cdot \psi_w^\circ$, where $\psi_w^\circ$ is an unramified additive character of $F_w$ and $(a \cdot \psi_w^\circ)(x) := \psi_w^\circ(ax)$ for $a\in F_w$. We define $\phi_w$ to be the form whose Whittaker function $W_{\phi_w} \in \mathcal{W}(\Pi_w, \psi_w)$ with respect to $\psi_w$ is given by:
    \[
        W_{\phi_w}(g) = W_{\Pi_w}^\circ(\mathrm{diag}(\varpi_w^{(n-1)c(\psi_w)}, \dots, \varpi_w^{c(\psi_w)}, 1)g)
    \]
    where $W_{\Pi_w}^\circ$ is the essential vector in $\mathcal{W}(\Pi_w, \psi_w^\circ)$ defined in \cref{subsection:newform}.
    \item at the places $\mathfrak p,\bar{\mathfrak p}\mid p$, we take $\phi_{\mathfrak p}$ and $\phi_{\bar{\mathfrak p}}$ to be the ordinary vectors with respect to $B_n$ and $\bar B_n$, respectively, in the corresponding one-dimensional ordinary subspaces, normalized by $W_{\phi_{\mathfrak p}}(I_n)=1$ and $W_{\phi_{\bar{\mathfrak p}}}(w_n)=1.$ See \cref{subsection:calculation} for the justification for this normalization.
\end{itemize}
Then $\phi_{\Pi}^{\ord}$ is a $U$-fixed ordinary vector in $\Pi_f$. By construction, $\delta^{t_F}(\phi_\Pi^{\ord})$ belongs to the one-dimensional space $eH_{\mathrm{cusp}}^{t_F} (U(1,1),V_{\mu_F}(\mathbb C)) [\Pi_f^{U}]$. By the definition of cuspidal cohomology groups in \cref{subsec:coho}, we can thus fix an $\mathcal O$-basis $\xi_\Pi$ of $eH_{\mathrm{cusp}}^{t_F} (U(1,1),V_{\mu_F}(\mathcal O)) [\Pi_f^{U}]$ and define the integral period $\Omega_{t_F,\Pi}$ by
\[
\delta^{t_F}(\phi_\Pi^{\ord})
=
\Omega_{t_F,\Pi}\,\xi_\Pi.
\]
The period $\Omega_{t_F,\Pi}$ is well-defined up to $\mathcal O^\times$.

\section{Flicker--Rallis periods and Asai residues}\label{section:L}
In this section, we give an interpretation of residues of Asai $L$-functions using the Flicker--Rallis integral. At finite places away from $p$, we use the local test vectors in \cref{subsection:newform}, and calculate the Flicker--Rallis period following \cite[Section~3.2]{Zha14} and \cite[Sections~6.2--6.3]{Ricoul25}.

\subsection{Flicker--Rallis periods and test vectors}

We first recall and fix basic notations. Write $F=\Q(\sqrt d)$ as in \cref{subsection:notations}, so that the discriminant $D_F$ of $F$ is $d$ if $d \equiv 1 \bmod 4$ and $4d$ if $d \equiv 2, 3 \bmod 4$. We use the additive character $\psi_F=\bigotimes_w\psi_w$ fixed in \cref{subsection:notations} and the fixed tame mirahoric ideal $\mathfrak n$ of \cref{subsection:EichlerShimura}. Let $S_{\mathfrak n}$ denote the set of primes below $\mathfrak n$. By \eqref{eq:split}, they are split in $F$. For $q\in S_{\mathfrak n}$, write $q=ww^c$ in $F$ and $c_q:=v_w(\mathfrak n)=v_{w^c}(\mathfrak n)$. Let $N_{\mathfrak n}:=\prod_{q\in S_{\mathfrak n}}q^{c_q}$.

We now specify the Haar measures used in the Flicker--Rallis period. For $q$ away from $S_{\mathfrak n}\cup\{p,\infty\}$, we use the normalized measures of \cref{subsec:measure} such that $\GL_n(\Z_q)$ has volume $1$. For $q\in S_{\mathfrak n}$ we normalize $dg_q$ by $\vol(K(q^{c_q}),dg_q)=1$, and at $\infty$ and $p$ we use the measures fixed in \cref{subsec:measure,subsection:RankinSelbergLocal}. On $N_n(\Q_q)$ we use the measure of \cref{subsec:measure} so that $\vol(N_n(\Z_q))=1$ at every finite prime. 
\medskip

Let $\Pi$ be a cuspidal automorphic representation of $\GL_n(\mathbb{A}_F)$. We say that $\Pi$ is {1-distinguished} (or simply {distinguished}) with respect to $\GL_n(\mathbb{A}_\Q)$ if its central character is trivial on $\mathbb{A}_\Q^\times$ and if there exists a form $\phi \in \Pi$ such that the so-called \textit{Flicker--Rallis period} defined by
\[
\mathcal{P}^+(\phi) := \int_{Z_n(\mathbb{A}_\Q)\GL_n(\Q)\backslash \GL_n(\mathbb{A}_\Q)} \phi(g)dg
\]
is nonzero. Similarly we say that $\Pi$ is $\alpha$-distinguished with respect to $\GL_n(\mathbb{A}_\mathbb{Q})$ if its central character is equal to $\alpha$ on $\mathbb{A}_\mathbb{Q}^\times$ and if there exists a form $\phi \in \Pi$ such that the twisted Flicker--Rallis period
\[
\mathcal{P}^-(\phi) := \int_{Z_n(\mathbb{A}_\mathbb{Q})\GL_n(\mathbb{Q})\backslash \GL_n(\mathbb{A}_\mathbb{Q})} \phi(g)\alpha(\det(g))dg
\]
is nonzero. We have the following lemma (see \cite[Theorem~6.6]{Ricoul25}, \cite{Mok15}).

\begin{lemma}\label{lemma:distinguished}
Assume that $n$ is odd, and let $\Pi$ be a unitary cuspidal conjugate self-dual representation of $\GL_n(\IA_F)$ with $\omega_\Pi|_{\IA_\Q^\times}=1$. Then $\Pi$ is distinguished and $L(\Pi,\mathrm{As}^{+},s)$ has a pole at $s=1$.
\end{lemma}

For the remainder of this section, we assume that $n$ is odd, and write $\mathrm{As}=\mathrm{As}^+$. Accordingly, the relevant Flicker--Rallis period is the period $\mathcal{P}^+$, and the corresponding Asai $L$-function is $L(\Pi,\mathrm{As}^+,s)$. Similar results hold for $n$ even if one replaces $\mathrm{As}^+$ by $\mathrm{As}^-$ and $\mathcal{P}^+$ by $\mathcal{P}^-$.

Let $\mathcal{W}(\Pi, \psi_F) = \otimes_w \mathcal{W}(\Pi_w, \psi_{F,w})$ be the Whittaker model of $\Pi$. For every place $v$ of $\Q$, let $d\bar h_v$ denote the quotient measure on $N_{n-1}(\Q_v)\backslash\GL_{n-1}(\Q_v)$ induced by the measures specified above. At $v=p$ we use the gauge measures of \cref{subsec:measure} for $\GL_{n-1}$ and $N_{n-1}$, and at $v=\infty$ those of \cite[\S2.1]{Zha14}. We define the linear form $\mathcal{L}_v : \mathcal{W}(\Pi_v, \psi_{F,v}) \to \mathbb{C}$ by
\[
\mathcal{L}_v(W_v) = \int_{N_{n-1}(\mathbb{Q}_v)\backslash \GL_{n-1}(\mathbb{Q}_v)} W_v \begin{pmatrix} h & \\ & 1 \end{pmatrix} d\bar{h}_v.
\]

This integral is absolutely convergent since $\Pi_v$ is a unitary generic irreducible admissible representation of $\GL_n(F_v)$ \cite[Section~4]{Fli88}. Moreover, the linear form $\mathcal L_v$ is $\GL_n(\mathbb Q_v)$-invariant, see \cite[Proposition~5.3]{AM17}.

At the archimedean place, we write
$
\mathcal L_\infty:
\mathcal W(\Pi_\infty,\psi_{F,\infty})\longrightarrow\mathbb C
$
for the functional defined above. It is nonzero by \cite[Theorem~1(iii)]{BP21}. It will be further studied in \cref{subsection:cohomologicalinterpretation}.
\medskip

For an integer $r\geq1$, let $m_r=mt^r\in \GL_n(F_p) \simeq \GL_n(\mathbb Q_p)\times \GL_n(\mathbb Q_p)$, as in \cref{subsec:twisting_identity}, and define
\[
\phi_{p,r}
=
p^{rc(n)}\,m_r\cdot \mathcal U_t^{-r}
\bigl(
\phi_{\Pi,\mathfrak p}^{\ord}
\otimes
\phi_{\Pi,\bar{\mathfrak p}}^{\mathrm{antiord}}
\bigr).
\]
We shall see in \cref{lemma:stable} that the local Flicker--Rallis period of $\phi_{p,r}$ is independent of $r$ for all sufficiently large $r$. For such an $r$, we take
\[
\phi
=
\left(
\bigotimes_{w\nmid p}\phi_{\Pi,w}
\right)
\otimes
\phi_{p,r}
\otimes
\phi_\infty.
\]

 To state our results, we first define the Euler factor.

\begin{definition}\label{defn:Euler}
For $r$ sufficiently large, define
\[
\mathcal{E}_{p,r}(\Pi)
:=
\frac{1}{L_p(\Pi,\mathrm{As},1)}
\mathcal{L}_p(\phi_{p,r}).
\]
By \cref{lemma:stable}, the right-hand side is independent of $r$ for $r$ sufficiently large. We denote this value by $\mathcal{E}_p(\Pi)$. Since $p\mathcal O_F=\mathfrak p\bar{\mathfrak p}$ splits in $F$, one has $L_p(\Pi,\mathrm{As},1)=L(1,\Pi_{\mathfrak p}\times\Pi_{\bar{\mathfrak p}})$.
\end{definition}

\subsection{Calculation away from $p$}
We define
\[
c_{F,n}:=
\begin{cases}
1, & d\equiv1\pmod4,\\
2^{\binom n3}, & d\equiv2,3\pmod4.
\end{cases}
\]

We then calculate the Flicker--Rallis period explicitly for the places away from $p$:
 \begin{proposition}\label{proposition:period}
Assume that $n$ is odd and \eqref{eq:split}. Let $\phi$ be the test vector chosen above. Then
\[
\mathcal{P}^+(\phi)
=
\,n\,c_{F,n}
|D_F|^{-\binom n3}
N_\mathfrak{n}^n\cdot
\operatorname*{Res}_{s=1}
L^{\mathrm{imp}}(\Pi,\mathrm{As},s)
\mathcal{L}_\infty(W_{\phi,\infty})
\mathcal{E}_p(\Pi).
\]

\end{proposition}
\begin{proof}

Let $\Phi \in \mathcal{S}(\mathbb{A}^n)$ be a Schwartz--Bruhat function which is a tensor product $\Phi = \bigotimes_v \Phi_v$ of local Schwartz--Bruhat functions $\Phi_v \in \mathcal{S}(\mathbb{Q}_v^n)$ with:
\begin{itemize}
    \item $\Phi_q$ is the characteristic function $1_{\mathbb{Z}_q^n}$ of $\mathbb{Z}_q^n$ for all finite places $q\notin S_{\mathfrak n}\cup\{p\}$.
    \item For $q\in S_\mathfrak{n}$, let $\Phi_q=\Phi_{q,c_q}$ be the characteristic function of \[ q^{c_q}\mathbb Z_q\times\cdots\times q^{c_q}\mathbb Z_q\times(1+q^{c_q}\mathbb Z_q). \]
    \item $\Phi_p = 1_{\mathbb{Z}_p^n}$.
    \item $\Phi_\infty$ is such that $\widehat{\Phi}_\infty(0) = 1$.
\end{itemize}

Consequently, for any rational prime $q$, we have
\[
\widehat{\Phi}_q(0)
=
\begin{cases}
1, & q\notin S_{\mathfrak n},\\[4pt]
q^{-nc_q}, & q\in S_{\mathfrak n}.
\end{cases}
\]
Indeed $\vol(q^{c_q}\Z_q)^{n-1} \vol(1+q^{c_q}\Z_q) = q^{-nc_q}$ because $\vol(\Z_q)=1$. Thus $\widehat{\Phi}_f(0)=N_{\mathfrak n}^{-n}$.

Consider the following integral:
$$ I(s, \Phi, \phi) = \int_{Z_n(\mathbb{A}_{\mathbb{Q}}) \GL_n(\mathbb{Q}) \backslash \GL_n(\mathbb{A}_{\mathbb{Q}})} E(g, \Phi, s) \phi(g) \, dg $$
which converges absolutely for $\mathrm{Re}(s) > 1$ and extends to a meromorphic function of $s \in \mathbb{C}$. Here $E(g, \Phi, s)$ is the Epstein--Eisenstein series
$$ E(g, \Phi, s) =  |g|^s\int_{\Q^\times \backslash \mathbb{A}_\Q^\times} \sum_{\xi \in {\Q}^n - \{0\}}\Phi(\xi a g)|a|^{ns}d^\times a  $$
as in \cite[Proposition~3.2]{Zha14}. The residue of $I(s, \Phi, \phi)$ at $s=1$ is equal to
$$ \frac{\vol(\mathbb{Q}^\times \backslash \mathbb{A}_{\mathbb{Q}}^1)}{n} \widehat{\Phi}(0) \mathcal{P}^+(\phi) = \frac{1}{n \cdot N_\mathfrak{n}^n} \mathcal{P}^+(\phi) $$
because $\vol(\mathbb{Q}^\times \backslash \mathbb{A}_{\mathbb{Q}}^1) =\operatorname*{Res}_{s=1}\zeta_{\mathbf Q}(s) = 1$ for our choice of Haar measures.
 
When $\mathrm{Re}(s)$ is large, by an unfolding argument, we can express this integral as another global integral involving the Whittaker function $W_\phi$ of $\phi$ (\cite[ Proposition p.303]{Fli88}):
$$ I(s, \Phi, \phi) = \Psi(s, \Phi, W_\phi) := \int_{N_n(\mathbb{A}_{\mathbb{Q}}) \backslash \GL_n(\mathbb{A}_{\mathbb{Q}})} \Phi(e_n g) W_\phi(g) |\det(g)|^s \, dg $$
where $e_n = (0, 0, \dots, 1)$. The quotient measure $d\bar g_v$ on $N_n(\Q_v)\backslash\GL_n(\Q_v)$ is induced by measures on $\GL_n(\Q_v)$ and $N_n(\Q_v)$. The global integral $\Psi(s, \Phi, W_\phi)$ admits a factorization into a product of local factors over the places $v$ of $\mathbb{Q}$, when $\Phi$ and $W_\phi$ are pure tensors (which they are by construction):
$$ \Psi(s, \Phi, W_\phi) = \prod_v \Psi_v(s, \Phi_v, W_{\phi, v}) $$
where the local zeta integrals are defined by:
$$ \Psi_v(s, \Phi_v, W_{\phi, v}) = \int_{N_n(\mathbb{Q}_v) \backslash \GL_n(\mathbb{Q}_v)} \Phi_v(e_n g) W_{\phi, v}(g) |\det(g)|_v^s \, dg $$

Here we decompose $\Pi = \bigotimes_v \Pi_v$ as a tensor product of local representations of $\GL_n(F_v)$, where $v$ is a place of $\mathbb{Q}$, $F_v = F \otimes_{\mathbb{Q}} \mathbb{Q}_v$, and $W_\phi = \bigotimes_v W_{\phi, v}$ where $W_{\phi, v} \in \mathcal{W}(\Pi_v, \psi_v)$. \vskip 0.2cm

\textit{Spherical places.} Let $v\neq p$ be a finite place of $\mathbb{Q}$ such that $\Pi_v$ is unramified. Suppose first that $v$ does not divide the discriminant $D_F$ of $F$, so that the local component $\psi_{F, v}$ of our fixed additive character $\psi_F$ is unramified, i.e., $\psi_{F, v}(\mathcal{O}_{F, v}) = 1$ and $\psi_{F, v}(\varpi_w^{-1}) \neq 1$ for $w \mid v$. Then $W_{\phi, v} = W_{\Pi_v}^\circ$ is the spherical vector of $\Pi_v$ with respect to $\psi_{F, v}$. If $v$ is split into $w'$ and $w''$ in $F$, then $W_{\phi, v} = W_{\Pi_{w'}}^\circ \otimes W_{\Pi_{w''}}^\circ$. If $v$ is not split and $w$ is the place of $F$ over $v$, not ramified in $F$, then we just have $W_{\phi, v} = W_{\Pi_w}^\circ$. We know from \cite[Proposition p. 305]{Fli88} that:
$$ \Psi_v(s, \Phi_v, W_{\phi, v}) = L(\Pi_v, \mathrm{As}, s). $$

Suppose now that $v$ divides $D_F$, i.e. $v$ is ramified in $F$, but that $\Pi_v$ is still unramified. Let $w$ be the place of $F$ above $v$, and let $\varpi_w$ (resp. $\varpi_v$) be a uniformizer of $F_w$ (resp. $\mathbb Q_v$). If $v\neq 2$, then $\psi_w$ has conductor $\varpi_w^{-2}$. Thus we may write $ \psi_w=\varpi_v\cdot\psi_w^\circ$, where $\psi_w^\circ$ is an unramified additive character of $F_w$ which is trivial on $\mathbb Q_v$, and $(a\cdot\psi_w^\circ)(x):=\psi_w^\circ(ax)$ for $a\in F_w$.

Then by the definition of $W_{\phi,w}$, we have \[ W_{\phi,w}(g) = W_{\Pi_w}^\circ \left( \operatorname{diag} (\varpi_v^{(n-1)},\ldots,\varpi_v,1)g \right), \] where $W_{\Pi_w}^\circ\in \mathcal W(\Pi_w,\psi_w^\circ)$ is the spherical Whittaker function. By \cite[Lemma~6.2]{Ricoul25}, we know $\Psi_v(s, 1_{\mathbb{Z}_v^n}, W_{\Pi_v}^\circ) = L(\Pi_v, \mathrm{As}, s)$. Let $r_n=\frac{n(n-1)}{2}$ and $b_n=\sum_{1\leq i<j\leq n}(j-i) =\frac{n(n-1)(n+1)}{6}.$ Then $ \delta_{B_n}(\operatorname{diag} (\varpi_v^{n-1},\varpi_v^{n-2},\ldots,\varpi_v,1))=|\varpi_v|_v^{\,b_n}$. Hence, by a change of variables,\[ \Psi_v(s,\Phi_v,W_{\phi,v}) = |\varpi_v|_v^{b_n-sr_n} \Psi_v(s,\Phi_v,W_{\Pi_w}^\circ) = |\varpi_v|_v^{b_n-sr_n} L(\Pi_v,\mathrm{As},s).\]

If $v=2$, then $\psi_w$ has conductor $\varpi_w^{-4}$ or $\varpi_w^{-2}$ according as $d\equiv 2\pmod 4$ or $d\equiv 3\pmod 4$. Set $k=2$ in the first case and $k=1$ in the second. Thus $\psi_w=2^{k}\cdot\psi_w^\circ$ for an unramified additive character $\psi_w^\circ$ of $F_w$ which is trivial on $\mathbb Q_2$. By the same change-of-variable argument as above, one obtains \[ \Psi_v(s,\Phi_v,W_{\phi,v}) = 2^{k(r_ns-b_n)} L(\Pi_v,\mathrm{As},s). \]

\textit{Archimedean and ramified places.} At the archimedean place and at the ramified places $v$, there exists a constant $c_{n, v} \in \mathbb{R}$, depending on our choice of Haar measures, such that
$$ \Psi_v(1, \Phi_v, W_{\phi, v}) = c_{n, v} \cdot \widehat{\Phi}_v(0) \cdot \mathcal{L}_v(W_{\phi, v}) $$
for all $W_{\phi, v} \in \mathcal{W}(\Pi_v, \psi_v)$ and $\Phi_v \in \mathcal{S}(\mathbb{Q}_v^n)$. At the archimedean place, our Haar measures agree with those of \cite[\S2.1]{Zha14}. Although our additive character differs from the one used there, the two Whittaker models are identified by diagonal translation. More precisely, if $\psi_F'(z) = \psi_{\Q}\left(\frac12\mathrm{Tr}_{F/\Q}(z)\right)$, $\eta=2\sqrt d,$ and $t_n=\mathrm{diag}(\eta^{n-1},\ldots,\eta,1)$, then $W(g)=W'(t_ng)$ identifies $\mathcal W(\Pi_\infty,\psi_F')$ with $\mathcal W(\Pi_\infty,\psi_{F,\infty})$. Under this identification, both the local zeta integral and the Flicker--Rallis functional agree with those of \cite[\S3.2]{Zha14}. Hence the identity following \cite[(3.19)]{Zha14} gives
\[
\Psi_\infty(1,\Phi_\infty,W_\infty)
=
\widehat{\Phi}_\infty(0)\mathcal L_\infty(W_\infty)
=
\mathcal L_\infty(W_\infty).
\]
Let $q\in S_{\mathfrak n}$. Since $q$ splits in $F$, we write $q=ww^c$. By \cite[Theorem~3.2]{Jo23}, we have
\[
\Psi_q(1,\Phi_q,W_{\phi,q})
=
L_q^{\mathrm{imp}}(\Pi_w\times\Pi_{w^c},1).
\]
On the other hand, the local Flicker--Rallis period of the essential vectors is
\[
\mathcal L_q(W_{\phi,q})
=
L_q^{\mathrm{imp}}(\Pi_w\times\Pi_{w^c},1).
\]
This follows from \cite[Theorem~3.5]{Jo23}, see also \cite[Lemma~4.1(i)]{Ricoul25}. Consequently,
\[
\Psi_q(1,\Phi_q,W_{\phi,q})
=
\mathcal L_q(W_{\phi,q}),
\]
and hence $ c_{n,q} = \widehat{\Phi}_{q,c_q}(0)^{-1} = q^{nc_q}. $

\textit{The place $p$.} As $\widehat\Phi_p(0)=1$, we have 
\[
\Psi_p(1,\Phi_p,W_{\phi,p})=\mathcal L_p(\phi_{p,r})=\mathcal E_p(\Pi)\,L_p(\Pi,\mathrm{As},1).
\]
This is the primitive factor at $p$, in accordance with our convention for $L^{\mathrm{imp}}$ in \cref{section:2}.

Comparing the residues of $I(s,\Phi,\phi)$ and $\Psi(s,\Phi,W_\phi)$ and gathering the local formulas above, we obtain
\[
\mathcal P^+(\phi)
=
\,n\,c_{F,n}
|D_F|^{-\binom n3}
N_\mathfrak{n}^n\cdot
\operatorname*{Res}_{s=1}
L^{\mathrm{imp}}(\Pi,\mathrm{As},s)
\mathcal{L}_\infty(W_{\phi,\infty})
\mathcal{E}_p(\Pi),
\]
as required.\end{proof}

\section{The $p$-adic Rankin--Selberg period and modifying Euler factor}\label{section:Euler}

In this section, we develop the $p$-adic modification of the local Flicker--Rallis periods. The primary analytic difficulty lies in the fact that the geometric support of the $p$-stabilized ordinary vector is not \textit{transverse} (in the sense of \cite{LS25}) to the integration cycle of the period. We resolve this relative position issue by adapting the $p$-adic period machinery of Disegni--Zhang to our setting.
\medskip

Note that when $p$ splits in $F$, by \cite[p.185]{GJR01}, the local Flicker--Rallis period is proportional to the local Rankin--Selberg period for $\GL_n\times \GL_n$. This allows us to work in the setting of the latter. We follow the idea of \cite[Section~5.2]{DZ24} to define this $p$-adic Rankin--Selberg period (thus the $p$-adic Flicker--Rallis period). Then we use the idea of \cite{LS25} to compute the explicit value of the integral.

\medskip

We work locally at $p$ throughout this section. Let $G_n=\GL_n(\Q_p)$, and $B_n\subset G_n$ be the standard upper-triangular Borel subgroup, with unipotent radical $N_n$, and let $\bar B_n$ be the opposite Borel subgroup, with unipotent radical $\bar N_n$. Let $G=G_n\times G_n$, $B=B_n\times\bar B_n$ and $N=N_n\times\bar N_n$. The opposite Borel subgroup of $G$ is $\bar B=\bar B_n\times B_n$, with unipotent radical $\bar N=\bar N_n\times N_n$.

\subsection{Rankin--Selberg integral and Flicker--Rallis integral}\label{subsection:RankinSelbergLocal}
 Let $\psi$ be the local component $\psi_{\mathfrak p}$ of the global additive character $\psi_F$ fixed in \cref{subsection:notations} at the split place $\mathfrak p\mid p$. Since $p$ is an odd split prime, $\psi$ is an unramified character of $\mathbb{Q}_p$. This induces a non-degenerate character on $N_n(\mathbb{Q}_p)$. We fix the Haar measures on $\GL_n(\mathbb{Q}_p)$, $N_n(\mathbb{Q}_p)$ and $B_n(\mathbb{Q}_p)$ as in \cite[Section~1.1]{LLSS23}. Write $|\cdot|_p : \mathbb{Q}_p \to \mathbb{R}$ for the normalized absolute value. We equip $\mathbb{Q}_p$ with the self-dual Haar measure associated to $\psi$.

The group $\GL_n(\mathbb{Q}_p)$ contains $\bar B_n(\mathbb{Q}_p) N_n(\mathbb{Q}_p)$ as an open dense subset, where $\bar B_n(\mathbb{Q}_p)$ is the subgroup of the lower triangular matrices, and $N_n(\mathbb{Q}_p)$ is the subgroup of the unipotent upper triangular matrices. The group $N_n(\mathbb{Q}_p)$ is equipped with the Haar measure
\begin{align*}
    du := \prod_{1 \le i < j \le n} du_{i,j}, \quad u = [u_{i,j}]_{1 \le i < j \le n} \in N_n(\mathbb{Q}_p),
\end{align*}
the group $\GL_n(\mathbb{Q}_p)$ is equipped with the Haar measure
\begin{align*}
    dg := |\det g|_p^{-n} \cdot \prod_{1 \le i, j \le n} dg_{i,j}, \quad g = [g_{i,j}]_{1 \le i, j \le n} \in \GL_n(\mathbb{Q}_p),
\end{align*}
and the group $\bar B_n(\mathbb{Q}_p)$ is equipped with the left invariant Haar measure
\begin{align*}
    d\bar{b} := \prod_{i=1}^n |\bar{b}_{i,i}|_p^{-i} \cdot \prod_{1 \le j \le i \le n} d\bar{b}_{i,j}, \quad \bar{b} = [\bar{b}_{i,j}]_{1 \le j \le i \le n} \in \bar B_n(\mathbb{Q}_p).
\end{align*}
Here $du_{i,j}$, $dg_{i,j}$ and $d\bar{b}_{i,j}$ indicate the Haar measure on $\mathbb{Q}_p$ associated to $\psi$ as before. The coset $N_n(\mathbb{Q}_p)\backslash \GL_n(\mathbb{Q}_p)$ is equipped with the invariant quotient measure. All measures appearing in integrals in this section are those specified above.

\medskip
Recall that $\Pi=\pi\boxtimes\pi^\vee$ is an admissible generic, smooth irreducible representation of $G$. We consider the Whittaker models of $\pi$ and $\pi^\vee$ with respect to the standard upper unipotent subgroup $N_n(\mathbb Q_p)$ and the characters $\psi$ and $\bar\psi=\psi^{-1}$, respectively. Thus we write $\mathcal W_\psi(\Pi) := \mathcal W(\pi,\psi)\otimes \mathcal W(\pi^\vee,\bar\psi).$
\medskip

For any pure tensor $W = W_1 \otimes W_2 \in \mathcal{W}_\psi(\Pi)$, we define the normalized Rankin--Selberg integral as follows:
\[
\mathcal{P}_{1, \Pi}(W) := \frac{1}{L(1,\pi\times \pi^\vee)} \int_{N_n(\mathbb{Q}_p) \backslash \GL_n(\mathbb{Q}_p)} W_1(g) W_2(g) \Phi(e_n g) |\det g| dg.
\]
We take \(\Phi=1_{\Z_p^n}\). Recall that the Rankin--Selberg period is related to the Flicker--Rallis period by \cite[p.185]{GJR01}:
\[
\mathcal{P}_{1, \Pi}(W) = \widehat{\Phi}(0) \cdot \mathcal{P}_{2, \Pi}(W),
\]
where $\mathcal{P}_{2, \Pi}(W)$ represents the normalized Flicker--Rallis integral, which is defined by
\[
\mathcal{P}_{2, \Pi}(W) := \frac{1}{L(1,\pi\times \pi^\vee)} \int_{N_{n-1}(\Q_p) \backslash \GL_{n-1}(\Q_p)} W \begin{pmatrix} g & \\ & 1 \end{pmatrix} dg.
\]
Here $F/\mathbb Q$ is an imaginary quadratic field in which $p$ splits, and $\Pi$ is viewed as a representation of $\GL_n(F_p) \simeq \GL_n(\mathbb Q_p)\times \GL_n(\mathbb Q_p)$, while $\GL_{n-1}(\mathbb Q_p)$ is embedded diagonally.

\begin{rem}
Our Haar measures differ from those of \cite[p.185]{GJR01} by a scalar, but the relation $\mathcal{P}_{1,\Pi}(W) = \widehat{\Phi}(0) \cdot \mathcal{P}_{2,\Pi}(W)$ remains valid. It rests on the decomposition $d(N_n\backslash \GL_n) = d(N_{n-1}\backslash \GL_{n-1}) \cdot |x|_p^{-n}dx$, with $dx$ the additive Haar measure on $\mathbb{Q}_p^n$, which holds with constant $1$ since both measures are built from the same self-dual additive measure via $dg = |\det g|_p^{-k} \prod dg_{i,j}$.
\end{rem}

Note that $\widehat{\Phi}(0)=\vol(\Z_p^n)=1$. The key idea of our approach is that studying the $p$-adic Flicker--Rallis period is conceptually equivalent to studying the $p$-adic Rankin--Selberg period equipped with a trivial character. In fact, the method introduced here also applies to the $p$-adic Rankin--Selberg period for $\GL_n\times \GL_n$ with non-trivial character.

\subsection{Twisting identity}
In this subsection, we give the twisting identity in our setting. Its spirit will guide the constructions of (locally) the $p$-adic Rankin--Selberg period and (globally) the modified Flicker--Rallis period in \cref{subsection:FRglobalmodified}.

\subsubsection{Group-theoretic setup}\label{subsub:group}
Let us establish the necessary group-theoretic preliminaries, following \cite[Section~5.1]{DZ24}. For elements $x, g \in G$, we denote the conjugation action by $x^g := g^{-1}xg$. We fix the standard lattice $\mathbb{Z}_p^n \subset \mathbb{Q}_p^n$, which naturally yields an integral model of the group $G$ over $\mathbb{Z}_p$. Let $T = T_n \times T_n \subset G$ be the diagonal torus, and let $W_n$ denote the associated Weyl group of $G_n$. Set $N^\circ=N_n(\mathbb Z_p)\times \bar N_n(\mathbb Z_p)$.

\medskip

Next, we discuss the Iwahori and deeper Iwahori subgroups. The standard Iwahori subgroup $\mathrm{Iw} \subset G$ is defined as $\Gamma_0(p)\times \bar{\Gamma}_0(p)$ where $\Gamma_0(p)$ (resp. $\bar{\Gamma}_0(p)$) is the set of matrices in $\GL_n(\mathbb{Z}_p)$ whose reduction modulo $p$ belongs to the image of the upper-triangular (resp. lower-triangular) matrices in $G(\mathbb{F}_p)$. We say a subgroup $K$ is a \textit{deeper Iwahori subgroup} if it satisfies $K \subset \mathrm{Iw}$ and $K \cap N = N^\circ$.

\medskip

Let $ t_n=\operatorname{diag}(p^{n-1},\ldots,p,1)$,  $w_n := (\delta_{i, n+1-j})_{i,j}$, $\bar t_n=w_nt_nw_n$ and $t=(t_n,\bar t_n)$. For $r\geq1$, let $N^{\circ,(r)}:=t^rN^\circ t^{-r}$. For an integer $r \in \Z\backslash\{0\}$, we define a filtration of subgroups
\[
K_n^{[r]} \subset K_n^{\langle r \rangle} \subset K_n^{(r)}
\]
within $G_n(\mathbb{Z}_p)$ as follows:
\begin{align*}
    K_n^{(r)} &= G_n(\mathbb{Z}_p) \cap t_n^{-r} G_n(\mathbb{Z}_p) t_n^r = \left\{ (g_{ij}) \in G_n(\mathbb{Z}_p) \;\middle|\; g_{ij} \in p^{\max\{r(i-j), 0\}} \mathbb{Z}_p \right\}, \\[1ex]
    K_n^{\langle r \rangle} &= \left\{ g \in K_n^{(r)} \;\middle|\; g_{ii} \in 1 + p^{|r|-1} \mathbb{Z}_p, \; 1 \le i \le n \right\}, \\[1ex]
    K_n^{[r]} &= \left\{ g \in K_n^{(r)} \;\middle|\; g_{ii} \in 1 + p^{|r|} \mathbb{Z}_p, \; 1 \le i \le n \right\}.
\end{align*}

\medskip

We further define $K^{(r)}=K_n^{(r)}\times K_n^{(-r)}$,  $K^{\langle r\rangle}=K_n^{\langle r\rangle}\times K_n^{\langle -r\rangle}$ and $K^{[r]}=K_n^{[r]}\times K_n^{[-r]}$.

Finally, for $r \ge 1$, we say that a deeper Iwahori subgroup $K\subset G_n$ has \textit{level} $\le r$ if $K_n^{\langle r \rangle} \subseteq K$, and a deeper Iwahori subgroup $K\subset G$ has \textit{level} $\le r$ if $K^{\langle r \rangle} \subseteq K$.
\medskip

 For an open compact subgroup $K\subset G$ for which the double coset is defined, let
\[
\mathcal U_{t,K}
:=
\vol(K)^{-1}\mathbf 1_{KtK}\,dg .
\]
When the level is clear from the context, we simply write $\mathcal U_t$. On $N^\circ$-fixed vectors one has
\[
\mathcal U_t
=
\sum_{x\in N^\circ/tN^\circ t^{-1}}xt.
\]
\subsubsection{Twisting identity}
\label{subsec:twisting_identity}
Let us consider $G_n=\GL_n(\Q_p)$ as a subgroup of $G$ which we embed diagonally into $G = \GL_n(\mathbb{Q}_p) \times \GL_n(\mathbb{Q}_p)$. Let $Q$ denote the mirabolic subgroup of $G_n$, which consists of matrices of the block form $\left(\begin{smallmatrix} * & * \\ 0 & 1 \end{smallmatrix}\right)$ where the top-left block is of size $(n-1) \times (n-1)$.

Consider the flag variety $\mathcal{F} := (\bar B_n\times B_n) \backslash G$, where $\bar B_n$ is the standard opposite Borel subgroup of $G_n$. The group $G$ acts on $\mathcal{F}$ by right multiplication. Via the diagonal embedding, we restrict this to an action of $Q$ on $\mathcal{F}$.

Following Loeffler \cite[Section~4.3]{Loe21}, we consider an open orbit of this action. We first define an element $m \in G(\mathbb{Z}_p)$ following \cite{DZ24} and \cite{Jan24}:
\[m:=\left(\begin{pmatrix} w_{n-1} & u \\ 0 & 1 \end{pmatrix},w_n\right) \]
where $w_{n-1}:=(\delta_{i,n-j})_{i,j}$ as before, and $u=(1,\ldots,1)^t$. Then, by \eqref{eq:intersection}, we have the following two properties:
\begin{enumerate}
    \item The $Q$-orbit of $m$ is open in $\mathcal{F}$.
    \item The intersection $m^{-1} Q m \cap (\bar B_n\times B_n)$ is trivial.
\end{enumerate}

Then the conditions in \cite[Section~4.3]{Loe21} are satisfied. For an integer $r \ge 1$, we define the subgroup $K_Q^{(r)}$ as in \textit{loc.~cit.}, by
\[
K_Q^{(r)} := m K^{[-r]} m^{-1} \cap Q \subset \GL_n(\mathbb{Z}_p).
\]
By \cite[Lemma~4.4.1]{Loe21}, this definition coincides with $m K^{\langle -r \rangle} m^{-1} \cap Q$. Furthermore, by \cite[Lemma~4.4.2]{Loe21}, the index between successive subgroups is given by
\[
[K_Q^{(r)} : K_Q^{(r+1)}] = [K^{[-r]} : K^{\langle -r-1 \rangle}] = p^{c(n)},
\]
where $c(n) = \frac{1}{3}(n-1)n(n+1)$. \vskip 0.2cm We define the twisted element $m_r := m \cdot t^r$. Then we can state the main lemma of this part, which is an analogue of \cite[Lemma~5.1.4]{DZ24}.

\begin{lemma}[Twisting identity]\label{lem:twisting}
Let $r \ge 1$ and let $K \subset G$ be a deeper Iwahori subgroup containing $K^{\langle r+1 \rangle}$. For all $x \in N^\circ$, there exists an element $h_x \in K_Q^{(r)}$ such that
\[
m_r x t K = h_x m_{r+1} K.
\]
Moreover, the map
\[
N^\circ/N^{\circ, (1)}  \to K_Q^{(r)}/ K_Q^{(r+1)}, \quad [x] \mapsto [h_x]
\]
is well-defined and constitutes a bijection.
\end{lemma}

\begin{proof}
It suffices to take $K = K^{\langle r+1 \rangle}$. Consider the following sequence of maps:
\[
K_Q^{(r)}/K_Q^{(r+1)}  \xrightarrow{\alpha} K^{[-r]}/K^{\langle -r-1 \rangle} \xleftarrow{\beta} N^{\circ, (r)}/N^{\circ, (r+1)}  \xleftarrow{\gamma}  N^\circ/N^{\circ, (1)},
\]
where $\alpha: h \mapsto m^{-1} h m$, $\beta$ is induced by the natural inclusion $N^{\circ, (r)} \subset K^{[-r]}$, and $\gamma$ is the isomorphism defined by $x \mapsto t^r x t^{-r}$. All four quotients have cardinality $p^{c(n)}$, with $c(n) = 2\sum_{1 \le i < j \le n} (j - i)$. By the definition of $K_Q^{(r)}$, we know that $\alpha$ is well-defined and injective. Hence all three maps are in fact isomorphisms, and the second statement of the lemma is proved by setting
\[
[h_x] = \alpha^{-1} \circ \beta \circ \gamma ([x]).
\]

It remains to verify the twisting identity. By the definition of $h_x$, there exists $k\in K^{\langle-r-1\rangle}$ such that $m^{-1}h_xm=t^rxt^{-r}k. $ Thus,
$
h_xm_{r+1}
=
mt^rxt
\bigl(t^{-r-1}kt^{r+1}\bigr).
$
Since $t^{-r-1}K^{\langle-r-1\rangle}t^{r+1} =K^{\langle r+1\rangle}\subset K$, we obtain $h_xm_{r+1}K=m_rxtK$, as required.
\end{proof}
As a consequence of the preceding lemma, we obtain the following relations for the operators.

\begin{corollary}\label{cor:twistingidentity}
Let $r \ge 1$, and let $K = K^{\langle r+1 \rangle} \subset G$. For all $s \ge r$, if $v$ is a $K$-fixed vector, we have the identity
\[
m_s \mathcal{U}_{t, K}v = \sum_{h \in K_Q^{(s)}/K_Q^{(s+1)}}  h m_{s+1} v.
\]

Furthermore, if $v$ is a $K$-fixed vector on which $\mathcal U_{t,K}$ acts invertibly, then
\[
p^{sc(n)}m_s\mathcal U_{t,K}^{-s}v
=
p^{(s+1)c(n)}
\sum_h^{\mathrm{avg}}
h\,m_{s+1}\mathcal U_{t,K}^{-(s+1)}v.
\]
Here the symbol $\sum^{\mathrm{avg}}$ denotes the average over the finite quotient.
\end{corollary}

\subsection{Ordinary vectors and the $p$-adic Rankin--Selberg period}
In this subsection, we fix the choice of test Whittaker function and define the $p$-adic Rankin--Selberg period.
\subsubsection{The ordinary vectors}
\label{subsection:ordinaryvector}
Recall that
$
\Pi=\pi\boxtimes\pi^\vee
$
is ordinary at the first factor and antiordinary at the second. Let $\xi:T\to \IC^\times$ be the corresponding ordinary refinement. By \cref{lemma:ordinary} and \cref{lemma:antiordinary}, the associated ordinary Whittaker eigenspace is one-dimensional. We denote by $W^{\ord}$ its unique vector normalized by
$
W^{\ord}(I_n,w_n)=1.
$
This is possible by \cref{subsection:calculation}. Thus $\mathcal U_t$ acts on $W^{\ord}$ through the nonzero eigenvalue $\xi(t)$.

\subsubsection{The $p$-adic Rankin--Selberg period}

Let $c_{\ord}$ be the least integer $c\geq1$ such that $W^{\ord}$ is fixed by $K^{\langle c\rangle}$, and let $ r_0=\max\{1,c_{\ord}-1\}. $ For $r\geq r_0$, define 
\[
\mathcal P_{1,\Pi,r}^\dagger(W^{\ord})
:=
p^{rc(n)}
\mathcal P_{1,\Pi}
\bigl(
m_r\mathcal U_t^{-r}W^{\ord}
\bigr).
\]
This value is independent of $r\geq r_0$ by the following lemma. We denote this value by $\mathcal P_{1,\Pi}^\dagger(W^{\ord})$.

\begin{lemma}\label{lemma:stable}
The value $\mathcal P_{1,\Pi,r}^\dagger(W^{\ord})$ is independent of $r$ for $r\geq r_0$.
\end{lemma}

\begin{proof}
For every $s\geq r_0$, let $V_{s+1}:= p^{(s+1)c(n)}m_{s+1}\mathcal U_{t,K}^{-(s+1)}W^{\ord}$. By \cref{cor:twistingidentity}, it remains to show that $\mathcal P_{1,\Pi}(h\cdot V_{s+1})=\mathcal P_{1,\Pi}(V_{s+1})$ for $h\in K_Q^{(s)}\subset\GL_n(\mathbb Z_p)$, which follows from the change of variable $g\mapsto gh^{-1}$, since $|\det h|_p=1$ and $\Phi=\mathbf 1_{\mathbb Z_p^n}$ is invariant under right multiplication by $\GL_n(\mathbb Z_p)$.
\end{proof}

\subsubsection{The $p$-adic Rankin--Selberg period at the ordinary vector}
\label{subsubsection:ordinaryvector}

Let $\xi$ and $W^{\ord}$ be as in \cref{subsection:ordinaryvector}. We define
\[
e(\Pi,\xi)
:=
\mathcal P_{1,\Pi}^\dagger(W^{\ord}).
\]
Let $\xi_{B_n}$ be the restriction of $\xi$ to the first factor $T_n$. Define
\[
\kappa
:=
\delta_{B_n}^{-1/2}\xi_{B_n}^{w_n},
\qquad
\xi_{B_n}^{w_n}(t)
=
\xi_{B_n}(w_ntw_n^{-1}),
\]
and write $\kappa=(\kappa_1,\ldots,\kappa_n)$.  For a character $\chi:\Q_p^\times\rightarrow\IC^\times$, we use the convention
\[
\gamma(s,\chi,\psi)^{-1}
=
\frac{L(s,\chi)}
{\varepsilon(s,\chi,\psi)L(1-s,\chi^{-1})}.
\]
We define
\[
\widehat e(\Pi,\xi)
:=
\frac{1}{L(1,\pi\times\pi^\vee)}
\prod_{i+j\leq n}
\gamma\bigl(
1,\kappa_{n+1-i}\kappa_j^{-1},\psi
\bigr)^{-1}.
\]
By the argument of \cite[Lemma~5.2.7]{DZ24}, together with the purity theorem of \cite[Theorem~1.1]{Car14}, we know these \(\gamma\)-factors are nonzero. Moreover, $\widehat e(\Pi,\xi)$ is the Coates--Perrin-Riou local modifying factor associated with the ordinary refinement $\xi$ predicted in \cite{CP89}. In \cref{subsection:calculation}, we compare it explicitly with the regularized Rankin--Selberg period $e(\Pi,\xi)$.

\subsection{Explicit calculation of the local period}
\label{subsection:calculation}

Recall that $\Pi=\pi\boxtimes\pi^\vee$ is the $p$-component of an $\iota$-ordinary cohomological cuspidal conjugate self-dual automorphic representation. By \cref{proposition:localcsd}, we can embed $\pi$ and $\pi^\vee$ in two principal series. The calculation will be established for these principal series.

\subsubsection{Open-orbit integral for principal series}

For simplicity, let $B^-:=\bar B_n\times\bar B_n$ and $N^+:=N_n\times N_n$. Let
$
\rho=(\rho_1,\ldots,\rho_n;\rho_1',\ldots,\rho_n')
$
be a smooth character of the diagonal torus of $B^-$. We view it as a character on $B^-$ by restriction to the torus. We write
\[
I(\rho):=\operatorname{Ind}_{B^-}^G(\rho)=\operatorname{Ind}_{\bar B_n}^{G_n}(\rho_1,\ldots,\rho_n)
\boxtimes
\operatorname{Ind}_{\bar B_n}^{G_n}(\rho_1',\ldots,\rho_n')
\]
for the normalized smooth induction.

Let $\psi_{N^+}$ denote the character of $N^+$ induced by $\psi$ on the first factor and $\bar\psi=\psi^{-1}$ on the second. By \cite[Theorem~15.4.1]{Wa92}, there is a unique Whittaker functional $\beta'\in\operatorname{Hom}_{N^+}(I(\rho),\psi_{N^+})$. When the Jacquet integral is absolutely convergent, it is given by
\begin{equation}
	\langle\beta',f\rangle
=
\int_{N^+} f(n)\psi_{N^+}^{-1}(n)\,dn.\label{eq:jacquet}
\end{equation}
Here $dn$ is the product of the self-dual Haar measures on the corresponding copies of $\mathbb Q_p$.
\medskip

We then write the unnormalized Rankin--Selberg integral map as
\begin{align*}
\mathcal{P}_\rho : I(\rho) &\longrightarrow \mathbb{C} \cup \{\infty\} \\
f &\longmapsto \int_{N_n(\mathbb{Q}_p) \backslash \GL_n(\mathbb{Q}_p)} \langle \beta', g \cdot f \rangle \Phi(e_n g) |\det g|_p \, d\bar{g},
\end{align*}
where the pairing $\langle \beta', g \cdot f \rangle = W_f(g)$ gives the corresponding Whittaker function, and $d\bar{g}$ is the quotient of the Haar measure $dg$ by the fixed measure on $N_n(\mathbb{Q}_p)$. This map is defined by meromorphic continuation of absolutely convergent integrals.
\medskip

Following \cite{LLSS23}, we also have the open orbit integral map
\begin{align*}
\Lambda : I(\rho) &\longrightarrow \mathbb{C} \cup \{\infty\} \\
f &\longmapsto \int_{\GL_n(\mathbb{Q}_p)} f(zg) \Phi(e_n g) |\det g|_p \, dg,
\end{align*}
which is defined by meromorphic continuation of absolutely convergent integrals. Here $z=(z_0,1)\in G(\Z_p)$ where $z_0:=\begin{pmatrix}w_{n-1}&u\\0&1\end{pmatrix}^{-1}$. In fact, the discussion in \cref{subsec:twisting_identity} implies that $z$ is an element in the open orbit under the action of $G_n$ on $(\bar B_n \backslash G_n\times \bar B_n \backslash G_n)$. Note that the element $z$ used here differs from the one used in \cite{LLSS23}. However, this difference is harmless, as shown by the following lemma.

\begin{lemma}\label{lem:open-orbit-representative}
Let $z_k$ be the matrices defined recursively in \cite[Section~1.3]{LLSS23}, and let
\[
D_n=
\begin{pmatrix}
z_{n-1}&0\\
0&1
\end{pmatrix},
\qquad
y_n=z_nD_n^{-1}.
\]
Let $\rho$ be a smooth inducing character as above and $\Phi=\mathbf 1_{\mathbb Z_p^n}$.
\begin{enumerate}
\item There exist $b_n\in\bar B_n(\mathbb Z)$ and $h_n\in\bar B_n(\mathbb Z)\cap Q(\mathbb Z)$ such that $z_0=b_ny_nh_n$.
\item $\varepsilon(\rho):=\rho(b_n,h_n^{-1})$ lies in $\{\pm1\}$, and $\varepsilon(\rho)=1$ if $\rho$ is unramified. Moreover, the open-orbit integral defined using $(z_0,1)$ is $\varepsilon(\rho)$ times the one in \cite[Theorem~1.6(a)]{LLSS23}.
\end{enumerate}
\end{lemma}

\begin{proof}
(1) By the recursive definition of the $z_k$ in \cite[Section~1.3]{LLSS23},
\[
y_n=
\begin{pmatrix}
X_n&e_1\\
0&1
\end{pmatrix},
\qquad
X_n=w_{n-1}y_{n-1}^tw_{n-1},
\qquad
y_{n-1}
=
I_{n-1}+
\sum_{i=1}^{\lfloor (n-1)/2\rfloor}E_{i,n-i}
+
\sum_{i=1}^{\lfloor(n-2)/2\rfloor}E_{i,n-1-i},
\]
where $e_1=(1,0,\ldots,0)^t$. Gaussian elimination gives unique matrices $L_{n-1},H_{n-1}\in\bar B_{n-1}(\mathbb Z)$, with diagonal entries in $\{\pm1\}$, such that $L_{n-1}X_nH_{n-1}=w_{n-1}$ and $L_{n-1}e_1=-u$. As $z_0=\left(\begin{smallmatrix}w_{n-1}&-u\\0&1\end{smallmatrix}\right)$, the matrices $b_n=\mathrm{diag}(L_{n-1},1)$ and $h_n=\mathrm{diag}(H_{n-1},1)\in Q(\mathbb Z)$ satisfy $z_0=b_ny_nh_n$.

(2) The representative used in \cite{LLSS23} is $(z_n,D_n,e_n)$. The change of variables $g\mapsto h_n^{-1}g$, which preserves $\Phi(e_ng)$ and $|\det g|_p$ since $h_n\in Q(\mathbb Z)$, transforms $(z_0g,g)$ into $(b_n,h_n^{-1})(y_ng,g)$. This contributes the scalar $\rho(b_n,h_n^{-1})=\varepsilon(\rho)$. It lies in $\{\pm1\}$ since the diagonal entries of $b_n$ and $h_n$ do, and it equals $1$ if $\rho$ is unramified.
\end{proof}

\begin{corollary}\label{cor:representative-sign}
Let $\kappa=(\kappa_1,\ldots,\kappa_n)$ and $\rho=(\kappa^{w_n},\kappa^{-1})$. Then the change-of-representative factor of \cref{lem:open-orbit-representative} is
\[
\varepsilon(\rho)
=
\kappa_1(-1)
\prod_{j=\lfloor n/2\rfloor+1}^{n}\kappa_j(-1).
\]
In particular, this factor belongs to $\{\pm1\}$.
\end{corollary}

\begin{proof}
A direct induction in the Gaussian elimination of the proof of \cref{lem:open-orbit-representative} gives, if $n=2r+1$, $(L_{n-1})_{ii}=(-1)^i$ and $(H_{n-1})_{ii}=(-1)^{\min\{i,\,2r+1-i\}}$, and, if $n=2r$, $(H_{n-1})_{ii}=(-1)^i$, with $(L_{n-1})_{ii}=(-1)^i$ for $i\le r$ and $(L_{n-1})_{ii}=(-1)^{2r-1-i}$ for $i>r$. The assertion follows, since $\varepsilon(\rho)=\prod_{i<n}\kappa_{n+1-i}\bigl((L_{n-1})_{ii}\bigr)\, \kappa_i\bigl((H_{n-1})_{ii}\bigr)$.
\end{proof}

To apply the comparison theorem of \cite{LLSS23}, we temporarily restore the complex Rankin--Selberg parameter, which we denote by $u$ to avoid confusion with the level $s$ used below. Let $\mathcal P_{\rho,u}$ and $\Lambda_{\rho,u}$ be obtained from $\mathcal P_\rho$ and $\Lambda$ by replacing $|\det g|_p$ with $|\det g|_p^u$, and let
\[
\Gamma_{\rho,\psi}(u)
:=
\prod_{i+j\leq n}
\gamma(u,\rho_i\rho_j',\psi)
\prod_{\substack{i>j\\ i+j\leq n}}
(\rho_i\rho_j')(-1),
\qquad
\Gamma_{\rho,\psi}:=\Gamma_{\rho,\psi}(1).
\]
The following theorem follows from \cite[Theorem~1.6(a)]{LLSS23} and \cite[Corollary~4.3]{LLS24}. Since our setting differs from that of \cite{LLS24}, we give a sketch of the proof here.

\begin{theorem}\label{thm:openorbitintegral}
Let $f\in I(\rho)$ be such that its restriction to the open orbit is compactly supported. Then
\[
\Lambda_{\rho,u}(f)
=
\varepsilon(\rho)\Gamma_{\rho,\psi}(u)\,
\mathcal P_{\rho,u}(f)
\]
as meromorphic functions of $u$. In particular, whenever the terms are regular at $u=1$, one has
\[
\Lambda(f)
=
\varepsilon(\rho)\Gamma_{\rho,\psi}\mathcal P_\rho(f).
\]
\end{theorem}

\begin{proof}
Write $\rho=(\nu;\nu')$. Let $\mathscr X_{\mathrm{ur}}\simeq\IC^\times$ be the group of unramified characters of $\Q_p^\times$. For $\chi,\chi'\in\mathscr X_{\mathrm{ur}}^n$, we consider the character $(\eta,\eta')=(\nu\chi,\nu'\chi')$. By Iwasawa decomposition, there is a unique element $f_{\eta,\eta'}\in I(\eta;\eta')$ such that  $f_{\eta,\eta'}|_{\GL_n(\Z_p)\times\GL_n(\Z_p)} =f|_{\GL_n(\Z_p)\times\GL_n(\Z_p)}$. In particular, the support of $f_{\eta,\eta'}$ on the open orbit does not depend on $(\eta,\eta')$, so $\Lambda_{\eta,\eta',u}(f_{\eta,\eta'})$ is a rational function of $p^{-u}$ and of $(\chi,\chi')$.  In the region of absolute convergence of \cite[Proposition~1.4]{LLSS23}, which is an open region for $(u,\eta,\eta')\in \mathbb C\times(\IC^\times)^{2n}$, \cref{lem:open-orbit-representative}(2) and \cite[Theorem~1.6(a)]{LLSS23} give
\[
\Lambda_{\eta,\eta',u}(f_{\eta,\eta'})
=
\varepsilon(\rho)
\Gamma_{\eta,\eta',\psi}(u)\,
\mathcal P_{\eta,\eta',u}(f_{\eta,\eta'}).
\]
By uniqueness of meromorphic continuation on the connected space $\mathbb C\times(\IC^\times)^{2n}$, this identity holds everywhere. Taking $(\eta,\eta')=(\nu,\nu')$ gives the assertion.
\end{proof}

\subsubsection{Test vectors}\label{subsub:test_vector}
Denote by $\beta$ the Whittaker functional on $\Pi$ with respect to $(\psi,\psi^{-1})$. As $\Pi^{\ord} \neq \{0\}$, we may choose $\phi\in \Pi$ such that $W_\phi:= g\mapsto \beta(g\cdot\phi)$ is the ordinary Whittaker function $W^{\ord}$ fixed in \cref{subsubsection:ordinaryvector}. Recall that $\kappa=\delta_{B_n}^{-1/2}\xi_{B_n}^{w_n}$. By \cref{proposition:localcsd} and the proof of \cite[Proposition~1.3]{Jan24}, after the Weyl conjugation adapted to the big cell, there are embeddings
\[
\pi \hookrightarrow I_{B_n}^{\GL_n}(\kappa),
\qquad
\pi^\vee \hookrightarrow
I_{\bar B_n}^{\GL_n}(\kappa^{-1}).
\]
Following \cite[Proposition~1.3]{Jan24}, we consider $(f_0, h_0) \in I_{B_n}^{\GL_n}(\kappa) \times I_{\bar B_n}^{\GL_n}(\kappa^{-1})$ defined by
$$ f_0(g) = \begin{cases} \kappa(b)\delta_{B_n}^{1/2}(b), & \text{if } g = bw_nr \text{ for } b \in B_n, r \in N_n(\mathbb{Z}_p), \\ 0, & \text{otherwise}, \end{cases} $$
and
$$ h_0(g) = \begin{cases} \kappa^{-1}(b)\delta_{\bar B_n}^{1/2}(b), & \text{if } g = bw_nr \text{ for } b \in \bar B_n, r \in \bar N_n(\mathbb{Z}_p), \\ 0, & \text{otherwise}. \end{cases} $$
Then $f_0$ is ordinary with respect to $B_n$, and $h_0$ with respect to $\bar B_n$. Let $\bar f_0(g):=f_0(w_ng)$. Then $\bar f_0\in I_{\bar B_n}^{\GL_n}(\kappa^{w_n})^{N_n(\Z_p)}$, with support $\bar B_nN_n^\circ$, and
\[
W_{f_0}(g) = \int_{N_n(\mathbb{Q}_p)} f_0(w_n n g) \bar{\psi}(n) \, dn=\int_{N_n(\mathbb{Q}_p)} \bar{f}_0(ng) \bar{\psi}(n) \, dn,
\qquad
W_{h_0}(g)
=
\int_{N_n(\mathbb{Q}_p)} h_0(ng)\psi(n)\,dn.
\]
The Whittaker function $W_{f_0}$ is the one used in \cite[Section~1.2]{LLSS23} and \cite[(8.11)]{LS25}, and it is given by \eqref{eq:jacquet}. As $W_{f_0}(I_n)=W_{h_0}(w_n)=\vol(N_n(\mathbb Z_p))=1$ and the ordinary eigenspace is one-dimensional, the Whittaker vector attached to $(f_0,h_0)$ is $W^{\ord}$.

Let $d(n)=\frac12c(n)$. For $s\ge1$ we define
$$ f_s = p^{d(n)s} \cdot t_n^s \cdot \mathcal{U}_{t_n}^{-s} f_0, \qquad \bar{f}_s(g) := f_s(w_ng), \qquad h_s = p^{d(n)s} \cdot \bar{t}_n^s \cdot \mathcal{U}_{\bar{t}_n}^{-s} h_0 .$$
Their supports are $\mathrm{supp}(\bar{f}_s) = \bar B_n N_n^\circ t_n^{-s}=\bar B_n N_n^{\circ,s}$ and $\mathrm{supp}(h_s) =\bar B_n w_n \bar N_n^{\circ,s}$, where $\bar N_n^{\circ,s}:=w_nN_n^{\circ,s}w_n$. We define $\phi_s:=m(\bar f_s,h_s)$, with $m$ as in \cref{subsec:twisting_identity}. Then $\phi_s$ belongs to $I(\rho)$ with $\rho=(\kappa^{w_n},\kappa^{-1})$, where $\kappa^{w_n}(t):=\kappa(w_ntw_n^{-1})$. By equivariance of the Jacquet integrals, the Whittaker function of $\phi_s$ is $W_{\phi_s} = p^{sc(n)}m_s\mathcal U_t^{-s}W^{\ord}$. Consequently, for every $s\geq r_0$,
\begin{equation}\label{eq:P-phi}
\mathcal P_{1,\Pi}^\dagger(W^{\ord})
=
\frac{1}{L(1,\pi\times\pi^\vee)}
\mathcal P_\rho(\phi_s).
\end{equation}

We now evaluate $\phi_s$ at $z=(z_0,1)$. Since $zm=(I_n,w_n)$,
$$ \phi_s(z) =\bar f_s(I_n)h_s(w_n)= p^{c(n)s} \left( \mathcal{U}_{t_n}^{-s} f_0 \right)(w_n t_n^s) \left( \mathcal{U}_{\bar{t}_n}^{-s} h_0 \right)(w_n \bar{t}_n^s). $$
Let $\lambda$ be the $\mathcal U_{t_n}$-eigenvalue of $f_0$. As $f_0$ is supported on $B_nw_nN_n^\circ$, only the trivial coset contributes to $(\mathcal U_{t_n}f_0)(w_n)=\sum_xf_0(w_nxt_n)$, so $\lambda = f_0(w_n t_n)=\kappa(\bar t_n)\delta_{B_n}^{1/2}(\bar t_n)=\xi_{B_n}(t_n)$. Since $f_0(w_nt_n^s)=f_0(\bar t_n^sw_n)=\lambda^s$, we get $(\mathcal{U}_{t_n}^{-s} f_0)(w_n t_n^s)=1$. The same argument for $\bar B_n$ gives $(\mathcal{U}_{\bar{t}_n}^{-s} h_0)(w_n \bar{t}_n^s) = 1$. Thus
\begin{equation} \phi_s(z) = p^{c(n)s}. \label{eq:valuationatz}\end{equation}
Moreover, the support of $\phi_s$ is $\bar B_n N_n^{\circ,s} z\times \bar B_n N_n^{\circ,s}$.

\subsubsection{Calculation of the open-orbit integral}
Let $s\geq r_0$ be sufficiently large and $\rho=(\kappa^{w_n},\kappa^{-1})$. Identify the open orbit \(B^{-}\backslash B^{-}zG_n\) with \(H_z\backslash G_n\), where \(H_z=z^{-1}B^{-}z\cap G_n\). By the support of $\phi_s$, the function \(g\mapsto \phi_s(zg)\) vanishes outside the image of the compact set \(\bar N_n(\mathbb Z_p)N_n^{\circ,s}\) in \(H_z\backslash G_n\) (see the proof of \cref{prop:volume_Ts}), which is closed since \(H_z\backslash G_n\) is Hausdorff. Thus $\phi_s$ satisfies the support condition of \cref{thm:openorbitintegral}, and the terms there are regular at $u=1$ by the purity argument of \cref{subsubsection:ordinaryvector}. Since $\varepsilon(\rho)^2=1$, \cref{thm:openorbitintegral} and \eqref{eq:P-phi} give
\begin{equation}\label{eq:P-Lambda}
\mathcal P_{1,\Pi}^\dagger(W^{\ord})
=
\frac{\varepsilon(\rho)\Gamma_{\rho,\psi}^{-1}}
{L(1,\pi\times\pi^\vee)}
\Lambda_\rho(\phi_s),
\qquad
\Lambda_\rho(\phi_s)
=
\int_{G_n}
\phi_s(zg)\Phi(e_ng)|\det g|_p\,dg.
\end{equation}
We now show that $\Lambda_\rho(\phi_s)=1$. The function $g\mapsto\phi_s(zg)$ is supported on $\widetilde T_s:=z^{-1} B^- (N^+)^{\circ,s}z\cap G_n$, where $(N^+)^{\circ,s}:=N_n^{\circ,s}\times N_n^{\circ,s}$. We also set $\widetilde T:=z^{-1} B^- z\cap G_n$.

We first record an explicit description of $\widetilde T$. Define $S:=\sum_{i=1}^n b_i$. Then
\begin{equation}
\widetilde{T}
=
z^{-1}B^-z\cap G_n
=
\left\{
\begin{pmatrix}
S & & & & 0 \\
b_1 & S-b_1 & & & \\
\vdots & \ddots & \ddots & & \\
b_1 & b_2 & \cdots & S-(b_1+\cdots+b_{n-2}) & \\
b_1 & b_2 & \cdots & b_{n-1} & b_n
\end{pmatrix}
\right\},
\label{eq:intersection}
\end{equation}
where $b_i\in\mathbb Q_p$ and $S,S-b_1,\ldots,b_n\in\mathbb Q_p^\times$. In particular, $\widetilde T$ is a torus via
\[
\widetilde T\xrightarrow{\;\sim\;}T_n,
\qquad
b\longmapsto (S,S-b_1,\ldots,b_n).
\]

\begin{lemma}\label{lem:integral-transversality}
Let $P_{\mathfrak n}:\mathfrak{gl}_n\rightarrow\mathfrak n_n$ be the projection associated with $\mathfrak{gl}_n=\bar{\mathfrak b}_n\oplus\mathfrak n_n$. Then
\[
A:=P_{\mathfrak n}\circ\operatorname{Ad}(z_0):
\bar{\mathfrak n}_n(\mathbb Z_p)
\longrightarrow
\mathfrak n_n(\mathbb Z_p)
\]
is an isomorphism.
\end{lemma}

\begin{proof}
It is enough to prove that the reduction of $A$ modulo $p$ is surjective. For the standard matrix units one computes
\[
A(E_{i,j})
=
E_{n-i,n-j}+E_{n-i,n}
\qquad (1\leq j<i<n),
\]
while
\[
A(E_{n,j})
=
-\sum_{k=1}^{n-j-1}E_{k,n-j}
-\sum_{k=1}^{n-1}E_{k,n}
\qquad (1\leq j<n).
\]
For $1\leq y<n$, these identities give
\[
A\left(
E_{n,n-y}+\sum_{x=1}^{y-1}E_{n-x,n-y}
\right)
=
-\sum_{x=y}^{n-1}E_{x,n}.
\]
Descending induction on $y$ therefore shows that $E_{x,n}$ lies in the image of $A$ for every $x<n$. The first identity then shows that every $E_{x,y}$ with $x<y<n$ also lies in the image. Hence $A$ is surjective modulo $p$, and therefore is an isomorphism over $\mathbb Z_p$.
\end{proof}

\begin{proposition}\label{prop:volume_Ts}
For every $s\geq1$, let $\widetilde T_s:=z^{-1}B^-(N^+)^{\circ,s}z\cap G_n$. Then
\[
\vol
\bigl(\widetilde T\backslash\widetilde T_s\bigr)
=
p^{-sc(n)},\]
where we pull back the measure $\prod_i d^\times t_i$, with $d^\times t_i=|t_i|_p^{-1}dt_i$, to $\widetilde T$, and $c(n)=\frac{1}{3}(n-1)n(n+1)$.
\end{proposition}

\begin{proof}
Let $q:\bar B_n\rightarrow T_n$ be the projection along $\bar B_n=T_n\bar N_n$. By \eqref{eq:intersection}, $q$ gives an isomorphism $\widetilde T\simeq T_n$, hence every class in $\widetilde T\backslash\widetilde T_s$ has a unique representative $\bar uv$ with $v\in N_n^{\circ,s}$ and $\bar u\in\bar N_n(\mathbb Q_p)$ such that $z_0\bar uvz_0^{-1}\in\bar B_nN_n^{\circ,s}$. Now we fix a $v\in N_n^{\circ,s}$, and let $\Omega_{v,s}$ be the set of $\bar u$ such that we can write uniquely $z_0\bar uvz_0^{-1}=b'v'$ with $b'\in\bar B_n$ and $v'\in N_n^{\circ,s}$.

Write $\bar u=1+X$ with $X\in\bar{\mathfrak n}_n(\mathbb Q_p)$, and let $K=vz_0^{-1}(v')^{-1}$. Then the condition $z_0\bar uvz_0^{-1}(v')^{-1}\in\bar B_n$ is equivalent to $P_{\mathfrak n}(z_0XK)=-P_{\mathfrak n}(z_0K)$. As $K\equiv z_0^{-1}\pmod{p^s}$, the map $X\mapsto P_{\mathfrak n}(z_0XK)$ reduces modulo $p$ to the isomorphism of \cref{lem:integral-transversality}, and $P_{\mathfrak n}(z_0K)\in p^s\mathfrak n_n(\mathbb Z_p)$, so for every $v'$ there is a unique solution $\bar{u}$ which lies in $p^s\bar{\mathfrak n}_n(\mathbb Z_p)$, hence $\Phi_{v,s}:\Omega_{v,s}\to N_n^{\circ,s}, \bar u\mapsto v'$ is a bijection, and $\Omega_{v,s}\subset1+p^s\bar{\mathfrak n}_n(\mathbb Z_p)$. In particular, $b'\in\bar B_n(\mathbb Z_p)$.

The differential of $\Phi_{v,s}$ at $\bar u$ is $Y\mapsto P_{\mathfrak n}(\operatorname{Ad}((b')^{-1}z_0)Y)$. Since $\operatorname{Ad}((b')^{-1})$ preserves $\bar{\mathfrak b}_n(\mathbb Z_p)$, \cref{lem:integral-transversality} shows that it is a $\mathbb Z_p$-isomorphism at every point, hence $\vol(\Omega_{v,s})=\vol(N_n^{\circ,s})$, and
\[
\vol\bigl(\widetilde T\backslash\widetilde T_s\bigr)
=
\vol(N_n^{\circ,s})^2
=
p^{-2s\sum_{i<j}(j-i)}
=
p^{-sc(n)}.\qedhere
\]
\end{proof}

We now decompose the open-orbit integral along $\widetilde T\backslash G_n$. For $t\in\widetilde T$, the two diagonal components of $ztz^{-1}\in B^-$ are $(t_n,\ldots,t_1)$ and $(t_1,\ldots,t_n)$, so $\delta_{B^-}(ztz^{-1})=1$, and
\[
\Lambda_\rho(\phi_s)
=
\int_{\widetilde T\backslash G_n}
\phi_s(zh)J(h)\,dh,
\qquad \text{ where }\qquad
J(h)
:=
\int_{\widetilde T}
\rho(ztz^{-1})
\Phi(e_nth)|\det(th)|_p\,d^\times t.
\]
This is well defined, since \(\phi_s(zt_0h)=\rho(zt_0z^{-1})\phi_s(zh)\) and \(J(t_0h)=\rho(zt_0z^{-1})^{-1}J(h)\) for $t_0\in\widetilde T$.

The outer integrand is supported on $\widetilde T\backslash\widetilde T_s$, and we use the representative $h=\bar uv$ in the proof of \cref{prop:volume_Ts} which satisfies $h\equiv1\pmod{p^s}$. As $J$ does not depend on $s$ and is locally constant, $J(h)=J(1)$ for $s$ large. Writing $z_0\bar uvz_0^{-1}=b'v'$ as there, one has $b'\equiv1\pmod{p^s}$ and
\[
\phi_s(zh)
=
\bar f_s(b'v')\,h_s(\bar u v w_n)
=
\bar f_s(I_n)h_s(w_n)
=
\phi_s(z)
\]
for $s$ large. Indeed, $\bar f_s$ is right $N_n^{\circ,s}$-invariant and $\kappa^{w_n}$ is trivial on the diagonal part of $b'$ for $s$ large. Similarly, $h_s$ is right $\bar N_n^{\circ,s}$-invariant, $w_nvw_n\in\bar N_n^{\circ,s}$, and the inducing and modulus characters are trivial on $\bar u\in\bar N_n$. By \eqref{eq:valuationatz} and \cref{prop:volume_Ts}, it follows that
\[
\Lambda_\rho(\phi_s)
=
\phi_s(z)\,
\vol
\bigl(\widetilde T\backslash\widetilde T_s\bigr)
J(1)
=
J(1).
\]
Finally, under $\widetilde T\simeq T_n$, with coordinates $(t_1,\ldots,t_n)$, one has
\[
\rho(ztz^{-1})=\kappa^{w_n}(t_n,\ldots,t_1)\,\kappa^{-1}(t_1,\ldots,t_n)=1,
\]
and $\Phi(e_nt)\neq0$ if and only if the $b_i$ in \eqref{eq:intersection} belong to $\mathbb Z_p$, i.e.\ $t_i\in\mathbb Z_p\setminus\{0\}$ for all $i$. We thus have
\[
J(1)
=
\int_{(\mathbb Z_p\setminus\{0\})^n}
p^{-\sum_i v_p(t_i)}
\,d^\times t_1\cdots d^\times t_n
=
1,
\]
and $\Lambda_\rho(\phi_s)=1$ for all sufficiently large $s$.

\subsubsection{Explicit value of the $p$-adic Rankin--Selberg period}

Recall that we define $\kappa=\delta_{B_n}^{-1/2}\xi_{B_n}^{w_n}$, where $\xi_{B_n}$ is the projection to the first component of the ordinary refinement $\xi$.

\begin{theorem}\label{thm:explicit} 
The modified Flicker--Rallis period is given by
\[
\mathcal{P}_{1,\Pi}^\dagger(W^{\ord})
=
c_\Pi\,\widehat e(\Pi,\xi)
=
\frac{c_\Pi}{L(1,\pi\times\pi^\vee)}
\prod_{i+j\leq n}
\gamma
\bigl(
1,
\kappa_{n+1-i}\kappa_j^{-1},
\psi
\bigr)^{-1}
\]
where the sign $c_\Pi$ is given by
\[c_\Pi
:=
\kappa_1(-1)
\prod_{j=\lfloor n/2\rfloor+1}^{n}\kappa_j(-1)
\prod_{\substack{i>j\\ i+j\le n}}
(\kappa_i\kappa_j^{-1})(-1).\]
In particular, the $p$-adic Rankin--Selberg period agrees with the Coates--Perrin-Riou factor up to the sign $c_\Pi$.
\end{theorem}
 
\begin{proof}
Substituting $\Lambda_\rho(\phi_s)=1$ in \eqref{eq:P-Lambda}, we have
\[
\mathcal P_{1,\Pi}^\dagger(W^{\ord})
=
\frac{\varepsilon(\rho)\Gamma_{\rho,\psi}^{-1}}
{L(1,\pi\times\pi^\vee)}.
\]
Here $\rho_i=\kappa_{n+1-i}$ and $\rho_j'=\kappa_j^{-1}$, so the $\gamma$-factors in $\Gamma_{\rho,\psi}$ are $\gamma(1,\kappa_{n+1-i}\kappa_j^{-1},\psi)$, and the remaining sign is $c_\Pi=\varepsilon(\rho)\prod_{i>j,\,i+j\le n}(\kappa_{n+1-i}\kappa_j^{-1})(-1)=\varepsilon(\rho)\prod_{i>j,\,i+j\le n}(\kappa_i\kappa_j^{-1})(-1)$, and the formula for $\varepsilon(\rho)$ follows from \cref{cor:representative-sign}.
\end{proof}

\begin{remark}
The same calculation applies to \cite[Proposition~5.2.6]{DZ24} in the ordinary case. 
\end{remark}

\begin{corollary}\label{cor:Euler-factor}
Retain the notation of \cref{defn:Euler,proposition:period}. Write $\xi_{B_n}=(\xi_1,\ldots,\xi_n)$ for the restriction of the ordinary refinement $\xi$ to the first factor $T_n$, and define
\[
\mathcal{E}_p^{\mathrm{As}}(\Pi,\xi):=\frac{1}{L(1,\Pi_{\mathfrak p}\times\Pi_{\mathfrak p}^\vee)}
\prod_{1\leq i<j\leq n}\gamma\bigl(1,|\cdot|_p^{\,j-i}\xi_i\xi_j^{-1},\psi\bigr)^{-1},
\]
the Coates--Perrin-Riou modifying factor for the Asai representation attached to $\xi$ \cite{CP89}. Let $c_\Pi\in\{\pm1\}$ be the sign of \cref{thm:explicit}. Then one has $ \mathcal{E}_p(\Pi) = c_\Pi\, \mathcal{E}_p^{\mathrm{As}}(\Pi,\xi). $
\end{corollary}

\begin{proof}
This follows immediately from \cref{thm:explicit} and the definition of $\mathcal E_p(\Pi)$ in \cref{defn:Euler}.
\end{proof}

\begin{remark}\label{remark:Iwahori-sign}
Recall that $\Pi$ is Iwahori-spherical if $\pi^{\Gamma_0(p)}\neq\{0\}$, where $\Gamma_0(p)$ is the standard Iwahori subgroup. In this case the inducing characters $\kappa_i$ may be taken to be unramified. Hence $\kappa_i(-1)=1$ for every $i$, and therefore $c_\Pi=1$.
\end{remark}

\section{$p$-adic interpolation of modified Flicker--Rallis periods}\label{section:interpolation}

In this section, we construct a cohomological modified Flicker--Rallis period, which reflects the idea of \cref{section:Euler} globally. Then we construct a big linear form on the ordinary completed cohomology group to interpolate it.

\subsection{Modified Flicker--Rallis period}\label{subsection:FRglobalmodified}
We first establish the cohomological realization of the modified Flicker--Rallis period. Recall that we have introduced two local elements
\[m=\left(\begin{pmatrix} w_{n-1} & u \\ 0 & 1 \end{pmatrix},w_n\right), t=\left (\mathrm{diag} (p^{n-1},\ldots,1), \mathrm{diag}(1,\ldots,p^{n-1}) \right ), \]
which lie in $\GL_n(F_p)$, where we use the fixed isomorphism $F_p\cong \Q_p\times \Q_p$. Now we view them as elements in $G^F(\IA_\Q^\infty)$ by the natural embedding $\Q_p\rightarrow \IA_\Q^\infty$. For $c\geq b \geq 1$ and $r\geq c$, we define $U_{b,c}^r=m_r U(b,c) m_r^{-1} \cap \GL_n(\IA_\Q^\infty)$ for $m_r:=mt^r$, where we view $\GL_n(\IA_\Q^\infty)$ as a subgroup of $G^F(\IA_\Q^\infty)$. As in \cref{subsection:Hecke}, we define $Y$ as the locally symmetric space $\GL_n(\R)/\R I_nO(n)$, and set
\[Y_{b,c}^r := \GL_n(\Q) \backslash[\GL_n(\IA^\infty)/U_{b,c}^r \times Y],\]
and we have natural maps
\[i_{b,c}^r : Y_{b,c}^r \rightarrow Y^F(b,c), [h,x]\mapsto [hmt^r,\iota_\infty(x)],\]
where $\iota_\infty:Y\rightarrow Y^F$ is the natural embedding.

\begin{lemma}\label{lem:BS-extension}
The maps $\iota_\infty$ and $i_{b,c}^r$ extend to continuous maps $\overline{\iota_\infty}$ and $\overline{i_{b,c}^r}$ of Borel--Serre compactifications, which send the boundary to the boundary and the interior to the interior. In particular, $i_{b,c}^r$ is proper.
\end{lemma}

\begin{proof}
Recall from \cite[\S 3.1.2]{NT16} that the Borel--Serre compactification of $Y^F$ is obtained by adding, for every $\Q$-rational parabolic subgroup $P$ of $G^F$, the boundary component $e(P)=A_P\backslash Y^F$, where $A_P$ is the split component of $P$ acting on $Y^F$ by the geodesic action. The same description also holds for $Y$. Now let $Q$ be a $\Q$-rational parabolic subgroup of $\GL_{n/\Q}$, then $P=\mathrm{Res}_{F/\Q}Q_F$ is a $\Q$-rational parabolic subgroup of $G^F$ containing $Q$, and we have $A_P=A_Q$, since the maximal $\Q$-split torus in the center of a Levi subgroup of $P$ is the corresponding torus of $Q$. The map $\iota_\infty$ is equivariant for $\GL_n(\R)\subset\GL_n(\IC)$, and for $x\in Y$ the Cartan involution attached to $\iota_\infty(x)$ restricts to the one attached to $x$, hence the lift of $A_Q$ to $Q(\R)$ which is stable under the Cartan involution of $x$ is also the lift of $A_P$ to $P(\R)$ which is stable under the Cartan involution of $\iota_\infty(x)$. Since the geodesic action at a point is defined through this lift, $\iota_\infty$ intertwines the geodesic actions of $A_Q$ on $Y$ and of $A_P$ on $Y^F$, and it induces maps $e(Q)=A_Q\backslash Y\to e(P)=A_P\backslash Y^F$. These maps are compatible with inclusions of parabolic subgroups, so they glue with $\iota_\infty$ to a continuous map on each corner $Y\times_{A_Q}\overline{A}_Q$, hence to a continuous map $\overline{\iota_\infty}$ of Borel--Serre compactifications. The map $\overline{i_{b,c}^r}$ is induced by $\overline{\iota_\infty}$ on each connected component, so it has the same properties. Finally, $\overline{Y_{b,c}^r}$ is compact and $(\overline{i_{b,c}^r})^{-1}(Y^F(b,c))=Y_{b,c}^r$, hence $i_{b,c}^r$ is proper.
\end{proof}

As $\overline{\iota_\infty}$ (hence $\overline{i_{b,c}^r}$) preserves the boundary, it induces maps between the relative singular chain complexes, denoted respectively by $C_{\IA_F,\bullet}^c$ and $C_{\IA_\Q,\bullet}^c$. Motivated by the construction of the $p$-adic Flicker--Rallis period in \cref{section:Euler}, we define
\begin{align*}
	eH_c^{t_F}(Y^F(1,1),V_{\mu_F}(\cO)) &\xrightarrow{\mathbf U_{p,\mu}^{-r}}eH_c^{t_F}(Y^F(1,1),V_{\mu_F}(\cO)) \\
	 &\xrightarrow{(i_{1,1}^r)^\ast}H_c^{t_F}(Y_{1,1}^r, (i_{1,1}^r)^\ast V_{\mu_F}(\cO) ) \\
	 &\xrightarrow{(\beta_{r})_\ast} H_c^{t_F}(Y_{1,1}^r, p^{-s}\cO) \\
	 &\xrightarrow{\mathrm{Int}_{1,1}^r} p^{-s}\cO.
\end{align*}
We describe these maps on cochains, and it is then easy to verify that they are well defined and induce maps between cohomology groups. First, the map $(i_{1,1}^r)^\ast$ is defined as
\[\Hom_{\Z[G^F(\Q)\times U(1,1)]}(C_{\IA_F,\bullet}^c,V_{\mu_F}(\cO))\rightarrow \Hom_{\Z[\GL_n(\Q)\times U^r_{1,1}]}(C_{\IA_\Q,\bullet}^c,(i^r)^\ast V_{\mu_F}(\cO)),\]
\[\varphi\mapsto \bigl((i_{1,1}^r)^\ast\varphi \colon (g,\sigma) \mapsto \varphi(gm_r, \overline{\iota_\infty}(\sigma))\bigr),\]
where the $U_{1,1}^r$-action on $(i^r)^\ast V_{\mu_F}(\cO)$ is defined as $u.v=(m_r^{-1}um_r)v$. Set $w_\mu=(w_0\mu,\mu^\vee)$, we define
\[\beta_r \colon (i^r)^\ast V_{\mu_F}(\cO) \rightarrow p^{-s}\cO, \qquad v\mapsto \langle \cdot, \cdot\rangle(m_r\circ v)=w_\mu(t^{-r}) \langle \cdot, \cdot\rangle(m_r v).\]
Here $s$ is the minimal integer such that $p^s V_{\mu_F}(\cO) \subset \cO $ and $\langle \cdot,\cdot \rangle := (-1)^{\mu_2+\ldots+\mu_n} \langle \cdot,\cdot \rangle^\circ$. The reason for this normalization is that $\langle \cdot, \cdot \rangle^\circ (v)=\langle \cdot, \cdot \rangle(mv)$ for $v\in L_\mu$. Indeed, write $m=(m_n,w_n)$ and $v=x\otimes y$, where $x\in V_\mu(K)$ is a lowest weight vector of weight $w_0\mu$, and $y\in V_{\mu^\vee}(K)$ is a highest weight vector of weight $-w_0\mu$. Then $x$ is fixed by $\bar N_n$, and $y$ is fixed by $N_n$. One computes directly that $w_n^{-1}m_n=u\,\epsilon\,\bar u$ with $u\in N_n(\Z)$, $\bar u\in\bar N_n(\Z)$ and $\epsilon=\mathrm{diag}(-1,\ldots,-1,1)$. Since $\langle\cdot,\cdot\rangle^\circ$ is $\GL_n$-invariant, we have
\[
\langle \cdot,\cdot\rangle^\circ(mv)
=\langle w_n^{-1}m_nx,\,y\rangle^\circ
=\langle \epsilon\bar ux,\,u^{-1}y\rangle^\circ
=(w_0\mu)(\epsilon)\,\langle \cdot,\cdot\rangle^\circ(v)
=(-1)^{\mu_2+\cdots+\mu_n}\langle \cdot,\cdot\rangle^\circ(v),
\]
which is the claim. Regarding $p^{-s}\cO$ as a trivial $U_{1,1}^r$-module, we can integrate over ${Y_{1,1}^r}$. Let $\mathcal{E}_{\mu,r}=\mathrm{Int}_{1,1}^r \circ (\beta_r)_\ast \circ (i_{1,1}^r)^\ast$ and set $\mathbb{L}_{\mu,r}:= \mathcal{E}_{\mu,r}\circ \mathbf U_{p,\mu}^{-r}$. We have the following analogue of \cref{lemma:stable} in this cohomological setting.
\begin{lemma}\label{lemma:stablecoh}
	For $r\geq 1$, we have $\mathcal{E}_{\mu,r}\circ \mathbf U_{p,\mu} = \mathcal{E}_{\mu,r+1}$. In particular, $\mathbb{L}_{\mu,r}$ is independent of $r$ for $r\geq 1$.
\end{lemma}

\begin{proof}
	It suffices to verify this on cochains. Let $N^\circ=N_n(\Z_p)\times \bar N_n(\Z_p)$, $N^{\circ,(1)}=tN^\circ t^{-1}$. Note that the factor $\mathbf U^n_{\mathfrak p,\mu}\bar{\mathbf U}^n_{\bar{\mathfrak p},\mu^\vee}$ of $\mathbf U_{p,\mu}$ is the translation by the central element $(pI_n,pI_n)$, which acts trivially on $V_{\mu_F}$ for the modified action. Since it commutes with $(i^r_{1,1})^\ast$ and $\beta_r$, and $\mathrm{Int}^r_{1,1}$ is invariant under it, we may ignore this factor. For $\varphi \in \Hom_{\Z[G^F(\Q)\times U(1,1)]}(C_{\IA_F,\bullet}^c, V_{\mu_F}(\cO)) $, by definition of \cref{subsection:Hecke}, we have
	\[\mathbf U_{p,\mu} \varphi (g,\sigma) = \sum_{x\in N^\circ / N^{\circ,(1)}} (xt)\circ \varphi(gxt,\sigma)=\sum_{x\in N^\circ / N^{\circ,(1)}} w_\mu(t^{-1})xt\cdot \varphi(gxt,\sigma),\]
	for $(g,\sigma)\in C_{\IA_{F},\bullet}^c$. By \cref{lem:twisting}, for $x\in  N^\circ / N^{\circ,(1)}$, we have $h_x\in U_{1,1}^{r}$ and $k_x\in U(1,1)$ such that $m_rxt=h_xm_{r+1}k_x$, where $[h_x]$ runs over $U_{1,1}^r/ U_{1,1}^{r+1}$ when $x$ runs over $N^\circ / N^{\circ,(1)}$. Indeed, at $p$ we have $K_Q^{(r)}\subset U^r_{1,1}$ and $K_Q^{(r)}\cap U^{r+1}_{1,1}=K_Q^{(r+1)}$, and by \cref{lem:diagonal}(2) both quotients have order $p^{c(n)}$.
	\begin{align*}
	\beta_r (i^r_{1,1})^\ast \mathbf U_{p,\mu}\varphi(g,\sigma)
	&= \sum_{x}w_\mu(t^{-(r+1)}) \langle\cdot,\cdot \rangle \bigl(h_xm_{r+1}k_x  \varphi(gm_rxt,\overline{\iota_\infty}(\sigma))\bigr) \\
	&= \sum_{x} \beta_{r+1}\bigl(\varphi(gm_rxtk_x^{-1},\overline{\iota_\infty}(\sigma))\bigr) \\
	&= \sum_{x}\beta_{r+1}(i^{r+1}_{1,1})^\ast \varphi(gh_x,\overline{\iota_\infty}(\sigma)),
	\end{align*}
where $x$ runs over $N^\circ / N^{\circ,(1)}$. Here the first equality follows from the definitions of $\mathbf U_{p,\mu}$ and $\beta_r$ and from $m_rxt=h_xm_{r+1}k_x$. In the second equality, we use the $\GL_n$-invariance of $\langle\cdot,\cdot\rangle$ to remove $h_x$, together with the $U(1,1)$-equivariance of $\varphi$, and the last equality follows from $m_rxtk_x^{-1}=h_xm_{r+1}$. As $U_{1,1}^r=\bigsqcup_{h_x\in U_{1,1}^r/ U_{1,1}^{r+1}}h_xU_{1,1}^{r+1} $, the trace map can be realized on cochains by \[\mathrm{tr}: C_{\IA_\Q,\bullet}^c(U_{1,1}^{r+1},p^{-s}\cO)\rightarrow C_{\IA_\Q,\bullet}^c(U_{1,1}^{r},p^{-s}\cO),\]
\[\mathrm{tr}(\varphi)(g,\sigma):=\sum_{h_x\in U_{1,1}^r/ U_{1,1}^{r+1}}h_x \varphi(gh_x,\sigma).\]
Since $h_x$ acts trivially on $p^{-s}\cO$, the calculation above gives
\[\mathcal{E}_{\mu,{r}}\circ \mathbf U_{p,\mu} = \mathrm{Int}_{1,1}^r\circ \mathrm{tr} \circ \beta_{r+1}\circ (i_{1,1}^{r+1})^\ast = \mathrm{Int}_{1,1}^{r+1}\circ \beta_{r+1}\circ (i_{1,1}^{r+1})^\ast=\mathcal{E}_{\mu,r+1}.\]
In particular, $\mathbb{L}_{\mu,r}$ is well-defined independent of $r\geq 1$.
\end{proof}

We thus denote $\mathbb{L}_{\mu,r}$, $r\geq 1$, simply by $\mathbb{L}_\mu$. For $c\geq 1$, let $A_c= \cO/\varpi^c \cO$. Replacing $\cO$, $Y^F(1,1)$ and $Y^r_{1,1}$ by $A_c$, $Y^F(1,c)$ and $Y^r_{1,c}$ in the construction above, we obtain $\mathcal{E}_{\mu,r}^c=\mathrm{Int}_{1,c}^r \circ (\beta_r^c)_\ast \circ (i_{1,c}^r)^\ast$ on $eH_c^{t_F}(Y^F(1,c),V_{\mu_F}(A_c))$, where
\[\beta_r^c \colon (i_{1,c}^r)^\ast V_{\mu_F}(A_c) \rightarrow A_c, v\mapsto  \langle \cdot, \cdot\rangle (m_r\circ v)=w_\mu(t^{-r}) \langle \cdot, \cdot\rangle (m_r v)\]
is not a priori the reduction of $\beta_r$, because of the denominator $p^{-s}$. However, for $v\in V_{\mu_F}(A_c)$ of weight $\nu$ we have $(w_\mu-\nu)(t^{-r})=((\nu-w_\mu)(t))^r$. By the discussion below \eqref{equation:modified-action}, if $\nu \neq w_\mu$, then $p^r\mid ((\nu-w_\mu)(t))^r$, while $\langle\cdot,\cdot\rangle(m\tilde v)\in p^{-s}\cO$ for any lift $\tilde v\in V_{\mu_F}(\cO)$ of $v$. Hence, for $r\geq c+s$, one can interpret $\beta_r^{c}$ as
\[\beta_r^c \colon (i_{1,c}^r)^\ast V_{\mu_F}(A_c) \rightarrow A_c, \qquad v\mapsto \langle   \cdot, \cdot\rangle (m p_{\mu}^c(v))=\langle \cdot,\cdot \rangle^\circ (p_\mu^c(v)).\]
Here $p_{\mu}^c=p_{\mu}\otimes_\cO A_c$ for $p_{\mu}\colon V_{\mu_F}(\cO)\rightarrow L_{\mu}$ the projection defined in \cref{subsection:Hecke}. The proof of \cref{lemma:stablecoh} applies here and shows that $\mathcal{E}_{\mu,r}^c\circ \mathbf U_{p,\mu} = \mathcal{E}_{\mu,r+1}^c$ for $r\geq c+s$. We can thus define $\mathbb{L}_{\mu}^c:=\mathcal{E}_{\mu,r}^c\circ \mathbf U_{p,\mu}^{-r}$, which does not depend on $r\geq c+s$.

We aim to realize $\mathbb{L}_\mu$ as the limit of the $\mathbb{L}_\mu^c$.

\begin{proposition}\label{prop:limitL}
\begin{enumerate}
\item There is a Hecke-equivariant isomorphism
\[\varprojlim eH_c^{t_F}(Y^F(1,c),V_{\mu_F}(A_c))\cong eH_c^{t_F}(Y^F(1,1),V_{\mu_F}(\cO)),\]
where the transition maps are induced by the reduction $V_{\mu_F}(A_{c+1})\rightarrow V_{\mu_F}(A_c)$ composed with the inverse of the isomorphism $\pi^\ast$ of \cref{lem:pullback}(2).
\item The $\mathbb{L}_\mu^c$ form a compatible system on this projective limit, which corresponds to $\mathbb{L}_\mu$ under the isomorphism of (1). In particular, $\mathbb{L}_\mu$ takes values in $\cO$.
\end{enumerate}
\end{proposition}

\begin{proof}
(1) By \cref{lem:pullback}(2), for every $c\geq1$ the composite of the pullback maps along $U(1,c)\subset U(1,c-1)\subset\cdots\subset U(1,1)$ induces a Hecke-equivariant isomorphism $\pi_c^\ast\colon eH_c^{t_F}(Y^F(1,1),V_{\mu_F}(A_c))\xrightarrow{\sim}eH_c^{t_F}(Y^F(1,c),V_{\mu_F}(A_c))$. Since the pullback maps commute with the reduction maps, the isomorphisms $\pi_c^\ast$ identify the projective system in (1) with the projective system $\bigl(eH_c^{t_F}(Y^F(1,1),V_{\mu_F}(A_c))\bigr)_c$ whose transition maps are the reduction maps. This proves
\[\varprojlim eH_c^{t_F}(Y^F(1,c),V_{\mu_F}(A_c))\cong \varprojlim eH_c^{t_F}(Y^F(1,1),V_{\mu_F}(A_c)) \cong eH_c^{t_F}(Y^F(1,1),V_{\mu_F}(\cO)).\]
(2) Now we prove that the limit of $\mathbb{L}_\mu^c$ coincides with $\mathbb{L}_\mu$. Fix $c>1$ and $r\geq c+s$. Let ${\beta}_{d,r}:(i_{1,d}^r)^\ast V_{\mu_F}(A_c)\rightarrow A_c$ be defined by $v\mapsto \langle \cdot, \cdot \rangle (mt^r\circ v)$, which is well-defined for the same reason as we explained above for $\beta_r^c$. Let $\mathcal{E}_{c,r}^d=\mathrm{Int}_{1,d}^r\circ \beta_{d,r}\circ (i_{1,d}^r)^\ast$. As in \cref{lemma:stablecoh}, we have $\mathcal{E}_{c,r}^d \circ \mathbf U_{p,\mu} = \mathcal{E}_{c,r+1}^d$, thus we can define $\mathbb{L}_{\mu,d}^c$ as $\mathcal{E}_{c,r}^d \circ \mathbf U_{p,\mu}^{-r}$ for $r\geq c+s$. For $1\leq d\leq c-1$, we have $U_{1,d+1}^r=U_{1,d}^r$ by \cref{lem:diagonal}(3) since $r\geq d+1$, hence $Y^r_{1,d+1}=Y^r_{1,d}$, and the composite of $i^r_{1,d+1}$ with the covering map $Y^F(1,d+1)\rightarrow Y^F(1,d)$ is $i^r_{1,d}$. On cochains, both $(i^r_{1,d+1})^\ast\circ\pi^\ast$ and $(i^r_{1,d})^\ast$ send $\varphi$ to $(g,\sigma)\mapsto\varphi(gm_r,\overline{\iota_\infty}(\sigma))$, with the same action of $U^r_{1,d}$ on the coefficients, thus we have $\mathcal{E}_{c,r}^{d+1}\circ\pi^\ast=\mathcal{E}_{c,r}^{d}$. As $\pi^\ast$ commutes with $\mathbf U_{p,\mu}$ by \cref{lem:pullback}(1), we know $\mathbb{L}_{\mu,d+1}^c\circ\pi^\ast=\mathbb{L}_{\mu,d}^c$, thus $\mathbb{L}_{\mu}^c\circ\pi_c^\ast=\mathbb{L}_{\mu,c}^c\circ\pi_c^\ast=\mathbb{L}_{\mu,1}^c$, which is the reduction of $\mathbb{L}_\mu$ modulo $\varpi^c$ on $eH_c^{t_F}(Y^F(1,1),V_{\mu_F}(A_c))$. Under the isomorphism of (1), the $\mathbb{L}_\mu^c$ form a compatible system corresponding to $\mathbb{L}_\mu$, and passing to the limit proves the claim.
\end{proof}

\subsection{Interpolation via ordinary completed cohomology}
Recall that in \cref{subsection:Hecke} we have defined the ordinary completed cohomology group $\varprojlim eH_c^{t_F} (Y^F(c,c),A_c)$. Let $L_\mu^c=L_\mu\otimes_\cO A_c$, on which $U(1,c)$ acts through its diagonal part by the character $w_\mu$. As for \eqref{eq:independentofweight}, the projection $p_\mu^c$ is $U(1,c)$-equivariant, hence induces $p^c_{\mu,*}\colon eH_c^{t_F}(Y^F(1,c),V_{\mu_F}(A_c))\rightarrow eH_c^{t_F}(Y^F(1,c),L_\mu^c)$, which commutes with the trace maps and satisfies $\mathbf U_p\,p^c_{\mu,*}=p^c_{\mu,*}\mathbf U_{p,\mu}$. Since $\beta_r^c$ factors through $p_\mu^c$ for $r\geq c+s$, we have
\begin{equation}\label{eq:Lfactor}
\mathbb L_\mu^c=\mathrm{Int}^r_{1,c}\circ(m_\mu)_\ast\circ(i^r_{1,c})^\ast\circ\mathbf U_p^{-r}\circ p^c_{\mu,*},
\end{equation}
where $\mathbf U_p^{-r}$ and $(i^r_{1,c})^\ast$ are taken on cohomology with coefficients in $L_\mu^c$. On the other hand, the trace map gives
\[
eH_c^{t_F}(Y^F(1,c),A_c[T(1,c)])\cong eH_c^{t_F}(Y^F(c,c),A_c)=eH_c^{t_F}(Y^F(c,c),L_\mu^c)\xrightarrow{\mathrm{tr}} eH_c^{t_F}(Y^F(1,c),L_\mu^c).
\]
Here $T(1,c)\cong U(1,c)/U(c,c)$ is equipped with $U(1,c)$-action by left multiplication, $U(c,c)$ acts trivially on $L_\mu^c$, and the first isomorphism is given by Shapiro's lemma. On cochains, Shapiro's isomorphism is given by $\mathrm{Sh}(\varphi)(g,\sigma)= \mathrm{pr}(\varphi(g,\sigma))$, where $\mathrm{pr}:A_c[T(1,c)]\rightarrow A_c$ sends $\sum_{h_x\in T(1,c)} a_{h_x}[h_x]$ to $a_1$. Hence
\[\mathrm{tr}(\mathrm{Sh}(\varphi))(g,\sigma) = \sum_{h_x \in T(1,c)} h_x\cdot\mathrm{pr}(h_x^{-1} \varphi(g,\sigma))=\sum_{h_x \in T(1,c)} a_{h_x}w_\mu(\overline{h_x}),\]
if $\varphi(g,\sigma)=\sum_{h_x\in T(1,c)}a_{h_x}[h_x]$. Therefore the composite map is induced by
\[
\vartheta_\mu\in \Hom_{\Z[G^F(\Q)\times U(1,c)]}(A_c[T(1,c)],L_\mu^c), \quad \sum_{h_x\in T(1,c)} a_{h_x}[h_x] \mapsto \sum_{h_x\in T(1,c)} a_{h_x} w_\mu(\overline{h_x}).
\]
This gives $\vartheta_\mu \colon eH_c^{t_F}(Y^F(1,c),A_c[T(1,c)])\rightarrow eH_c^{t_F}(Y^F(1,c),L_\mu^c)$ together with the commutative diagram
\[
\begin{tikzcd}
eH_c^{t_F}\bigl(Y^F(1,c), A_c[T(1,c)]\bigr)
  \arrow[r, "(i_{1,c}^r)^\ast"]
  \arrow[d, "\vartheta_\mu"]
& H_c^{t_F}\bigl(Y_{1,c}^r, (i_{1,c}^r)^\ast A_c[T(1,c)]\bigr)
  \arrow[d, "(i_{1,c}^r)^\ast \vartheta_\mu"]
\\
eH_c^{t_F}\bigl(Y^F(1,c), L_\mu^c\bigr)
  \arrow[r, "(i_{1,c}^r)^\ast"]
&
H_c^{t_F}\bigl(Y_{1,c}^r, (i_{1,c}^r)^\ast L_\mu^c\bigr)
\end{tikzcd}
\]
for $r\geq c$. We now need a $U_{1,c}^r$-equivariant commutative diagram
\[
\begin{tikzcd}[column sep=large, row sep=large]
(i_{1,c}^r)^\ast A_c[T(1,c)]
  \arrow[rr, dashed, "m"]
  \arrow[d, "(i_{1,c}^r)^\ast\vartheta_\mu"']
&&
A_c[T_n(1,c)]
  \arrow[d, "w_0\mu"]
\\
(i_{1,c}^r)^\ast L_{\mu}^c
  \arrow[rr, "m_\mu"']
&&
A_c
\end{tikzcd}
\]Here $A_c[T_n(1,c)]$ is equipped with trivial $U_{1,c}^r$-action, and $m_\mu=\langle \cdot ,\cdot \rangle^\circ |_{L_\mu^c}$ which sends $1\in L_\mu^c$ to $1\in A_c$. We then define $m:(i_{1,c}^r)^\ast A_c[T(1,c)]\rightarrow A_c[T_n(1,c)]$ by $m[(t_1,t_2)]=[t_1t_2^{-1}]$ and extend it $A_c$-linearly, which makes the diagram commutative. To check that the maps in this diagram are $U_{1,c}^r$-equivariant, we need the following lemma.
\begin{lemma}\label{lem:diagonal}
Let $r\geq c$.
\begin{enumerate}
\item The image of $U_{1,c}^r/U_{c,c}^r$ under $U_{1,c}/U_{c,c}\cong T_n(1,c)\times T_n(1,c)$ is the diagonal subgroup $\{(d,d) : d\in T_n(1,c)\}$.
\item There is a matrix $V\in\GL_n(\mathbb Z_p)$, independent of $r$ and $c$, such that $ U_{1,c}^r = VM_{1,c}^{(r)}V^{-1} $ and $ U_{c,c}^r = VM_{c,c}^{(r)}V^{-1}, $ where
\[
M_{1,c}^{(r)}
=
\left\{
(g_{ij})\in\GL_n(\mathbb Z_p):
g_{ii}\in1+p\mathbb Z_p,\
g_{ij}\in p^{r|i-j|}\mathbb Z_p\ (i\neq j)
\right\},
\]
and $M_{c,c}^{(r)}$ is obtained by replacing the diagonal condition by $g_{ii}\in1+p^c\mathbb Z_p$. In particular, $ [U_{1,c}^r:U_{1,c}^{r+1}] = [U_{c,c}^r:U_{c,c}^{r+1}] = p^{c(n)} $, where $c(n)=\frac{(n-1)n(n+1)}3$.
\item If $r\geq c+1$, then $U_{1,c+1}^{r}=U_{1,c}^{r}$ and $ [U_{c,c}^{r}: U_{c+1,c+1}^{r}] = p^{n}. $
\end{enumerate}
\end{lemma}

\begin{proof}
(1) Write $m_r=(a_r,b_r)$ with $a_r=m_nt_n^r$ and $b_r=w_n\bar t_n^r=t_n^rw_n$, and set $q=p^r$. For $g=(d,d)$ where $d\in \GL_n(\Q_p)$, denote by $A=a_r^{-1}ga_r$, $B=b_r^{-1}gb_r$ and $D_r=a_r^{-1}b_r$. Then $A=D_rBD_r^{-1}$. A direct calculation gives $D_r=L_rT_rR_r$, where
$
R_r=I_n-q\sum_{i=1}^{n-1}E_{i,i+1},
$
the diagonal entries of $T_r$ are $(T_r)_{ii}=-q^{2i-n-1}$ for $1\leq i<n$ and $(T_r)_{nn}=q^{n-1}$, and $L_r$ is lower unipotent with $(L_r)_{ij}=q^{i-j}$ for $1\leq j<i<n$ and $(L_r)_{nj}=-q^{n-j}$ for $j<n$.

Setting $A'=L_r^{-1}AL_r$ and $B'=R_rBR_r^{-1}$, one has $A'=T_rB'T_r^{-1}$ and therefore $A'_{ii}=B'_{ii}$. Since $L_r\equiv R_r\equiv I_n\pmod{p^r}$ and $r\geq c$, $\operatorname{diag}(A)\equiv\operatorname{diag}(B) \pmod{p^c}$. Thus the image of $U_{1,c}^r/U_{c,c}^r$ is in the diagonal copy of $T_n({1,c})$. The surjectivity follows from the same calculation.

(2) Let $S_r=\operatorname{diag}(1,q,\ldots,q^{n-1})$. Then $b_rR_r^{-1}=VS_r$, where
\[
V_{ij}
=
\begin{cases}
1,&i+j\geq n+1,\\
0,&i+j<n+1.
\end{cases}
\]
The conditions $B'\in\bar I(1,c)$ and $T_rB'T_r^{-1}\in I(1,c)$ are equivalent to $B'_{ij}\in p^{2r(j-i)}\mathbb Z_p$ for $i<j$ together with $B'_{ii}\in1+p\mathbb Z_p$. Conjugating by $S_r$ gives the conditions for $M_{1,c}^{(r)}$. Replacing the diagonal condition by congruence to $1$ modulo $p^c$ gives $M_{c,c}^{(r)}$. The index formula in (2) and assertion (3) follow by a direct calculation.
\end{proof}

By \cref{lem:diagonal}(1), the maps $m$ and $m_\mu$ are $U_{1,c}^r$-equivariant, because $T_n(1,c)$ is commutative and $w_\mu$ is trivial on $\{(d,d) : d\in T_n(1,c)\}$. We can thus define $\mathbb{L}_{\Lambda,r}^c$ to be the composite map
\begin{align*}
	eH_c^{t_F}(Y^F(c,c),A_c) & \xrightarrow{\mathbf U_p^{-r}} eH_c^{t_F}(Y^F(c,c),A_c) \\
	& \xrightarrow{\mathrm{Sh}} eH_c^{t_F}(Y^F(1,c),A_c[T(1,c)]) \\
	  & \xrightarrow{(i_{1,c}^r)^\ast} 
	  H_c^{t_F}(Y_{1,c}^r,(i_{1,c}^r)^\ast A_c[T(1,c)]) \\
	  & \xrightarrow{m}
	  H_c^{t_F}(Y_{1,c}^r, A_c[T_n(1,c)]) \\
	   & \xrightarrow{\mathrm{Int}_{1,c}^r}
	  A_c[T_n(1,c)]. 
\end{align*}
Similarly to \cref{lemma:stablecoh}, we can prove that $\mathbb{L}_{\Lambda,r}^c$ is independent of $r \geq c$. We thus denote this map by $\mathbb{L}_\Lambda^c$. Moreover, under Shapiro's isomorphism, the action of $[s]$ for $s\in T(1,c)$, namely the diamond operator $\langle s^{-1}\rangle$, corresponds to the right multiplication by $[s]$ on $A_c[T(1,c)]$, and we have $m([ts])=m([t])\,c(s)$, where $c\colon T(1,c)\rightarrow T_n(1,c)$ is given by $c(t_1,t_2)=t_1t_2^{-1}$. Thus $\mathbb{L}_\Lambda^c$, and therefore $\mathbb L_\Lambda$, is $\Lambda_F$-linear, where $\Lambda_F$ acts on $A_c[T_n(1,c)]$ and on $\Lambda=\cO[[T_n^1]]$ through the map $c_\ast$ induced by $c$.
\begin{proposition}\label{prop:interpolation}
	For $c\geq 1$, we have the commutative diagram
	\[
\begin{tikzcd}
eH_c^{t_F}(Y^F(c,c),A_c)
  \arrow[r, "\mathbb{L}_\Lambda^c"]
  \arrow[d, "\mathrm{tr}\circ \alpha_{\mu,\ast}"]
&
A_c[T_n(1,c)]
  \arrow[d,"w_0\mu"]
\\
eH_c^{t_F}(Y^F(1,c),V_{\mu_F}(A_c))
  \arrow[r, "\mathbb{L}_\mu^c"]
&
A_c
\end{tikzcd}.
\]
Taking the projective limit, we get the commutative diagram
\[
\begin{tikzcd}
\varprojlim eH_c^{t_F}(Y^F(c,c),A_c)
  \arrow[r, "\mathbb{L}_\Lambda"]
  \arrow[d, "\mathrm{tr}\circ \alpha_{\mu,\ast}"]
&
\Lambda
  \arrow[d,"\phi_\mu"]
\\
eH_c^{t_F}(Y^F(1,1),V_{\mu_F}(\cO))
  \arrow[r, "\mathbb{L}_\mu"]
&
\cO
\end{tikzcd}.
\]
Here $\Lambda=\cO[[T_n^1]]$, and $\phi_\mu:\Lambda\to\cO$ is induced by the character $w_0\mu$.
\end{proposition}

\begin{proof}
	For the first diagram, as $p^c_{\mu,*}$ commutes with the trace maps and $p^c_{\mu,*}\circ\alpha_{\mu,\ast}$ is the identity on ordinary parts, \eqref{eq:Lfactor} gives $\mathbb L_\mu^c\circ\mathrm{tr}\circ\alpha_{\mu,\ast}=\mathrm{Int}^r_{1,c}\circ(m_\mu)_\ast\circ(i^r_{1,c})^\ast\circ\mathbf U_p^{-r}\circ\mathrm{tr}$, and the commutativity follows from the two diagrams preceding \cref{lem:diagonal}. 
	
	For the second one, it suffices to check the compatibility with the transition maps. For $\mathbb{L}_\Lambda^c$, under Shapiro's isomorphism, the trace part of $\tau_c$ corresponds to the projection $A_{c+1}[T(1,c+1)]\rightarrow A_c[T(1,c)]$, while the compatibility with the pullback part follows from \cref{lem:diagonal}(3) as in the proof of \cref{prop:limitL}(2). For $\mathbb L_\mu^c$, this is \cref{prop:limitL}(2). For $w_0\mu$, this is trivial. Finally, for the maps $\mathrm{tr}\circ\alpha_{\mu,\ast}$, note that pullback maps commute with $\alpha_{\mu,\ast}$, and for $u\in U(c,c+1)$ we have $p_{\mu,\ast}\langle u\rangle=(w_0\mu,-w_0\mu)(u)\langle u\rangle p_{\mu,\ast}$ with $(w_0\mu,-w_0\mu)(u)\equiv1\bmod p^c$, thus $\alpha_{\mu,\ast}$ commutes with the trace map along $U(c+1,c+1)\subset U(c,c+1)$ after reduction modulo $\varpi^c$. Moreover, the coverings $Y^F(c,c)\rightarrow Y^F(1,c)$ and $Y^F(U(c,c+1))\rightarrow Y^F(1,c+1)$ have the same covering group $T(1,c)$, so the trace maps along them commute with the pullback maps. This shows that the left vertical map, defined as the projective limit of the maps $\mathrm{tr}\circ\alpha_{\mu,\ast}$ composed with the isomorphism of \cref{prop:limitL}(1), is well defined.
\end{proof}
\subsection{Cohomological interpretation of Asai residues}
\label{subsection:cohomologicalinterpretation}

We now compare the modified cohomological Flicker--Rallis period $\mathbb{L}_\mu$ constructed in \cref{subsection:FRglobalmodified} with the global Flicker--Rallis period computed in \cref{section:L}. Let $\Pi$ be a conjugate self-dual automorphic representation of weight $\mu_F$ and $\Pi_f^{U(1,1)}\neq \{0\}$. Write $\omega_\Pi=\omega_{\Pi_f}\otimes\omega_{\Pi_\infty}$ and assume that $\omega_{\Pi_f}$ is trivial on $\mathbb A_{\mathbb Q,f}^{\times}$.

\medskip
\subsubsection{The archimedean Flicker--Rallis period}
We first describe the archimedean Flicker--Rallis period, which is the last missing ingredient in \cref{proposition:period}. Recall the groups $K_\infty^F$, $Z_\infty^F$ and the space $\mathfrak p_\infty^F$ defined in \cref{subsection:notations}. Similarly, for $\GL_{n/\Q}$, let $ K_\infty^{\mathbb Q}:=O(n) $, and let $ \mathfrak g_\infty^{\mathbb Q} := \mathfrak{gl}_n(\mathbb R), $ $ \mathfrak p_{\mathbb Q} := \mathfrak g_\infty^{\mathbb Q}/ \mathrm{Lie}(Z_\infty^{\mathbb Q}K_\infty^{\mathbb Q}) = \mathfrak{gl}_n(\mathbb R)/ \bigl( \mathfrak{so}_n(\mathbb R)+\mathbb R\cdot I_n \bigr). $ The diagonal embedding $ \GL_n/\mathbb Q \hookrightarrow \Res_{F/\mathbb Q}\GL_n $ induces an embedding $ \iota_\infty: \mathfrak p_{\mathbb Q} \hookrightarrow \mathfrak p_\infty^F. $ Since $ \dim_{\mathbb R}\mathfrak p_{\mathbb Q} = \frac{n(n+1)}2-1 = t_F, $ the space $ \bigwedge^{t_F} \mathfrak p_{\mathbb Q,\mathbb C}^* $ is one-dimensional. 

Recall from \cref{subsection:EichlerShimura} that $ H^{t_F}\left( \mathfrak g_\infty^F,K_\infty^FZ_\infty^F; \mathcal W(\Pi_\infty)\otimes V_{\mu_F}(\mathbb C) \right) $ is realized by the space of relative Lie algebra cochains  $ \left( \mathcal W(\Pi_\infty)\otimes V_{\mu_F}(\mathbb C) \otimes \bigwedge^{t_F} (\mathfrak p_{\infty,\mathbb C}^F)^* \right)^{K_\infty^F} $. We now define a linear form on this space as a tensor product of three linear forms on the three factors. Fix a nonzero form $ \operatorname{dvol}_\infty \in \bigwedge^{t_F} \mathfrak p_{\mathbb Q,\mathbb C}^* $ whose associated Haar measure on $ Z_\infty^{\mathbb Q}K_\infty^{\mathbb Q} \backslash \GL_n(\mathbb R) $ agrees with the quotient measure induced by the Haar measures fixed in \cref{subsec:measure}.  Firstly, we define
\[
\ell:
\bigwedge^{t_F}
(\mathfrak p_{\infty,\mathbb C}^F)^*
\longrightarrow
\mathbb C
\]
by the identity
\[
\left(
\bigwedge\nolimits^{t_F}\iota_\infty^*
\right)(\omega)
=
\ell(\omega)\,
\operatorname{dvol}_\infty.
\]
Secondly, for $V_{\mu_F}(\IC)$, we use the $\GL_n(\mathbb{R})$-equivariant pairing $\langle \cdot ,\cdot \rangle=(-1)^{\mu_2+\ldots+\mu_n}\langle \cdot ,\cdot \rangle^\circ$ normalized in \cref{subsection:FRglobalmodified}, first defined over $K$ in \cref{subsection:Hecke}, which extends to $\mathbb{C}$ once we fix an isomorphism $\overline{\Q_p}\cong \IC$. Thirdly, we use the archimedean Flicker--Rallis functional
\[
\mathcal L_\infty
\in
\operatorname{Hom}_{\GL_n(\mathbb R)}
\left(
\mathcal W(\Pi_\infty),
\operatorname{sgn}^{\,n-1}
\right),
\]
which is given by
\[
\mathcal L_\infty(W_\infty)
=
\int_{N_{n-1}(\mathbb R)\backslash
      \GL_{n-1}(\mathbb R)}
W_\infty
\begin{pmatrix}
h & \\
  & 1
\end{pmatrix}
\operatorname{sgn}^{\,n-1}(\det h)\,dh.
\]
We thus obtain a linear form
\[
\mathfrak L:
H^{t_F}\left(
\mathfrak g_\infty^F,K_\infty^FZ_\infty^F;
\mathcal W(\Pi_\infty)\otimes V_{\mu_F}(\mathbb C)
\right)
\longrightarrow
\mathbb C.
\]
Under the relative cochain realization above, it is given on pure tensor products by
\[
\mathfrak L(W_\infty\otimes P\otimes\omega)
=
\mathcal L_\infty(W_\infty)\,
\langle \cdot,\cdot \rangle(P)\,
\ell(\omega).
\]
\subsubsection{Explicit evaluation}
We now evaluate this linear form on a normalized vector in this one-dimensional space. For $n=2,3$, this was computed by Chen \cite[Lemmas~7.4 and~7.5]{Che23}, up to nonzero rational factors. Here we give an exact evaluation of the cohomology class $[\Pi_\infty]_{t_F}$ constructed below in arbitrary rank (we only present the odd case, and the even case follows similarly, using the results in \cite{Wan26}).

To construct $[\Pi_\infty]_{t_F}$ following \cite{HMN25}, we first recall their normalization of the minimal $U(n)$-type and its Whittaker realization. Let $ d_\mu:=2\mu^\vee+2\rho_n$ and $\rho_n = \left( \frac{n-1}{2},\frac{n-3}{2},\ldots,\frac{1-n}{2} \right)$. Using the notation of \cite[\S2.4]{HMN25}, our conjugate self-dual coefficient $\mu_F=(\mu,\mu^\vee)$ corresponds to $\lambda=\mu^\vee$ and purity weight $\mathrm w=0$, so that the minimal $U(n)$-type is identified with $V_{d_\mu}$. For every dominant weight $\lambda$, let $E_{\lambda}$ be the highest-weight vector of $V_\lambda$ using the determinantal realization in \cite[\S 2.3.1]{HMN25}, and let $\langle\cdot ,\cdot \rangle_{\lambda}\colon V_{\lambda}\times V_{\lambda^\vee} \rightarrow \IC$ be the bilinear pairing defined in \cite[(2.33)]{HMN25}.   We use the normalized $U(n)$-equivariant Whittaker embedding
\[
W^{(+)}_{d_\mu,0}:
V_{d_\mu}\longrightarrow
\mathcal W(\Pi_\infty,\psi_+)
\]
of \cite[(2.57)]{HMN25}, where $\psi_+(z)=\exp(2\pi\sqrt{-1}(z+\bar z))$. Recall that the character fixed in \cref{subsection:notations} satisfies $\psi_\infty(z)=\psi_+(\sqrt d\,z)$. We thus define $\iota_\mu:V_{d_\mu}\to\mathcal W_{\psi_\infty}(\Pi_\infty)$ by
\[
\iota_\mu(v)(g)
=
W^{(+)}_{d_\mu,0}(v)(a_Fg).
\]
Here $ a_F = \operatorname{diag} \bigl( (\sqrt d)^{n-1},(\sqrt d)^{n-2},\ldots,\sqrt d,1 \bigr). $

Now we identify $V_{\mu_F}(\mathbb C)$ with $V_\mu\otimes V_{\mu^\vee}^{\mathrm{conj}}$, where $V_{\mu^\vee}^{\mathrm{conj}}$ denotes the representation obtained from $V_{\mu^\vee}$ by twisting the $\GL_n(\mathbb C)$-action by complex conjugation. For dominant weights $\alpha,\beta$,
\[
I_{\alpha+\beta}^{\alpha,\beta}:
V_{\alpha+\beta}\longrightarrow V_\alpha\otimes V_\beta
\]
is the Cartan-component embedding as normalized in \cite[(2.38)]{HMN25}.  We also use the $U(n)$-equivariant isomorphism $I_\mu^{\mathrm{conj}}: V_\mu\to V_{\mu^\vee}^{\mathrm{conj}}$ with the normalization of \cite[(2.30)]{HMN25}. Then the composite
\[
\begin{aligned}
V_{d_\mu^\vee}
&\xrightarrow{\ I_{d_\mu^\vee}^{\,2\rho_n,\,2\mu}\ }
V_{2\rho_n}\otimes V_{2\mu}
\xrightarrow{\ \mathrm{id}\otimes I_{2\mu}^{\,\mu,\mu}\ }
V_{2\rho_n}\otimes V_\mu\otimes V_\mu  \\
&\xrightarrow{\ \mathrm{id}\otimes\mathrm{id}
\otimes I_\mu^{\mathrm{conj}}\ }
V_{2\rho_n}\otimes V_\mu\otimes
V_{\mu^\vee}^{\mathrm{conj}}
\end{aligned}
\]
therefore gives, after permuting the tensor factors, a normalized $U(n)$-equivariant map
\[
\eta_\mu:
V_{d_\mu^\vee}
\longrightarrow
V_{\mu_F}(\mathbb C)\otimes V_{2\rho_n}.
\]
This is the specialization of the construction in \cite[(2.59)]{HMN25} to $\lambda=\mu^\vee$ and $\mathrm w=0$. Then, let $E_{i,j}^{\mathfrak p,\vee}$ denote the root covectors in $(\mathfrak p_{\infty,\mathbb C}^F)^*$, and for $1\leq r\leq n-1$ let $H_r=E_{r,r}^{\mathfrak p}-E_{r+1,r+1}^{\mathfrak p}$ and denote by $H_r^\vee$ the corresponding Cartan covectors.  We define
\[
\omega_{t_F}^{\mathfrak p}
:=
\left(
E_{2,1}^{\mathfrak p,\vee}
\wedge E_{3,1}^{\mathfrak p,\vee}
\wedge E_{3,2}^{\mathfrak p,\vee}
\wedge\cdots\wedge
E_{n,1}^{\mathfrak p,\vee}
\wedge\cdots\wedge
E_{n,n-1}^{\mathfrak p,\vee}
\right)
\wedge
H_1^\vee\wedge\cdots\wedge H_{n-1}^\vee.
\]
The first factor is the highest-weight vector of weight $2\rho_n$ used in \cite[(2.58)]{HMN25}, see also \cite[Lemma~3.3]{HMN25}. Since $H_r^\vee$ have weight zero, $\omega_{t_F}^{\mathfrak p}$ still has weight $2\rho_n$. Moreover, if $X_\alpha$ is a positive root vector, then $X_\alpha$ annihilates the first factor, and $X_\alpha\cdot H_r^\vee$ is a multiple of the covector dual to $X_{-\alpha}$, which already occurs in the first factor. This shows that $X_\alpha\cdot\omega_{t_F}^{\mathfrak p}=0$, so $\omega_{t_F}^{\mathfrak p}$ is again a highest-weight vector. Following \cite[(2.58)]{HMN25}, we denote by
\[
I_{2\rho_n}^{\mathfrak p,t}:
V_{2\rho_n}
\longrightarrow
\bigwedge^{t_F}
(\mathfrak p_{\infty,\mathbb C}^F)^*
\]
the unique $U(n)$-equivariant map sending the fixed $E_{2\rho_n}$ to $\omega_{t_F}^{\mathfrak p}$, and define
\[
\xi_{\mu,t_F}
:=
\bigl(
\mathrm{id}_{V_{\mu_F}}\otimes
I_{2\rho_n}^{\mathfrak p,t}
\bigr)\circ\eta_\mu:
V_{d_\mu^\vee}
\longrightarrow
V_{\mu_F}(\mathbb C)\otimes
\bigwedge^{t_F}
(\mathfrak p_{\infty,\mathbb C}^F)^*.
\]
Finally, let $\operatorname{coev}_{V_{d_\mu}}(1) \in V_{d_\mu}\otimes V_{d_\mu^\vee}$ be the canonical tensor corresponding to $\operatorname{id}_{V_{d_\mu}}$ described in \cite[(2.60)]{HMN25}. Under the canonical identification
\[
\operatorname{Hom}_{U(n)}\left(
V_{d_\mu^\vee},\,
V_{\mu_F}(\mathbb C)\otimes
\bigwedge^{t_F}(\mathfrak p_{\infty,\mathbb C}^F)^*
\right)
\simeq
\left(
V_{d_\mu}\otimes V_{\mu_F}(\mathbb C)\otimes
\bigwedge^{t_F}(\mathfrak p_{\infty,\mathbb C}^F)^*
\right)^{U(n)},
\]
the map $\xi_{\mu,t_F}$ corresponds to
\[
(\mathrm{id}_{V_{d_\mu}}\otimes\xi_{\mu,t_F})
\bigl(\operatorname{coev}_{V_{d_\mu}}(1)\bigr).
\]
We define
\[
[\Pi_\infty]_{t_F}
:=
\left[
(\iota_\mu\otimes\xi_{\mu,t_F})
\bigl(\operatorname{coev}_{V_{d_\mu}}(1)\bigr)
\right].
\]

\medskip
We now compute $\mathfrak{L}([\Pi_\infty]_{t_F})$. Take dual bases $\{e_i\}$ of $V_{d_\mu}$ and $\{e^i\}$ of $V_{d_\mu^\vee}$ for the pairing $\langle \cdot , \cdot \rangle_{d_\mu}$. By definition, $ \operatorname{coev}_{V_{d_\mu}}(1)=\sum_i e_i\otimes e^i,$ and we know this element does not depend on our choice of bases. We can interpret $\mathfrak{L}([\Pi_\infty]_{t_F})$ as
\begin{align*}
	\sum_i e_i\otimes e^i \in V_{d_\mu}\otimes V_{d_\mu^\vee} & \xrightarrow{\mathrm{id}\otimes \eta_\mu} V_{d_\mu}\otimes V_{2\rho_n} \otimes V_\mu \otimes V_{\mu^\vee}^\mathrm{conj} \\
	& \xrightarrow{\mathrm{id} \otimes  I_{2\rho_n}^{\mathfrak p,t}\otimes \mathrm{id}_{V_{\mu_F}(\IC)}} V_{d_\mu} \otimes \wedge^{t_F} \mathfrak{p}_{\infty,\IC}^\ast \otimes V_{\mu_F}(\IC) \\
	& \xrightarrow{\mathrm{id} \otimes \langle \cdot, \cdot \rangle \otimes \ell} V_{d_\mu} \\
	& \xrightarrow{\mathcal{L}_\infty\circ \iota_\mu}  \IC.
\end{align*}
We define
\[
 F_\mu:=(\langle \cdot,\cdot \rangle\otimes\ell)
                     \circ\xi_{\mu,t_F}
       :V_{d_\mu^\vee}\longrightarrow\mathbb C.
\]
Then $\mathfrak{L}([\Pi_\infty])=(\mathcal{L}_\infty \circ \iota_\mu)(\mathrm{id}\otimes F_\mu)(\sum_i e_i\otimes e^i)$. Let $v_F=\sum_i F_\mu(e^i)e_i \in V_{d_\mu}$. As $\langle \cdot,\cdot \rangle$ is $\GL_n(\mathbb R)$-invariant and $O(n)|_{\wedge^{t_F} \mathfrak{p}_{\infty,\IC}^F}^\ast$ has character $\det^{n-1}=1$, the functional $F_\mu$ is $O(n)$-invariant. Equivalently, $v_F$ lies in $V_{d_\mu}^{O_n}$, which is one-dimensional by the Cartan--Helgason theorem (see \cite[Lemma~4.1]{Wan26} for details). There is thus a unique $O(n)$-fixed vector $S\in V_{d_\mu}$ satisfying $ \langle S,E_{d_\mu^\vee}\rangle_{d_\mu}=1. $ Take  $c_\mu \in \IC$ such that $v_F= c_\mu S$. Since $\langle S,E_{d_\mu^\vee}\rangle_{d_\mu}=1$, we have $c_\mu=\langle v_F, E_{d_\mu^\vee}\rangle_{d_\mu}=F_\mu(E_{d_\mu^\vee})$. As $\eta_\mu$ sends the highest-weight vector $E_{d_\mu^\vee}$ to
\[
 \eta_\mu(E_{d_\mu^\vee})
 =\bigl(E_\mu\otimes
         I_\mu^{\mathrm{conj}}(E_\mu)\bigr)
         \otimes E_{2\rho_n},
\]
with the tensor factors permuted as above, we have
\[
 c_\mu
 =\langle \cdot,\cdot \rangle
       \bigl(E_\mu\otimes
         I_\mu^{\mathrm{conj}}(E_\mu)\bigr)
       \ell(\omega_{t_F}^{\mathfrak p}).
\]
To calculate the pairing here, let $M^+=H(\mu)$ and $M^-=H(w_0\mu)$ be the highest and lowest Gel'fand--Tsetlin patterns of type $\mu$.  Their normalizing factors are $r(M^+)=r(M^-)=1$, and $ q(M^+)=\sum_{j=1}^{n-1}(n-j)\mu_j, q(M^-)=\sum_{j=1}^n(j-1)\mu_j. $ By \cite[(2.30) and (2.33)]{HMN25},
\[
 I_\mu^{\mathrm{conj}}(E_\mu)
  =(-1)^{q(M^+)}\xi_{(M^+)^\vee},
 \qquad
 \langle E_\mu,
          \xi_{(M^+)^\vee}\rangle_\mu
  =(-1)^{q(M^+)},
\]
thus $ \langle E_\mu, I_\mu^{\mathrm{conj}}(E_\mu) \rangle_\mu=1. $ On the other hand, our normalization of $\langle \cdot,\cdot \rangle$ gives
\[
 \langle \cdot,\cdot \rangle
 =(-1)^{\sum_{j=2}^n\mu_j+q(M^-)}
        \langle\cdot ,\cdot \rangle_\mu
 =(-1)^{\sum_{j=2}^n j\mu_j}
        \langle\cdot ,\cdot \rangle_\mu.
\]
Here we use that the generator of $L_\mu$ fixed in \cref{subsection:Hecke} corresponds to $\xi_{M^-}\otimes E_{\mu^\vee}$ in the realization of \cite{HMN25}. Another choice of generator would multiply $\varepsilon_\mu$, and hence $A_\mu$ below, by a scalar. Therefore
\begin{equation}
 \langle \cdot,\cdot \rangle
       \bigl(E_\mu\otimes
       I_\mu^{\mathrm{conj}}(E_\mu)\bigr)
 =(-1)^{\sum_{j=2}^n j\mu_j}
 =:\varepsilon_\mu.\label{eq:epsilonmu}
\end{equation}
For the constant $\ell(\omega_{t_F}^\mathfrak{p})$, let $ S_{ij}=E_{ij}+E_{ji}, A_{ij}=E_{ij}-E_{ji}, H_r=E_{rr}-E_{r+1,r+1}, $ and consider the ordered basis
\[
 \mathcal B_{\mathbb Q}
 =(S_{21},S_{31},S_{32},\ldots,S_{n,n-1},
   H_1,\ldots,H_{n-1})
\]
of $\mathfrak p_{\mathbb Q}$.  We choose the orientation so that $\operatorname{dvol}_\infty(\mathcal B_{\mathbb Q})>0$. Recall that $I_{2\rho_n}^{\mathfrak p,t}$ maps the fixed highest weight vector $v_{2\rho_n}^{\mathrm{hw}}$ to
\[
 \omega_{t_F}^{\mathfrak p}
 =\bigl(E_{2,1}^{\mathfrak p,\vee}
      \wedge E_{3,1}^{\mathfrak p,\vee}
      \wedge E_{3,2}^{\mathfrak p,\vee}
      \wedge\cdots\wedge E_{n,n-1}^{\mathfrak p,\vee}\bigr)
     \wedge H_1^\vee\wedge\cdots\wedge H_{n-1}^\vee,
\]
where the pairs $(i,j)$ are taken in the order as in $\mathcal B_{\mathbb Q}$.  Since $\iota_\infty(S_{ji})=E_{j,i}^{\mathfrak p} +E_{i,j}^{\mathfrak p}$ and $\iota_\infty(H_r)=H_r$, the dual bases give
\[
 (\bigwedge^{t_F}\iota_\infty^*)
   (\omega_{t_F}^{\mathfrak p})(\mathcal B_{\mathbb Q})=1.
\]
Consequently, by our definition of $\ell$, we have $ \ell(\omega_{t_F}^{\mathfrak p}) =\operatorname{dvol}_\infty(\mathcal B_{\mathbb Q})^{-1}. $ Now, in a neighborhood of the identity, change coordinates to $ X=cI_n+\sum_{i<j}a_{ij}A_{ij} +\sum_{i<j}s_{ij}S_{ij} +\sum_{r=1}^{n-1}h_rH_r$, which is compatible with the Haar measures associated with the Iwasawa decomposition. The Jacobian of the change of variables from these coordinates to the matrix entries is $n2^{n(n-1)/2}$.  For the Haar measure $\prod_{i<j}da_{ij}$ on $\mathfrak{so}_n(\mathbb R)$,
\[
 \vol(O(n))
 =\prod_{j=1}^n\vol(S^{j-1})
 =\frac{2^n\pi^{n(n+1)/4}}
       {\prod_{j=1}^n\Gamma(j/2)}.
\]
It follows that
\[
 \operatorname{dvol}_\infty(\mathcal B_{\mathbb Q})
 =n2^{n(n-1)/2}\frac{\vol(O(n))}{2}
 =\frac{n2^{(n-1)(n+2)/2}\pi^{n(n+1)/4}}
        {\prod_{j=1}^n\Gamma(j/2)}.
\]
Here $1/2$ comes from the fact that $ \ker(\mathbb R^\times\times O(n)\to \mathbb R^\times O(n))=\{(1,I_n),(-1,-I_n)\}$. Thus
\begin{equation}\label{eq:arch-explicit-kappa}
  \ell(\omega_{t_F}^{\mathfrak p})
 =\frac{\prod_{j=1}^n\Gamma(j/2)}
        {n2^{(n-1)(n+2)/2}\pi^{n(n+1)/4}}.
\end{equation}
Collecting the two constants above, we thus obtain
\[ \mathfrak L([\Pi_\infty]_{t_F})
 =\varepsilon_\mu \ell(\omega_{t_F}^{\mathfrak p})
   \mathcal L_\infty
        \bigl(\iota_\mu(S)\bigr).
\]
It remains to compute the archimedean Flicker--Rallis period. Let $\mathcal J_{\psi_+}$ denote the {unnormalized} Jacquet integral for $\psi_+(u)=\exp(4\pi i\sum_{j=1}^{n-1} \operatorname{Re}u_{j,j+1})$, and set
\begin{equation}\label{eq:Jmu-def}
 J(\mu):=
 \int_{N_{n-1}(\mathbb R)\backslash\GL_{n-1}(\mathbb R)}
 \mathcal J_{\psi_+}
       f_{B_n,d_\mu,0}(S)
       \bigl(a_F\operatorname{diag}(h,1)\bigr)
   \,d\bar h.
\end{equation}
Here $a_F=\mathrm{diag}(\sqrt{d}^{n-1},\ldots,\sqrt{d},1)$, and $f_{B_n,d_\mu,0}$ is defined in \cite[(2.48)]{HMN25}. By \cite[(2.57)]{HMN25}, for $v\in V_{d_\mu}$, their normalization of the Whittaker function gives $\iota_\mu(v)(g)=W_{d_\mu,0}^{(+)}(v)(a_Fg)$, where $W_{d_\mu,0}^{(+)}(v) =(-i)^{q_\mu}\Delta_\mu\, \mathcal J_{\psi_+}f_{B_n,d_\mu,0}(v)$. Here $\Delta_\mu =\prod_{1\le i<j\le n}(\mu_i-\mu_j+j-i)!$ is the normalizing factor, and $q_\mu=\sum_{j=1}^n(j-1)d_{\mu,j}$.  Consequently
$
 \mathcal L_\infty(\iota_\mu(S))
       =(-i)^{q_\mu}\Delta_\mu J(\mu).
$
Therefore,
\begin{equation}\label{eq:arch-explicit-cohomological-reduction}
 \mathfrak L([\Pi_\infty]_{t_F})
   =\varepsilon_\mu(-i)^{q_\mu}
        \ell(\omega_{t_F}^{\mathfrak p})\Delta_\mu J(\mu).
\end{equation}
In \cite[Remark~4.3]{Wan26}, the explicit value of $J(\mu)$ is computed:
\begin{equation}
	\label{eq:Jmu}
  J(\mu)
  =i^{q_\mu}
   \frac{\pi^{n(n+1)/4}}
        {\prod_{j=1}^n\Gamma(j/2)}
   |d|^{n(n-1)(n-2)/12}.
\end{equation}
We give a quick translation from the result there to this formula. First, one needs to replace the Haar measure used there by the gauge measure fixed in this paper, which gives the factor
\[
\frac{\pi^{n(n-1)/4}}
          {\prod_{j=1}^{n-1}\Gamma(j/2)}.
          \]
 This can be done by comparing the volumes of $O(n-1)$.  Let $ D_n=\operatorname{diag}(i^{n-1},\ldots,i,1), b=\operatorname{diag}(|d|^{(n-1)/2},\ldots,|d|^{1/2}). $ Then $a_F=D_n\operatorname{diag}(b,1)$. This gives $ \delta_{B_{n-1}(\mathbb R)}(b) =|d|^{n(n-1)(n-2)/12}. $ Finally, \cite[Remark~4.3]{Wan26} shows $ \mathcal J_{\psi_+}f(D_ng) =i^{q_\mu}\mathcal J_\psi f(g), $ and \cite[Theorem~4.2]{Wan26} gives (under the measure there)
 \[
  \int_{N_{n-1}(\mathbb R)\backslash\GL_{n-1}(\mathbb R)}
  \mathcal J_\psi f_{B_n,d_\mu,0}(S)
       (\operatorname{diag}(h,1))\,d\bar h
  =\frac{\pi^{n/2}}{\Gamma(n/2)}.
 \]
Combining the factors above gives \eqref{eq:Jmu}.

\begin{proposition}\label{prop:arch-explicit-evaluation}
For $n=2m+1$, with the notation above, we have
 \[
 \mathfrak L([\Pi_\infty]_{t_F})
 =(-1)^{\mu_3+\mu_5+\cdots+\mu_{2m+1}}
  \frac{\Delta_\mu}{n2^{(n-1)(n+2)/2}}
  |d|^{n(n-1)(n-2)/12}.
 \]
 In particular, $\mathfrak L([\Pi_\infty]_{t_F})\neq0$.
\end{proposition}
\begin{proof} 
Substituting \eqref{eq:epsilonmu}, \eqref{eq:arch-explicit-kappa} and \eqref{eq:Jmu} in \eqref{eq:arch-explicit-cohomological-reduction} gives the formula.
\end{proof}

\subsubsection{Comparison with the adelic period}
We next compare $\mathbb L_\mu$ with the adelic Flicker--Rallis period.  Let $\phi_f^{\ord}$ be the normalized ordinary finite vector fixed in \cref{subsection:EichlerShimura}.  Write
\[
[\Pi_\infty]_{t_F}
=
\sum_{i\in I}
W_i\otimes P_i\otimes\omega_i,
\]
and let $\phi_i\in\Pi$ be the automorphic form whose finite part is $\phi_f^{\ord}$ and whose archimedean Whittaker component is $W_i$. Fix $r\geq 1$. We need to compute
\[
\begin{aligned}
\mathbb L_\mu\bigl(
\delta^{t_F}
(\phi_f^{\ord})
\bigr)
=
\int_{Y^r_{1,1}}
\sum_{i\in I}
\langle \cdot,\cdot \rangle(P_i)\,
\ell(\omega_i)\,
\bigl(
m_r \mathbf U_p^{-r}\phi_i
\bigr)(h)\,dh,
\end{aligned}
\]
because $\beta_r\circ \mathbf U_{p,\mu}^{-r}=\langle\cdot,\cdot\rangle(m_r\,\cdot)\circ \mathbf U_p^{-r}$, as the normalizing factors cancel.

We first compare the measure on $Y^r_{1,1}$ with the adelic quotient measure in the Flicker--Rallis period. Let $U_Z:=Z_n(\IA_{\Q,f})\cap U^r_{1,1}$, which is independent of $r$ since $m_r$ commutes with the center, and let $\overline U^r_{1,1}$ be the image of $U^r_{1,1}$ in $Z_n(\IA_{\Q,f})\backslash\GL_n(\IA_{\Q,f})$, so that $\vol(\overline U^r_{1,1})=\vol(U^r_{1,1})/\vol(U_Z)$. The group $Z_n(\IA_{\Q,f})$ acts on $Y^r_{1,1}$ through $\Q^\times\backslash\IA_{\Q,f}^\times/U_Z\simeq\widehat\Z^\times/\{\pm1\}U_Z$, since $\Q^\times$ acts trivially. This group has order $(2\vol(U_Z))^{-1}$, because $-1\notin U_Z$ by neatness. Then the quotient is
\[
Y':=Z_n(\IA_\Q)\GL_n(\Q)\backslash\GL_n(\IA_\Q)/\overline U^r_{1,1}Z_\infty K_\infty,
\]
and we have $\mathcal P^+(f)=\vol(\overline U^r_{1,1})\int_{Y'}f\operatorname{dvol}_\infty$ for $f$ invariant under $\overline U^r_{1,1}Z_\infty K_\infty$. Since
\[
\bigwedge^{t_F}\iota_\infty^*(\omega_i)
=
\ell(\omega_i)\operatorname{dvol}_\infty,
\]
we obtain
\[
\int_{Y^r_{1,1}}
 \sum_{i\in I}
 \langle \cdot,\cdot \rangle(P_i)\,
 \ell(\omega_i)\,
 \bigl(m_r\mathbf U_p^{-r}\phi_i\bigr)(h)\,dh
=
\bigl(2\vol(U_{1,1}^r)\bigr)^{-1}
\sum_{i\in I}
\langle \cdot,\cdot \rangle(P_i)\,
\ell(\omega_i)\,
\mathcal P^+\bigl(m_r\mathbf U_p^{-r}\phi_i\bigr).
\]

Since the local measures away from $p$ were normalized in \cref{section:L} so that the fixed tame level has volume $1$, we have $\vol(U_{1,1}^r)=\vol((U_{1,1}^r)_p,dg_p)$. By \cref{lem:diagonal}(2), applied with $c=1$, the group $(U_{1,1}^r)_p$ is conjugate by an element of $\GL_n(\mathbb Z_p)$ to $M^{(r)}_{1,1}$, hence $\vol((U_{1,1}^r)_p,dg_p)= \vol(M^{(r)}_{1,1})=p^{-r\sum_{i\neq j}|i-j|}\cdot p^{-n}=p^{-rc(n)-n}$. Thus
\[
\begin{aligned}
\mathbb L_\mu\bigl(
\delta^{t_F}
(\phi_f^{\ord})
\bigr)
=
\frac{p^n}{2}
\sum_{i\in I}
\langle \cdot,\cdot \rangle(P_i)\,
\ell(\omega_i)\,
\mathcal P^+\bigl(
p^{rc(n)}
m_r\mathbf U_p^{-r}\phi_i
\bigr).
\end{aligned}
\]
The $p$-component of the vector occurring in $\mathcal{P}^+$ is precisely the test vector of \cref{section:L}. Combining the above calculations, we obtain the following result.

\begin{proposition}\label{prop:cohomological-Asai}
Let
\begin{align*}
A_\mu
:=
(-1)^{\mu_3+\mu_5+\cdots+\mu_{2m+1}}
\prod_{1\le i<j\le n}(\mu_i-\mu_j+j-i)!, \qquad
C_{\mathrm{As}}:=
\frac{N_{\mathfrak n}^{\,n}p^n}
{2^{n(n+1)/2}|D_F|^{\frac12\binom n3}}.
\end{align*}
Assume \eqref{eq:split}. Then
\[
\mathbb L_\mu\bigl(
\delta^{t_F}(\phi_f^{\ord})
\bigr)
=
C_{\mathrm{As}}\,A_\mu\,
\mathcal E_p(\Pi)\,
\operatorname*{Res}_{s=1}
L^{\mathrm{imp}}(\Pi,\mathrm{As},s).
\]
\end{proposition}

\begin{proof}
Apply \cref{proposition:period} to $ p^{rc(n)} m_r\mathbf U_p^{-r}\phi_i$. The archimedean contribution of the $i$-th term is $\mathcal L_\infty(W_i)$, hence the preceding formula, together with \cref{proposition:period}, gives $C_{\mathrm{As}}A_\mu\mathcal{E}_p(\Pi)$ multiplied by
$\sum_{i\in I}
\mathcal L_\infty(W_i)\,
\langle \cdot,\cdot \rangle(P_i)\,
\ell(\omega_i),$ which is $\mathfrak L([\Pi_\infty]_{t_F})$ by the definition of $\mathfrak{L}$. Then we conclude by \cref{prop:arch-explicit-evaluation}, where we use $
c_{F,n} = \left({|D_F|}{|d|}^{-1}\right)^{\frac12\binom n3}$ by its definition in \cref{proposition:period}.
\end{proof}

\begin{lemma}\label{lem:arch-Asai}
Let $k_{ij}=\mu_i-\mu_j+j-i$ for $1\le i<j\le n$, and let $N(\mu)=\sum_{1\le i<j\le n}(1+k_{ij})$. Then the archimedean Asai factor of $\Pi$ is
\[
L_\infty(s,\Pi_\infty,\mathrm{As})=\Gamma_{\mathbb R}(s)^n\prod_{1\le i<j\le n}\Gamma_{\IC}(s+k_{ij}),
\]
where $\Gamma_{\mathbb R}(s)=\pi^{-s/2}\Gamma(s/2)$ and $\Gamma_{\IC}(s)=2(2\pi)^{-s}\Gamma(s)$. In particular,
\[
L_\infty(1,\Pi_\infty,\mathrm{As})=2^{n(n-1)/2}(2\pi)^{-N(\mu)}\Delta_\mu .
\]
\end{lemma}

\begin{proof}
Here $L_\infty(s,\Pi_\infty,\mathrm{As})$ is the $L$-factor of $\mathrm{As}(\phi)$, where $\phi$ is the Langlands parameter of the unitary representation $\Pi_\infty$, and $\mathrm{As}$ is the tensor induction from $W_{\IC}$ to $W_{\mathbb R}$, normalized so that it is the restriction to $\mathbb R^\times$ when $n=1$. By the convention of \cref{subsec:weight}, one has $\phi=\bigoplus_{i=1}^n\chi_i$ with $\chi_i(z)=(z/|z|)^{b_i-a_i}$, where $a_i-b_i=2\mu_i+n+1-2i$ is even, hence $\chi_i|_{\mathbb R^\times}=1$ and $\chi_i\circ c=\chi_i^{-1}$, where $c$ denotes the complex conjugation. We then have
\[
\mathrm{As}(\phi)=\bigoplus_{i=1}^n\chi_i|_{\mathbb R^\times}\oplus\bigoplus_{1\le i<j\le n}\mathrm{Ind}_{W_{\IC}}^{W_{\mathbb R}}\bigl(\chi_i\cdot(\chi_j\circ c)\bigr),
\]
and $\chi_i\cdot(\chi_j\circ c)=\chi_i\chi_j^{-1}=(z/|z|)^{-2k_{ij}}$. Since $L(s,\mathbf 1_{\mathbb R^\times})=\Gamma_{\mathbb R}(s)$ and $L(s,(z/|z|)^m)=\Gamma_{\IC}(s+|m|/2)$, we obtain the first formula. The second one follows from $\Gamma_{\mathbb R}(1)=1$ and $\Gamma_{\IC}(1+k)=2(2\pi)^{-1-k}k!$.
\end{proof}

\begin{remark}
Up to sign, $A_\mu$ comes from the normalizing factor $\Delta_\mu$ of \cite[(2.57)]{HMN25}, that is, the value at $\nu=0$ and $d=d_\mu$ of $\Gamma_n(\nu;d)=\prod_{1\le i\le j\le n}\Gamma\bigl(\nu_i-\nu_j+1+\tfrac{|d_i-d_j|}2\bigr)$ from \cite[(2.55)]{HMN25}. This is the Gamma factor of $\prod_{i<j}L(1,\chi_i\chi_j^{-1})$, where $\chi_1,\ldots,\chi_n$ are the characters of the principal series realizing $\Pi_\infty$. By \cite[Proposition~2.13]{HMN25}, it makes the Whittaker function entire in $\nu$ and invariant under permuting the $\chi_i$, so it does not depend on the choice of the principal series realizing $\Pi_\infty$. By \cref{lem:arch-Asai}, $\Delta_\mu$ is also the product of the factorials occurring in $L_\infty(1,\Pi_\infty,\mathrm{As})$. See \cref{rmk:perrinriou} for its link to Perrin-Riou's conjecture.
\end{remark}

\section{The interpolation of Asai residues on a Hida family}\label{section:Hida}

In this section, we construct a $p$-adic $L$-function interpolating the residue of Asai $L$-functions for a Hida family. In \cref{subsec:bigordinary}, we recall the notation and study the control theorem concerning the edge map of \eqref{eq:control-spectral-sequence}. In \cref{subsec:family} we fix a Hida family and study some properties of the ordinary completed cohomology over the big Hecke algebra, then we construct the $p$-adic $L$-function in \cref{subsec:construction}.

\subsection{Big ordinary Hecke algebra and control theorems}
\label{subsec:bigordinary}

\subsubsection{Basic notation}
\label{subsection:universal-Hecke}

We recall the notation needed in this section. We keep the assumption that $p$ splits in $F$ as $p\mathcal O_F=\mathfrak p\bar{\mathfrak p}$, and $p>n+1$. Let $\mathfrak n$ be the fixed mirahoric level, prime to $p$. For $c\geq 1$, recall that we have defined
\[
U(c,c)
=
\left\{
x\in K(\mathfrak n):
x_{\mathfrak p}\in I_{\mathfrak p}(c,c),\;
x_{\bar{\mathfrak p}}\in\bar I_{\bar{\mathfrak p}}(c,c)
\right\}.
\]
Here $K(\mathfrak n)$ is the mirahoric subgroup defined in \cref{subsection:EichlerShimura}, and $U:=U(1,1)$ is the level used there. We write
\[
Y^F(c,c)
=
G^F(\mathbb Q)\backslash G^F(\mathbb A)/
U(c,c)Z_\infty^F K_\infty^F .
\]
Then we define the ordinary completed cohomology group as $\varprojlim_c eH_c^\bullet(Y^F(c,c),\mathcal O)$, where the transition maps are the maps $\tau_c$ of \cref{subsection:Hecke}. We also use the levels $U(1,c)$ and the groups $T(1,c)\simeq U(1,c)/U(c,c)$ of \cref{subsection:Hecke}. Let $T_n^1=\ker(T_n(\Z_p)\rightarrow T_n(\Z/p\Z))$ and $T^1=T_n^1\times T_n^1$. The ordinary completed cohomology is a finitely generated module over $\Lambda_F=\cO[[T^1]]$. We also set $\Lambda=\cO[[T_n^1]]$, and we let $c_\ast \colon \Lambda_F\rightarrow \Lambda$ be the $\cO$-algebra morphism induced by $c\colon T^1\rightarrow T_n^1$, $c(t_1,t_2)=t_1t_2^{-1}$.

For a dominant algebraic weight $\mu=(\mu_1,\ldots,\mu_n)$, we defined in \cref{section:interpolation} the specialization map $ \phi_\mu:\Lambda\longrightarrow\mathcal O$, $ \phi_\mu([t])=(w_0\mu)(t). $ We write $ P_\mu=\ker(\phi_\mu). $ For $ \mu_F=(\mu,\mu^\vee)$ with $\mu^\vee=-w_0\mu$, we set $ \phi_{\mu_F}:\Lambda_F\longrightarrow\mathcal O$, $\phi_{\mu_F}([t_1,t_2]) = (w_0\mu)(t_1)(w_0\mu)(t_2)^{-1}$ and denote $ P_{\mu_F}=\ker(\phi_{\mu_F}) $. In particular, we note that $ \phi_\mu\circ c_\ast = \phi_{\mu_F}. $

\subsubsection{Hecke algebras and top degree cohomology}
\label{subsub:topdegree}
Let $\mathbb T_F^{\mathrm{univ}}$ denote the abstract commutative Hecke algebra over $\Lambda_F$ generated by the spherical Hecke operators at the places of $F$ not dividing $\mathfrak npD_F$, together with the operators $\mathbf U_{\mathfrak p}^i, \bar{\mathbf U}_{\bar{\mathfrak p}}^i$ for $1\leq i\leq n$. We define the big ordinary Hecke algebra as
\[
\mathbb{T}_F(U)
=
\operatorname{Im}\left(
\mathbb T_F^{\mathrm{univ}}
\longrightarrow
\operatorname{End}_{\mathbf D(\Lambda_F)}
(F_\infty^\bullet)
\right).
\]
Here $\mathbf D(\Lambda_F)$ is the derived category of complexes of $\Lambda_F$-modules. Taking cohomology in top degree, we define $ \hF $ to be the image of $\mathbb{T}_F(U)$ in $\operatorname{End}_{\Lambda_F}H^{t_F}(F_\infty^\bullet)$.

Fix a non-Eisenstein maximal ideal $\mathfrak m\subset\mathbb T_F(U)$ with residue field $\cO/\varpi$, enlarging $\cO$ if necessary. Here non-Eisenstein means, as in \cite{KT17}, that the residual Galois representation $\bar\rho_{\mathfrak m}$ attached to $\mathfrak m$ is absolutely irreducible. The existence of $\bar\rho_{\mathfrak m}$ is due to \cite{Sch15}, see \cite[Lemma~6.17 and Remark~6.19(1)]{KT17}. By \cite[\S 2.4]{KT17}, the maximal ideal $\mathfrak m$ gives an idempotent $e_\mathfrak{m}\in \operatorname{End}_{\mathbf{D}(\Lambda_F)}(F_\infty^\bullet)$, and we write $F_\mathfrak{m}^\bullet $ for a minimal complex representing $e_\mathfrak{m}(F_\infty^\bullet)$ in $\mathbf{D}(\Lambda_F)$, which is well-defined up to quasi-isomorphism. Following the discussion in \cite[\S 6.5]{KT17}, we have the localized spectral sequence
\begin{equation}\label{eq:control-spectral-sequence}
E_2^{-r,q}
=
\operatorname{Tor}_r^{\Lambda_F}
\left(
 H^q(F_\mathfrak{m}^\bullet),
\Lambda_F/P_{\mu_F}
\right)
\Longrightarrow
eH_c^{q-r}\bigl(
Y^F(1,1),V_{\mu_F}(\cO)
\bigr)_{\mathfrak m}.
\end{equation}
The subscript $\mathfrak m$ on the right-hand side is explained below. Define
\[
\mathbb H:=H^{t_F}(F^\bullet_{\mathfrak m}),\qquad
\mathbb T:=(\hF)_{\mathfrak m}.
\]
We write $\iota_F:\Lambda_F\to\mathbb T$ for the structure map. By definition of $\hF$, the algebra $\mathbb T$ acts faithfully on $\mathbb H$, and it is thus finite over $\Lambda_F$ as $\mathbb H$ is.

For a dominant weight $\mu$, we denote
\[
H_\mu:=H^{t_F}\bigl(F^\bullet_{\mathfrak m}\otimes_{\Lambda_F}
\Lambda_F/P_{\mu_F}\bigr),\qquad
\overline H_\mu:=H_\mu/(\cO\text{-torsion}).
\]
Since $F^\bullet_{\mathfrak m}=e_{\mathfrak m}F_\infty^\bullet$ is a direct summand of $F^\bullet_\infty$, the Hecke-equivariant isomorphism in \cref{subsection:Hecke}
$
H^i(F_\infty^\bullet\otimes_{\Lambda_F}\Lambda_F/P_{\mu_F})\simeq eH^i_c(Y^F(1,1),V_{\mu_F}(\cO))$ gives an isomorphism between $H_\mu$ and a direct summand of $eH^{t_F}_c(Y^F(1,1),V_{\mu_F}(\cO))$, namely its localization at the finitely many maximal ideals of the finite level Hecke algebra lying above $\mathfrak m$. As before, we write $H_\mu=eH^{t_F}_c(Y^F(1,1),V_{\mu_F}(\cO))_{\mathfrak m}$. These maximal ideals have residual Galois representation $\bar\rho_{\mathfrak m}$, hence are non-Eisenstein. Let
\[
\rho_\mu:\mathbb H\longrightarrow \mathbb H\otimes_{\Lambda_F}\Lambda_F/P_{\mu_F}
\longrightarrow H_\mu
\]
be the edge map of \eqref{eq:control-spectral-sequence} in degree $t_F$ which is $\mathbb T_F^{\mathrm{univ}}$-equivariant. As $\rho_\mu$ is the restriction to $\mathbb H$ of the left vertical map in the second diagram of \cref{prop:interpolation}, we have
\begin{equation}\label{eq:interp-M}
\phi_\mu\bigl(\mathbb L_\Lambda(x)\bigr)
=\mathbb L_\mu\bigl(\rho_\mu(x)\bigr),\qquad x\in \mathbb H .
\end{equation}

\subsubsection{Control theorem in characteristic zero}\label{subsub:control}
We now study the edge map $\rho_\mu$.

\begin{lemma}\label{lem:top-degree}
Let $R$ be a ring and $C^\bullet$ a bounded complex of projective $R$-modules.
\begin{enumerate}
\item If $H^i(C^\bullet)=0$ for $i>q$, then for every $R$-module $N$ one has $H^i(C^\bullet\otimes_RN)=0$ for $i>q$, and the natural map $H^q(C^\bullet)\otimes_RN\to H^q(C^\bullet\otimes_RN)$ is an isomorphism.
\item Assume that $R$ is noetherian and local, that the $C^i$ are finitely generated, and let $I$ be a proper ideal of $R$. If $H^i(C^\bullet\otimes_RR/I)=0$ for all $i>q$, then $H^i(C^\bullet)=0$ for all $i>q$ (compare \cite[Corollary~2.2]{KT17}).
\end{enumerate}
\end{lemma}

\begin{proof}
Let $b$ be maximal with $C^b\neq0$. If $b\le q$ the assertions follow from the right exactness of $\otimes_RN$. If $b>q$, then $d^{b-1}:C^{b-1}\to C^b$ is surjective, hence admits a section $s$. Now $C^\bullet$ is the direct sum of the complex $\cdots\to C^{b-2}\to\ker(d^{b-1})\to0$, whose terms are projective, and of the complex $s(C^b)\xrightarrow{\sim}C^b$ concentrated in degrees $b-1,b$. The latter remains acyclic after $\otimes_RN$. We conclude by induction on $b$ (see also \cite[5.6.4]{Wei94}). For (2), suppose that $H^i(C^\bullet)\neq0$ for some $i>q$ and let $i_0$ be the largest such $i$. By (1) applied with $q=i_0$, the module $H^{i_0}(C^\bullet\otimes_RR/I)\simeq H^{i_0}(C^\bullet)\otimes_RR/I$ is nonzero by Nakayama's lemma, a contradiction.
\end{proof}

\begin{lemma}\label{lem:rational-control}
Let $\mu$ be a dominant weight. Then:
\begin{enumerate}
\item $H^q(F^\bullet_{\mathfrak m})_{P_{\mu_F}}=0$ for all $q>t_F$.
\item $\rho_\mu\otimes_\cO E:\mathbb H\otimes_{\Lambda_F,\phi_{\mu_F}}E\to H_\mu\otimes_\cO E$ is an isomorphism, where $E=\cO[1/p]$.
\item $\operatorname{coker}(\rho_\mu)$ is a finite $\cO$-module, which admits a finite filtration whose graded pieces are subquotients of $\operatorname{Tor}_r^{\Lambda_F}\bigl(H^{t_F+r}(F^\bullet_{\mathfrak m}), \Lambda_F/P_{\mu_F}\bigr)$, $r\ge1$.
\end{enumerate}
\end{lemma}

\begin{proof}
First, $H_c^j(Y^F(1,1),V_{\mu_F}(\cO))_{\mathfrak m}\otimes_\cO E=0$ for $j>t_F$. Indeed, the level $U(1,1)$ is good by \cref{lem:good-gamma1-level} and the relevant maximal ideals are non-Eisenstein, so $H_c^j(Y^F(1,1),V_{\mu_F}(\cO))_{\mathfrak m}[1/p]=0$ for $j\notin[q_F,t_F]$ by \cite[Theorem~2.4.10(2)]{ACC23}, and \cite[Theorem~4.2]{NT16}.

Let $R=(\Lambda_F)_{P_{\mu_F}}$, a local ring with residue field $\kappa=\Frac(\Lambda_F/P_{\mu_F})=E$, and let $C^\bullet=F^\bullet_{\mathfrak m}\otimes_{\Lambda_F}R$, a bounded complex of finite free $R$-modules with $H^q(C^\bullet)=H^q(F_{\mathfrak m}^\bullet)_{P_{\mu_F}}$. Then we have
\[
H^j(C^\bullet\otimes_R\kappa)
=H^j\bigl(F^\bullet_{\mathfrak m}\otimes_{\Lambda_F}\Lambda_F/P_{\mu_F}\bigr)\otimes_\cO E
\simeq eH_c^j(Y^F(1,1),V_{\mu_F}(\cO))_{\mathfrak m}\otimes_\cO E .
\]
Hence (1) follows from \cref{lem:top-degree}(2). Applying \cref{lem:top-degree}(1) with $q=t_F$ gives $\mathbb H\otimes_{\Lambda_F}E=H^{t_F}(C^\bullet)\otimes_R\kappa\simeq H^{t_F}(C^\bullet\otimes_R\kappa)=H_\mu\otimes_\cO E$, and this isomorphism is $\rho_\mu\otimes E$. This is (2). By (2), $\operatorname{coker}(\rho_\mu)$ is a finitely generated torsion $\cO$-module, hence finite.

(3) follows directly from the spectral sequence \eqref{eq:control-spectral-sequence}.
\end{proof}

\subsubsection{Integral control under Calegari--Geraghty hypothesis}\label{subsub:exactcontrol}

For a dominant weight $\mu$, we consider the following conjecture introduced by Calegari--Geraghty \cite[Conjecture B.4]{CG18}:
\begin{equation}\label{eq:Van}
H^i\bigl(Y^F(1,1),V_{\mu_F}(k)\bigr)_{\mathfrak m}=0,
\qquad i\notin[q_F,t_F].
\tag{CG}
\end{equation}

\begin{lemma}\label{lem:7.2}
Assume that $\mathfrak m$ is non-Eisenstein and that \eqref{eq:Van} holds for some dominant weight $\mu_0$. Then $H^q(F_{\mathfrak m}^\bullet)=0$ for every $q>t_F$.
\end{lemma}

\begin{proof}
For $R=\cO,k$, we write $H^j_c(R):=eH^j_c\bigl(Y^F(1,1),V_{\mu_{0,F}}(R)\bigr)_{\mathfrak m}$. The long exact cohomology sequence associated to the exact sequence $0\to V_{\mu_{0,F}}(\cO)\xrightarrow{\varpi}V_{\mu_{0,F}}(\cO)\to V_{\mu_{0,F}}(k)\to0$ is Hecke-equivariant, and taking ordinary parts and localizing are exact \cite[Section~2.4]{KT17}, so we obtain injections $H^j_c(\cO)\otimes_\cO k\hookrightarrow H^j_c(k)$ for all $j$. By \cite[Theorem~4.2]{NT16}, $H^\bullet_c(Y^F(1,1),V_{\mu_{0,F}}(k))_{\mathfrak m}\simeq H^\bullet(Y^F(1,1),V_{\mu_{0,F}}(k))_{\mathfrak m}$, so \eqref{eq:Van} gives $H^j_c(k)=0$, hence $H^j_c(\cO)\otimes_\cO k=0$. By Nakayama's lemma, $H^j_c(\cO)=0$ for every $j>t_F$. Now the assertion follows from \cref{lem:top-degree}(2) together with
  the isomorphism $H^j(F^\bullet_{\mathfrak m}\otimes_{\Lambda_F}\Lambda_F/P_{\mu_{0,F}})\simeq H^j_c(\cO)$ in \cref{subsection:Hecke}.
  \end{proof}

\begin{proposition}\label{prop:exactcontrol}
Assume that $\mathfrak m$ is non-Eisenstein and that \eqref{eq:Van} holds for one dominant weight. Then for every dominant weight $\mu$ the map
\[
\mathbb H\otimes_{\Lambda_F}\Lambda_F/P_{\mu_F}\longrightarrow H_\mu
\]
induced by $\rho_\mu$, i.e.\ the edge morphism of \eqref{eq:control-spectral-sequence} in degree $t_F$, is a Hecke-equivariant isomorphism. \end{proposition}

\begin{proof}
By \cref{lem:7.2}, $H^q(F^\bullet_{\mathfrak m})=0$ for $q>t_F$, and the assertion follows from \cref{lem:top-degree}(1).
\end{proof}

\subsection{Hida families: generic fiber and arithmetic points}\label{subsec:family}

\subsubsection{Hida family and arithmetic points}\label{subsub:family}

Let $\mathbb I$ be a normal domain, finite and torsion-free over $\Lambda$, with field of fractions $\mathcal K$. We view $\mathbb I$ as a $\Lambda_F$-algebra through $\Lambda_F\xrightarrow{c_\ast}\Lambda\to\mathbb I$, and we fix a $\Lambda_F$-algebra homomorphism $\lambda^F:\mathbb T\to\mathbb I$ which we call a Hida family.  Define
\[
\mathbb H_{\mathbb I}:=\mathbb H\otimes_{\Lambda_F}\mathbb I,\quad
\mathbb T_{\mathbb I}:=\mathbb T\otimes_{\Lambda_F}\mathbb I,\quad
\mathbb H_{\mathcal K}:=\mathbb H_{\mathbb I}\otimes_{\mathbb I}\mathcal K,\quad
\mathbb T_{\mathcal K}:=\mathbb T_{\mathbb I}\otimes_{\mathbb I}\mathcal K,
\]
let $\lambda_{\mathbb I}:\mathbb T_{\mathbb I}\to\mathbb I$, $t\otimes a\mapsto\lambda^F(t)a$, and $J:=\ker(\lambda_{\mathbb I})$. We write $\mathbb H\otimes_{\lambda^F}\mathbb I:=\mathbb H\otimes_{\mathbb T,\lambda^F}\mathbb I\simeq\mathbb H_{\mathbb I}/J\mathbb H_{\mathbb I}$ for the $\lambda^F$-coinvariants. Let $\mathbb H_{\mathbb I}^{\mathrm{tor}}$ be the $\mathbb I$-torsion submodule of $\mathbb H_{\mathbb I}$, i.e. the kernel of $\mathbb H_{\mathbb I}\to \mathbb H_{\mathcal K}$, and $\overline{\mathbb H}_{\mathbb I}$ the image of $\mathbb H_{\mathbb I}$ in $\mathbb H_{\mathcal K}$. We define $\mathbb L_{\mathbb I}:\mathbb H_{\mathbb I}\to\mathbb I$ by $\mathbb L_{\mathbb I}(x\otimes a)=a\,\mathbb L_\Lambda(x)$, which is well defined since $\mathbb L_\Lambda$ is $\Lambda_F$-linear. Since $\mathbb I$ is a domain and $\mathbb L_{\mathbb I}$ is $\mathbb I$-linear, $\mathbb L_{\mathbb I}$ vanishes on $\mathbb H_{\mathbb I}^{\mathrm{tor}}$, hence $\mathbb L_{\mathbb I}$ factors through $\overline{\mathbb H}_{\mathbb I}$, and its $\mathcal K$-linear extension is denoted by $\mathbb L_{\mathcal K}:=\mathbb L_{\mathbb I}\otimes_{\mathbb I}\mathcal K: \mathbb H_{\mathcal K}\to\mathcal K$.

\medskip We call a prime ideal $P\subset\mathbb I$ an \textit{arithmetic point} of
weight $\mu$ if $P\cap\Lambda=\ker(\phi_\mu)$. Then $\mathbb I/P$ is a domain, finite over $\cO=\Lambda/\ker(\phi_\mu)$. We define $K_P:=\Frac(\mathbb I/P)$ and let $\cO_P$ be the integral closure of $\cO$ in $K_P$, which is a discrete valuation ring, finite over $\cO$, containing $\mathbb I/P$. Equivalently, following \cite{Hid88AIF}, one may view an arithmetic point of weight $\mu$ as an $\cO$-algebra homomorphism $\mathbb I\to\overline{\mathbb Q}_p$ extending $\phi_\mu$. For $f$ in the localization $\mathbb I_P$ we write $f(P)\in K_P$ for its image. We define
\[
\lambda^F_P:\mathbb T\xrightarrow{\lambda^F}\mathbb I\longrightarrow
\mathbb I/P\subset\cO_P .
\]
Since $\phi_\mu\circ c_\ast=\phi_{\mu_F}$, the restriction of $\lambda^F_P$ to $\Lambda_F$ is $\phi_{\mu_F}$. Let $\mathcal A$ be the set of arithmetic points of $\mathbb I$. Since $\Spec(\mathbb I)\to\Spec(\Lambda)$ is finite and surjective and the dominant weights are Zariski dense in $\Spec(\Lambda)$, the set $\mathcal A$ is Zariski dense in $\Spec(\mathbb I)$ by \cite[Lemma~6.2.8]{Che04}.

For $P\in\mathcal A$ of weight $\mu$ we define
\[
\rho_P:\mathbb H_{\mathbb I}\longrightarrow H_\mu\otimes_{\cO}\cO_P,
\qquad x\otimes a\longmapsto\rho_\mu(x)\otimes a(P),
\]
which is well defined because $\rho_\mu(\ell x)=\phi_{\mu_F}(\ell)\rho_\mu(x)$ for $\ell\in\Lambda_F$. We write $\bar\rho_P(x)$ for the image of $\rho_P(x)$ in $H_\mu\otimes_\cO K_P$ which lies in the lattice $\overline H_\mu\otimes_\cO\cO_P$.

\subsubsection{Classical points}\label{subsub:classical}

By \cref{lem:rational-control}(2), the action of $\mathbb T_F^{\mathrm{univ}}$ on $H_\mu\otimes_\cO E$, and hence on $\overline H_\mu\subset H_\mu\otimes_\cO E$, factors through $\mathbb T$. This action is semisimple by the following lemma.

\begin{lemma}\label{lem:finite-level}
Let $\mu$ be a dominant weight and $L\supset E$ a field. Then:
\begin{enumerate}
\item $\mathbb T$ acts semisimply on $H_\mu\otimes_\cO L$.
\item Let $P\in\mathcal A$ be of weight $\mu$. Then $\mathbb H\otimes_{\mathbb T,\lambda^F_P}K_P\simeq(H_\mu\otimes_\cO K_P)[\lambda^F_P]$, and this space is nonzero. Consequently there is a cuspidal automorphic representation $\Pi_P$ of $G^F(\mathbb A)$, unique up to isomorphism, occurring in $eH^{t_F}_{\mathrm{cusp}}(Y^F(1,1),V_{\mu_F}(\IC))_{\mathfrak m}$, whose $\mathbb T_F^{\mathrm{univ}}$-eigensystem is $\lambda^F_P$.
\end{enumerate}
\end{lemma}

\begin{proof}
By \cite[Theorem~4.2]{NT16} and the proof of \cite[Theorem~2.4.10]{ACC23} (see also \cite[Lemma~4.19(d)]{Fon26}),
\[
H_\mu\otimes_{\cO,\iota}\IC
\simeq eH^{t_F}_{\mathrm{cusp}}(Y^F(1,1),V_{\mu_F}(\IC))_{\mathfrak m}
\simeq\bigoplus_{\Pi'}H^{t_F}\bigl(\mathfrak g_\infty^F,K_\infty^FZ_\infty^F;
\Pi'_\infty\otimes V_{\mu_F}(\IC)\bigr)\otimes e(\Pi'_f)^{U(1,1)},
\]
where $\Pi'$ runs over the cuspidal automorphic representations contributing to the left-hand side, each occurring once by the multiplicity one theorem \cite{Sha74}. The algebra $\mathbb T_F^{\mathrm{univ}}$ acts on the $\Pi'$-summand through a character $\theta_{\Pi'}$: the spherical operators at $w\nmid\mathfrak npD_F$ act on the line $(\Pi'_w)^{\GL_n(\cO_w)}$, and the ordinary operators at $\mathfrak p,\bar{\mathfrak p}$ act on the ordinary and antiordinary parts at level $I_{\mathfrak p}(1,1)$ and $\bar I_{\bar{\mathfrak p}}(1,1)$, which have dimension at most one by \cref{lemma:ordinary,lemma:antiordinary}, hence $H_\mu\otimes_{\cO,\iota}\IC$ is a direct sum of eigenspaces. This proves (1).

For (2), let $\mathfrak q=\ker(\lambda^F_P)\subset \mathbb{T}$. Since $\mathbb T$ acts faithfully on the finitely generated module $\mathbb H$, we know $\operatorname{Supp}_{\mathbb T}\mathbb H=\Spec\mathbb T$, so $\mathbb H_{\mathfrak q}\ne0$. Let $\kappa(\mathfrak{q})=\Frac(\mathbb{T}/\mathfrak{q})$. By Nakayama's lemma, we know $\mathbb H\otimes_{\mathbb T,\lambda^F_P}K_P= (\mathbb{H} \otimes_{\mathbb T} \kappa(\mathfrak{q}))\otimes_{\kappa(\mathfrak{q}),\lambda^F_P} K_P\neq0$. As $\lambda^F_P|_{\Lambda_F}=\phi_{\mu_F}$, \cref{lem:rational-control}(2) gives
\[
\mathbb H\otimes_{\mathbb T,\lambda^F_P}K_P
=\mathbb H\otimes_{\mathbb T}(\mathbb T\otimes_{\Lambda_F}K_P)\otimes_{\mathbb T\otimes_{\Lambda_F}K_P,\lambda^F_P}K_P
\simeq(H_\mu\otimes_\cO K_P)\otimes_{\mathbb T\otimes_{\Lambda_F}K_P,\lambda^F_P}K_P ,
\]
which is the $\lambda^F_P$-coinvariants of $H_\mu\otimes_\cO K_P$. As they are nonzero, $\lambda^F_P$ factors through the image of $\mathbb T\otimes_{\Lambda_F}K_P$ in $\operatorname{End}(H_\mu\otimes_\cO K_P)$. By (1), we know this is a finite product of fields, hence the coinvariants are isomorphic to $(H_\mu\otimes_\cO K_P)[\lambda^F_P]$. By the decomposition above, this eigenspace corresponds to a cuspidal automorphic representation $\Pi_P$, which is unique by multiplicity one.
\end{proof}
\noindent
Recall that we have fixed a mirahoric level $\mathfrak{n}$ in \cref{subsection:EichlerShimura}. We now make the following assumption:
\begin{equation}
\text{for every }P\in\mathcal A\text{ and every finite place }
w\nmid p\text{, }c\bigl((\Pi_P)_w\bigr)=v_w(\mathfrak n).
\tag{Cond}\label{eq:cond}
\end{equation}
For the Hida families constructed by base change in \cref{section:unitary}, this is proved by \cref{proposition:conductorconstant}.

\begin{lemma}\label{lem:mult-one}
Assume \eqref{eq:cond} and let $P\in\mathcal A$ be of weight $\mu$. Then $\dim_{K_P}(H_\mu\otimes_\cO K_P)[\lambda^F_P]=1$.
\end{lemma}

\begin{proof}
By the proof of \cref{lem:finite-level}, after extending scalars to $\IC$ via $\iota$, it suffices to count the contribution of $\Pi_P$, which follows from \cref{subsection:EichlerShimura} (for the dimension of top degree of $(\mathfrak g_\infty^F,K_\infty^FZ_\infty^F)$-cohomology), \cref{thm:newvector}, \eqref{eq:cond} and \cref{lemma:ordinary,lemma:antiordinary}.
\end{proof}

Assume \eqref{eq:cond}, and let $P\in\mathcal A$ be of weight $\mu$. We write $V_P:=(H_\mu\otimes_\cO K_P)[\lambda^F_P]$ which is one-dimensional by \cref{lem:mult-one}, and $\mathbb T_{\mu,P}:=\mathbb T(H_\mu\otimes_\cO K_P)$ for the image of $\mathbb T\otimes_{\Lambda_F}K_P$ in $\operatorname{End}_{K_P}(H_\mu\otimes_\cO K_P)$. By the proof of \cref{lem:finite-level}, $\mathbb T_{\mu,P}$ is a finite product of fields through which $\lambda^F_P$ factors. We let $e_P\in\mathbb T_{\mu,P}$ be the idempotent corresponding to $\bar{\mathfrak a}_P:=\ker(\lambda^F_P:\mathbb T_{\mu,P}\to K_P)=(1-e_P)\mathbb T_{\mu,P}$. Thus $e_P(H_\mu\otimes_\cO K_P)=V_P$, so $V_P$ is also the localization of the $\mathbb T_{\mu,P}$-module $H_\mu\otimes_\cO K_P$ at $\bar{\mathfrak a}_P$, and $\mathbb H\otimes_{\mathbb T,\lambda^F_P}K_P\simeq V_P$ by \cref{lem:finite-level}(2).

\subsubsection{The generic fiber}
For a module $N$ with an action of $\mathbb T$ we write $\mathbb T(N)$ for the image of the Hecke algebra in the endomorphisms of $N$. Thus $\mathbb T(\mathbb H_{\mathcal K})$ denotes the image of $\mathbb T_{\mathcal K}$ in $\operatorname{End}_{\mathcal K}(\mathbb H_{\mathcal K})$, and $\mathbb T(\overline{\mathbb H}_{\mathbb I})$ the image of $\mathbb T_{\mathbb I}$ in $\operatorname{End}_{\mathbb I}(\overline{\mathbb H}_{\mathbb I})$. Since $\overline{\mathbb H}_{\mathbb I}\subset\mathbb H_{\mathcal K}$ is $\mathbb T_{\mathbb I}$-stable and spans $\mathbb H_{\mathcal K}$, we identify $\mathbb T(\overline{\mathbb H}_{\mathbb I})$ with the image of $\mathbb T_{\mathbb I}$ in $\operatorname{End}_{\mathcal K}(\mathbb H_{\mathcal K})$, thus $\mathbb T(\mathbb H_{\mathcal K})$ is the $\mathcal K$-vector space spanned by $\mathbb T(\overline{\mathbb H}_{\mathbb I})$.

\begin{lemma}\label{lem:generic}
Assume \eqref{eq:cond}. Then:
\begin{enumerate}
\item $\mathbb H_{\mathcal K}$ is a semisimple $\mathbb T_{\mathcal K}$-module. In particular $\mathbb T(\mathbb H_{\mathcal K})$ is a finite product of fields.
\item The subspace $\mathbb H_{\mathcal K}[\lambda^F]:=\{x\in\mathbb H_{\mathcal K}:\ tx=\lambda^F(t)x\text{ for all }t\in\mathbb T\}$ is one-dimensional. In particular $\lambda_{\mathbb I}\otimes\mathcal K$ factors through $\mathbb T(\mathbb H_{\mathcal K})$.
\end{enumerate}
\end{lemma}

\begin{proof}
By generic freeness \cite[Theorem~24.1]{Mat89} there is $0\ne f\in\mathbb I$ with $(\mathbb H_{\mathbb I})_f$ free over $\mathbb I_f$, of rank $r=\dim_{\mathcal K}\mathbb H_{\mathcal K}$. For $P\in\mathcal A\cap D(f)$ of weight $\mu$ we have a $\mathbb T$-equivariant isomorphism 
by \cref{lem:rational-control}(2)
\begin{equation}\label{eq:fiber}
(\mathbb H_{\mathbb I})_f\otimes_{\mathbb I_f}K_P=\mathbb H\otimes_{\Lambda_F}K_P
\simeq H_\mu\otimes_\cO K_P.
\end{equation}

For (1), it suffices to show that $\mathbb T(\mathbb H_{\mathcal K})$ is reduced. Let $y\in\mathbb T(\mathbb H_{\mathcal K})$ with $y^m=0$. After multiplying $y$ by a nonzero element of $\mathbb I$ we may assume that $y$ is the image of some $x\in\mathbb T_{\mathbb I}$. As $(\mathbb H_{\mathbb I})_f$ is free, it embeds into $\mathbb H_{\mathcal K}$, so $x^m=0$ on $(\mathbb H_{\mathbb I})_f$. Let $P\in\mathcal A\cap D(f)$, and let $x_P$ be the endomorphism of \eqref{eq:fiber} induced by $x$. Then $x_P^m=0$. On the other hand, $x_P$ is a $K_P$-linear combination of images of elements of $\mathbb T$, which act on $H_\mu\otimes_\cO K_P$ by commuting semisimple endomorphisms by \cref{lem:finite-level}(1), hence $x_P$ is semisimple, and therefore $x_P=0$. Thus $x=0$ on $(\mathbb H_{\mathbb I})_f$ as $\mathcal A\cap D(f)$ is Zariski dense in $D(f)$, hence on $\mathbb H_{\mathcal K}$, and $y=0$.

For (2), let $d:=\dim_{\mathcal K}\mathbb H\otimes_{\lambda^F}\mathbb I\otimes_{\mathbb I}\mathcal K=\dim_{\mathcal K}\mathbb H_{\mathcal K}\otimes_{\mathbb T_{\mathcal K},\lambda_{\mathbb I}\otimes\mathcal K}\mathcal K$. Choose $0\neq f'\in\mathbb I$ with $(\mathbb H\otimes_{\lambda^F}\mathbb I)_{f'}$ free of rank $d$. For $P\in\mathcal A\cap D(f')$ of weight $\mu$, we have
\[
d=\dim_{K_P}(\mathbb H\otimes_{\lambda^F}\mathbb I)_{f'}\otimes_{\mathbb I_{f'}}K_P=\dim_{K_P}\mathbb H\otimes_{\mathbb T,\lambda^F_P}K_P
=\dim_{K_P}V_P=1 .
\] Hence the
$\lambda_{\mathbb I}\otimes\mathcal K$-coinvariants $Q:=\mathbb H_{\mathcal K}\otimes_{\mathbb T_{\mathcal K},\lambda_{\mathbb I}\otimes\mathcal K}\mathcal K=\mathbb H_{\mathcal K}/J\mathbb H_{\mathcal K}$ are one-dimensional, thus $\lambda_{\mathbb I}\otimes\mathcal K$ factors through $\mathbb T(\mathbb H_{\mathcal K})$. As in the proof of \cref{lem:finite-level}(2) the coinvariants $Q$ are isomorphic to the eigenspace $\mathbb H_{\mathcal K}[\lambda^F]$, which is therefore one-dimensional.
\end{proof}

By \cref{lem:generic}, there is a unique idempotent $e_{\lambda^F}\in\mathbb T(\mathbb H_{\mathcal K})$ such that $t\,e_{\lambda^F}=\lambda_{\mathbb I}(t)e_{\lambda^F}$ for $t\in\mathbb T_{\mathbb I}$. Equivalently, we have $e_{\lambda^F}\mathbb H_{\mathcal K}=\mathbb H_{\mathcal K}[\lambda^F]$. For the lattices inside $\mathbb{H}_\mathcal{K}$, we can also introduce analogous idempotents. This invites us to consider the formalism of congruence modules (see for example \cite[\S2.1]{TU22}) to the torsion-free $\mathbb T_{\mathbb I}$-module $\overline{\mathbb H}_{\mathbb I}$. In \textit{loc.\ cit.\ }the base ring is a discrete valuation ring, but the definitions and the elementary facts recalled below are formal and hold over $\mathbb I$. 
\begin{definition}\label{def:lattices}
Assume \eqref{eq:cond}. Let $\mathbb T(\overline{\mathbb H}_{\mathbb I})^c$ be the image of $\mathbb T(\overline{\mathbb H}_{\mathbb I})$ in $(1-e_{\lambda^F})\mathbb T(\mathbb H_{\mathcal K})$.
 We define:
\begin{enumerate}
\item $\overline{\mathbb H}{}^{\lambda^F}_{\mathbb I}:=e_{\lambda^F}\overline{\mathbb H}_{\mathbb I} \subset \mathbb H_{\mathcal K}[\lambda^F]$ and $\overline{\mathbb H}_{\mathbb I,\lambda^F}:=\overline{\mathbb H}_{\mathbb I}\cap e_{\lambda^F}\mathbb H_{\mathcal K}$,
\item the congruence module $C_0^{\lambda^F}(\overline{\mathbb H}_{\mathbb I}):=\overline{\mathbb H}{}^{\lambda^F}_{\mathbb I}/\overline{\mathbb H}_{\mathbb I,\lambda^F}$,
\item the congruence ideal of the Hecke algebra $\eta_{\lambda^F}:=\lambda_{\mathbb I}\bigl(\ker(\mathbb T(\overline{\mathbb H}_{\mathbb I})\to\mathbb T(\overline{\mathbb H}_{\mathbb I})^c)\bigr)\subset\mathbb I$.
\end{enumerate}
\end{definition}

The lattice $\overline{\mathbb H}{}^{\lambda^F}_{\mathbb I}$ is a quotient of $\mathbb H\otimes_{\lambda^F}\mathbb I$. Indeed, the map $\mathbb H\otimes_{\lambda^F}\mathbb I\to\overline{\mathbb H}{}^{\lambda^F}_{\mathbb I}$, $x\bmod J\mapsto e_{\lambda^F}\bar x$, is well defined since $e_{\lambda^F}j=\lambda_{\mathbb I}(j)e_{\lambda^F}=0$ for $j\in J$, it is surjective by definition, and it becomes an isomorphism after extending scalars to $\mathcal K$. We thus have
\begin{equation}\label{eq:lattices}
\overline{\mathbb H}{}^{\lambda^F}_{\mathbb I}\simeq (\mathbb H\otimes_{\lambda^F}\mathbb I)/(\mathbb I\text{-torsion}),
\end{equation}
and by \cref{lem:generic} it is a finitely generated torsion-free $\mathbb I$-module of rank one.

As in \cite[\S2.1]{TU22}, one has $\overline{\mathbb H}_{\mathbb I,\lambda^F}\subset \overline{\mathbb H}{}^{\lambda^F}_{\mathbb I}$, since $x=e_{\lambda^F}x$ for $x$ in the former. An element $h$ of $\ker(\mathbb T(\overline{\mathbb H}_{\mathbb I})\to\mathbb T(\overline{\mathbb H}_{\mathbb I})^c)$ satisfies $h=he_{\lambda^F}=\lambda_{\mathbb I}(h)e_{\lambda^F}$, so that
\begin{equation}\label{eq:eta}
\eta_{\lambda^F}=\{a\in\mathbb I:\ ae_{\lambda^F}\in\mathbb T(\overline{\mathbb H}_{\mathbb I})\}.
\end{equation}
This ideal is nonzero, since $\mathbb T(\overline{\mathbb H}_{\mathbb I})$ spans $\mathbb T(\mathbb H_{\mathcal K})$ over $\mathcal{K}$.  Moreover, if $a\in\eta_{\lambda^F}$ then $a\,\overline{\mathbb H}{}^{\lambda^F}_{\mathbb I}=(ae_{\lambda^F})\overline{\mathbb H}_{\mathbb I} \subset\overline{\mathbb H}_{\mathbb I}\cap e_{\lambda^F}\mathbb H_{\mathcal K}$, so
\begin{equation}\label{eq:eta-ann}
\eta_{\lambda^F}\subset\operatorname{Ann}_{\mathbb I}C_0^{\lambda^F}(\overline{\mathbb H}_{\mathbb I}),
\end{equation}
and this inclusion may be strict \cite[(2.2)]{TU22}.

\subsubsection{Local structure at arithmetic points}\label{subsub:local-arith}
 We keep the notations in \cref{subsub:classical}. In this paragraph, we study the local structures of Hecke algebras and cohomology groups. Assume \eqref{eq:cond} and fix $P\in\mathcal A$ of weight $\mu$, we denote the localizations at $P$ by
\[
\mathbb H_P:=(\mathbb H_{\mathbb I})_P=\mathbb H\otimes_{\Lambda_F}\mathbb I_P,\qquad
\mathbb T_P:=(\mathbb T_{\mathbb I})_P=\mathbb T\otimes_{\Lambda_F}\mathbb I_P,\qquad
\lambda_{\mathbb I_P}:=(\lambda_{\mathbb I})_P:\mathbb T_P\to \mathbb I_P .
\]
Thus $\mathbb I_P$ is a local domain with maximal ideal $P\mathbb I_P$ and residue field $K_P$, $\mathbb H_P=\mathbb H\otimes_{\mathbb T}\mathbb T_P$ is a finitely generated $\mathbb T_P$-module, $\lambda_{\mathbb I_P}$ is surjective, and its kernel is $J_P:=J\mathbb T_P$ (apply $\otimes_{\mathbb I}\mathbb I_P$ to the exact sequence $J\to\mathbb T_{\mathbb I}\to\mathbb I\to0$). Let
\[
\mathfrak q_P:=\ker(\lambda^F_P)\subset\mathbb T,\qquad
\mathfrak Q_P:=\lambda_{\mathbb I_P}^{-1}(P\mathbb I_P)\subset \mathbb T_P .
\]
Then $\mathfrak Q_P$ is a maximal ideal with $\mathbb T_P/\mathfrak Q_P\simeq K_P$, containing $P\mathbb T_P$, and the preimage of $\mathfrak Q_P$ in $\mathbb T$ is $\mathfrak q_P$ because $P\mathbb I_P\cap\mathbb I=P$. The image of $\mathfrak Q_P=\ker(\mathbb{T}_P\rightarrow K_P)$ in $\mathbb T_{\mu,P}$ is $\bar{\mathfrak a}_P$.

The map $\bar\rho_P:\mathbb H_{\mathbb I}\to H_\mu\otimes_\cO K_P$ is $\mathbb I$-linear for the $\mathbb I$-module structure on the target given by $c\mapsto c(P)$, and elements of $\mathbb I\setminus P$ act invertibly on the target, hence $\bar\rho_P$ extends uniquely to an $\mathbb I_P$-linear map $\bar\rho_P:\mathbb H_P\to H_\mu\otimes_\cO K_P$. It is equivariant for $\mathbb T_P$, acting on the target through $\mathbb T_P\to \mathbb T_P/P\mathbb T_P=\mathbb T\otimes_{\Lambda_F}K_P\to \mathbb T_{\mu,P}$, and it induces the isomorphism $\mathbb H_P\otimes_{\mathbb I_P}K_P=\mathbb H\otimes_{\Lambda_F}K_P\simeq H_\mu\otimes_\cO K_P$ of \cref{lem:rational-control}(2). Similarly $\mathbb L_{\mathbb I}$ extends uniquely to an $\mathbb I_P$-linear map $\mathbb L_{\mathbb I_P}:\mathbb H_P\to \mathbb I_P$, and $\mathbb L_{\mathcal K}(\bar z)=\mathbb L_{\mathbb I_P}(z)$ for $z\in \mathbb H_P$ with image $\bar z$ in $\mathbb H_P\otimes_{\mathbb I_P}\mathcal K=\mathbb H_{\mathcal K}$. For $z=x\otimes c\in \mathbb H_{\mathbb I}$, \eqref{eq:interp-M} gives $\mathbb L_{\mathbb I}(z)(P)=c(P)\,\phi_\mu(\mathbb L_\Lambda(x )) =\mathbb L_\mu(\bar\rho_P(z))$, where $\mathbb L_\mu$ is extended $K_P$-linearly. By linearity,
\begin{equation}\label{eq:interp-HP}
\mathbb L_{\mathbb I_P}(z)(P)=\mathbb L_\mu\bigl(\bar\rho_P(z)\bigr),\qquad z\in \mathbb H_P .
\end{equation}

\begin{lemma}\label{lem:local-arith}
Assume \eqref{eq:cond} and let $P\in\mathcal A$ be of weight $\mu$.
\begin{enumerate}
\item $\mathbb H_{\mathfrak q_P}$ is free of rank one over $\mathbb T_{\mathfrak q_P}$. Consequently $(\mathbb H\otimes_{\lambda^F}\mathbb I)_P\simeq \mathbb I_P$ and $(\overline{\mathbb H}{}^{\lambda^F}_{\mathbb I})_P\simeq \mathbb I_P$.
\item There is an idempotent $e_{\lambda^F,P}$ in the image of $\mathbb T_P$ in $\operatorname{End}_{\mathbb I_P}(\mathbb H_P)$ such that
\[
e_{\lambda^F,P}\mathbb H_P=\mathbb H_P[J_P]:=\{x\in \mathbb H_P:\ J_Px=0\}
\quad\text{and}\quad e_{\lambda^F,P}\mathbb H_P\simeq \mathbb I_P .
\]
Moreover the $\mathbb I_P$-torsion submodule of $\mathbb H_P$ is contained in $(1-e_{\lambda^F,P})\mathbb H_P$, the image of $e_{\lambda^F,P}$ in $\operatorname{End}_{\mathcal K}(\mathbb H_{\mathcal K})$ is $e_{\lambda^F}$, and $\bar\rho_P(e_{\lambda^F,P}z)=e_P\bar\rho_P(z)$ for $z\in \mathbb H_P$.
\item The natural map $e_{\lambda^F,P}\mathbb H_P\to \mathbb H_{\mathcal K}$ is injective, with image $(\overline{\mathbb H}{}^{\lambda^F}_{\mathbb I})_P$. Moreover $\eta_{\lambda^F}\not\subset P$. In particular $C_0^{\lambda^F}(\overline{\mathbb H}_{\mathbb I})_P=0$, i.e.\ $(\overline{\mathbb H}{}^{\lambda^F}_{\mathbb I})_P=(\overline{\mathbb H}_{\mathbb I,\lambda^F})_P$.
\item $\overline{\mathbb H}_{\mathbb I,\lambda^F}\neq0$, and $C_0^{\lambda^F}(\overline{\mathbb H}_{\mathbb I})$ is a finitely generated torsion $\mathbb I$-module whose support contains no point of $\mathcal A$.
\end{enumerate}
\end{lemma}

\begin{proof}
(1) By \cref{lem:finite-level}(2) and \cref{lem:mult-one}, $\dim_{K_P}\mathbb H\otimes_{\mathbb T,\lambda^F_P}K_P=1$. As
\[
\mathbb H\otimes_{\mathbb T,\lambda^F_P}K_P=(\mathbb H_{\mathfrak q_P}/\mathfrak q_P\mathbb H_{\mathfrak q_P})
\otimes_{\kappa(\mathfrak q_P),\lambda^F_P}K_P,
\]
the $\kappa(\mathfrak q_P)$-vector space $\mathbb H_{\mathfrak q_P}/\mathfrak q_P\mathbb H_{\mathfrak q_P}$ is one-dimensional. Choose $x\in\mathbb H_{\mathfrak q_P}$ whose image spans it, then Nakayama's lemma gives $\mathbb T_{\mathfrak q_P}x=\mathbb H_{\mathfrak q_P}$, thus gives a surjection $\mathbb T_{\mathfrak q_P}\twoheadrightarrow\mathbb H_{\mathfrak q_P}$, and its kernel is $\operatorname{Ann}_{\mathbb T_{\mathfrak q_P}}(x) =\operatorname{Ann}_{\mathbb T_{\mathfrak q_P}}(\mathbb H_{\mathfrak q_P}) =(\operatorname{Ann}_{\mathbb T}\mathbb H)_{\mathfrak q_P}=0$, hence $\mathbb H_{\mathfrak q_P}\simeq\mathbb T_{\mathfrak q_P}$. Next, $t\mapsto\lambda^F(t)$ maps $\mathbb T\setminus\mathfrak q_P$ into $\mathbb I_P^\times$, so $(\mathbb H\otimes_{\lambda^F}\mathbb I)_P=\mathbb H\otimes_{\mathbb T,\lambda^F}\mathbb I_P =\mathbb H_{\mathfrak q_P}\otimes_{\mathbb T_{\mathfrak q_P}}\mathbb I_P\simeq \mathbb I_P$. Finally, $\overline{\mathbb H}{}^{\lambda^F}_{\mathbb I}\simeq (\mathbb H\otimes_{\lambda^F}\mathbb I)/(\mathbb I\text{-torsion})$ by \eqref{eq:lattices}, so $(\overline{\mathbb H}{}^{\lambda^F}_{\mathbb I})_P\simeq (\mathbb H\otimes_{\lambda^F}\mathbb I)_P/(\mathbb I_P\text{-torsion}) \simeq \mathbb I_P$.

(2) We have $\mathbb H_P/J_P\mathbb H_P=\mathbb H_P\otimes_{\mathbb T_P,\lambda_{\mathbb I_P}}\mathbb I_P=\mathbb H\otimes_{\mathbb T,\lambda^F}\mathbb I_P \simeq \mathbb I_P$ by (1). Since $\lambda_{\mathbb I_P}(\mathbb T_P\setminus\mathfrak Q_P)\subset \mathbb I_P^\times$, the $\mathbb T_P$-module $\mathbb H_P/J_P\mathbb H_P$ is unchanged by localization at $\mathfrak Q_P$, and we obtain an exact sequence
\[
0\longrightarrow J_P(\mathbb H_P)_{\mathfrak Q_P}\longrightarrow (\mathbb H_P)_{\mathfrak Q_P}
\longrightarrow \mathbb I_P\longrightarrow0
\]
of $\mathbb I_P$-modules, which splits since $\mathbb I_P$ is free. Applying $\otimes_{\mathbb I_P}K_P$ gives $\dim_{K_P}(J_P(\mathbb H_P)_{\mathfrak Q_P}\otimes_{\mathbb I_P}K_P)+1= \dim_{K_P}((\mathbb H_P)_{\mathfrak Q_P}\otimes_{\mathbb I_P}K_P)$. Now $(\mathbb H_P)_{\mathfrak Q_P}\otimes_{\mathbb I_P}K_P=(\mathbb H_P\otimes_{\mathbb I_P}K_P)_{\mathfrak Q_P}$, and $\mathbb H_P\otimes_{\mathbb I_P}K_P\simeq H_\mu\otimes_\cO K_P$ is a $\mathbb T_P$-module through the surjection $\mathbb T_P\to \mathbb T_{\mu,P}$, under which $\mathfrak Q_P$ is the preimage of $\bar{\mathfrak a}_P$, hence $(\mathbb H_P\otimes_{\mathbb I_P}K_P)_{\mathfrak Q_P}$ is the localization of the $\mathbb T_{\mu,P}$-module $H_\mu\otimes_\cO K_P$ at $\bar{\mathfrak a}_P$, namely $V_P$, which is one-dimensional. Thus $J_P(\mathbb H_P)_{\mathfrak Q_P}\otimes_{\mathbb{I}_P} K_P=0$. By Nakayama's lemma, we know $J_P(\mathbb H_P)_{\mathfrak Q_P}=0$, so there is $h\in \mathbb T_P\setminus\mathfrak Q_P$ with $hJ_P\mathbb H_P=0$. Take $u:=\lambda_{\mathbb I_P}(h)\in \mathbb I_P^\times$, and let $e_{\lambda^F,P}$ be the image of $u^{-1}h$ in $\operatorname{End}_{\mathbb I_P}(\mathbb H_P)$.

We prove that $e_{\lambda^F,P}$ is an idempotent  with $e_{\lambda^F,P}\mathbb{H}_P=\mathbb{H}_P[J_P]$. Since $h-u\in J_P$, we have $h(h-u)\mathbb H_P\subset hJ_P\mathbb H_P=0$, so $e_{\lambda^F,P}^2=e_{\lambda^F,P}$. For $j\in J_P$, $je_{\lambda^F,P}\mathbb H_P=u^{-1}h\,j\mathbb H_P\subset u^{-1}hJ_P\mathbb H_P=0$, so $e_{\lambda^F,P}\mathbb H_P\subset \mathbb H_P[J_P]$. Conversely, if $x\in \mathbb H_P[J_P]$ then $hx=ux+(h-u)x=ux$, so $e_{\lambda^F,P}x=x$, thus $e_{\lambda^F,P}\mathbb H_P=\mathbb H_P[J_P]$. Moreover, the composite $e_{\lambda^F,P}\mathbb H_P\hookrightarrow \mathbb H_P\to \mathbb H_P/J_P\mathbb H_P$ is bijective: it is surjective because $x=e_{\lambda^F,P}x+u^{-1}(u-h)x\in e_{\lambda^F,P}\mathbb{H}_P + J_P\mathbb H_P$, and injective because $e_{\lambda^F,P}x\in J_P\mathbb H_P$ implies $e_{\lambda^F,P}x=e_{\lambda^F,P}(e_{\lambda^F,P}x)\in e_{\lambda^F,P}J_P\mathbb H_P=0$, hence $e_{\lambda^F,P}\mathbb H_P\simeq \mathbb{H}_P/J_P \mathbb{H}_P\cong \mathbb I_P$.

As $\mathbb H_P=e_{\lambda^F,P}\mathbb H_P\oplus(1-e_{\lambda^F,P})\mathbb H_P$ and $e_{\lambda^F,P}\mathbb H_P$ is torsion-free, the torsion submodule $(\mathbb H_P)_{\mathrm{tor}}$ satisfies $e_{\lambda^F,P}(\mathbb H_P)_{\mathrm{tor}}\subset(e_{\lambda^F,P}\mathbb H_P)_{\mathrm{tor}}=0$, i.e.\ $(\mathbb H_P)_{\mathrm{tor}}\subset(1-e_{\lambda^F,P})\mathbb H_P$.

Let $e_{\lambda^F,P}\otimes\mathcal K$ denote the image of $e_{\lambda^F,P}$ in $\operatorname{End}_{\mathcal K}(\mathbb H_{\mathcal K})$. It is an idempotent of $\mathbb T(\mathbb H_{\mathcal K})$. Since $\mathcal K$ is flat over $\mathbb I_P$ and $J_P$ is finitely generated, $(e_{\lambda^F,P}\otimes\mathcal K)\mathbb H_{\mathcal K}=\mathbb H_P[J_P]\otimes_{\mathbb I_P}\mathcal K =\mathbb H_{\mathcal K}[J]=\mathbb H_{\mathcal K}[\lambda^F]=e_{\lambda^F}\mathbb H_{\mathcal K}$. Two idempotents $e_1,e_2$ of a commutative algebra acting faithfully on $\mathbb H_{\mathcal K}$ with $e_1\mathbb H_{\mathcal K}=e_2\mathbb H_{\mathcal K}$ coincide, since $e_1=e_1^2=e_1e_2=e_2^2=e_2$. Hence $e_{\lambda^F,P}\otimes\mathcal K=e_{\lambda^F}$.

Similarly, let $\bar e_{\lambda^F,P}\in \mathbb T_{\mu,P}$ be the image of $u^{-1}h$, so that $\bar\rho_P(e_{\lambda^F,P}z)=\bar e_{\lambda^F,P}\bar\rho_P(z)$ for $z\in \mathbb H_P$. Under $\mathbb H_P\otimes_{\mathbb I_P}K_P\simeq H_\mu\otimes_\cO K_P$, the image of $\bar e_{\lambda^F,P}$ is the image of $e_{\lambda^F,P}\mathbb H_P\otimes_{\mathbb I_P}K_P$, which is one-dimensional because $e_{\lambda^F,P}\mathbb H_P\simeq \mathbb I_P$. As $e_{\lambda^F,P}J_P=0$, this one-dimensional space is killed by the image of $J$, which generates $\ker(\lambda^F_P:\mathbb T\otimes_{\Lambda_F}K_P\to K_P)$ (apply $\otimes_{\mathbb I}K_P$ to $J\to\mathbb T_{\mathbb I}\to\mathbb I\to0$), hence it is contained in, and therefore equal to, the one-dimensional space $V_P$. As above, $\bar e_{\lambda^F,P}=e_P$.

(3) The kernel of $\mathbb H_P\to \mathbb H_P\otimes_{\mathbb I_P}\mathcal K=\mathbb H_{\mathcal K}$ is $(\mathbb H_P)_{\mathrm{tor}}$, which lies in $(1-e_{\lambda^F,P})\mathbb H_P$ by (2). Moreover, the image of $\mathbb H_P$ in $\mathbb H_{\mathcal K}$ is $(\overline{\mathbb H}_{\mathbb I})_P$, and $e_{\lambda^F}\bar z$ is the image of $e_{\lambda^F,P}z$ for $z\in \mathbb H_P$ by (2), hence $(\overline{\mathbb H}{}^{\lambda^F}_{\mathbb I})_P=e_{\lambda^F}(\overline{\mathbb H}_{\mathbb I})_P$ is the image of $e_{\lambda^F,P}\mathbb H_P$. To prove $\eta_{\lambda^F}\not\subset P$, we first write $h=\tilde h\otimes s^{-1}$ with $\tilde h\in\mathbb T_{\mathbb I}$ and $s\in\mathbb I\setminus P$, so that $e_{\lambda^F,P}=u^{-1}h$ is the image of $\tilde h\otimes(us)^{-1}$. Take $a:=\lambda_{\mathbb I}(\tilde h)\in\mathbb I$. Applying $\lambda_{\mathbb I_P}$ gives $a/(us)=u^{-1}\lambda_{\mathbb I_P}(h)=1$, so $a=us$ is a unit of $\mathbb I_P$, hence $a\notin P\mathbb I_P\cap\mathbb I=P$. On the other hand, the image of $\tilde h$ in $\operatorname{End}_{\mathcal K}(\mathbb H_{\mathcal K})$ is $us\,(e_{\lambda^F,P}\otimes\mathcal K)=a\,e_{\lambda^F}$, so $a\in\eta_{\lambda^F}$ by \eqref{eq:eta}. Thus $\eta_{\lambda^F}\not\subset P$, and \eqref{eq:eta-ann} gives $C_0^{\lambda^F}(\overline{\mathbb H}_{\mathbb I})_P=0$.

(4) We know $(\overline{\mathbb H}_{\mathbb I,\lambda^F})_P=(\overline{\mathbb H}{}^{\lambda^F}_{\mathbb I})_P\simeq \mathbb I_P\neq0$ by (1) and (3), so $\overline{\mathbb H}_{\mathbb I,\lambda^F}\ne0$. As $\overline{\mathbb H}{}^{\lambda^F}_{\mathbb I}$ is torsion-free of rank one and $\mathbb I$ is noetherian, $C_0^{\lambda^F}(\overline{\mathbb H}_{\mathbb I})$ is finitely generated and torsion. Its support contains no point in $\mathcal A$ by (3).
\end{proof}

\begin{remark}\label{rem:local-arith}
\begin{enumerate}
\item By \cref{lem:local-arith}(1), $\mathbb H$ is free of rank one over $\mathbb T$ locally at $\mathfrak q_P$ for every $P\in\mathcal A$. Moreover $\mathbb T$ is unramified over $\Lambda_F$ at $\mathfrak q_P$, i.e.\ $\mathfrak q_P\mathbb T_{\mathfrak q_P}=P_{\mu_F}\mathbb T_{\mathfrak q_P}$. Indeed, $A_P:=\mathbb T_{\mathfrak q_P}/P_{\mu_F}\mathbb T_{\mathfrak q_P}$ is a localization of the finite $E$-algebra $\mathbb T\otimes_{\Lambda_F}E$, hence Artinian. On the other hand, by $\mathbb H_{\mathfrak q_P}\simeq\mathbb T_{\mathfrak q_P}$ and \cref{lem:rational-control}(2), $A_P$ acts faithfully on $(H_\mu\otimes_\cO E)_{\mathfrak q_P}$, where $\mathbb T$ acts semisimply (\cref{lem:finite-level}(1)). So $A_P$ is reduced, hence a field.
\item It is instructive to compare (1) with the classical case of elliptic modular forms, where Hida proved that the ordinary Hecke algebra is \'etale over the weight algebra $\Z_p[[X]]$ at arithmetic points of weight $k\ge2$ \cite[Corollary~1.4]{Hid86}. In that case $\ell_0=0$ and the ordinary Hecke algebra is finite and flat over $\Z_p[[X]]$, so \'etaleness amounts to unramifiedness, for which an argument as in (1) applies. In our setting $\ell_0=n-1>0$, and as in \cite[Corollary~6.24]{KT17}, one can show that the finitely generated $\Lambda_F$-module $\mathbb T$ is torsion. For $\GL_2$ over an imaginary quadratic field ($\ell_0=1$), Hida showed that its support is purely of codimension one \cite[Theorems~5.2 and 6.2]{Hid94}. In general, this codimension of support is expected to be $\ell_0$. This is Hida's non-abelian Leopoldt conjecture \cite{Hida98}, see also \cite[Conjecture~7.2]{KT17}, \cite[Section~7.4]{TU24}, \cite[Section~1.3]{TU26}.
\end{enumerate}
\end{remark}

\begin{corollary}
	
	\label{cor:specialization}
Assume \eqref{eq:cond}. Let $P\in\mathcal A$ be of weight $\mu$.
\begin{enumerate}
\item If $x\in \mathbb H_{\mathbb I}$ satisfies $e_{\lambda^F}\bar x=0$, then $e_P\bar\rho_P(x)=0$, hence there is a well defined map
\[
\mathrm{sp}_P:\overline{\mathbb H}{}^{\lambda^F}_{\mathbb I}\longrightarrow
e_P\bigl(\overline H_\mu\otimes_\cO\cO_P\bigr),\qquad
e_{\lambda^F}\bar x\longmapsto e_P\bar\rho_P(x),
\]
satisfying $\mathrm{sp}_P(cy)=c(P)\,\mathrm{sp}_P(y)$ for $c\in\mathbb I$.
\item For $y\in\overline{\mathbb H}{}^{\lambda^F}_{\mathbb I}$, $\mathbb L_{\mathcal K}(y)\in\mathbb I_P$ and $\mathbb L_{\mathcal K}(y)(P)=\mathbb L_\mu\bigl(\mathrm{sp}_P(y)\bigr)$, where $\mathbb L_\mu$ is extended $K_P$-linearly.
\end{enumerate}
\end{corollary}

\begin{proof}
We use the idempotent $e_{\lambda^F,P}$ of \cref{lem:local-arith}(2), and view elements of $\mathbb H_{\mathbb I}$ in $\mathbb H_P$.

(1) For $x\in \mathbb H_{\mathbb I}$, the image of $e_{\lambda^F,P}x\in e_{\lambda^F,P}\mathbb H_P$ in $\mathbb H_{\mathcal K}$ is $e_{\lambda^F}\bar x$ by \cref{lem:local-arith}(2). If $e_{\lambda^F}\bar x=0$, then $e_{\lambda^F,P}x=0$ by \cref{lem:local-arith}(3), so $e_P\bar\rho_P(x)=\bar\rho_P(e_{\lambda^F,P}x)=0$, thus $\mathrm{sp}_P$ is well-defined. 

(2) Write $y=e_{\lambda^F}\bar x$ with $x\in \mathbb H_{\mathbb I}$. Then $\mathbb L_{\mathcal K}(y)=\mathbb L_{\mathbb I_P}(e_{\lambda^F,P}x\in \mathbb H_P)\in\mathbb I_P$, and by \eqref{eq:interp-HP} and \cref{lem:local-arith}(2),
$
\mathbb L_{\mathcal K}(y)(P)=\mathbb L_\mu\bigl(\bar\rho_P(e_{\lambda^F,P}x)\bigr)
=\mathbb L_\mu\bigl(e_P\bar\rho_P(x)\bigr)
=\mathbb L_\mu\bigl(\mathrm{sp}_P(y)\bigr). 
$
\end{proof}

\subsection{Construction of the $p$-adic $L$-function}\label{subsec:construction}

We keep the notation above.

\subsubsection{Congruence numbers and the control defect}

Let $P\in\mathcal A$ be of weight $\mu$ and assume \eqref{eq:cond}. Recall the line $V_P=(H_\mu\otimes_\cO K_P)[\lambda^F_P]$ and the idempotent $e_P$ of \cref{subsub:classical}, and define
\[
L_P:=(\overline H_\mu\otimes_\cO\cO_P)\cap V_P,\qquad
L^P:=e_P\bigl(\overline H_\mu\otimes_\cO\cO_P\bigr),\qquad
L^P_{\mathrm{ctl}}:=e_P\bigl(\overline H_\mu^{\mathrm{ctl}}\otimes_\cO\cO_P\bigr),
\]
where $\overline H_\mu^{\mathrm{ctl}}$ is the image of $\rho_\mu(\mathbb H)$ in $\overline H_\mu$. These are nonzero finitely generated $\cO_P$-submodules of $V_P$, hence free of rank one. To compare these lattices, we define $f_P\in\cO_P\setminus\{0\}$ and a nonzero ideal $\mathfrak d_P\subset\cO_P$ by
\[
L^P=f_P^{-1}L_P,\qquad L^P_{\mathrm{ctl}}=\mathfrak d_P\,L^P .
\]
Here $f_P$ is well defined up to $\cO_P^\times$, and $C_0^{\lambda^F_P}(\overline H_\mu):=L^P/L_P\simeq\cO_P/(f_P)$ is the congruence module of $\overline H_\mu\otimes_\cO\cO_P$ with respect to $\lambda^F_P$, hence $f_P$ generates the Fitting ideal and is the so-called congruence number. $\mathfrak d_P$ measures the failure of the control map in \cref{cor:specialization} to be surjective. 

Note that $L_P=(\overline H_\mu\otimes_\cO\cO_P)[\lambda^F_P\otimes\cO_P]$.
 Since $\Pi_P$ is cuspidal, \cite[Theorem~4.2]{NT16} and strong multiplicity one identify the $\lambda^F_P$-eigenspace of $eH^{t_F}_c(Y^F(1,1),V_{\mu_F}(\IC))_{\mathfrak m}$ with the $\Pi_{P,f}^U$-isotypic part of the cuspidal cohomology, hence $L_P$ is the lattice $eH^{t_F}_{\mathrm{cusp}}(Y^F(1,1),V_{\mu_F}(\cO_P))[\Pi_{P,f}^U]$ of \cref{subsection:EichlerShimura}, where the coefficient ring there is taken to be $\cO_P$ (see the convention at the beginning of \cref{subsection:EichlerShimura}). We let $\delta_P:=\xi_{\Pi_P}$ be its generator and $\Omega_{t_F,P}:=\Omega_{t_F,\Pi_P}$ the corresponding integral period, so that $\delta^{t_F}(\phi^{\ord}_{\Pi_P})=\Omega_{t_F,P}\,\delta_P$, where the test vector $\phi^{\ord}_{\Pi_P}$ is well-defined since $c((\Pi_P)_w)=v_w(\mathfrak n)$ for $w\nmid p$ by \eqref{eq:cond}. Thus $\Omega_{t_F,P}$ is the period of \cref{subsection:EichlerShimura}, well defined up to $\cO_P^\times$.

\begin{lemma}\label{lem:defect}
Let $P\in\mathcal A$ be of weight $\mu$ and assume \eqref{eq:cond}.
\begin{enumerate}
\item $\operatorname{length}_{\cO_P}(\cO_P/\mathfrak d_P)\le \operatorname{length}_{\cO_P}\bigl(\operatorname{coker}(\rho_\mu)\otimes_\cO\cO_P\bigr)$.
\item $\mathfrak d_P=\cO_P$ if $\rho_\mu$ is surjective, which holds if $H^q(F^\bullet_{\mathfrak m})=0$ for $q>t_F$.
\end{enumerate}
\end{lemma}

\begin{proof}
$e_P$ induces a surjection $(\overline H_\mu/\overline H_\mu^{\mathrm{ctl}})\otimes_\cO\cO_P \twoheadrightarrow L^P/L^P_{\mathrm{ctl}}\simeq\cO_P/\mathfrak d_P$. Note that $\overline H_\mu/\overline H^{\mathrm{ctl}}_\mu$ is a quotient of $\operatorname{coker}(\rho_\mu)$, since $H_\mu\to\overline H_\mu$ is surjective and maps $\rho_\mu(\mathbb H)$ onto $\overline H^{\mathrm{ctl}}_\mu$, thus (1) follows. The last assertion of (2) follows from \cref{lem:top-degree}(1).
\end{proof}

\subsubsection{The $p$-adic $L$-function and defect}

We define
\[
\mathfrak L_p:=\mathbb L_{\mathcal K}\bigl(\overline{\mathbb H}{}^{\lambda^F}_{\mathbb I}\bigr)\subset\mathcal K,
\]
which is a finitely generated $\mathbb I$-submodule of $\mathcal K$ and will serve as our $p$-adic $L$-function.

\begin{theorem}\label{thm:padicL-ideal}
Assume that $p>n+1$ splits in $F$, that \eqref{eq:split} and \eqref{eq:cond} hold, and that $\mathfrak m$ is non-Eisenstein. Then for every $P\in\mathcal A$ such that $P|_\Lambda=\phi_\mu$, we have $\mathfrak L_p\subset\mathbb I_P$, and the $\cO_P$-submodule $\mathfrak L_p(P)$ of $K_P$ is
\[
\mathfrak L_p(P)=\mathfrak d_P\cdot
p^n\Delta_\mu\,\mathcal E_p(\Pi_P)\,
\frac{\operatorname*{Res}_{s=1}L^{\mathrm{imp}}(\Pi_P,\mathrm{As},s)}
{\Omega_{t_F,P}\,f_P}\cdot\cO_P .
\]
Here $\Delta_\mu=\prod_{1\le i<j\le n}(\mu_i-\mu_j+j-i)!$. Moreover, if \eqref{eq:Van} holds for one dominant weight, then $\mathfrak d_P=\cO_P$ for every $P\in\mathcal A$.
\end{theorem}

\begin{proof}
Let $P\in\mathcal A$. By \cref{cor:specialization}(2), $\mathfrak L_p\subset\mathbb I_P$ and
\[
\mathfrak L_p(P)=\cO_P\cdot\mathbb L_\mu\bigl(\mathrm{sp}_P(\overline{\mathbb H}{}^{\lambda^F}_{\mathbb I})\bigr)
=\mathbb L_\mu\bigl(\cO_P\cdot\mathrm{sp}_P(\overline{\mathbb H}{}^{\lambda^F}_{\mathbb I})\bigr).
\]
By \cref{cor:specialization}(1) and the definition of $\bar\rho_P$,
\[
\cO_P\cdot\mathrm{sp}_P(\overline{\mathbb H}{}^{\lambda^F}_{\mathbb I})
=e_P(\cO_P\cdot\bar\rho_P(\mathbb H_{\mathbb I}))
=e_P(\overline H_\mu^{\mathrm{ctl}}\otimes_\cO\cO_P)=L^P_{\mathrm{ctl}}
=\mathfrak d_Pf_P^{-1}\cO_P\,\delta_P .
\]
It remains to compute $\mathbb L_\mu(\delta_P)$. If $\Pi_P$ is not distinguished then the formula is trivial. Suppose that $\Pi_P$ is distinguished. Then $L(\Pi_P,\mathrm{As},s)$, hence $L(\Pi_P\times\Pi_P^c,s)$, has a pole at $s=1$, thus $\Pi_P$ is conjugate self-dual. By \cref{prop:cohomological-Asai}, we have
\[
\mathbb L_\mu(\delta_P)=\Omega_{t_F,P}^{-1}\mathbb L_\mu(\delta^{t_F}(\phi^{\ord}_{\Pi_P}))
=\frac{C_{\mathrm{As}}A_\mu\mathcal E_p(\Pi_P)\operatorname*{Res}_{s=1}L^{\mathrm{imp}}(\Pi_P,\mathrm{As},s)}{\Omega_{t_F,P}}.
\]
Since $p$ is odd and prime to $D_FN_{\mathfrak n}$, the constant $C_{\mathrm{As}}$ of \cref{prop:cohomological-Asai} lies in $p^n\cO_P^\times$, and $A_\mu=\pm\Delta_\mu$, which gives the formula. Under \eqref{eq:Van}, $\rho_\mu$ is surjective by \cref{prop:exactcontrol} thus $\mathfrak d_P=\cO_P$ by \cref{lem:defect}(2).
\end{proof}

\begin{remark}\label{rem:padicL-ideal}
In our setting only the lattice $\overline{\mathbb H}{}^{\lambda^F}_{\mathbb I}$ is canonical, and hence so is the ideal $\mathfrak L_p$, which depends only on $\lambda^F$, $\mathbb H$ and $\mathbb L_\Lambda$. When $\mathfrak L_p$ is principal, for instance when $\overline{\mathbb H}{}^{\lambda^F}_{\mathbb I}$ is free of rank one over $\mathbb I$, the $p$-adic $L$-function is given by an element of $\mathcal K$, but this element depends on the choice of a generator and is only unique up to $\mathbb I^\times$, see \cref{thm:padicL}. The same ambiguity already occurs in Hida's Rankin--Selberg construction \cite{Hid88AIF}. There the $\Lambda$-adic eigenform is canonically normalized by its $q$-expansion (which does not exist in our setting), so that the $p$-adic $L$-function is a canonical element of the fraction field of $\mathbb I$, but an element of $\mathbb I$ is obtained only after multiplying by a generator of the congruence ideal of the family, which is unique up to $\mathbb I^\times$.\end{remark}

\subsubsection{The principal case}
In an analogous setting, the following condition is proved in \cite[Theorem~13]{TU24} under the usual assumptions for the Calegari--Geraghty patching method \cite{CG18}:
\begin{equation}\label{eq:free}
\mathbb H\ \text{is free of rank one over }\mathbb T.
\tag{$\mathrm{Fr}_{\mathfrak m}$}
\end{equation}
The same argument may apply here, but our tame level is mirahoric rather than Iwahori, and the corresponding deformation problem mixes minimal deformations in the sense of \cite{CHT08} with unrestricted ones. In general, the dimensions attached to these two kinds of deformation problems differ, so that the argument based on the Auslander--Buchsbaum formula in \cite{TU24,Cai21} (and also in \cite{KT17} where no ramifications are supposed)  does not apply directly. We hope to come back to this condition in our setting in the future. We also consider the weaker condition
\begin{equation}\label{eq:free-lambda}
\overline{\mathbb H}{}^{\lambda^F}_{\mathbb I}\ \text{is free of rank one over }\mathbb I.
\tag{$\mathrm{Fr}^{\lambda^F}$}
\end{equation}
Then \eqref{eq:free} implies \eqref{eq:free-lambda}, and in that case $\overline{\mathbb H}{}^{\lambda^F}_{\mathbb I}=\mathbb H\otimes_{\lambda^F}\mathbb I$ by \eqref{eq:lattices} and $\mathfrak L_p$ is principal.

\begin{corollary}\label{thm:padicL}
In the situation of \cref{thm:padicL-ideal}, assume \eqref{eq:free-lambda}, let $y_0$ be a generator of $\overline{\mathbb H}{}^{\lambda^F}_{\mathbb I}$, and let $\mathbb L^{(p)}:=\mathbb L_{\mathcal K}(y_0)$. Then $\mathfrak L_p=\mathbb I\,\mathbb L^{(p)}$, and for every $P\in\mathcal A$ of weight $\mu$ one has $\mathbb L^{(p)}\in\mathbb I_P$ and
\[
\bigl(\mathbb L^{(p)}(P)\bigr)=\mathfrak d_P\cdot
p^n\Delta_\mu\,\mathcal E_p(\Pi_P)\,
\frac{\operatorname*{Res}_{s=1}L^{\mathrm{imp}}(\Pi_P,\mathrm{As},s)}
{\Omega_{t_F,P}\,f_P}\cdot\cO_P .
\]
\end{corollary}

\begin{proof}
This follows from $\mathfrak L_p=\mathbb L_{\mathcal K}(\mathbb Iy_0)$ and \cref{thm:padicL-ideal}. 
\end{proof}

\section{A twisted adjoint $p$-adic $L$-function for unitary groups}\label{section:unitary}

As an application, we construct a twisted adjoint $p$-adic $L$-function for the Geraghty--Hida families \cite{Ger19} on definite unitary groups.

\subsection{Geraghty--Hida families}\label{subsection:GH}

Let $G$ be the definite unitary group over $\Q$ attached to an $n$-dimensional Hermitian space over $F$, so that
\[
G(R)=\{g\in M_n(F)\otimes_\Q R:\ g^\dagger g=1\}
\]
for every $\Q$-algebra $R$, where $\dagger$ is an involution whose restriction to $F$ is complex conjugation. Then $G$ is an outer form of $\GL_n$ and $G\times_\Q F\simeq\GL_{n/F}$. We assume that $n=2m+1$ is odd. Then $\dagger$ can be chosen so that $G(\R)\simeq U_n(\R)$ is compact and $G$ is quasi-split at every finite place \cite[Section~2.1]{Ger19}, and we fix such a choice (see \cref{rem:parity} for the case of even $n$). For every prime $\ell$ split in $F$ we fix an isomorphism $G(\Q_\ell)\simeq\GL_n(\Q_\ell)$ identifying $G(\Z_\ell)$ with $\GL_n(\Z_\ell)$, which applies in particular to $\ell=p$. For a prime $q$ which does not split in $F$, we write $G(\Z_q)$ for a fixed hyperspecial maximal compact subgroup of $G(\Q_q)$ if $q$ is inert, and for a fixed special maximal compact subgroup \cite[\S3.5]{Tit79} if $q$ is ramified in $F$. In the latter case $G(\Q_q)$ is quasi-split but not unramified.

\begin{remark}\label{rem:parity}
The assumption that $n$ is odd and $F$ is imaginary quadratic is mainly for simplifying the notations. For even $n$, the residue at $s=1$ of $L(\Pi^F,\mathrm{As}^-,s)$ is computed by the Flicker--Rallis period twisted by the character $\alpha\circ\det$, see for example \cite[Theorem~6.6]{Ricoul25}, thus all the results apart from \cref{section:unitary} can be obtained analogously for $n$ even. For $n\equiv 0 \mod 4$, the results in \cref{section:unitary} can also apply. However, for $n\equiv2\pmod 4$, $G$ has to be non-quasi-split at some finite place \cite[Lemma~I.7.1]{HT01}, and this would introduce a local factor at that place which we do not compute here. Similarly, the arguments of this paper extend to CM fields under the analogous splitting assumptions at $p$, but we focus on this case to simplify the notations.
\end{remark}

We fix a tame level $K^p=\prod_{q\ne p}K_q$, and let $S_G$ be the finite set of primes $q\neq p$ with $K_q\neq G(\Z_q)$. We assume that every $q\in S_G$ splits in $F$, say $q=ww^c$, and that $K_q=K(q^{c_q})$ is the mirahoric subgroup of \cref{subsection:newform} under the fixed isomorphism $G(\Q_q)\simeq\GL_n(\Q_q)$. Let
\[
\mathfrak n=\prod_{q=ww^c\in S_G}(ww^c)^{c_q}.
\]
This ideal of $\cO_F$ satisfies \eqref{eq:split}, and on $G^F$ we use the level $K(\mathfrak n)$ of \cref{subsection:EichlerShimura}. For $r\ge1$ let $K_r=K^pI_p(r,r)$, where $I_p(r,r)$ is the subgroup of \cref{subsection:Hecke}.

For a dominant weight $\mu\in\Z^n$ let $V_\mu(\cO)=\operatorname{Ind}_{B_n}^{\GL_n}(w_0\mu)(\cO)$ as in \cite[Definition~2.1]{Ger19}. The set $Y_G(K_r)=G(\Q)\backslash G(\IA_\Q^\infty)/K_r$ is finite, and $H^0(Y_G(K_r),V_\mu(\cO))$ is the space of algebraic automorphic forms of weight $\mu$ and level $K_r$. Let $\mathbb T_{G,\mu,r}$ be the $\cO$-subalgebra of $\operatorname{End}_\cO H^0(Y_G(K_r),V_\mu(\cO))$ generated by the operators $T_{v,i}$ and $T_{v,n}^{-1}$ at the split primes $v\notin S_G\cup\{p\}$, and by the operators $\mathbf U^{j}_{G,p,\mu}=(w_0\mu)(\alpha^{(j)}_{p})^{-1}[K_r\alpha^{(j)}_{p}K_r]$, where $\alpha^{(j)}_{p}=\operatorname{diag}(p1_j,1_{n-j})\in\GL_n(\Q_p)\simeq G(\Q_p)$, and the diamond operators $\langle u\rangle$ at $p$ \cite[Definitions~2.8 and 2.11]{Ger19}. Note that the scalar factor in $\mathbf U^{j}_{G,p,\mu}$ ensures that it preserves the integral structure as we discussed for \eqref{equation:modified-action}. Let $\mathbf U_{G,p,\mu}=\prod_{j=1}^n\mathbf U^{j}_{G,p,\mu}$, and let $e=\lim_k\mathbf U_{G,p,\mu}^{k!}$ be the ordinary projector, and let $\mathbb T^{\ord}_{G,\mu,r}$ be the image of $\mathbb T_{G,\mu,r}$ in $\operatorname{End}_\cO\bigl(eH^0(Y_G(K_r),V_\mu(\cO))\bigr)$. We define the big ordinary Hecke algebra of $G$ by
\[
\mathbf h:=\varprojlim_r\mathbb T^{\ord}_{G,0,r}.
\]
Via the diamond operators, $\mathbf h$ is an algebra over $\Lambda=\cO[[T_n^1]]$, where as in \cref{subsection:Hecke} we let $[u]$ act by $\langle u^{-1}\rangle$, and we write $\iota_G:\Lambda\to\mathbf h$ for the structure map. By \cite[Corollary~2.21]{Ger19}, $\mathbf h$ is finite over $\Lambda$. By \cite[Lemma~2.17 and Proposition~2.22]{Ger19}, for every dominant $\mu$ there is an isomorphism $\mathbf h\simeq\varprojlim_r\mathbb T^{\ord}_{G,\mu,r}$, which is Hecke-equivariant up to the twisting relations at $p$ of loc.\ cit. We define arithmetic points of $\Lambda$-algebras and the maps $\phi_\mu$ as in \cref{subsub:family}.

\subsection{Stable base change}\label{subsection:base change}

In this subsection, $\Pi$ is a cuspidal automorphic representation of $G(\IA_\Q)$.

\subsubsection{$L$-groups}

The $L$-group of $G$ is ${}^LG=\GL_n(\IC)\rtimes\mathrm{Gal}(F/\Q)$, where the non-trivial element $\sigma$ acts by $g\mapsto\Phi\,{}^tg^{-1}\Phi^{-1}$ with $\Phi=\mathrm{antidiag}((-1)^{n-1},\ldots,-1,1)$. The $L$-group of $G^F=\mathrm{Res}_{F/\Q}\GL_{n/F}$ is ${}^LG^F=(\GL_n(\IC)\times\GL_n(\IC))\rtimes\mathrm{Gal}(F/\Q)$, where $\sigma$ swaps the two factors. Stable base change is the transfer attached to the $L$-morphism
\[
\mathrm{SBC}:{}^LG\longrightarrow{}^LG^F,\qquad
g\rtimes1\mapsto(g,{}^tg^{-1})\rtimes1,\quad
I_n\rtimes\sigma\mapsto(\Phi,\Phi^{-1})\rtimes\sigma .
\]

\subsubsection{Local stable base change}

Let $v$ be a place of $\Q$. If $v$ splits in $F$, we set $\mathrm{SBC}(\Pi_v)=\Pi_v\boxtimes\Pi_v^\vee$. If $v$ does not split, $\mathrm{SBC}(\Pi_v)$ is the irreducible admissible representation of $\GL_n(F_v)$ with $L$-parameter $\mathrm{SBC}\circ\phi_{\Pi_v}$, where $\phi_{\Pi_v}:\mathcal L_{\Q_v}\to{}^LG$ is the $L$-parameter of $\Pi_v$ and $\mathcal L_{\Q_v}$ is the Weil--Deligne group of $\Q_v$. If $v$ is inert and $\Pi_v$ is $G(\Z_v)$-spherical, the stable base change can be described in terms of Satake parameters as follows \cite{Min07}. In this case, $\Pi_v$ corresponds to an $m$-tuple $(\chi_1,\ldots,\chi_m)$ of unramified characters of $F_v^\times$, up to the action of the Weyl group, and its Satake parameter is the conjugacy class of
\[
\mathrm{diag}\bigl(\chi_1(\varpi_{F_v})^{1/2},\ldots,\chi_m(\varpi_{F_v})^{1/2},1,
\chi_m(\varpi_{F_v})^{-1/2},\ldots,\chi_1(\varpi_{F_v})^{-1/2}\bigr)\rtimes\sigma
\in{}^LG .
\]
Then $\mathrm{SBC}(\Pi_v)$ is the spherical representation of $\GL_n(F_v)$ with Satake parameter
\[
\mathrm{diag}\bigl(\chi_1(\varpi_{F_v}),\ldots,\chi_m(\varpi_{F_v}),1,
\chi_m(\varpi_{F_v})^{-1},\ldots,\chi_1(\varpi_{F_v})^{-1}\bigr)\in\GL_n(\IC).
\]
If $v$ is ramified in $F$, we use the following standard lemma. We include a short proof for lack of a convenient reference.

\begin{lemma}\label{lem:ramified-unramified}
Let $q$ be a prime ramified in $F$, and let $\pi$ be an irreducible admissible $G(\Z_q)$-spherical representation of $G(\Q_q)$. Then $\mathrm{SBC}(\pi)$ is unramified.
\end{lemma}

\begin{proof}
Since $G(\Z_q)$ is special, $\pi$ is the spherical Langlands quotient of a principal series $\operatorname{Ind}_{P_0}^G(\chi)$ with $\chi=(\chi_1,\ldots,\chi_m,\eta)$ trivial on $T(\Q_q)\cap G(\Z_q)$ \cite[\S IV]{Car79}, where $T(\Q_q)\simeq(F_q^\times)^m\times U(1)(\Q_q)$. By \cite[\S1.6]{KMSW14}, $\mathrm{SBC}(\phi_\pi)|_{W_{F_q}}$ is the sum of the characters $\chi_i$, $(\chi_i\circ c)^{-1}$ and $z\mapsto\eta(z/\bar z)$, with trivial monodromy. These characters are unramified, since $\eta$ is trivial on $\{z/\bar z:\ z\in\cO_{F_q}^\times\}$, thus $\mathrm{SBC}(\pi)$ is unramified by the local Langlands correspondence for $\GL_n(F_q)$.
\end{proof}

An automorphic representation $\Pi^F$ of $\GL_n(\IA_F)$ is called a base change of $\Pi$ if $\Pi^F_\ell\simeq\mathrm{SBC}(\Pi_\ell)$ for every finite place $\ell$ of $\Q$. As in \cite[Remark~1.2.3]{DZ24}, we freely use the results of \cite{Mok15,KMSW14} on automorphic representations of unitary groups, including the local Langlands correspondence for the groups $G(\Q_q)$ and its standard properties \cite[\S1.6]{KMSW14}. The following theorem is the simple generic case of the endoscopic classification for unitary groups \cite[Theorem~1.5.2]{Mok15}, \cite[Theorem~1.7.1]{KMSW14}, see also Shin's result \cite[Theorem~A.1]{Gol14}. The base change of \cite{Lab11} used in \cite{Ger19} requires the totally real field to be different from $\Q$, so it does not apply in our setting.

\begin{theorem}\label{thm:stable-base-change}
Let $\Pi$ be an automorphic representation of $G(\IA_\Q)$ whose global Arthur parameter $\psi_\Pi$ is simple generic.
\begin{enumerate}
\item There is a unique conjugate self-dual cuspidal automorphic representation $\Pi^F=\mathrm{SBC}(\Pi)$ of $\GL_n(\IA_F)$ underlying $\psi_\Pi$.
\item The local Langlands parameters of $\Pi^F$ are the stable base change of those of $\Pi$.
\item If $\Pi$ is cohomological of weight $\mu$, then $\Pi^F$ is cohomological of weight $\mu_F=(\mu,\mu^\vee)$.
\end{enumerate}
\end{theorem}

In what follows, we only apply \cref{thm:stable-base-change} to cohomological representations in a non-Eisenstein localization. Their parameters are simple generic by \cref{lem:stable-localization}(1) below.

\subsubsection{Asai $L$-functions}

For a unitary cuspidal automorphic representation $\Pi^F$ of $\GL_n(\IA_F)$ one has $L(\Pi^F\times(\Pi^F)^\sigma,s)=L(\Pi^F,\mathrm{As}^+,s)\,L(\Pi^F,\mathrm{As}^-,s)$. Since $n$ is odd, one has \cite[Paragraph~6.4.2]{HZ19}
\[
\mathrm{As}^+\circ\mathrm{SBC}=(\mathrm{Ad}\otimes\alpha)\oplus\mathbf 1,\qquad
\mathrm{As}^-\circ\mathrm{SBC}=\mathrm{Ad}\oplus\alpha,
\]
and we write $\mathrm{As}=\mathrm{As}^+$. Let $\Pi$ have simple generic parameter and let $\Pi^F=\mathrm{SBC}(\Pi)$. Then $L(\Pi^F,\mathrm{As},s)=\zeta_\Q(s)\,L(\Pi,\mathrm{Ad}\otimes\alpha,s)$. The same identity holds for the imprimitive $L$-functions, with primitive factors at $p$ as in \cref{section:2}. Indeed, at $p$ it holds by the definition of $L(\pi,\mathrm{Ad},s)$. At the primes $q\neq p$ where $\Pi^F$ is ramified, which split in $F$ by \eqref{eq:split}, write $q=ww^c$. Then one has $\Pi^F_w\simeq\Pi_q$, $\Pi^F_{w^c}\simeq\Pi_q^\vee$ and $\alpha_q=1$, so
\[
L_q^{\mathrm{imp}}(\Pi^F,\mathrm{As},s)
=L^{\mathrm{imp}}(\Pi_q\times\Pi_q^\vee,s)
=\zeta_q(s)\,L_q^{\mathrm{imp}}(\Pi,\mathrm{Ad}\otimes\alpha,s).
\]
Thus the formula holds for imprimitive $L$-functions. Since $\operatorname{Res}_{s=1}\zeta_\Q(s)=1$, we obtain
\begin{equation}\label{eq:decompositionAsai}
\operatorname*{Res}_{s=1}L^{\mathrm{imp}}(\Pi^F,\mathrm{As},s)
=L^{\mathrm{imp}}(\Pi,\mathrm{Ad}\otimes\alpha,1).
\end{equation}

Let $\xi^F$ be the ordinary refinement of $\Pi^F$ at $p$ and $\xi$ the corresponding refinement of $\Pi$. By \cref{cor:Euler-factor}, $\mathcal E_p(\Pi^F)=c_{\Pi^F}\,\mathcal E_p^{\mathrm{As}}(\Pi^F,\xi^F)$ with $c_{\Pi^F}\in\{\pm1\}$. As $\alpha_p=1$, we know
\begin{equation}\label{eq:CPR}
\mathcal E_p(\Pi^F)=c_{\Pi^F}(1-p^{-1})\,\mathcal E_p^{\mathrm{Ad}\otimes\alpha}(\Pi),
\end{equation}
where, with $\xi_1,\ldots,\xi_n$ as in \cref{cor:Euler-factor},
\[
\mathcal E_p^{\mathrm{Ad}\otimes\alpha}(\Pi):=\frac{1}{L(1,\Pi_p,\mathrm{Ad})}
\prod_{1\leq i<j\leq n}\gamma\bigl(1,|\cdot|_p^{\,j-i}\xi_i\xi_j^{-1},\psi\bigr)^{-1}
\]
is the Coates--Perrin-Riou modifying factor of $\mathrm{Ad}(\Pi)\otimes\alpha$ attached to $\xi$.

Let $C_{\mathrm{Ad}}:=(1-p^{-1})C_{\mathrm{As}}$, with $C_{\mathrm{As}}$ as in \cref{prop:cohomological-Asai}. Then \eqref{eq:decompositionAsai} and \eqref{eq:CPR} give
\begin{equation}\label{eq:As-Ad}
C_{\mathrm{As}}\,\mathcal E_p(\Pi^F)\operatorname*{Res}_{s=1}L^{\mathrm{imp}}(\Pi^F,\mathrm{As},s)
=c_{\Pi^F}\,C_{\mathrm{Ad}}\,\mathcal E_p^{\mathrm{Ad}\otimes\alpha}(\Pi)\,
L^{\mathrm{imp}}(\Pi,\mathrm{Ad}\otimes\alpha,1).
\end{equation}
Thus, by \cref{prop:cohomological-Asai}, the Asai interpolation formula for $\Pi^F$ becomes a formula for the twisted adjoint value of $\Pi$ whenever $\Pi^F$ satisfies \eqref{eq:split}. This motivates us to study the stable base change of a Hida family of $G$, which is the main subject of the following subsection.

\subsection{Hecke algebras and stable base change}

In this subsection, we construct a stable base change from the localized big ordinary Hecke algebra of $G^F$ to that of $G$. This is done in three steps. First, we define a morphism between the abstract Hecke algebras generated by the operators at the split places and at $p$, using the base change identities at these places. We then show that after localization the operators at the split places and at $p$ already generate the big Hecke algebra of $G^F$. Finally, we check that the abstract morphism descends to the localized big Hecke algebras. The strategy is adapted from \cite[\S6.2.6]{Ricoul25}.

\subsubsection{Abstract Hecke algebras}\label{subsub:abstractHecke}

We first recall the abstract Hecke algebras that we need. We denote by $S_{\Q,s}$ the set of primes which are split in $F$, and by $S_{F,s}$ the set of places of $F$ above them. Note that the set $S_{F,s}$ has density one. For each $v\in S_{\Q,s}$, we fix an isomorphism $F\otimes_\Q\Q_v\simeq F_{w_v}\times F_{w_v^\sigma}$. Let $K_f=\prod_vK_{f,v}$ be an open compact subgroup of $G(\IA_\Q^\infty)$ such that $K_{f,v}\subset K_v=G(\Z_v)$ for all $v$, and let $S_G$ be the set of primes $v\neq p$ such that $K_{f,v}\neq K_v$.

Let $\mathcal H_p(K_p;\cO)$ be the commutative $\cO$-algebra generated by the operators $\mathbf U^{i}_{G,p}$ $(1\le i\le n)$, $(\mathbf U^{n}_{G,p})^{-1}$ and the diamond operators. Although Geraghty does not include $(\mathbf U^{n}_{G,p})^{-1}$ among the generators \cite[Definition~2.11]{Ger19}, adjoining it is harmless for our purposes, since $\mathbf U^{n}_{G,p}$ acts invertibly on the ordinary part. For a split prime $v\notin S_G\cup\{p\}$, let $\mathcal H(K_v;\cO)=\cO[T_{v,1},\ldots,T_{v,n-1},T_{v,n}^{\pm1}]$. We define the split Hecke algebra of level $K_f$ for $G$ by
\[
\mathcal H_G(K_f;\cO)=\Bigl(\bigotimes_{v\in S_{\Q,s}\setminus(S_G\cup\{p\})}
\mathcal H(K_v;\cO)\Bigr)\otimes_\cO\mathcal H_p(K_p;\cO).
\]
Note that, as in \cite[Definition~2.11]{Ger19}, we do not use Hecke operators at the inert primes.

Similarly, let $K^F_f=\prod_wK^F_{f,w}$ be an open compact subgroup of $\GL_n(\IA_F^\infty)$ with $K^F_{f,w}\subset\GL_n(\cO_{F,w})$ for all $w$, and let $S_F$ be the set of places $w\nmid p$ such that $K^F_{f,w}\neq\GL_n(\cO_{F,w})$. Let $\mathcal H_p(K^F_p;\cO)$ be the algebra generated by $\mathbf U^i_{\mathfrak p}$, $\bar{\mathbf U}^i_{\bar{\mathfrak p}}$, $\langle u\rangle_{\mathfrak p}$ and $\langle u\rangle_{\bar{\mathfrak p}}$, where $p\mathcal O_F=\mathfrak p\bar{\mathfrak p}$. For $w\in S_{F,s}\setminus S_F$ with $w\nmid p$, let $\mathcal H(K^F_w;\cO)=\cO[T_{w,1},\ldots,T_{w,n-1},T_{w,n}^{\pm1}]$. We define the split Hecke algebra of level $K^F_f$ for $G^F$ by
\[
\mathcal H_{F,s+p}(K^F_f;\cO)=\Bigl(\bigotimes_{w\in S_{F,s}\setminus S_F,\ w\nmid p}\mathcal H(K^F_w;\cO)\Bigr)\otimes_\cO\mathcal H_p(K^F_p;\cO).
\]
We also need its analogue for the big Hecke algebras. We denote by $\mathbb T^{\mathrm{univ}}_{s+p}\subset\mathbb T_F^{\mathrm{univ}}$ the $\Lambda_F$-subalgebra of the algebra of \cref{subsub:topdegree} generated by the spherical operators at the split places $w\nmid\mathfrak np$ and by the operators at $p$.

We now assume that $S_F$ is the set of places above $S_G$. In this case, there is a morphism $\theta:\mathcal H_{F,s+p}(K^F_f;\cO)\to\mathcal H_G(K_f;\cO)$ given by
\[
\theta(T_{w_v,i})=T_{v,i},\qquad
\theta(T_{w_v^\sigma,i})=T_{v,i}^\vee:=[K_v\alpha_{v,i}^{-1}K_v]
\]
for $v\in S_{\Q,s}\setminus(S_G\cup\{p\})$, and at $p\mathcal O_F=\mathfrak p\bar{\mathfrak p}$ by
\[
\theta(\mathbf U^i_{\mathfrak p})=\mathbf U^{i}_{G,p},\quad
\theta(\bar{\mathbf U}^i_{\bar{\mathfrak p}})=\mathbf U^{n-i}_{G,p}(\mathbf U^{n}_{G,p})^{-1},\quad
\theta(\langle u\rangle_{\mathfrak p})=\langle u\rangle_p,\quad
\theta(\langle u\rangle_{\bar{\mathfrak p}})=\langle u^{-1}\rangle_p
\]
for $1\le i\le n$, where $\mathbf U^{0}_{G,p}=1$. The map $\theta$ is surjective by construction. The same formulas, where the diamond operators are sent through $c_\ast$, define a morphism of $\Lambda_F$-algebras
\[
\theta^{\mathrm{univ}}:\mathbb T^{\mathrm{univ}}_{s+p}\longrightarrow\mathbf h,
\]
where $\mathbf h$ is regarded as a $\Lambda_F$-algebra via $\iota_G\circ c_\ast$. The morphism $\theta^{\mathrm{univ}}$ is also surjective, since $\mathbf h$ is finite over $\Lambda$ and generated by the images of these operators.

\subsubsection{Classical points}

Let $\mu$ be a dominant weight and $\mu_F=(\mu,\mu^\vee)$. We denote by $h_G(K_f;\cO)$ the image of $\mathcal H_G(K_f;\cO)$ in $\operatorname{End}_\cO H^0(Y_G(K_f),V_\mu(\cO))$. At the tame ramified places, if $q=ww^c\in S_G$, we take $K_{f,q}=K(q^{c_q})$, $K^F_{f,w}=K(w^{c_q})$ and $K^F_{f,w^c}=K((w^c)^{c_q})$, as in \cref{subsection:GH}. 

Since $G(\R)$ is compact, we have the decomposition
\[
H^0(Y_G(K_f),V_\mu(\IC))=\bigoplus_{\Pi\in\mathrm{Coh}(G,\mu,K_f)}\Pi_f^{K_f}.
\]
On the other hand, the cuspidal cohomology $H^{t_F}_{\mathrm{cusp}}(Y^F(K^F_f),V_{\mu_F}(\IC))$ decomposes as
\[
H^{t_F}_{\mathrm{cusp}}(Y^F(K^F_f),V_{\mu_F}(\IC))\simeq\bigoplus_{\Pi^F\in \mathrm{Coh}(G^F,\mu_F,K_f^F)}(\Pi^F_f)^{K^F_f}\otimes H^{t_F}\bigl(\mathfrak g^F_\infty,K^F_\infty Z^F_\infty;\Pi^F_\infty\otimes V_{\mu_F}(\IC)\bigr),
\]
compatibly with the Hecke action.

We first show that the stable base change map $\theta$ can descend to corresponding cohomological Hecke algebras. Assume that $\Pi$ has simple generic parameter and that $\Pi^F=\mathrm{SBC}(\Pi)$ contributes to the cuspidal cohomology of level $K^F_f$. For $v\in S_{\Q,s}\setminus(S_G\cup\{p\})$ we have $\Pi^F_{w_v}\simeq\Pi_v$ and $\Pi^F_{w_v^\sigma}\simeq\Pi_v^\vee$, so the eigenvalues of $T_{w_v,i}$ and $T_{w_v^\sigma,i}$ on $\Pi^F$ are those of $T_{v,i}$ and $T_{v,i}^\vee$ on $\Pi$. At $p$, we have $\Pi^F_{\mathfrak p}\simeq\Pi_p$ and $\Pi^F_{\bar{\mathfrak p}}\simeq\Pi_p^\vee$. This gives the analogous statement for $\mathbf U^i_{\mathfrak p}$ and the diamond operators, and \cref{lem:3.7valuation} gives it for $\bar{\mathbf U}^i_{\bar{\mathfrak p}}$. Consequently, the Hecke eigensystem $\lambda_{\Pi^F,s+p}$ of $\Pi^F$ on $\mathcal H_{F,s+p}(K^F_f;\cO)$ satisfies
\begin{equation}\label{eq:theta-compat}
\lambda_{\Pi^F,s+p}=\lambda_\Pi\circ\theta .
\end{equation}
Moreover, for the weight $\mu_F=(\mu,\mu^\vee)$ we have
\[
\mu^\vee(\bar\alpha_{\bar{\mathfrak p},i})^{-1}=(w_0\mu)(\alpha^{(n)}_{p})(w_0\mu)(\alpha^{(n-i)}_{p})^{-1},
\]
so $\theta(\bar{\mathbf U}^i_{\bar{\mathfrak p},\mu^\vee})=\mathbf U^{n-i}_{G,p,\mu}(\mathbf U^{n}_{G,p,\mu})^{-1}$. Thus \eqref{eq:theta-compat} also holds for the normalized operators at $p$.

We next record the consequence of the residual absolute irreducibility which allows us to apply stable base change. Fix a cohomological ordinary automorphic representation $\Pi$ of $G(\IA_\Q)$ of weight $\mu$ and level $K_f$. Since $G(\R)$ is compact, its global Arthur parameter is discrete as
\[
\psi_\Pi=\boxplus_i\tau_i\boxtimes\nu_{d_i},
\]
where $\tau_i$ is cuspidal on $\GL_{n_i}(\IA_F)$ and $\nu_{d_i}$ is the irreducible $d_i$-dimensional representation of $\mathrm{SL}_2(\IC)$, see \cite[\S1.3]{KMSW14}. Since the infinitesimal character of $\Pi_\infty$ is regular, each of the representations
\[
\Sigma_{i,j}=\tau_i|\det|^{(d_i+1-2j)/2},\qquad 1\le j\le d_i,
\]
is regular $L$-algebraic, and \cite[Corollary~5.4.2]{Sch15} attaches to it a Galois representation $r_{i,j}$. We set
\[
\rho_\Pi:=\bigoplus_{i,j}r_{i,j}:G_F\longrightarrow\GL_n(\overline{\Q}_p).
\]
It is semisimple and characterized by the Hecke eigenvalues of $\Pi$ at the split unramified places. By choosing a lattice stable under the action of $\rho_\Pi$, we may denote by $\bar\rho_\Pi^{\mathrm{ss}}$ the semisimplification of its reduction, whose isomorphism class does not depend on the choice of this stable lattice. Let $\lambda_\Pi:h_G(K_f;\cO)\to\cO$ be the Hecke eigensystem of $\Pi$, and let $\mathfrak m_\Pi$ be the kernel of $\lambda_\Pi \mod \varpi$ .

\begin{lemma}\label{lem:stable-localization}
Assume that $\bar\rho_\Pi^{\mathrm{ss}}$ is absolutely irreducible. Let $\Pi'$ be an automorphic representation occurring in $H^0(Y_G(K_f),V_\mu(\cO))_{\mathfrak m_\Pi}\otimes_\cO\overline K$.
\begin{enumerate}
\item The global Arthur parameter of $\Pi'$ is simple generic.
\item $\Pi'^F:=\mathrm{SBC}(\Pi')$ is a conjugate self-dual cuspidal representation of $\GL_n(\IA_F)$ of weight $\mu_F$. Moreover, $\Pi'^F$ occurs in the decomposition of $H^{t_F}_{\mathrm{cusp}}(Y^F(K^F_f),V_{\mu_F}(\IC))$.
\end{enumerate}
\end{lemma}

\begin{proof}
(1) The residual Hecke eigensystem of $\Pi'$ coincides with that of $\Pi$, thus at the places $w\in S_{F,s}$, the characteristic polynomials of $\rho_{\Pi'}(\mathrm{Frob}_w)$ and $\rho_\Pi(\mathrm{Frob}_w)$ are the same modulo $\varpi$. By Chebotarev density and Brauer--Nesbitt, we know $\bar\rho_{\Pi'}^{\mathrm{ss}}\simeq\bar\rho_\Pi^{\mathrm{ss}}$, which is absolutely irreducible. The only possible case is $n_1=n$, thus $\psi_\Pi'$ is simple generic.

(2) By (1) and \cref{thm:stable-base-change}, $\Pi'^F$ is cuspidal, conjugate self-dual and of weight $\mu_F$. It suffices to check the level. Let $q=ww^c\in S_G$. Then $(\Pi'_q)^{K(q^{c_q})}\neq0$, and $\Pi'^F_w\simeq\Pi'_q$, $\Pi'^F_{w^c}\simeq(\Pi'_q)^\vee$. By \cref{thm:newvector}, we know that $c((\Pi'_q)^\vee)=c(\Pi'_q)$, hence $\Pi'^F_w$ and $\Pi'^F_{w^c}$ have nonzero fixed vectors under $K(w^{c_q})$ and $K((w^c)^{c_q})$. The analogous assertion at $p$ follows from \cref{proposition:localcsd}. Let $q\notin S_G\cup\{p\}$. Since $\Pi'_q$ is $G(\Z_q)$-spherical, the representation $\Pi'^F_q$ is unramified. This is clear if $q$ splits, and it follows from \cite{Min07} if $q$ is inert and from \cref{lem:ramified-unramified} if $q$ is ramified in $F$. 
\end{proof}

\subsubsection{Base change of big ordinary Hecke algebras}

Let $\mathfrak m_G\subset\mathbf h$ be a maximal ideal. As in the proof of \cite[Proposition~2.28]{Ger19}, the reduction of the Hecke eigensystem of some classical $\Pi$ corresponds to $\mathfrak m_G$. By Chebotarev density and Brauer--Nesbitt, the representation $\bar\rho_\Pi$ depends only on $\mathfrak m_G$, and we denote it by $\bar\rho_{\mathfrak m_G}$. As in \cite{Ger19}, we say that $\mathfrak m_G$ is non-Eisenstein if $\bar\rho_{\mathfrak m_G}$ is absolutely irreducible. 

We first show that, after localization at a non-Eisenstein maximal ideal, the operators at the split places and at $p$ generate the big Hecke algebra of $G^F$.

\begin{lemma}\label{lem:carayol}
Let $\mathfrak m$ be a non-Eisenstein maximal ideal of $\hF$, and $\mathbb T=(\hF)_{\mathfrak m}$.
\begin{enumerate}
\item The image of $\mathbb T^{\mathrm{univ}}_{s+p}$ in $\mathbb T$ is $\mathbb T$.
\item $\mathfrak m$ is the only maximal ideal of $\hF$ with the same inverse image in $\mathbb T^{\mathrm{univ}}_{s+p}$.
\end{enumerate}
\end{lemma}

\begin{proof}
Let $\mathbb T_F(U)_{\mathfrak m}$ be the image of $\mathbb T^{\mathrm{univ}}_F$ in $\operatorname{End}_{\mathbf D(\Lambda_F)}(F^\bullet_{\mathfrak m})$ which is a finite $\Lambda_F$-algebra with quotient $\mathbb T$. We work with $\mathbb T_F(U)_{\mathfrak m}$ rather than with $\mathbb T$, since $\mathbb T$ only acts on the top-degree cohomology $\mathbb H$, whereas the results of \cite{KT17,Car20} used below concern Hecke algebras acting on complexes at finite level. For $c\ge1$ let $\mathfrak a_c=\ker(\Lambda_F\to\cO/\varpi^c[T(1,c)])$. Since $F^\bullet_{\mathfrak m}$ is perfect, we have
\[
\operatorname{End}_{\mathbf D(\Lambda_F)}(F^\bullet_{\mathfrak m})
=\varprojlim_c\operatorname{End}_{\mathbf D(\Lambda_F/\mathfrak a_c)}
(F^\bullet_{\mathfrak m}\otimes_{\Lambda_F}\Lambda_F/\mathfrak a_c),
\]
and $F^\bullet_{\mathfrak m}\otimes_{\Lambda_F}\Lambda_F/\mathfrak a_c$ is computed by the localized ordinary part of $R\Gamma_c(Y^F(c,c),\cO/\varpi^c)$ \cite[Proposition~6.6]{KT17}. We denote by $B_c$ and $A_c$ the images of $\mathbb T^{\mathrm{univ}}_F$ and $\mathbb T^{\mathrm{univ}}_{s+p}$ in the $c$-th term, thus $\mathbb T_F(U)_{\mathfrak m}$ injects into $\varprojlim_cB_c$.

In order to apply \cite[Theorem~6.1.4]{Car20}, which assumes that the level is small in the sense of \cite[Definition~5.6]{NT16}, we need to use auxiliary primes. Fix two distinct primes $\ell_1,\ell_2\nmid 2pD_F\mathrm N(\mathfrak n)$ which split in $F$ and whose orders modulo $p$ are greater than $n$ (such primes exist by Chebotarev density, since $p>n+1$ and $F$ is linearly disjoint from $\Q(\zeta_p)$). For $j=1,2$, let $U'_j\subset U(c,c)$ be the normal subgroup which differs from $U(c,c)$ only at the two places above $\ell_j$, where it is the principal congruence subgroup of level $\ell_j$. Then $U'_j$ is small, and $[U(c,c):U'_j]=\#\GL_n(\mathbb F_{\ell_j})^2$ is prime to $p$, so the covering $Y^F(U'_j)\to Y^F(c,c)$ is Galois of degree prime to $p$ by \cite[Lemma~6.1]{KT17}, thus the pullback map and the trace map realize $R\Gamma_c(Y^F(c,c),\cO/\varpi^c)$ as a direct summand of $R\Gamma_c(Y^F(U'_j),\cO/\varpi^c)$. Since the ordinary part is also stable under the action of Hecke operators, the image in $B_c$ of the spherical operators at the places $w\nmid\mathfrak np\ell_jD_F$ is a quotient of the localized derived Hecke algebra of level $U'_j$ of \cite[\S6.7]{Car20}. Then for $j=1,2$, \cite[Theorem~6.1.4]{Car20} gives a representation $\rho_{c,j}:G_F\to\GL_n(B_c)$ such that
\[
\det\bigl(X-\rho_{c,j}(\mathrm{Frob}_w)\bigr)=\sum_{i=0}^n(-1)^iq_w^{i(i-1)/2}T_{w,i}X^{n-i}
\]
for every place $w\nmid\mathfrak np\ell_jD_F$. 

Now let $w\nmid\mathfrak npD_F$ be a place of $F$. We can choose $j$ such that $w\nmid\ell_j$. Since $\rho_{c,j}$ has finite image and $S_{F,s}$ has density one, we know $\rho_{c,j}(\mathrm{Frob}_w)$ is conjugate to $\rho_{c,j}(\mathrm{Frob}_{w'})$ for some $w'\in S_{F,s}$ with $w'\nmid\mathfrak np\ell_jD_F$. By comparing the coefficients of the characteristic polynomials, we know $q_w^{i(i-1)/2}T_{w,i}=q_{w'}^{i(i-1)/2}T_{w',i}\in A_c$, hence $T_{w,i}\in A_c$. Thus $A_c=B_c$, and the image of $\mathbb T^{\mathrm{univ}}_{s+p}$ in $\mathbb T_F(U)_{\mathfrak m}$ maps onto every $A_c=B_c$. Thus $\mathbb T_F(U)_{\mathfrak m}\simeq\varprojlim_cB_c$. Passing to the quotient $\mathbb T$ gives (1).

For (2), let $\mathfrak m'$ be another maximal ideal of $\hF$ with the same inverse image in $\mathbb T^{\mathrm{univ}}_{s+p}$. Then the residual representations attached to $\mathfrak m$ and $\mathfrak m'$ by \cite[Theorem~6.1.2]{Car20} have the same characteristic polynomials at the places $w\in S_{F,s}$ with $w\nmid\mathfrak np$. By Chebotarev density and Brauer--Nesbitt, they agree at every $w\nmid\mathfrak npD_F$, hence every generator of $\mathbb T^{\mathrm{univ}}_F$ has the same image modulo $\mathfrak m$ and modulo $\mathfrak m'$, and thus $\mathfrak m=\mathfrak m'$.
\end{proof}

We can now state and prove the main result of this subsection. For this, we first state a version of the control theorem in \cite{Ger19}.

\begin{lemma}\label{lem:Gcontrol}
Let $\mathfrak m_G\subset\mathbf h$ be a maximal ideal.
\begin{enumerate}
\item For every dominant $\mu$, the module $eH^0(Y_G(K_1),V_\mu(\cO))_{\mathfrak m_G}$ is nonzero.
\item Let $h\in\mathbf h_{\mathfrak m_G}$ be such that $\lambda_{\Pi'}(h)=0$ for every dominant weight $\mu$ and every automorphic representation $\Pi'$ occurring in $eH^0(Y_G(K_1),V_\mu(\cO))_{\mathfrak m_G}\otimes_\cO\overline K$. Then $h=0$.
\end{enumerate}
\end{lemma}

\begin{proof}
Let $S=\bigl(\varinjlim_r eH^0(Y_G(K_r),K/\cO)\bigr)_{\mathfrak m_G}$, and let $M=\operatorname{Hom}_\cO(S,K/\cO)$ be its Pontryagin dual. By \cite[Lemma~2.17]{Ger19}, $\mathbf h$ acts faithfully on $\varinjlim_r eH^0(Y_G(K_r),K/\cO)$, hence $\mathbf h_{\mathfrak m_G}$ acts faithfully on $S$ and on $M$. Let $\Lambda_{c}=\cO[[T_n(1,c)]]$, where $T_n(1,c)$ is the kernel of $T_n(\Z_p)\to T_n(\Z_p/p^{c}\Z_p)$. By \cite[Proposition~2.20]{Ger19}, the Pontryagin dual of $\varinjlim_r eH^0(Y_G(K_r),K/\cO)$ is free of finite rank over $\Lambda_c$ for $c$ large enough, and so is its direct summand $M$, as $\Lambda_c$ is local. Since $\Lambda$ is a domain which is finite over the normal domain $\Lambda_c$, every nonzero element of $\Lambda$ divides a nonzero element of $\Lambda_c$, for example the constant term of its minimal polynomial over $\operatorname{Frac}(\Lambda_c)$, hence $M$ is a torsion-free $\Lambda$-module, and thus $M$ embeds into a free $\Lambda$-module $L$ of finite rank.

Let $\mu$ be a dominant weight. By \cite[Proposition~2.22]{Ger19} and the proof of \cite[Lemma~2.25]{Ger19}, applied with $\alpha=1$ and $r=1$ there, we have
\[
(M/P_\mu M)\otimes_\cO K\simeq\operatorname{Hom}_K\bigl(eH^0(Y_G(K_1),V_\mu(K))_{\mathfrak m_G},K\bigr),
\]
compatibly with the Hecke operators. Here, with our normalization of the diamond operators, the isomorphism $\mathbf h\simeq\varprojlim_r\mathbb T^{\ord}_{G,\mu,r}$ makes $\Lambda$ act on $eH^0(Y_G(K_1),V_\mu(\cO))$ through $\phi_\mu$, so that $P_\mu$ plays the role of the ideal $\wp_{\mu,1}$ of \cite[Definition~2.24]{Ger19}, which is defined with respect to the renormalized $\Lambda$-structure of \cite[Definition~2.23]{Ger19}.

(1) Since $\mathbf h_{\mathfrak m_G}\neq0$ acts faithfully on $M$, the module $M$ is nonzero. As $M$ is also torsion-free, we have $M_{P_\mu}\neq0$. Nakayama's lemma over the local ring $\Lambda_{P_\mu}$ gives $(M/P_\mu M)\otimes_\cO K=M_{P_\mu}/P_\mu M_{P_\mu}\neq0$. Hence $eH^0(Y_G(K_1),V_\mu(K))_{\mathfrak m_G}\neq0$.

(2)  $\mathbf h$ acts on $eH^0(Y_G(K_1),V_\mu(\overline K))_{\mathfrak m_G}$ semisimply. For every dominant $\mu$, the assumption of (2) implies that $h$ kills $eH^0(Y_G(K_1),V_\mu(K))_{\mathfrak m_G}$, hence also $(M/P_\mu M)\otimes_\cO K$. Thus for every $x\in hM$ there is $k\geq0$ with $\varpi^kx\in P_\mu M\subset P_\mu L$. Since $L/P_\mu L$ is a free $\cO$-module, we know $hM\subset P_\mu L$. Since the dominant weights are Zariski dense in $\Spec\Lambda$, we know $hM\subset\bigcap_\mu P_\mu L=0$, thus $h=0$.
\end{proof}

\begin{theorem}\label{thm:bcHida}
Let $\mathfrak m_G\subset\mathbf h$ be a non-Eisenstein maximal ideal. Then there is a unique non-Eisenstein maximal ideal $\mathfrak m_F\subset\hF$ with a surjective morphism of $\Lambda_F$-algebras
\[
\theta:(\hF)_{\mathfrak m_F}\twoheadrightarrow\mathbf h_{\mathfrak m_G}
\]
compatible with the morphism $\theta^{\mathrm{univ}}$ of \cref{subsub:abstractHecke}. 
\end{theorem}

\begin{proof}
Let $\mu$ be a dominant weight and let $\Pi'$ occur in $eH^0(Y_G(K_1),V_\mu(\cO))_{\mathfrak m_G}\otimes_\cO\overline K$. Since $\bar\rho_{\Pi'}=\bar\rho_{\mathfrak m_G}$ is absolutely irreducible, \cref{lem:stable-localization} shows that $\Pi'^F$ is cuspidal and ordinary and it contributes to $eH^{t_F}_c(Y^F(1,1),V_{\mu_F}(\cO))\otimes_\cO\overline K$. By \eqref{eq:theta-compat}, we know $\lambda_{\Pi'^F,s+p}=\lambda_{\Pi'}\circ\theta^{\mathrm{univ}}$. Let $\mathfrak m'$ be the maximal ideal of $\mathbb T_F(U)$ given by the residual eigensystem of $\Pi'^F$. It is non-Eisenstein since $\bar\rho_{\Pi'^F}=\bar\rho_{\Pi'}$. It defines a maximal ideal of $\hF$ by \cref{lem:rational-control}(2), and its inverse image in $\mathbb T^{\mathrm{univ}}_{s+p}$ is $(\theta^{\mathrm{univ}})^{-1}(\mathfrak m_G)$. Hence, by \cref{lem:carayol}(2), $\mathfrak m'$ does not depend on $\mu$ and $\Pi'$, and we denote it by $\mathfrak m_F$.  Any maximal ideal $\mathfrak m$ as in the statement also has inverse image $(\theta^{\mathrm{univ}})^{-1}(\mathfrak m_G)$, so $\mathfrak m=\mathfrak m_F$ by \cref{lem:carayol}(2).

Let $T\in\mathbb T^{\mathrm{univ}}_{s+p}$ be such that $T\mathbb H=0$, and let $h$ be the image of $\theta^{\mathrm{univ}}(T)$ in $\mathbf h_{\mathfrak m_G}$. For every $\mu$ and $\Pi'$ as above, $\Pi'^F$ contributes to $H_\mu\otimes_\cO\overline K$, where $H_\mu$ is defined with $\mathfrak m=\mathfrak m_F$, so \cref{lem:rational-control}(2) gives $\lambda_{\Pi'}(h)=\lambda_{\Pi'^F,s+p}(T)=0$, hence $h=0$ by \cref{lem:Gcontrol}(2). Thus $\theta^{\mathrm{univ}}$ factors through the image of $\mathbb T^{\mathrm{univ}}_{s+p}$ in $\mathbb T$, which is $\mathbb T$ by \cref{lem:carayol}(1), and we obtain a surjective morphism of $\Lambda_F$-algebras $\theta:\mathbb T\twoheadrightarrow\mathbf h_{\mathfrak m_G}$.
\end{proof}

\subsubsection{Base change of Hida families}
\label{subsub:bcHida}

Let $\lambda:\mathbf h\to\mathbb I$ be a morphism of $\Lambda$-algebras, where $\mathbb I$ is a normal domain, finite and torsion-free over $\Lambda$. Since $\mathbb I$ is local, $\lambda$ factors through $\mathbf h_{\mathfrak m_G}$ for a maximal ideal $\mathfrak m_G$ of $\mathbf h$. By \cref{thm:bcHida}, we can determine a non-Eisenstein maximal ideal of $\mathbf{h}_F$, and we are in the setting of \cref{section:Hida} with $\mathbb T=(\hF)_{\mathfrak m_F}$. In this way, we obtain
\[
\lambda^F:=\lambda\circ\theta:\mathbb T\longrightarrow\mathbb I,
\]
and we call it the stable base change of $\lambda$. It is a Hida family in the sense of \cref{subsub:family}.

Let $P\in\mathcal A$ be of weight $\mu$. By \cite[Lemmas~2.5 and 2.25]{Ger19}, the eigensystem $\lambda\bmod P$ is realized by an ordinary automorphic representation $\Pi_P$ of $G(\IA_\Q)$ of weight $\mu$. This $\Pi_P$ may not be unique. However, since $\bar\rho_{\Pi_P}=\bar\rho_{\mathfrak m_G}$, \cref{lem:stable-localization}(1) shows that every such $\Pi_P$ has simple generic parameter, and $\Pi_P^F:=\mathrm{SBC}(\Pi_P)$ has Hecke eigensystem $\lambda^F\bmod P$ (at least on the operators at the split places and at $p$). As in the proof of \cref{thm:bcHida}, we know $\Pi_P^F$ contributes to $H_\mu\otimes_\cO\overline K$, hence its eigensystem factors through $\mathbb T$. By \cref{lem:carayol}(1), it is determined by the eigenvalues of the operators at the split places and at $p$, thus $\Pi_P^F$ is the representation attached to $\lambda^F_P$ in \cref{lem:finite-level}(2), and in particular it does not depend on the choice of $\Pi_P$.

\subsection{Twisted adjoint $p$-adic $L$-function}

Keep the notations and conventions in \cref{subsub:bcHida}. We first show that \eqref{eq:cond} holds for the stable base change Hida family $\lambda^F$. Let $\mathfrak a=\ker(\lambda)$. Since $\mathbb I$ is a domain torsion-free over $\Lambda$, we have $\mathfrak a\cap\Lambda=0$, thus $\mathfrak a$ is a minimal prime of $\mathbf h$.

\begin{proposition}\label{proposition:conductorconstant}
Suppose that $p>n$. For every finite place $w\nmid p$ of $F$, there is an integer $r_w\ge0$ such that $c\bigl((\Pi_P^F)_w\bigr)=r_w$ for all $P\in\mathcal A$.
\end{proposition}

\begin{proof}
The proof of \cite[Theorem~4.1]{Saha17} applies to the irreducible component determined by $\mathfrak a$, with the weak base change of \cite{Lab11} replaced by the stable base change of \cref{thm:stable-base-change}. Indeed, for $P\in\mathcal A$, the global Arthur parameter attached to $\lambda\bmod P$ is simple generic by \cref{lem:stable-localization}(1), so $\Pi^F_P$ is cuspidal, which is the only condition required in loc.\ cit. 
\end{proof}

Let $\mathfrak n_\lambda=\prod_{w\nmid p}w^{r_w}$. We assume that the tame level $K^p$ is chosen so that $\mathfrak n=\mathfrak n_\lambda$. Then \eqref{eq:cond} holds for $\lambda^F$ by \cref{proposition:conductorconstant}, and every $\Pi_P^F$, $P\in\mathcal A$, has the mirahoric level required in \cref{proposition:period}. Let $\mathcal K=\Frac(\mathbb I)$, and let $\mathfrak L_p\subset\mathcal K$, $\Omega_{t_F,P}$, $f_P$ and $\mathfrak d_P$ be attached to $\lambda^F$ as in \cref{section:Hida}.

\begin{theorem}\label{thm:unitarypadicL}
Assume $p>n+1$ and \eqref{eq:split}. Let $\lambda:\mathbf h\to\mathbb I$ be as above with $\mathfrak m_G$ non-Eisenstein, and let $\lambda^F$ be its stable base change. Then for every $P\in\mathcal A$ of weight $\mu$, we have $\mathfrak L_p\subset\mathbb I_P$ and
\[
\mathfrak L_p(P)=\mathfrak d_P\cdot p^{n-1}\,\Delta_\mu\,
\mathcal E_p^{\mathrm{Ad}\otimes\alpha}(\Pi_P)\,
\frac{L^{\mathrm{imp}}(\Pi_P,\mathrm{Ad}\otimes\alpha,1)}{\Omega_{t_F,P}\,f_P}\cdot\cO_P .
\]
Moreover, if \eqref{eq:Van} holds for some dominant weight, then $\mathfrak d_P=\cO_P$ for every $P\in\mathcal A$. If \eqref{eq:free-lambda} holds, then $\mathfrak L_p$ is principal. \end{theorem}

\begin{proof}
The ideal $\mathfrak m_F$ is non-Eisenstein by \cref{thm:bcHida}, hence \cref{thm:padicL-ideal} and \cref{thm:padicL} apply to $\lambda^F$. By the discussion following \cref{thm:bcHida}, the representation attached to $P$ is $\Pi_P^F$. Then \eqref{eq:decompositionAsai} and \eqref{eq:CPR} together with \cref{thm:padicL-ideal} give the formula above.
\end{proof}

\newcommand{\etalchar}[1]{$^{#1}$}
\providecommand{\bysame}{\leavevmode\hbox to3em{\hrulefill}\thinspace}
\providecommand{\MR}{\relax\ifhmode\unskip\space\fi MR }

\providecommand{\MRhref}[2]{
  \href{http://www.ams.org/mathscinet-getitem?mr=#1}{#2}
}
\providecommand{\href}[2]{#2}


\begin{thebibliography}{KMSW14}

\bibitem[ACC{\etalchar{+}}23]{ACC23}
Patrick~B. Allen, Frank Calegari, Ana Caraiani, Toby Gee, David Helm, Bao~V.
  Le~Hung, James Newton, Peter Scholze, Richard Taylor, and Jack~A. Thorne,
  \emph{Potential automorphy over {CM} fields}, Ann. of Math. (2) \textbf{197}
  (2023), no.~3, 897--1113.

\bibitem[AM17]{AM17}
U.~K. Anandavardhanan and Nadir Matringe, \emph{Test vectors for local
  periods}, Forum Math. \textbf{29} (2017), no.~6, 1245--1260.

\bibitem[Bei85]{Bei85}
Alexander~A. Beilinson, \emph{Higher regulators and values of {$L$}-functions},
  J. Soviet Math. \textbf{30} (1985), no.~2, 2036--2070.

\bibitem[Ben11]{Ben11}
Denis Benois, \emph{A generalization of {G}reenberg's {$\mathcal
  L$}-invariant}, Amer. J. Math. \textbf{133} (2011), no.~6, 1573--1632.

\bibitem[BK90]{BK90}
Spencer Bloch and Kazuya Kato, \emph{{$L$}-functions and {T}amagawa numbers of
  motives}, The {G}rothendieck {F}estschrift, {V}ol. {I}, Progr. Math.,
  vol.~86, Birkh\"auser Boston, Boston, MA, 1990, pp.~333--400.

\bibitem[Bor81]{Bor81}
Armand Borel, \emph{Stable real cohomology of arithmetic groups ii}, Manifolds
  and Lie Groups, Progress in Mathematics, vol.~14, Birkh{\"a}user, Boston,
  1981, pp.~21--55.

\bibitem[BP21]{BP21}
Rapha{\"e}l Beuzart-Plessis, \emph{Archimedean theory and $\epsilon$-factors
  for the {Asai} {Rankin}-{Selberg} integrals}, Relative Trace Formulas, Simons
  Symposia, Springer, 2021, pp.~1--50.

\bibitem[BR17]{BR17}
Baskar Balasubramanyam and Anantharam Raghuram, \emph{Special values of adjoint
  {$L$}-functions and congruences for automorphic forms on {$\mathrm{GL}_n$}
  over a number field}, Amer. J. Math. \textbf{139} (2017), no.~3, 641--679.

\bibitem[BS73]{BS73}
Armand Borel and Jean-Pierre Serre, \emph{Corners and arithmetic groups},
  Commentarii Mathematici Helvetici \textbf{48} (1973), 436--491, With an
  appendix: Arrondissement des vari\'et\'es \`a coins, by A. Douady and L.
  H\'erault.

\bibitem[BW00]{BW00}
Armand Borel and Nolan Wallach, \emph{Continuous cohomology, discrete
  subgroups, and representations of reductive groups}, second ed., Mathematical
  Surveys and Monographs, vol.~67, American Mathematical Society, Providence,
  RI, 2000.

\bibitem[Cai21]{Cai21}
Yichang Cai, \emph{Derived deformation rings and cohomology of locally
  symmetric spaces}, {Ph.D.} thesis, Universit{\'e} Sorbonne Paris Nord, 2021,
  HAL: tel-03416431.

\bibitem[Car79]{Car79}
P.~Cartier, \emph{Representations of {$p$}-adic groups: a survey}, Automorphic
  forms, representations and {$L$}-functions ({P}roc. {S}ympos. {P}ure {M}ath.,
  {O}regon {S}tate {U}niv., {C}orvallis, {O}re., 1977), {P}art 1, Proc. Sympos.
  Pure Math., vol. XXXIII, Amer. Math. Soc., Providence, RI, 1979,
  pp.~111--155.

\bibitem[Car14]{Car14}
Ana Caraiani, \emph{Monodromy and local-global compatibility for $l = p$},
  Algebra Number Theory \textbf{8} (2014), no.~7, 1597--1646. \MR{3272276}

\bibitem[Cas95]{Cas95}
William~Allen Casselman, \emph{Introduction to the theory of admissible
  representations of $p$-adic reductive groups}, Unpublished notes distributed
  by P. Sally, 1995.

\bibitem[CG18]{CG18}
Frank Calegari and David Geraghty, \emph{Modularity lifting beyond the
  {T}aylor--{W}iles method}, Invent. Math. \textbf{211} (2018), no.~1,
  297--433.

\bibitem[CGH{\etalchar{+}}20]{Car20}
Ana Caraiani, Daniel~R. Gulotta, Chi-Yun Hsu, Christian Johansson, Lucia Mocz,
  Emanuel Reinecke, and Sheng-Chi Shih, \emph{{Shimura} varieties at level
  {$\Gamma_1(p^\infty)$} and {Galois} representations}, Compositio Mathematica
  \textbf{156} (2020), 1152--1230.

\bibitem[Che04]{Che04}
Ga{\"e}tan Chenevier, \emph{Familles {$p$}-adiques de formes automorphes pour
  {${\rm GL}_n$}}, J. Reine Angew. Math. \textbf{570} (2004), 143--217.

\bibitem[Che23]{Che23}
Shih-Yu Chen, \emph{On {Deligne}'s conjecture for symmetric fourth
  {L}-functions of {Hilbert} modular forms}, Advances in Mathematics
  \textbf{414} (2023), 108860.

\bibitem[CHT08]{CHT08}
Laurent Clozel, Michael Harris, and Richard Taylor, \emph{Automorphy for some
  $\ell$-adic lifts of automorphic mod $\ell$ galois representations},
  Publications Math{\'e}matiques de l'IH{\'E}S \textbf{108} (2008), 1--181,
  With an appendix A summarizing unpublished work of Russ Mann, and an appendix
  B by Marie-France Vign{\'e}ras.

\bibitem[Clo90]{Clo90}
Laurent Clozel, \emph{Motives and automorphic forms: application of the
  functoriality principle}, Automorphic forms, {S}himura varieties, and
  {L}-functions, {V}ol.~{I}, Perspectives in Mathematics, vol.~10, Academic
  Press, Inc., Boston, MA, 1990, Proceedings of a Conference held at the
  University of Michigan, Ann Arbor, July 6--16, 1988, pp.~77--159.

\bibitem[CPR89]{CP89}
John Coates and Bernadette Perrin-Riou, \emph{On $p$-adic {L}-functions
  attached to motives over $\mathbb{Q}$}, Algebraic number theory, Adv. Stud.
  Pure Math., vol.~17, Academic Press, Boston, MA, 1989, In honor of K.
  Iwasawa, pp.~23--54.

\bibitem[CT14]{CT14}
Laurent Clozel and Jack~A. Thorne, \emph{Level-raising and symmetric power
  functoriality, {I}}, Compos. Math. \textbf{150} (2014), no.~5, 729--748.

\bibitem[Del79]{Del79}
Pierre Deligne, \emph{Valeurs de fonctions {L} et p{\'e}riodes
  d'int{\'e}grales}, Automorphic Forms, Representations and {L}-functions
  ({P}roc. {S}ympos. {P}ure {M}ath., {O}regon {S}tate {U}niv., {C}orvallis,
  {O}re., 1977), {P}art 2, Proc. Sympos. Pure Math., vol.~33, American
  Mathematical Society, Providence, RI, 1979, pp.~313--346.

\bibitem[DZ24]{DZ24}
Daniel Disegni and Wei Zhang, \emph{{Gan--Gross--Prasad} cycles and derivatives
  of {$p$}-adic {$L$}-functions}, 2024, arXiv:2410.08401.

\bibitem[EHLS20]{EHLS20}
Ellen Eischen, Michael Harris, Jianshu Li, and Christopher Skinner,
  \emph{{$p$}-adic {$L$}-functions for unitary groups}, Forum Math. Pi
  \textbf{8} (2020), e9.

\bibitem[Fla79]{Fla79}
Daniel Flath, \emph{Decomposition of representations into tensor products},
  Automorphic forms, representations and {L}-functions ({P}roc. {S}ymp. {P}ure
  {M}ath., {O}regon {S}tate {U}niv., {C}orvallis, {O}re., 1977), {P}art 1,
  Proc. Sympos. Pure Math., vol.~33, Amer. Math. Soc., Providence, R.I., 1979,
  pp.~179--183.

\bibitem[Fli88]{Fli88}
Yuval~Z. Flicker, \emph{Twisted tensors and {Euler} products}, Bull. Soc. Math.
  France \textbf{116} (1988), no.~3, 295--313.

\bibitem[Fon26]{Fon26}
Ho~Leung Fong, \emph{Adjoint {$L$}-functions, congruence ideals, and {S}elmer
  groups over {$\mathrm{GL}_n$}}, Res. Number Theory \textbf{12} (2026), no.~1,
  20.

\bibitem[FPR94]{FP94}
Jean-Marc Fontaine and Bernadette Perrin-Riou, \emph{Autour des conjectures de
  {B}loch et {K}ato : cohomologie galoisienne et valeurs de fonctions {$L$}},
  Motives ({S}eattle, {WA}, 1991), Proc. Sympos. Pure Math., vol. 55, Part 1,
  Amer. Math. Soc., Providence, RI, 1994, pp.~599--706.

\bibitem[FZ95]{FZ95}
Yuval~Z. Flicker and Dmitrii Zinoviev, \emph{On poles of twisted tensor
  {$L$}-functions}, Proc. Japan Acad. Ser. A Math. Sci. \textbf{71} (1995),
  no.~6, 114--116. \MR{1344660}

\bibitem[Ger19]{Ger19}
David Geraghty, \emph{Modularity lifting theorems for ordinary {G}alois
  representations}, Math. Ann. \textbf{373} (2019), no.~3--4, 1341--1427.

\bibitem[GJR01]{GJR01}
Stephen Gelbart, Herv{\'e} Jacquet, and Jonathan Rogawski, \emph{Generic
  representations for the unitary group in three variables}, Israel J. Math.
  \textbf{126} (2001), 173--237.

\bibitem[Gol14]{Gol14}
Wushi Goldring, \emph{Galois representations associated to holomorphic limits
  of discrete series}, Compos. Math. \textbf{150} (2014), no.~2, 191--228, With
  an appendix by Sug Woo Shin.

\bibitem[Gre94]{Gre94}
Ralph Greenberg, \emph{Trivial zeros of {$p$}-adic {$L$}-functions}, {$p$}-adic
  monodromy and the {B}irch and {S}winnerton-{D}yer conjecture ({B}oston, {MA},
  1991), Contemp. Math., vol. 165, Amer. Math. Soc., Providence, RI, 1994,
  pp.~149--174.

\bibitem[GS93]{GS93}
Ralph Greenberg and Glenn Stevens, \emph{$p$-adic {L}-functions and $p$-adic
  periods of modular forms}, Invent. Math. \textbf{111} (1993), no.~2,
  407--447.

\bibitem[Har90]{Har90}
Michael Harris, \emph{Automorphic forms and the cohomology of vector bundles on
  {S}himura varieties}, Automorphic Forms, Shimura Varieties, and L-functions
  (Laurent Clozel and James~S. Milne, eds.), Perspectives in Mathematics,
  vol.~11, Academic Press, Boston, 1990, pp.~41--92.

\bibitem[Hid81]{Hid81a}
Haruzo Hida, \emph{Congruence of cusp forms and special values of their zeta
  functions}, Invent. Math. \textbf{63} (1981), no.~2, 225--261.

\bibitem[Hid86]{Hid86}
\bysame, \emph{Galois representations into {${\rm GL}_2(\mathbb Z_p[[X]])$}
  attached to ordinary cusp forms}, Invent. Math. \textbf{85} (1986), no.~3,
  545--613.

\bibitem[Hid88a]{Hid88}
\bysame, \emph{Modules of congruence of {H}ecke algebras and {$L$}-functions
  associated with cusp forms}, Amer. J. Math. \textbf{110} (1988), no.~2,
  323--382.

\bibitem[Hid88b]{Hid88AIF}
\bysame, \emph{A {$p$}-adic measure attached to the zeta functions associated
  with two elliptic modular forms. {II}}, Ann. Inst. Fourier (Grenoble)
  \textbf{38} (1988), no.~3, 1--83.

\bibitem[Hid94]{Hid94}
\bysame, \emph{{$p$}-adic ordinary {H}ecke algebras for {${\rm GL}(2)$}}, Ann.
  Inst. Fourier (Grenoble) \textbf{44} (1994), no.~5, 1289--1322.

\bibitem[Hid95]{Hid95}
\bysame, \emph{Control theorems of {$p$}-nearly ordinary cohomology groups for
  {$\mathrm{SL}(n)$}}, Bull. Soc. Math. France \textbf{123} (1995), no.~3,
  425--475.

\bibitem[Hid98]{Hida98}
\bysame, \emph{Automorphic induction and {L}eopoldt type conjectures for
  {$\mathrm{GL}(n)$}}, Asian J. Math. \textbf{2} (1998), no.~4, 667--710.

\bibitem[Hid99]{Hid99}
\bysame, \emph{Non-critical values of adjoint {L}-functions for {SL}(2)},
  Automorphic forms, automorphic representations, and arithmetic ({F}ort
  {W}orth, {TX}, 1996), Proc. Sympos. Pure Math., vol. 66, Part 1, American
  Mathematical Society, Providence, RI, 1999, pp.~123--175. \MR{1703749}

\bibitem[Hid04]{Hid04}
\bysame, \emph{Greenberg's {$\mathcal L$}-invariants of adjoint square {G}alois
  representations}, Int. Math. Res. Not. (2004), no.~59, 3177--3189.

\bibitem[HJ24]{HJ24}
Peter Humphries and Yeongseong Jo, \emph{Test vectors for archimedean period
  integrals}, Publ. Mat. \textbf{68} (2024), no.~1, 139--185.

\bibitem[HMN25]{HMN25}
Takashi Hara, Tadashi Miyazaki, and Kenichi Namikawa, \emph{Uniform integrality
  of critical values of the {Rankin}-{Selberg} {L}-function for {GL}$_n \times
  \mathrm{GL}_{n-1}$}, Represent. Theory \textbf{29} (2025), 527--615.

\bibitem[HT01]{HT01}
Michael Harris and Richard Taylor, \emph{The geometry and cohomology of some
  simple {Shimura} varieties}, Annals of Mathematics Studies, vol. 151,
  Princeton University Press, Princeton, NJ, 2001, With an appendix by Vladimir
  G. Berkovich.

\bibitem[HZ21]{HZ19}
Joseph Hundley and Qing Zhang, \emph{Adjoint {$L$}-functions for
  {$\mathrm{GL}(3)$} and {$\mathrm{U}_{2,1}$}}, International Mathematics
  Research Notices \textbf{2021} (2021), no.~1, 324--381.

\bibitem[Jac79]{Jac79}
Herv{\'e} Jacquet, \emph{Principal {$L$}-functions of the linear group},
  Automorphic forms, representations and {$L$}-functions ({P}roc. {S}ympos.
  {P}ure {M}ath., {O}regon {S}tate {U}niv., {C}orvallis, {O}re., 1977), {P}art
  2, Proc. Sympos. Pure Math., XXXIII, American Mathematical Society,
  Providence, RI, 1979, pp.~63--86. \MR{0546609}

\bibitem[Jan24]{Jan24}
Fabian Januszewski, \emph{Non-abelian {$p$}-adic {Rankin--Selberg}
  {$L$}-functions and non-vanishing of central {$L$}-values}, Amer. J. Math.
  \textbf{146} (2024), no.~2, 495--578.

\bibitem[Jo23]{Jo23}
Yeongseong Jo, \emph{The local period integrals and essential vectors}, Math.
  Nachr. \textbf{296} (2023), no.~1, 339--367.

\bibitem[JPSS81]{JPSS81}
H.~Jacquet, I.~I. Piatetskii-Shapiro, and J.~A. Shalika, \emph{Conducteur des
  repr{\'e}sentations du groupe lin{\'e}aire}, Math. Ann. \textbf{256} (1981),
  no.~2, 199--214.

\bibitem[JPSS83]{JPSS83}
H.~Jacquet, I.~I. Piatetski-Shapiro, and J.~A. Shalika, \emph{Rankin--{S}elberg
  convolutions}, Amer. J. Math. \textbf{105} (1983), no.~2, 367--464.

\bibitem[JS81]{JS81}
H.~Jacquet and J.~A. Shalika, \emph{On {Euler} products and the classification
  of automorphic representations {I}}, Amer. J. Math. \textbf{103} (1981),
  no.~3, 499--558.

\bibitem[Kit94]{Kit94}
Koji Kitagawa, \emph{On standard {$p$}-adic {$L$}-functions of families of
  elliptic cusp forms}, {$p$}-adic monodromy and the {B}irch and
  {S}winnerton-{D}yer conjecture ({B}oston, {MA}, 1991), Contemp. Math., vol.
  165, Amer. Math. Soc., Providence, RI, 1994, pp.~81--110.

\bibitem[KMSW14]{KMSW14}
Tasho Kaletha, Alberto M{\'i}nguez, Sug~Woo Shin, and Paul-James White,
  \emph{Endoscopic classification of representations: inner forms of unitary
  groups}, 2014, arXiv:1409.3731.

\bibitem[KT17]{KT17}
Chandrashekhar~B. Khare and Jack~A. Thorne, \emph{Potential automorphy and the
  {L}eopoldt conjecture}, Amer. J. Math. \textbf{139} (2017), no.~5,
  1205--1273.

\bibitem[Lab11]{Lab11}
Jean-Pierre Labesse, \emph{Changement de base {CM} et s{\'e}ries
  discr{\`e}tes}, Stabilization of the trace formula, Shimura varieties, and
  arithmetic applications. Vol. 1, Int. Press, Somerville, MA, 2011,
  pp.~429--470.

\bibitem[Lee21]{Lee21}
Pak-Hin Lee, \emph{A {$p$}-adic {$L$}-function for non-critical adjoint
  {$L$}-values}, 2021, arXiv:2103.05589.

\bibitem[LLS24]{LLS24}
Jian-Shu Li, Dongwen Liu, and Binyong Sun, \emph{Period relations for
  {Rankin--Selberg} convolutions for {$\mathrm{GL}(n)\times
  \mathrm{GL}(n-1)$}}, Compos. Math. \textbf{160} (2024), no.~8, 1871--1915.

\bibitem[LLSS23]{LLSS23}
Jian-Shu Li, Dongwen Liu, Feng Su, and Binyong Sun, \emph{{Rankin--Selberg}
  convolutions for {GL}($n$)$\times${GL}($n$) and {GL}($n$)$\times${GL}($n-1$)
  for principal series representations}, Sci. China Math. \textbf{66} (2023),
  2203--2218.

\bibitem[Loe21]{Loe21}
David Loeffler, \emph{Spherical varieties and norm relations in {Iwasawa}
  theory}, J. Th{\'e}or. Nombres Bordeaux \textbf{33} (2021), no.~3.2,
  1021--1043.

\bibitem[LS25]{LS25}
Dongwen Liu and Binyong Sun, \emph{Relative completed cohomologies and modular
  symbols}, 2025, arXiv:1709.05762.

\bibitem[Mat89]{Mat89}
Hideyuki Matsumura, \emph{Commutative ring theory}, Cambridge Studies in
  Advanced Mathematics, vol.~8, Cambridge University Press, 1989.

\bibitem[Mat13]{Mat13}
Nadir Matringe, \emph{Essential {W}hittaker functions for {$\mathrm{GL}(n)$}},
  Doc. Math. \textbf{18} (2013), 1191--1214.

\bibitem[M{\'i}n11]{Min07}
Alberto M{\'i}nguez, \emph{Unramified representations of unitary groups}, On
  the Stabilization of the Trace Formula, Stab. Trace Formula Shimura Var.
  Arith. Appl., vol.~1, International Press, Somerville, MA, 2011,
  pp.~389--410.

\bibitem[Miy14]{Miy14}
Michitaka Miyauchi, \emph{Whittaker functions associated to newforms for
  {$\mathrm{GL}(n)$} over {$p$}-adic fields}, J. Math. Soc. Japan \textbf{66}
  (2014), no.~1, 17--24.

\bibitem[Mok15]{Mok15}
Chung~Pang Mok, \emph{Endoscopic classification of representations of
  quasi-split unitary groups}, Mem. Amer. Math. Soc. \textbf{235} (2015),
  no.~1108, vi+248.

\bibitem[NT16]{NT16}
James Newton and Jack~A. Thorne, \emph{Torsion {G}alois representations over
  {CM} fields and {H}ecke algebras in the derived category}, Forum Math. Sigma
  \textbf{4} (2016), e21.

\bibitem[PR95]{PR95}
Bernadette Perrin-Riou, \emph{Fonctions {$L$} {$p$}-adiques des
  repr{\'e}sentations {$p$}-adiques}, Ast{\'e}risque, no. 229, Soci{\'e}t{\'e}
  Math{\'e}matique de France, 1995.

\bibitem[Ric25]{Ricoul25}
Tristan Ricoul, \emph{Changements de base quadratiques r{\'e}els pour {GL}(3)
  et relations enti{\`e}res de p{\'e}riodes automorphes}, Ph.D. thesis,
  Universit{\'e} Paris 13, 2025.

\bibitem[Sah17]{Saha17}
Jyoti~Prakash Saha, \emph{Conductors in {$p$}-adic families}, Ramanujan Journal
  \textbf{44} (2017), no.~2, 359--366.

\bibitem[Sch15]{Sch15}
Peter Scholze, \emph{On torsion in the cohomology of locally symmetric
  varieties}, Ann. of Math. (2) \textbf{182} (2015), no.~3, 945--1066.

\bibitem[Sha74]{Sha74}
J.~A. Shalika, \emph{The multiplicity one theorem for {${\rm GL}_n$}}, Ann. of
  Math. (2) \textbf{100} (1974), 171--193.

\bibitem[Tit79]{Tit79}
J.~Tits, \emph{Reductive groups over local fields}, Automorphic forms,
  representations and {$L$}-functions ({P}roc. {S}ympos. {P}ure {M}ath.,
  {O}regon {S}tate {U}niv., {C}orvallis, {O}re., 1977), {P}art 1, Proc. Sympos.
  Pure Math., vol. XXXIII, Amer. Math. Soc., Providence, RI, 1979, pp.~29--69.

\bibitem[TU22]{TU22}
Jacques Tilouine and Eric Urban, \emph{Integral period relations and
  congruences}, Algebra Number Theory \textbf{16} (2022), no.~3, 647--695.

\bibitem[TU24]{TU24}
\bysame, \emph{On the cohomology of {$\mathrm{GL}(N)$} and adjoint {S}elmer
  groups}, Int. Math. Res. Not. IMRN \textbf{2024} (2024), no.~3, 2622--2700.

\bibitem[TU26]{TU26}
\bysame, \emph{On {Iwasawa} theory of derived deformations of {Galois}
  representations}, Preprint, to appear in a special issue of Pure and Applied
  Mathematics Quarterly in memory of John Coates, 2026.

\bibitem[Urb95]{Urb95}
{\'E}ric Urban, \emph{Formes automorphes cuspidales pour {GL}$_2$ sur un corps
  quadratique imaginaire. {V}aleurs sp{\'e}ciales de fonctions {$L$} et
  congruences}, Compositio Math. \textbf{99} (1995), no.~3, 283--324.

\bibitem[Wal92]{Wa92}
Nolan~R. Wallach, \emph{Real reductive groups {II}}, Pure and Applied
  Mathematics, vol. 132, Academic Press, Inc., San Diego, CA, 1992.
  \MR{1170566}

\bibitem[Wan26]{Wan26}
Zheng Wang, \emph{Exact archimedean {F}licker--{R}allis periods on
  cohomological minimal {$K$}-types}, 2026, arXiv:2610.31018.

\bibitem[Wei94]{Wei94}
Charles~A. Weibel, \emph{An introduction to homological algebra}, Cambridge
  Studies in Advanced Mathematics, vol.~38, Cambridge University Press, 1994.

\bibitem[Zha14]{Zha14}
Wei Zhang, \emph{Automorphic period and the central value of {Rankin--Selberg}
  {$L$}-function}, J. Amer. Math. Soc. \textbf{27} (2014), no.~2, 541--612.

\end{thebibliography}
\end{document}